\RequirePackage{fix-cm}
\documentclass[a4paper,11pt,oneside,openany]{book}
\usepackage[width=425pt,height=659pt,top=31.0mm,headheight=15pt,headsep=16pt,footskip=29pt]{geometry}
\usepackage{amsmath,amssymb,amsfonts,amsthm,mathtools,mathrsfs,bm}
\DeclareFontFamily{U}{rsfs}{\skewchar\font127 }
\DeclareFontShape{U}{rsfs}{m}{n}{<-6>rsfs5 <6-9>rsfs7 <9->rsfs10}{}
\usepackage{iftex}
\ifPDFTeX
\usepackage[T1]{fontenc}
\usepackage{lmodern}
\else
\usepackage{fontspec}
\fi
\usepackage{array,booktabs,enumitem,xcolor,titlesec,fancyhdr}
\definecolor{deep}{HTML}{132D40}
\definecolor{pine}{HTML}{006259}
\definecolor{ash}{HTML}{435D6C}
\usepackage[colorlinks,linkcolor=pine,citecolor=pine,urlcolor=pine,bookmarksnumbered,bookmarksdepth=2,bookmarksopen,bookmarksopenlevel=0,pdfusetitle]{hyperref}
\hypersetup{pdftitle={Quantitative homogenization of Hamilton–Jacobi equations by comparison},pdfauthor={Kai Qin}}
\newcommand{\bodybaseline}{13.35pt}
\newcommand{\displaygap}{6.8pt}
\let\booknormalsize\normalsize
\renewcommand{\normalsize}{%
  \booknormalsize\fontsize{10.5pt}{\bodybaseline}\selectfont
  \setlength{\abovedisplayskip}{\displaygap\space plus 2pt minus 3pt}%
  \setlength{\belowdisplayskip}{\displaygap\space plus 2pt minus 3pt}%
  \setlength{\abovedisplayshortskip}{3pt plus 2pt}%
  \setlength{\belowdisplayshortskip}{5pt plus 2pt minus 2pt}}
\DeclareMathSizes{10.5}{10.5}{7.5}{5.5}
\normalsize
\allowdisplaybreaks[2]
\setlist{topsep=4pt,itemsep=3pt,parsep=0pt}
\titleformat{\chapter}[display]{\normalfont\color{deep}\bfseries\LARGE\raggedright\hyphenpenalty=10000\exhyphenpenalty=10000}
{\sffamily\small\bfseries\color{pine}\MakeUppercase{\chaptertitlename}\quad\thechapter}{8pt}{}[\vspace{4pt}{\color{pine}\titlerule[.7pt]}]
\titlespacing*{\chapter}{0pt}{0pt}{18pt}
\titleformat{\section}{\large\bfseries\color{deep}\raggedright\hyphenpenalty=10000}{\thesection}{.8em}{}
\titleformat{\subsection}{\normalsize\bfseries\color{deep}}{\thesubsection}{.7em}{}
\titlespacing*{\section}{0pt}{15pt plus 2pt minus 2pt}{6pt}
\titlespacing*{\subsection}{0pt}{11pt plus 2pt minus 1pt}{4pt}
\fancypagestyle{plain}{\fancyhf{}\fancyfoot[C]{\sffamily\small\color{pine}\thepage}}
\newtheorem{theorem}{Theorem}[chapter]
\newtheorem{lemma}[theorem]{Lemma}
\newtheorem{proposition}[theorem]{Proposition}
\newtheorem{corollary}[theorem]{Corollary}
\newcounter{mainrate}
\makeatletter
\renewcommand{\themainrate}{\Alph{mainrate}}

\newcommand{\RateEntry}[2]{#2:\nobreakspace Theorem~#1}
\newenvironment{modelrate}[2]{%
  \stepcounter{mainrate}%
  \setlength{\abovedisplayskip}{5pt plus 1pt minus 1pt}%
  \setlength{\belowdisplayskip}{5pt plus 1pt minus 1pt}%
  \setlength{\abovedisplayshortskip}{2.5pt plus 1pt}%
  \setlength{\belowdisplayshortskip}{4pt plus 1pt minus 1pt}%
  \subsection{\protect\RateEntry{\themainrate}{#1}}%
  \edef\@currentlabel{\themainrate}\edef\@currentlabelname{#1: Theorem \themainrate}\label{rate:#2}%
  \ignorespaces
}{\par}
\makeatother
\newcommand{\modelpair}[2]{%
  \noindent Consider the microscopic and effective equations
  \[
    \begin{aligned}
    #1&=0,\\
    #2&=0.
    \end{aligned}
  \]
  \ignorespaces}
\newenvironment{rateconditions}{%
  \begin{description}[leftmargin=3.35em,labelwidth=2.65em,labelsep=.7em,
    font=\normalfont\sffamily\color{deep},align=left,topsep=4pt,
    parsep=0pt,itemsep=2.5pt]
}{\end{description}}

\newcommand{\ratenote}[1]{\par\smallskip\noindent\textit{#1.}\enspace\ignorespaces}

\theoremstyle{definition}

\newtheorem{example}[theorem]{Example}

\theoremstyle{remark}
\newtheorem{remark}[theorem]{Remark}
\numberwithin{equation}{chapter}
\newcommand{\eps}{\varepsilon}
\newcommand{\R}{\mathbb R}
\newcommand{\T}{\mathbb T}
\newcommand{\Z}{\mathbb Z}
\newcommand{\N}{\mathbb N}
\newcommand{\E}{\mathbb E}
\newcommand{\PP}{\mathbb P}
\newcommand{\cG}{\mathcal G}
\DeclareMathOperator{\Lip}{Lip}
\DeclareMathOperator{\osc}{osc}
\DeclareMathOperator{\dist}{dist}
\DeclareMathOperator{\diam}{diam}

\DeclareMathOperator{\supp}{supp}
\DeclareMathOperator{\co}{co}

\DeclareMathOperator{\Var}{Var}
\DeclareMathOperator{\Cov}{Cov}
\DeclareMathOperator*{\esssup}{ess\,sup}

\newcommand{\arxivref}[1]{\mbox{\href{https://arxiv.org/abs/#1}{arXiv:#1}}}
\newcommand{\doiref}[1]{\mbox{\href{https://doi.org/#1}{doi:#1}}}
\newcommand{\BookmarkResult}[1]{}
\makeatletter
\def\GuideField{}
\newcommand{\GuideMark}[1]{\gdef\GuideField{#1}}
\newcommand{\GuideLink}[2]{\hyperref[#1]{\textcolor{pine}{#2}}}
\newcommand{\GuideRate}[1]{\GuideLink{rate:#1}{Theorem~\ref*{rate:#1}}}
\newcommand{\GuideExample}[1]{\GuideLink{#1}{Example~\ref*{#1}}}
\newcommand{\GuideExtension}{\GuideLink{in:contacts}{extensions of Section~\ref*{in:contacts}}}
\newcommand{\GuideAnchor}[1]{\leavevmode\phantomsection\label{overview:#1}}
\newcommand{\ProofTitle}[2]{\hyperref[overview:#1]{\textcolor{deep}{#2}}}
\newcommand{\ProofLink}[1]{\hyperref[#1]{\S\ref*{#1}}}
\newenvironment{proofmap}[1]{%
  \par\smallskip\noindent\begin{minipage}{\linewidth}
  \centering\fontsize{9.65}{12.1}\selectfont
  \setlength{\tabcolsep}{3pt}\renewcommand{\arraystretch}{1.16}%
  \begin{tabular*}{\linewidth}{@{\extracolsep{\fill}}*{#1}{c}@{}}
  \toprule
}{\bottomrule\end{tabular*}\end{minipage}\par}
\newcommand{\ContentsGap}{7.8pt}
\newcommand{\ContentsLeading}{14.00}
\newcommand{\ContentsSubLeading}{13.00}
\newcommand{\ContentsNumber}{29pt}
\newcommand{\ContentsSubNumber}{36pt}
\newcommand{\ContentsSectionGap}{3.35pt}

\renewcommand*\l@chapter[2]{%
  \par\addpenalty{-\@highpenalty}\addvspace{\ContentsGap}%
  \begingroup
  \fontsize{10.45}{11.7}\selectfont
  \setlength\@tempdima{\ContentsNumber}\parindent\z@\parfillskip\z@
  \noindent\bfseries #1%
  \ifx\GuideField\@empty\else
    \textcolor{pine}{:}\nobreakspace\mbox{\GuideField}%
  \fi
  \nobreak\hfill\nobreak\hb@xt@26pt{\hss #2}\par
  \endgroup\gdef\GuideField{}\nobreak\vskip 1.7pt\relax}
\renewcommand*\l@section[2]{%
  \addvspace{\ContentsSectionGap}%
  \begingroup\hypersetup{linkcolor=deep}%
  \fontsize{10.25}{\ContentsLeading}\selectfont
  \@dottedtocline{1}{\ContentsNumber}{\ContentsNumber}{#1}{#2}\endgroup}
\renewcommand*\l@subsection[2]{%
  \begingroup\hypersetup{linkcolor=ash}%
  \fontsize{9.55}{\ContentsSubLeading}\selectfont
  \@dottedtocline{2}{\dimexpr\ContentsNumber+\ContentsNumber\relax}{\ContentsSubNumber}{#1}{#2}\endgroup}
\renewcommand{\@dotsep}{6.3}
\renewcommand{\@pnumwidth}{23pt}
\renewcommand{\@tocrmarg}{28pt}

\makeatother

\title{Quantitative homogenization of\\Hamilton--Jacobi equations\\by comparison}
\author{Kai Qin}
\date{December 14, 2026}

\begin{document}
\frontmatter
\thispagestyle{empty}
\pdfbookmark[0]{Title and abstract}{title}

\vspace*{43pt}
\makeatletter
\noindent{\color{deep}\fontsize{24}{29}\selectfont\bfseries\@title\par}
\vspace{18pt}
\noindent{\large\@author\par}
\vspace{5pt}
\noindent{\color{ash}\@date\par}
\makeatother
\vspace{19pt}{\color{pine}\hrule height .8pt}\vspace{22pt}
\noindent{\sffamily\bfseries\color{pine} Abstract}\par\smallskip
\noindent
We estimate the homogenization error for convex Hamilton--Jacobi
equations by two comparison arguments. \emph{Comparison by evolution}
gives a lower bound by evolving a minimum of planes below the
initial datum and an upper bound by evolving a cone above it.
\emph{Comparison with correctors} starts with a corrector at each
fixed slope. We construct smooth comparison functions and add the
correctors at their local slopes.

In both arguments we ask how much of the rate for linear initial
data carries over to Lipschitz data. The four applications cover
first- and second-order equations in periodic and random media.

\medskip
\noindent{\small\color{ash}\textit{Keywords.} Periodic and stochastic homogenization, viscosity solutions, convex duality, comparison principle, rates of convergence.}\par

\vfill
\begingroup
\small
\noindent\textit{Qiuzhen College, Tsinghua University, Beijing 100084}\par
\vspace{2pt}
\noindent\href{mailto:qin-j21@mails.tsinghua.edu.cn}{qin-j21@mails.tsinghua.edu.cn}\par
\endgroup
\clearpage
\pdfbookmark[0]{Contents}{contents}
\markboth{Contents}{Contents}
\makeatletter
{\linespread{1.00}\fontsize{10.6}{11.8}\selectfont
 \@starttoc{toc}\par}
\makeatother

\mainmatter

\chapter{Introduction}\label{ch:start}
\section{The homogenization problem}\label{in:intro}

Let $H(p,y)$ be convex in $p$ and let $g$ be a Lipschitz function
on $\R^n$. We consider the Cauchy problem
\begin{equation}\label{in:problem}
 u_t^\eps-\tfrac{\sigma\eps}{2}\Delta u^\eps
       +H(Du^\eps,x/\eps)=0,\qquad u^\eps(\cdot,0)=g .
\end{equation}
We take $\sigma=0$ for the first-order equation and $\sigma=1$
for the second-order equation with small diffusion.

In homogenization one seeks an effective Hamiltonian $h$ such that,
as $\eps\to0$, $u^\eps$ converges locally uniformly to the solution of
\begin{equation}\label{in:effective}
 u_t+h(Du)=0,\qquad u(\cdot,0)=g .
\end{equation}
The effective Hamiltonian $h$ depends on $H$ and $\sigma$.
We seek the decay rate of $|u^\eps-u|$ as $\eps\to0$.

Write $p$ for momentum and $q$ for velocity. The microscopic and
effective Lagrangians are
\begin{equation}\label{in:duals}
 L(q,y)=\sup_p\{p\cdot q-H(p,y)\},\qquad
 \beta(q)=\sup_p\{p\cdot q-h(p)\}.
\end{equation}
For finite convex $h$, the Hopf--Lax formula gives
\begin{equation}\label{in:hopf}
 u(x,t)=\min_z\left\{g(z)+t\beta\left(\frac{x-z}{t}\right)\right\},
 \qquad t>0 .
\end{equation}

\section{From linear to Lipschitz initial data}\label{in:cuspsection}

For the initial datum $g_p(y)=p\cdot y$, write $u_p^\eps$ and $u_p$
for the microscopic and effective solutions. The effective solution
is the plane $u_p(x,t)=p\cdot x-th(p)$. Substituting
\[
 u_p(x,t)+\eps\chi(p,x/\eps)
\]
into the microscopic equation gives the cell problem for $\chi=\chi(p,\cdot)$,
\begin{equation}\label{in:cell}
 -\tfrac{\sigma}{2}\Delta\chi+H(p+D\chi,y)=h(p).
\end{equation}
When $H$ is periodic in $y$, a \emph{corrector at slope $p$} is a
periodic viscosity solution of \eqref{in:cell}.

\begin{theorem}[Linear initial data]\label{thm:linear-opening}
Let $\sigma\in\{0,1\}$. Assume comparison and let $H$ be periodic
in $y$. If $\chi$ is a corrector at slope $p$, then
\[
 \sup_{x\in\R^n,\,t\ge0}|u_p^\eps(x,t)-u_p(x,t)|
 \le\eps\,(\max\chi-\min\chi).
\]
\end{theorem}
\begin{proof}
The corrected plane solves the microscopic equation by \eqref{in:cell}.
Its translates by $-\eps\max\chi$ and $-\eps\min\chi$ bracket $g_p$
initially. Comparison gives the estimate.
\end{proof}

For Lipschitz data the slope can vary. We might try
\[
 u(x,t)+\eps\chi(Du(x,t),x/\eps).
\]
The gradient $Du$ need not exist everywhere, and $\chi$ may lack
regularity in $p$. In some first-order problems one cannot even choose
$\chi$ continuously in $p$~\cite[Theorem~5.4]{MTY}. The next example
shows that the $O(\eps)$ rate itself can fail.

\begin{example}[A periodic equation with logarithmic loss]\label{ex:periodic-opening}
Let $\sigma=1$, $g(x)=|x|$ and $\psi(y)=2+\cos(2\pi y_1)$. For
\begin{equation}\label{in:potential}
 H(p,y)=\tfrac12|p|^2+V(y),\qquad V(y)=-\frac{\Delta\psi(y)}{2\psi(y)},
\end{equation}
the error at $(0,1)$ is
\begin{equation}\label{in:cusp}
 u^\eps(0,1)-u(0,1)=\tfrac n2\eps\log(1/\eps)+O(\eps).
\end{equation}
\end{example}
\begin{proof}
At $p=0$ the corrector $-\log\psi$ gives $h(0)=0$.
Reflection in the cell equation gives $h(-p)=h(p)$.
By convexity $\min h=0$, hence $\beta\ge\beta(0)=0$ and
\[
 u(0,1)=\min_y\{|y|+\beta(-y)\}=0.
\]
For $v=\exp(-u^\eps/\eps)$,
\[
 v_t=\tfrac{\eps}{2}\Delta v+\eps^{-1}V(x/\eps)v,\qquad
 v(x,0)=e^{-|x|/\eps}.
\]
Let $k_s$ be the heat kernel of $\tfrac12\Delta+V$ on $\R^n$.
In microscopic coordinates,
\[
 v(0,1)=\int_{\R^n}k_{1/\eps}(0,y)e^{-|y|}\,dy .
\]
For large $s$ we have the heat kernel estimate \cite[Theorem~A.1]{LTY}
\begin{equation}\label{in:heat}
 c\,s^{-n/2}\mathbf1_{\{|y-w|\le1\}}\le k_s(y,w)\le C\,s^{-n/2}.
\end{equation}
Integrating against $e^{-|y|}$ yields $v(0,1)\asymp\eps^{n/2}$.
Taking $-\eps\log v(0,1)$ proves the assertion.
\end{proof}

For the same equation every plane has error $O(\eps)$, while the cone
has error of order $\eps\log(1/\eps)$. How much of the rate for
planes carries over to general Lipschitz data?

Section~\ref{in:evolve} starts with the plane error $u_p^\eps-u_p$
in the evolution of $g_p$, and Section~\ref{in:correctors} starts
with the corrector $\chi(p,\cdot)$ at the same slope.

\section{Two routes from comparison to convergence rates}\label{in:contacts}

\subsection{Comparison by evolution: a minimum of planes and a cone}\label{in:evolve}

Fix $(x,t)$ with $t>0$. We seek initial data $g^-\le g\le g^+$
whose effective solutions both take the value $u(x,t)$ at $(x,t)$.
Let $z$ minimize \eqref{in:hopf} and take $M\ge\Lip g$.
By convex duality,
\begin{equation}\label{in:betaM}
 \beta_M(q)=\max_{|p|\le M}\{p\cdot q-h(p)\}
           =\min_{q'}\{\beta(q')+M|q-q'|\}.
\end{equation}
Since $\min_y\{g(y)+M|y-w|\}=g(w)$, we have
\begin{equation}\label{in:origin}
 \min_y\left\{g(y)+t\beta_M\left(\frac{x-y}{t}\right)\right\}
 =\min_w\left\{g(w)+t\beta\left(\frac{x-w}{t}\right)\right\}=u(x,t).
\end{equation}
As $\beta_M\le\beta$, $z$ minimizes both expressions. Set
\begin{equation}\label{in:data}
 \begin{aligned}
 g^-(y)&=u(x,t)-t\beta_M\left(\frac{x-y}{t}\right)
       =\min_{|p|\le M}\{u(x,t)+p\cdot(y-x)+th(p)\},\\
 g^+(y)&=g(z)+M|y-z|.
 \end{aligned}
\end{equation}
By \eqref{in:origin} and the Lipschitz continuity of $g$,
\begin{equation}\label{in:order}
 g^-\le g\le g^+,\qquad g^-(z)=g(z)=g^+(z).
\end{equation}
Write $S_s,S_s^\eps$ for the effective and microscopic evolutions and set
\begin{equation}\label{in:operators}
 u^\pm(\cdot,s)=S_sg^\pm,\qquad
 u^{\eps,\pm}(\cdot,s)=S_s^\eps g^\pm .
\end{equation}
For either sign, $g^\pm(y)+t\beta((x-y)/t)\ge u(x,t)$ with equality
at $y=z$. Thus Hopf--Lax and comparison give
\begin{equation}\label{in:contact}
 u^-(x,t)=u(x,t)=u^+(x,t),\qquad
 u^{\eps,-}(x,t)\le u^\eps(x,t)\le u^{\eps,+}(x,t).
\end{equation}
Subtracting $u(x,t)$ gives
\begin{equation}\label{in:main}
 \boxed{\ (u^{\eps,-}-u^-)(x,t)\le (u^\eps-u)(x,t)
                       \le (u^{\eps,+}-u^+)(x,t).\ }
\end{equation}

In \eqref{in:main} each error is the microscopic evolution minus the
effective one. We first estimate \GuideAnchor{planes}the plane errors
$u_p^\eps-u_p$, then obtain \GuideAnchor{lower}the lower bound by
evolving the minimum of planes $g^-$ and \GuideAnchor{upper}the upper
bound by evolving the cone $g^+$. The table shows where we carry out these
three steps for Theorems~\ref{rate:periodic}, \ref{rate:periodicvis}
($m=2$), \ref{rate:random} and \ref{rate:randomvis}.

\begin{proofmap}{4}
\textbf{Theorem}&\textbf{Plane errors}&\textbf{Lower bound}&\textbf{Upper bound}\\
\midrule
\GuideLink{rate:periodic}{A}&\ProofLink{01:sec-plane}&\ProofLink{two:minimum}&\ProofLink{01:sec-select}\\
\GuideLink{rate:periodicvis}{B ($m=2$)}&\ProofLink{02:planes-stage}&\ProofLink{two:smooth-min}&\ProofLink{two:steps}\\
\GuideLink{rate:random}{C}&\ProofLink{03:moving}&\ProofLink{03:lower-stage}&\ProofLink{two:truncation}\\
\GuideLink{rate:randomvis}{D}&\ProofLink{04:plane-stage}&\ProofLink{04:lower-stage}&\ProofLink{04:upper-stage}\\
\end{proofmap}

\subsection{Comparison with correctors: endpoint errors and residuals}\label{in:correctors}

\GuideAnchor{cells}For each slope $p$ we choose an exact or
approximate corrector $\chi(p,\cdot)$ for \eqref{in:cell}.
\GuideAnchor{profiles}We fix the additive constants in the smooth
comparison functions $W^-$ and $W^+$ by requiring
\begin{equation}\label{in:W-contact}
 W^-(x,t)=u(x,t)=W^+(x,t).
\end{equation}
Let $z$ minimize \eqref{in:hopf} and take $M\ge\Lip g$.
We choose $W^-$ and $W^+$ to approximate two space--time cones,
one extending backward from $(x,t)$ and the other forward from $(z,0)$,
\begin{equation}\label{in:W-cones}
 \begin{aligned}
 W^-(y,s)&\approx u(x,t)-(t-s)\beta_M\left(\frac{x-y}{t-s}\right),\\
 W^+(y,s)&\approx g(z)+s\beta_M\left(\frac{y-z}{s}\right),
 \qquad 0<s<t .
 \end{aligned}
\end{equation}
\GuideAnchor{add}We add the corrector at the local slope,
\begin{equation}\label{in:W-corrected}
 W^{\eps,\pm}(y,s)=W^\pm(y,s)+\eps\chi(DW^\pm(y,s),y/\eps).
\end{equation}

Write $\mathcal P^\eps v=v_s-\tfrac{\sigma\eps}2\Delta v+H(Dv,y/\eps)$
and $a_+=\max\{a,0\}$. Each $E_\pm$ is the sum of the initial
error and the accumulated one-sided residual,
\begin{equation}\label{in:W-errors}
 \begin{aligned}
 E_-(s)&=\big\|(W^{\eps,-}(\cdot,0)-g)_+\big\|_\infty
   +\int_0^s\big\|(\mathcal P^\eps W^{\eps,-}(\cdot,r))_+\big\|_\infty\,dr,\\
 E_+(s)&=\big\|(g-W^{\eps,+}(\cdot,0))_+\big\|_\infty
   +\int_0^s\big\|(-\mathcal P^\eps W^{\eps,+}(\cdot,r))_+\big\|_\infty\,dr .
 \end{aligned}
\end{equation}
We compare $u^\eps$ with the subsolution $W^{\eps,-}-E_-$ and the
supersolution $W^{\eps,+}+E_+$. Subtracting the common value in
\eqref{in:W-contact} gives
\begin{equation}\label{in:W-bound}
 \boxed{\ (W^{\eps,-}-W^-)(x,t)-E_-(t)\le (u^\eps-u)(x,t)
              \le (W^{\eps,+}-W^+)(x,t)+E_+(t).\ }
\end{equation}

For Theorem~\ref{rate:periodicvis} with $2\le m\le\infty$,
we construct the correctors in \ProofLink{02:cell-est} and
the comparison functions in \ProofLink{02:comparison-functions}.
We add the correctors in \ProofLink{02:add-stage} and derive
the error bound in \ProofLink{02:conclusion}.

\begin{proofmap}{5}
\textbf{Theorem}&\textbf{Correctors}&\textbf{Comparison functions}&\textbf{Corrected functions}&\GuideAnchor{bound}\textbf{Error bound}\\
\midrule
\GuideLink{rate:periodicvis}{B}&\ProofLink{02:cell-est}&\ProofLink{02:comparison-functions}&\ProofLink{02:add-stage}&\ProofLink{02:conclusion}\\
\end{proofmap}

\smallskip
Appendix~\ref{app:cells} shows how to
\hyperref[tr:fixed]{recover local correctors from plane errors} and
\hyperref[tr:varying]{use correctors that are H\"older continuous in $p$}.
Both techniques may be useful in other models.

\section{Notation and scaling}\label{in:notation}

\noindent\textbf{Initial data and solutions.}
For each datum $f$, write $u_f(\cdot,s)=S_s f$ and
$u_f^\eps(\cdot,s)=S_s^\eps f$. Since $H$ is independent of time,
$S_{r+s}=S_rS_s$ and $S_{r+s}^\eps=S_r^\eps S_s^\eps$.

\par\smallskip{\centering
\renewcommand{\arraystretch}{1.15}
\begin{tabular}{@{}lcccc@{}}
\toprule
Initial datum $f$ & $g$ & $g_p$ & $g^-(\cdot;x,t)$ & $g^+(\cdot;z)$\\\midrule
Effective solution $u_f$ & $u$ & $u_p$ & $u^-$ & $u^+$\\
Microscopic solution $u_f^\eps$ & $u^\eps$ & $u_p^\eps$ & $u^{\eps,-}$ & $u^{\eps,+}$\\
\bottomrule
\end{tabular}
\par}\smallskip

\smallskip\noindent\textbf{Effective solutions for the comparison data.}
For $r\ge0$ write
\begin{equation}\label{in:action}
 \mathscr L_M(z,x,r)=\max_{|p|\le M}\{p\cdot(x-z)-rh(p)\}
 =\begin{cases}r\beta_M((x-z)/r),&r>0,\\ M|x-z|,&r=0.\end{cases}
\end{equation}
The Hopf--Lax formula applied to \eqref{in:data} gives
\begin{equation}\label{in:table}
 \begin{aligned}
 u^-(y,s)&=u(x,t)-\mathscr L_M(y,x,t-s),\\
 u^+(y,s)&=g(z)+\mathscr L_M(z,y,s),\qquad 0\le s\le t .
 \end{aligned}
\end{equation}

\smallskip\noindent\textbf{Comparison with correctors.}
In \eqref{in:W-corrected}, $W^\pm$ and $\chi$ may depend on $\eps$.
We may replace the initial errors in \eqref{in:W-errors} by upper
bounds $E_\pm(0)$ and the integrands by continuous upper bounds
$\ell_\pm$. We then set
\begin{equation}\label{in:error-bounds}
 E_\pm(s)=E_\pm(0)+\int_0^s\ell_\pm(r)\,dr .
\end{equation}
Comparison on $\R^n\times[0,t]$ gives
\begin{equation}\label{two:res}
 W^{\eps,-}(y,s)-E_-(s)\le u^\eps(y,s)\le W^{\eps,+}(y,s)+E_+(s),
 \qquad 0\le s\le t .
\end{equation}
Without the normalization \eqref{in:W-contact}, we use \eqref{two:res}
at $(x,t)$ and estimate the endpoint errors
\({W^{\eps,\pm}(x,t)-u(x,t)}\) directly.

\smallskip\noindent\textbf{Microscopic and effective actions.}
For an absolutely continuous path $\gamma$ set
\[
 I^\eps_{a,b}(\gamma)=\int_a^b L(\dot\gamma(s),\gamma(s)/\eps)\,ds,\qquad
 I_{a,b}(\gamma)=\int_a^b\beta(\dot\gamma(s))\,ds.
\]
For the first-order problem with a path formula, fix $z,x$ and $t>0$. Then
\begin{equation}\label{in:microaction}
 \begin{aligned}
 \mathscr L^\eps(z,x,t)
   &=\inf_{\gamma(0)=z,\,\gamma(t)=x} I^\eps_{0,t}(\gamma)
     =\eps\,\mathscr L^1(z/\eps,x/\eps,t/\eps),\\
 \mathscr L(z,x,t)
   &=\inf_{\gamma(0)=z,\,\gamma(t)=x} I_{0,t}(\gamma)
     =t\beta((x-z)/t).
 \end{aligned}
\end{equation}

For a cone we allow a different starting point $w$ at cost $M|w-z|$,
\[
 \begin{alignedat}{2}
 \mathscr L_M^\eps(z,x,t)&=S_t^\eps[M|\cdot-z|](x)
 &&=\inf_w\{M|w-z|+\mathscr L^\eps(w,x,t)\},\\
 \mathscr L_M(z,x,t)&=S_t[M|\cdot-z|](x)
 &&=\inf_w\{M|w-z|+\mathscr L(w,x,t)\}.
 \end{alignedat}
\]
By \eqref{in:action}, $\mathscr L_M(z,x,t)=t\beta_M((x-z)/t)$ for $t>0$.
With diffusion we define $\mathscr L_M^\eps$ by $S_t^\eps$.
In either case,
\[
 (u^{\eps,+}-u^+)(x,t)=\mathscr L_M^\eps(z,x,t)-\mathscr L_M(z,x,t).
\]

\smallskip\noindent\textbf{Solution space.}
For $g\in\cG_K=\{f:\R^n\to\R:\Lip f\le K\}$ we require
\[
 v\in C(\R^n\times[0,\infty)),\qquad v(\cdot,0)=g,\qquad
 \sup_{0\le s\le T}\|v(\cdot,s)-g\|_\infty<\infty\quad(T<\infty).
\]
If $f\le g$ and $0\le r,s\le T$, then
$u_f^\eps(y,s)-u_g^\eps(w,r)\le C_T+K|y-w|$.

\smallskip\noindent\textbf{Variables and bounds.}
Let $\T^n=\R^n/\Z^n$ have unit volume. Write $B_R=B_R(0)$,
$\osc_A f=\sup_A f-\inf_A f$.
We use \cite{CIL} for viscosity solutions, comparison and stability.
Write $\chi_p(y)=\chi(p,y)$ and $\widehat p=p+D_y\chi$.
For $H,L$ and likewise for $h,\beta$,
\[
 q\in\partial_p H(p,y)
 \ \Longleftrightarrow\ p\in\partial_q L(q,y)
 \ \Longleftrightarrow\ H(p,y)+L(q,y)=p\cdot q .
\]
\par\smallskip{\centering
\renewcommand{\arraystretch}{1.04}
\begin{tabular}{@{}lll@{}}
\toprule
Quantity & Symbols & Typical restriction\\ \midrule
Momentum & $p,p',p_i$ & $|p|\le M$\\
Velocity & $q,q',q_i$ & $|q|\le V$\\
Unit direction & $e,e'$ & $|e|=1$\\
Energy & $\mu,\nu$ & $0<\mu,\nu\le\mu_0$\\
Target and origin & $(x,t),\,z$ & $|x|\le D$, \ $0\le t\le T$\\
Running point & $(y,s)$ & $y\in\R^n$, \ $0\le s\le t$\\
\bottomrule
\end{tabular}
\par}\smallskip

\smallskip\noindent\textbf{Change of scale.}
Set $f(y)=g(\eps y)/\eps$. Then $\Lip f=\Lip g$ and
\[
 \begin{aligned}
 S_t^\eps g(x)&=\eps S_{t/\eps}^1 f(x/\eps),&
 S_t g(x)&=\eps S_{t/\eps}f(x/\eps),\\
 g^+(\eps y;z)&=\eps f^+(y;z/\eps),&
 g^-(\eps y;x,t)&=\eps f^-(y;x/\eps,t/\eps).
 \end{aligned}
\]
We write $\PP$ for probability, $\E$ for expectation and $A\asymp B$
for $cB\le A\le CB$. Constants may vary from line to line.

\section{Main convergence rates}\label{in:results}

Fix $K>0$. In each pair of equations we prescribe the same initial datum
\[
 u^\eps(\cdot,0)=u(\cdot,0)=g,\qquad \Lip g\le K.
\]
All estimates are uniform in $g$ unless a particular datum is specified.

\begin{modelrate}{First-order periodic equations}{periodic}
\modelpair{u_t^\eps+H(Du^\eps,x/\eps)}{u_t+h(Du)}
Under (A1)--(A4), for every $\eps>0$,
\[
 \sup_{\substack{x\in\R^n\\t\ge0}}|u^\eps(x,t)-u(x,t)|\le C(n,H,K)\eps .
\]
\begin{rateconditions}
\item[(A1)] $H$ is $\Z^n$-periodic in $y$.
\item[(A2)] $H\in C(\R^n\times\T^n)$.
\item[(A3)] $H(p,y)\to+\infty$ as $|p|\to\infty$, uniformly in $y$.
\item[(A4)] $H(\cdot,y)$ is convex for every $y$.
\end{rateconditions}
\end{modelrate}

\par\medskip\noindent
Tran and Yu \cite[Theorem~1.1]{TY} first proved the two-sided $O(\eps)$
bound in all dimensions for bounded Lipschitz data. We give a proof
to illustrate comparison by evolution (Section~\ref{in:evolve}).
\filbreak

\begin{modelrate}{Second-order periodic equations}{periodicvis}
\modelpair{u_t^\eps-\tfrac{\eps}{2}\Delta u^\eps+H(Du^\eps,x/\eps)}{u_t+h(Du)}
Under (B1)--(B4), for $0<\eps\le1$ and $t\ge0$, with $C=C(n,H,K,m)$,
\begin{equation}\label{in:log}
 \sup_{x\in\R^n}|u^\eps(x,t)-u(x,t)|
 \le C
 \begin{cases}
 \eps[1+\log(1+t/\eps)], &m=2,\\[2pt]
 \eps^{m/(2m-2)}t^{(m-2)/(2m-2)}, &2<m<\infty,\\[2pt]
 \sqrt{\eps t}, &m=\infty .
 \end{cases}
\end{equation}
\begin{rateconditions}
\item[(B1)] $H$ is $\Z^n$-periodic in $y$.
\item[(B2)] $H$ is Lipschitz on each $\overline B_M\times\T^n$.
\item[(B3)] For each $A>0$ there is $R_A$ such that for all $|p|\ge R_A$,
$y\in\R^n$ and $r>0$,
\[
 n[H(p,y+rp)-H(p,y)]+\int_0^r H(p,y+sp)^2\,ds\ge Ar .
\]
\item[(B4)] For $2\le m<\infty$ and each $M>0$ there is $\lambda_M>0$
such that, for $p,p'\in\overline B_M$, $y\in\T^n$ and $0\le\theta\le1$,
\[
 \theta H(p,y)+(1-\theta)H(p',y)-H(\theta p+(1-\theta)p',y)
 \ge\lambda_M\theta(1-\theta)|p-p'|^m .
\]
For $m=\infty$ assume only convexity in $p$.
\end{rateconditions}
\end{modelrate}

\par\medskip\noindent
For $m=2$, both methods in Section~\ref{in:contacts} give the sharp rate
$O(\eps|\log\eps|)$ on bounded time intervals. The author previously
proved this rate for bounded Lipschitz data and $C^3$ Hamiltonians with
$D^2_{pp}H>0$ satisfying a Bernstein growth condition
\cite[Theorem~1.3]{Qin}. Comparison with correctors also gives the
sharp rates for $2<m\le\infty$.

\begin{modelrate}{First-order random equations}{random}
\modelpair{u_t^\eps+H(Du^\eps,x/\eps,\omega)}{u_t+h(Du)}
Under (C1)--(C5), $h$ is deterministic and $\min h=h(0)=0$.
Fix $D,T,m>0$. For $0<\eps\le1/2$, with probability at least $1-C_m\eps^m$,
\begin{equation}\label{in:random}
 -C_m\sqrt{\eps|\log\eps|}\le u^\eps(x,t)-u(x,t)
 \le C_m\big[\sqrt{\eps|\log\eps|}+\Omega_F(\eps)\big]
\end{equation}
simultaneously for $|x|\le D$, $0\le t\le T$ and all $g\in\cG_K$.
Here $F(d)$ is the probability of finding a point in $\overline B_1$
where waiting costs at most $d$ per unit time. For fixed $0<d_0\le1$,
\[
 \begin{aligned}
 F(d)&=\PP\left\{\min_{y\in\overline B_1}[-H(0,y,\omega)]\le d\right\},\\
 \Omega_F(\eps)&=
 \sum_{\substack{j\ge0\\2^{-j}\ge\eps\log(e/\eps)}}\min\left\{2^{-j},
 \inf_{0<d\le d_0}\left[2^{-j}d+\eps\left(\frac{\log(e/\eps)}{F(d)}\right)^{1/n}\right]\right\}
 \longrightarrow0 .
 \end{aligned}
\]
On the same event every constant datum satisfies
\[
 0\le u^\eps(x,t)-u(x,t)\le
 C_m\inf_{0<d\le d_0}\left[d+\eps\left(\frac{|\log\eps|}{F(d)}\right)^{1/n}\right].
\]
\filbreak
\begin{rateconditions}
\item[(C1)] $n\ge 1$. The jointly measurable field $H$ is stationary under spatial translations.
For some $\ell>0$ its restrictions to Borel sets at distance greater than $\ell$ are independent.
\item[(C2)] Almost surely $\|H\|_\infty+\Lip H\le C_M$ on $\overline B_M\times\R^n$ for each $M>0$,
with deterministic $C_M$.
\item[(C3)] Almost surely $H(p,y)\ge V|p|-C_V$ for every $V>0$ and all $p,y$,
with deterministic $C_V$.
\item[(C4)] Almost surely $H(\cdot,y)$ is convex for all $y$.
\item[(C5)] Almost surely $H(0,y)=\min_p H(p,y)$ for all $y$, and
$\esssup_\omega H(0,0,\omega)=0$.
\end{rateconditions}
\end{modelrate}

\ratenote{Dependence on the lower tail}
Armstrong, Cardaliaguet and Souganidis~\cite{ACS} showed how the
cost of waiting at the minimum energy can rule out every algebraic
rate. For $\theta\ge0$ and $A,\alpha>0$, Corollary~\ref{03:tail}
gives the following bounds when the indicated condition holds for
all sufficiently small $d>0$,
\[
 \begin{aligned}
 F(d)\ge c d^\theta
 &\quad\Longrightarrow\quad
 u^\eps-u\le C_m\big[\sqrt{\eps|\log\eps|}+
                \eps^{n/(n+\theta)}|\log\eps|^{1/(n+\theta)}\big],\\
 F(d)\ge e^{-A d^{-\alpha}}
 &\quad\Longrightarrow\quad u^\eps-u\le C_m|\log\eps|^{-1/\alpha}.
 \end{aligned}
\]
For $\theta\le n$ the first bound gives $|u^\eps-u|\le C_m\sqrt{\eps|\log\eps|}$.
For $n\ge2$ and $\theta=n$ we can weaken the bound $F(d)\ge c d^n$ by
a logarithmic factor and still obtain the same rate,
\[
 F(d)\ge \frac{c d^n}{(1+|\log d|)^{n-1}}
 \quad\Longrightarrow\quad |u^\eps-u|\le C_m\sqrt{\eps|\log\eps|}.
\]

\begin{modelrate}{Second-order random equations}{randomvis}
\modelpair{u_t^\eps-\tfrac{\eps}2\Delta u^\eps+H(Du^\eps,x/\eps,\omega)}{u_t+h(Du)}
Under (D1)--(D5), $h$ is deterministic and convex with $\min h=h(0)=0$.
Fix $D,T>0$. For $0<\eps\le1/2$ and $a\ge0$, with probability at least $1-Ce^{-a}$,
\begin{equation}\label{in:randomvis}
 \sup_{\substack{g\in\cG_K\\|x|\le D,\ 0\le t\le T}}
 |u_g^\eps(x,t)-u_g(x,t)|
 \le C\sqrt{\eps(1+|\log\eps|+a)} .
\end{equation}
\begin{rateconditions}
\item[(D1)] $n\ge 1$. The jointly measurable field $H$ is stationary under spatial translations.
For some $\ell>0$ its restrictions to Borel sets at distance greater than $\ell$ are independent.
\item[(D2)] Almost surely $H$ is continuous in $(p,y)$.
\item[(D3)] Almost surely $H(\cdot,y)$ is convex for all $y$.
\item[(D4)] Almost surely $p=0$ minimizes $H(\cdot,y)$ for every $y$, with
\[
 \frac{\lambda}{2}|p|^2\le H(p,y)-H(0,y)\le\frac{\Lambda}{2}|p|^2
 \qquad (p,y\in\R^n)
\]
for deterministic $0<\lambda\le\Lambda<\infty$.
\item[(D5)] Almost surely $H(0,y)=0$ for all $y$.
\end{rateconditions}
\end{modelrate}

\par\medskip\noindent
Under similar assumptions on the minimizer and the minimum value,
Armstrong and Cardaliaguet \cite[Theorem~3]{ACvis} proved an algebraic
rate for $C^{1,1}$ initial data and possibly degenerate diffusion.

\section{Related work}\label{in:originwork}

\noindent\textbf{Doubling of variables and perturbed test functions.}
Lions, Papanicolaou and Varadhan \cite{LPV} established periodic
homogenization for first-order equations. Evans \cite{Evans,Evans92}
perturbed a test function $\phi$ touching the limit at $(x,t)$ by
adding $\eps\chi(p,y/\eps)$, keeping $p=D\phi(x,t)$ fixed.

To estimate the error, Capuzzo-Dolcetta and Ishii \cite{CI}
doubled the variables and used approximate correctors. The penalty
$|x-y|^2/(2\delta)$ selects the common slope $p=(x-y)/\delta$.
Balancing the penalization and cell errors gives $O(\eps^{1/3})$
without convexity. For general nonconvex Hamiltonians, Jang, Sun,
Tran and Yu \cite{JSTY} showed that the optimal exponent is $1/2$
on the line and $1/3$ in dimensions $n\ge2$, up to a logarithmic
factor when $n=2$. With diffusion $\eps\Delta/2$, Qian, Sprekeler,
Tran and Yu \cite{QSTY} used the dependence of periodic correctors
on $p$ to obtain the sharp $O(\sqrt\eps)$ bound in the general case.

\smallskip\noindent\textbf{Cutting and joining minimizing curves.}
For convex first-order equations, corrected planes bound every
path cost from below \cite{MTY}. For the upper bound one needs a
curve with prescribed endpoints. Cooperman \cite{Coop} obtained a
logarithmic loss using first-passage percolation.

Tran and Yu \cite{TY} adapted Burago's argument for periodic metrics
\cite{Bur}. Cut a minimizing curve from $0$ to $2Tq$ into two
families of arcs, each of total duration $T$ and displacement $Tq$.
Translate the cheaper family by periods and join its arcs. The
number of cuts depends only on the dimension. For bounded $q$ and
large $T$ this gives
\[
 \mathscr L^1(0,Tq,T)\le\tfrac12 \mathscr L^1(0,2Tq,2T)+C
 \quad\Longrightarrow\quad \mathscr L^1(0,Tq,T)\le \mathscr L(0,Tq,T)+2C
\]
by iteration. This bounded error gives the linear rate after rescaling.
The method extends to space-time periodic media~\cite{NT}
and periodically perforated domains~\cite{HJMT}.

\begin{samepage}\smallskip\noindent\textbf{Random media.}
For convex first-order equations in stationary ergodic spatial media,
homogenization was proved by Souganidis~\cite{Soug} and by
Rezakhanlou and Tarver~\cite{RT}. For viscous equations see
Lions and Souganidis~\cite{LSst} and Kosygina, Rezakhanlou and
Varadhan~\cite{KRV}. Armstrong and Tran~\cite{AT} allowed
nonuniform coercivity. For nonconvex first-order equations,
Gao~\cite{Gao} proved homogenization for coercive Hamiltonians
on the line, while Ziliotto~\cite{Zil} gave a counterexample in
two dimensions.\par\end{samepage}

Under finite-range dependence, Armstrong, Cardaliaguet and
Souganidis~\cite{ACS} estimated both the fluctuations of the random
metric about its mean and the convergence of the mean after rescaling.
For first-order equations with a common minimizing momentum they
obtained a one-sided algebraic rate for Lipschitz data and a two-sided
rate under a tail condition on the minimum. Armstrong and Cardaliaguet
proved algebraic rates for degenerate viscous equations~\cite{ACvis}
and geometric motions~\cite{AC}. In oriented differential games,
Davini, Saona and Ziliotto~\cite{DSZ} obtained a square-root rate up
to a logarithmic factor for linear data.

For media stationary and ergodic under space-time shifts,
Schwab~\cite{Schwab} proved homogenization for first-order equations
and Kosygina and Varadhan~\cite{KV} for viscous equations.
Jing, Souganidis and Tran~\cite{JST} allowed degenerate diffusion
under superquadratic growth. For convex first-order equations,
Guo, Jing, Tran and Zhang~\cite[Theorem~1.2]{GJTZ} obtained a
square-root rate up to a slowly varying factor for Lipschitz data.
They assumed unit-range dependence in time and imposed no spatial
mixing condition.

\smallskip\noindent\textbf{Comparison with correctors.}
The author began this project in September 2026 with the logarithmic
rate for periodic Hamilton--Jacobi equations with small diffusion
\cite[Theorem~1.3]{Qin}. The idea was to correct two comparison
functions, one running backward from the observation point and the
other forward from a minimizing point. Chapter~\ref{ch:02} develops
the same argument for locally Lipschitz Hamiltonians. It recovers
the logarithmic rate for $m=2$ and gives the power law for $m>2$.

\addtocontents{toc}{\protect\GuideMark{\protect\GuideRate{periodic}}}
\chapter[First-order periodic equations\protect\BookmarkResult{Theorem A}]{First-order periodic equations: \mbox{\GuideRate{periodic}}}
\label{ch:01}
\renewcommand{\displaygap}{5.85pt}\normalsize

\section{Introduction}

Let $H$ be $\Z^n$-periodic in $y$ and continuous in $(p,y)$. Assume
\begin{equation}\label{01:coercive}
 \lim_{M\to\infty}\ \inf_{\substack{|p|\ge M\\y\in\T^n}}H(p,y)=+\infty.
\end{equation}
Assume also that $H(\cdot,y)$ is convex for every $y$. For each $p$ let
$\chi(p,\cdot)$ be a periodic viscosity solution with cell constant $h(p)$,
\begin{equation}\label{01:cell}
 H(p+D_y\chi(p,y),y)=h(p),\qquad \chi(p,0)=0.
\end{equation}
We use an arbitrary such solution at each momentum. The Cauchy problems are
\begin{equation}\label{01:cauchy}
\begin{aligned}
 u_t^\eps+H(Du^\eps,x/\eps)&=0,& u^\eps(\cdot,0)&=g,\\
 u_t+h(Du)&=0,& u(\cdot,0)&=g .
\end{aligned}
\end{equation}

\begin{theorem}[{Tran and Yu \cite[Theorem~1.1]{TY}}]\label{01:main}
Under the preceding assumptions on $H$, there is \(C=C(n,H,K)\) such that
\[
 \sup_{g\in\cG_K}\ \sup_{x\in\R^n,\ t\ge0}
       |u^\eps_g(x,t)-u_g(x,t)|\le C\eps\qquad(\eps>0).
\]
Both solutions are unique among continuous viscosity solutions with
bounded increments from $g$ on each finite time strip.
\end{theorem}

Mitake, Tran and Yu \cite[Theorem~1.1(i)]{MTY} proved the lower bound
$u^\eps-u\ge-C\eps$ in all dimensions. Cooperman \cite{Coop} obtained the upper bound
$C\eps\log(C+t/\eps)$. Tran and Yu \cite[Section~3]{TY} removed the
logarithm by adapting Burago's argument for periodic metrics \cite{Bur}.
They compare actions at times $T$ and $2T$. Here we choose the durations
of calibrated curves to prescribe both endpoints at time $T$.

For the assertion with prescribed endpoints we strengthen
\eqref{01:coercive} to uniform superlinearity,
\begin{equation}\label{01:super}
 \lim_{M\to\infty}\ \inf_{\substack{|p|\ge M\\y\in\T^n}}
             \frac{H(p,y)}{|p|}=+\infty .
\end{equation}
For $|q|\le V$ we have
$p\cdot q-H(p,y)\le V|p|-H(p,y)\to-\infty$ uniformly in $q,y$.
The maximum defining $L(q,y)$ is attained on a common momentum
ball, so $L$ is finite and continuous. At unit period the actions are
\begin{equation}\label{01:m}
 \begin{aligned}
 \mathscr L^1(Y,X,T)&=\inf_{\substack{\gamma(0)=Y\\\gamma(T)=X}}
             \int_0^T L(\dot\gamma(s),\gamma(s))\,ds,\\
 \mathscr L(Y,X,T)&=T\beta\left(\frac{X-Y}{T}\right).
 \end{aligned}
\end{equation}
The infimum runs over absolutely continuous paths.

\begin{theorem}[Prescribed endpoints]\label{01:action}
Assume \eqref{01:super}. For each \(V<\infty\) there is \(C=C(n,H,V)\)
such that
\begin{equation}\label{01:action-bound}
 \left|\mathscr L^1(Y,X,T)-\mathscr L(Y,X,T)\right|\le C
 \qquad(T>0,\ |X-Y|\le VT).
\end{equation}
The upper bound is realized by a competitor with speed at most \(C\).
\end{theorem}

At unit period the microscopic and effective operators are \(S_T^1\) and
\(S_T\). For \(X=x/\eps,\ T=t/\eps,\ f(Y)=\eps^{-1}g(\eps Y)\),
\begin{equation}\label{01:scaling}
  u^\eps(x,t)=\eps S_T^1f(X),\qquad
  u(x,t)=\eps S_Tf(X),\qquad \Lip f\le K.
\end{equation}
Since $\Lip f=\Lip g$, it suffices to bound
$|S_T^1f(X)-S_Tf(X)|$ uniformly in $X,T$ and $f\in\cG_K$.

\smallskip\noindent\emph{Idea of the proof.}
The oscillation of a periodic corrector bounds the error for each
plane. The path formula lets us minimize over paths and slopes in
either order, giving the lower bound in Section~\ref{two:minimum}.
For the upper bound we join the cone vertex to the observation point
in time $T$. We choose the durations of at most $n+1$ calibrated
arcs to match the prescribed displacement, then translate the arcs
by lattice vectors to join them at bounded cost.

\section{The path formula with bounded speed}
\label{01:sec-cap}

A bound on the test momenta lets us replace $H$ outside a ball and
use a finite running cost even when $H$ has linear growth.
For $K\ge0$ fix
\begin{equation}\label{01:cap}
 \mu_K=\max_{\substack{|p|\le K\\y\in\T^n}}|H(p,y)|,\qquad
 M_K>K+1,\qquad
 \inf_{\substack{|p|\ge M_K\\y\in\T^n}}H(p,y)>\mu_K+1.
\end{equation}
Take \(M_K\) nondecreasing in \(K\).

\subsection{Dynamic programming with a speed constraint}

\begin{lemma}[A common bound on velocities]\label{01:control}
If \(\Lip f\le K\), then
\begin{equation}\label{01:lips}
 \Lip(S_t^1f)\le M_K,\qquad
 \|S_{t+s}^1f-S_t^1f\|_\infty\le \mu_Ks\qquad(s,t\ge0).
\end{equation}
For any \(M>M_K\) put
\[
 J(p,y)=H(p,y)+(|p|-M)_+^2,\qquad L_J(\cdot,y)=J(\cdot,y)^* .
\]
Under \eqref{01:super} one can also take \(J=H\). For all sufficiently
large \(V\), depending only on \(J,M\), one has
\begin{equation}\label{01:control-rep}
 S_t^1f(X)=
 \min_{\substack{\gamma(t)=X\\|\dot\gamma|\le V}}
  \left\{ f(\gamma(0))+\int_0^t L_J(\dot\gamma,\gamma)\,ds\right\}.
\end{equation}
Curves in this formula are absolutely continuous. The operator preserves
order, commutes with addition of constants and with lattice translations,
and satisfies \(S_{t+s}^1=S_t^1 S_s^1\).
\end{lemma}

\begin{proof}
We first restrict the velocities to $\overline B_V$. The corresponding Hamiltonian is
\[
 J_V(p,y)=\max_{|q|\le V}\{p\cdot q-L_J(q,y)\}.
\]
For \(0\ne q\in\partial_p J(p,y)\) and \(|p|\le M\),
\[
 |q|\le J(p+q/|q|,y)-J(p,y)
       \le 2\max_{|p'|\le M+1,\ z\in\T^n}|J(p',z)|.
\]
Choose $V$ larger than this bound. For $|p|\le M$ and
$q\in\partial_p J(p,y)$,
\[
 J(p,y)=p\cdot q-L_J(q,y)\le J_V(p,y)\le J(p,y).
\]
Together with convexity this gives
\begin{equation}\label{01:J}
 \begin{split}
 J_V=J=H\quad (|p|\le M),\qquad
 \{p:J_V(p,y)\le\mu_K\}\subset B_{M_K}.
 \end{split}
\end{equation}
For the inclusion take $r\ge M_K$ and $|e|=1$. Then
\[
 J_V(re,y)\ge J_V(0,y)+\frac r{M_K}
                   \big(J_V(M_Ke,y)-J_V(0,y)\big)>\mu_K.
\]
If \(\omega\) is a spatial modulus of \(L_J\) for \(|q|\le V\), then
\[
 |J_V(p,x)-J_V(p',y)|\le V|p-p'|+\omega(|x-y|).
\]

Write $U(X,t)=\mathcal T_t f(X)$ for the infimum in
\eqref{01:control-rep} with this fixed $V,J$. Splitting at $t-d$ gives
\[
 U(X,t)=\inf_{\substack{\gamma(t)=X\\|\dot\gamma|\le V}}
 \left\{U(\gamma(t-d),t-d)+\int_{t-d}^t L_J(\dot\gamma,\gamma)\,ds\right\},
 \qquad 0<d\le t .
\]
In particular $\mathcal T_t=\mathcal T_d\mathcal T_{t-d}$.
Comparing $f$ and $g$ along the same paths gives the first
inequality below. Translating each path by $z$ gives the second,
\begin{align*}
 \inf(f-g)&\le\mathcal T_t f-\mathcal T_tg\le\sup(f-g),\\
 |U(X+z,t)-U(X,t)|&\le K|z|+t\omega(|z|).
\end{align*}
For $z\in\Z^n$ the action is unchanged, so
$\mathcal T_t[f(\cdot+z)](X)=U(X+z,t)$.
On an interval of length $s$, use the constant path and
$|X-\gamma(0)|\le Vs$ to obtain
\[
 \|U(\cdot,t+s)-U(\cdot,t)\|_\infty
 \le \|\mathcal T_s f-f\|_\infty
 \le s\big(KV+\max_{|q|\le V,y}|L_J(q,y)|\big).
\]

At an upper contact with a smooth test \(\varphi\) at \((X,t)\), use
a final segment of velocity \(q\) and duration \(d\). For \(|q|\le V\),
\[
 \varphi(X,t)-\varphi(X-dq,t-d)
 \le \int_{t-d}^t L_J(q,X+(s-t)q)\,ds .
\]
Hence \(\varphi_t+J_V(D\varphi,X)\le0\).
At a lower contact take a final arc within \(d^2\) of the infimum in
dynamic programming. Set \(q_d=(X-\gamma(t-d))/d\). Then
\begin{align*}
 \varphi_t+D\varphi\cdot q_d+o(1)
 &\ge d^{-1}\int_{t-d}^t L_J(\dot\gamma,\gamma)\,ds-d\\
 &\ge L_J(q_d,X)-\omega(Vd)-d .
\end{align*}
Along a subsequence $q_d\to q$ with $|q|\le V$, so
$\varphi_t+J_V(D\varphi,X)\ge\varphi_t+D\varphi\cdot q-L_J(q,X)\ge0$.

\subsection{Comparison for the truncated equation: doubling of variables}

Let $U_1,U_2$ be a subsolution and a supersolution for $J_V$
with ordered $K$-Lipschitz initial data and bounded increments on
finite strips. Suppose $U_1>U_2$ somewhere before time $s_*$. For
$\alpha,\rho,\delta,d>0$ maximize
\[
 U_1(x,t)-U_2(y,s)
 -\frac{|x-y|^2+|t-s|^2}{2d}
 -\alpha t-\frac{\rho}{s_*-t}-\delta\sqrt{1+|x|^2}
\]
over $0\le t<s_*$ and $0\le s\le s_*$. For fixed small
$\alpha,\rho,\delta$ the value on the diagonal is positive at
the point of failure, uniformly in $d$. Since
$U_1(x,t)-U_2(y,s)\le C+K|x-y|$, every positive value requires
\[
 \delta\sqrt{1+|x|^2}+\frac{\rho}{s_*-t}
 +\frac{|x-y|^2}{4d}+\frac{|t-s|^2}{2d}\le C+K^2d .
\]
Thus the maxima are attained in a common compact set for $d\le1$.
As $d\downarrow0$, every limit satisfies $x=y$ and $t=s<s_*$.
Initial order excludes $t=s=0$. At an interior maximum put
$p=(x-y)/d$. Subtracting the viscosity inequalities gives
\[
 \alpha\le J_V(p,y)-J_V(p+\delta x/\sqrt{1+|x|^2},x)
          \le V\delta+\omega(|x-y|).
\]
Letting $d\downarrow0$ and then $\delta\downarrow0$ contradicts
$\alpha>0$. For $H$ suppose one of $U_1,U_2$ is $M$-Lipschitz
in space. Since the test gradients differ by at most $\delta\le1$,
both belong to $\overline B_{M+1}$. With $\omega_{M+1}$ a modulus
of $H$ on $\overline B_{M+1}\times\T^n$, the same argument gives
$\alpha\le\omega_{M+1}(|x-y|+\delta)$ and the same contradiction.

\subsection{Removing the speed constraint: a gradient bound}

Since $f\pm\mu_Kt$ are barriers by \eqref{01:J},
\[
 \|U(\cdot,t+s)-U(\cdot,t)\|_\infty
 \le\|\mathcal T_s f-f\|_\infty\le\mu_Ks .
\]
If \(\varphi\) touches \(U(\cdot,t)\) strictly from above at \(X\),
maximize
\[
 U(y,s)-\varphi(y)-(s-t)^2/(2d)
\]
in a small closed cylinder about \((X,t)\), \(t>0\). At the maximizing
points \((y_d,s_d)\to(X,t)\),
\[
 J_V(D\varphi(y_d),y_d)\le -(s_d-t)/d\le\mu_K .
\]
For the second inequality use the time bound at the contact,
\[
 -\mu_K|r|\le U(y_d,s_d+r)-U(y_d,s_d)
 \le\frac{s_d-t}{d}\,r+\frac{r^2}{2d}.
\]
Let $r\to0$ from each side. By \eqref{01:J} we have $|D\varphi(X)|\le M_K$.

To pass from this test bound to a Lipschitz bound, let
$w=U(\cdot,t)$ and set
\[
 w_d(x)=\max_z\{w(z)-|x-z|^2/(2d)\}.
\]
The maximum exists by linear growth. At each maximizer $z$ the
quadratic upper test gives $|z-x|\le dM_K$, so $w_d(x)\to w(x)$.
If $z$ now maximizes at $x+\xi$, testing $w_d(x)$ at $z$ gives
\[
 w_d(x+\xi)-w_d(x)
 \le\frac{2(z-x-\xi)\cdot\xi+|\xi|^2}{2d}
 \le M_K|\xi|+\frac{|\xi|^2}{2d}.
\]
Subdivide the segment into $N$ equal parts in both directions to obtain
\[
 |w_d(x+\xi)-w_d(x)|\le M_K|\xi|+\frac{|\xi|^2}{2dN}.
\]
Let $N\to\infty$, then $d\downarrow0$. This proves \eqref{01:lips}.
Both upper and lower test momenta now lie where $J_V=H$.
Comparison with $U$ proves uniqueness and independence of $V,J$.
The time translate $U(\cdot,t+s)$ and $S_t^1[U(\cdot,s)]$ solve
the same equation in $t$ with the same initial value, so
$S_{t+s}^1=S_t^1 S_s^1$ even if we change the velocity bound at $s$.

All admissible paths end at $X$ and have speed at most $V$.
By Arzel\`a--Ascoli a minimizing sequence in \eqref{01:control-rep}
has a uniformly convergent subsequence $\gamma_j\to\gamma$ with
$\Lip\gamma\le V$.
On a partition interval \([a,b]\) of length \(d\), Jensen's inequality
gives
\[
 \int_a^b L_J(\dot\gamma_j,\gamma_j)\,ds
 \ge d L_J\left(\frac{\gamma_j(b)-\gamma_j(a)}d,\gamma(a)\right)
        -d\omega(Vd+\|\gamma_j-\gamma\|_\infty).
\]
For $d=t/2^m$, set $\gamma_d(s)=\gamma(a)$ and
$q_d(s)=(\gamma(b)-\gamma(a))/d$ on each dyadic interval $[a,b)$.
Sum and let $j\to\infty$ to obtain
\[
 \liminf_j\int_0^t L_J(\dot\gamma_j,\gamma_j)\,ds
 \ge\int_0^t L_J(q_d,\gamma_d)\,ds-t\omega(Vd).
\]
Since $|q_d|\le V$ and $(q_d,\gamma_d)\to(\dot\gamma,\gamma)$
almost everywhere, bounded convergence as $d\downarrow0$ yields
\[
 \int_0^t L_J(\dot\gamma,\gamma)\,ds
 \le\liminf_j\int_0^t L_J(\dot\gamma_j,\gamma_j)\,ds .
\]
The initial values converge as well, so $\gamma$ attains the minimum.
\end{proof}

\begin{remark}\label{01:nonperiodic}
The estimates and representation in Lemma~\ref{01:control} remain valid
for a nonperiodic \(H\) if \eqref{01:coercive} is uniform over \(y\in\R^n\)
and \(H\) is bounded and uniformly continuous on each
\(\overline B_M\times\R^n\). Replace coefficient maxima by suprema.
Uniform superlinearity of \(J\) still restricts the dual maximization for
\(|q|\le V\) to a common compact set of momenta, so \(L_J\) has a
uniform spatial modulus there. Commutation with lattice translations
requires the corresponding symmetry of $H$.
\end{remark}

\section[Plane errors: oscillation of periodic correctors]{\ProofTitle{planes}{Plane errors: oscillation of periodic correctors}}\label{01:sec-plane}

By Theorem~\ref{thm:linear-opening} it suffices to construct a
periodic corrector at each slope and bound its oscillation uniformly
on $\overline B_K$. We use vanishing discount. We will also use the evolution of the corrected
plane to construct the path for the upper bound.

\begin{proposition}\label{01:corrector}
Equation \eqref{01:cell} determines \(h(p)\) uniquely.
For \(|p|\le K\), put \(\chi_p=\chi(p,\cdot)\). Then
\begin{align}
 \Lip(g_p+\chi_p)&\le M_K,\qquad
 \osc\chi_p\le (K+M_K)\sqrt n/2,\label{01:osc}\\
 S_s^1(g_p+\chi_p)&=g_p+\chi_p-sh(p).\label{01:plane}
\end{align}
The function \(h\) is finite, convex and coercive. It is superlinear
under \eqref{01:super}.
\end{proposition}

\begin{proof}
Fix $|p|\le K$. Choose $M>M_K$ and take $J,L_J,V$ as in Lemma~\ref{01:control}.
For \(\delta>0\) let \(\chi^\delta=\chi^\delta(p,\cdot)\) be given by
\[
 \chi^\delta(X)=
 \inf_{\substack{\gamma(0)=X\\|\dot\gamma|\le V}}
 \int_{-\infty}^0 e^{\delta s}
      \{L_J(\dot\gamma,\gamma)-p\cdot\dot\gamma\}\,ds .
\]
The integrand in braces is bounded. Translating curves proves periodicity
and spatial continuity with modulus \(\omega/\delta\). Splitting at
\(-d\) gives
\[
 \chi^\delta(X)=\inf_{\gamma(0)=X,\ |\dot\gamma|\le V}
 \left\{ e^{-\delta d}\chi^\delta(\gamma(-d))+
 \int_{-d}^0e^{\delta s}\{L_J(\dot\gamma,\gamma)-p\cdot\dot\gamma\}\,ds\right\}.
\]
The error from replacing $e^{\delta s}$ in the integral by $1$
is at most $C\delta d^2$. At an upper contact with $\varphi$, take
$\gamma(s)=X+sq$. At a lower contact, take a path within $d^2$ of
the infimum and set $q_d=(X-\gamma(-d))/d$. As in the final-arc
tests for $J_V$,
\begin{align*}
 \delta\chi^\delta(X)+(p+D\varphi(X))\cdot q
     &\le L_J(q,X)+o(1) && (|q|\le V),\\
 \delta\chi^\delta(X)+(p+D\varphi(X))\cdot q_d
     &\ge L_J(q_d,X)-\omega(Vd)-o(1).
\end{align*}
Here $(1-e^{-\delta d})/d\to\delta$. Taking $d\downarrow0$
at fixed $\delta$ gives
\[
 \delta \chi^\delta+J_V(p+D\chi^\delta,y)=0.
\]
Constant tests at the extrema give
$-\mu_K\le\delta\min\chi^\delta\le\delta\max\chi^\delta\le\mu_K$.
By \eqref{01:J} every upper test for $g_p+\chi^\delta$ has slope
at most $M_K$, whence
\[
 \Lip(g_p+\chi^\delta)\le M_K,\qquad
 \osc\chi^\delta\le(K+M_K)\diam(\T^n)=(K+M_K)\sqrt n/2.
\]
We may therefore replace $J_V$ by $H$. By compactness, along a
sequence $\delta\downarrow0$,
\[
 \chi^\delta-\chi^\delta(0)\longrightarrow\chi_p\ \text{ uniformly},\qquad
 -\delta \chi^\delta(0)\longrightarrow h(p).
\]
Since
\[
 \|\delta\chi^\delta+h(p)\|_\infty
 \le\delta\osc\chi^\delta+|\delta\chi^\delta(0)+h(p)|\to0,
\]
viscosity stability gives \eqref{01:cell}. Substitution of
$g_p+\chi_p-sh(p)$ gives \eqref{01:plane}. For any other periodic
solution the constant test at its minimum bounds its cell constant
by $\max_y H(p,y)$. The upper tests therefore give the same gradient
bound. For two such pairs, contraction gives
\[
 \|\chi_p-\widetilde\chi_p-s(h(p)-\widetilde h(p))\|_\infty
 \le\|\chi_p-\widetilde\chi_p\|_\infty .
\]
Thus $|h(p)-\widetilde h(p)|\le2\|\chi_p-\widetilde\chi_p\|_\infty/s$
for every $s>0$, proving uniqueness of the constant.

The maximum and minimum of \(\chi_p\) give
\begin{equation}\label{01:h-order}
 \min_y H(p,y)\le h(p)\le\max_y H(p,y).
\end{equation}
In particular \(h\) inherits coercivity and, when assumed, superlinearity.

\smallskip\noindent\emph{The oscillation bound and the evolution of planes.}
The two translates of the corrected plane bracket the initial datum,
\[
 g_p+\chi_p-\max\chi_p\le g_p\le g_p+\chi_p-\min\chi_p .
\]
Applying $S_s^1$ and using \eqref{01:plane} gives
\begin{equation}\label{01:affine}
 |(u_p^1-u_p)(X,s)|\le\osc\chi_p .
\end{equation}
Write $\Omega_K=\sup_{|p|\le K}\osc\chi_p$, finite by \eqref{01:osc}.
The velocity bound in \eqref{01:control-rep} is common to $|p|\le K$.
Thus $h$ is convex on every such ball as a limit of suprema of
affine functions,
\[
 h(p)=\lim_{s\to\infty}
 \sup_{\substack{\gamma(s)=X\\|\dot\gamma|\le V}}
 \frac{p\cdot(X-\gamma(0))-\int_0^sL_J(\dot\gamma,\gamma)\,dr}{s}.
\]
\end{proof}
Rescaling \eqref{01:affine} by \eqref{01:scaling} yields
\[
 \sup_{|p|\le K}\big|(u_p^\eps-u_p)(x,t)\big|\le\eps\Omega_K .
\]

\section[Lower bound by evolution: infima over paths and planes]{\ProofTitle{lower}{Lower bound by evolution: infima over paths and planes}}\label{two:minimum}
For $\Lip g\le M$ write the lower datum of \eqref{in:data} as
\[
 g^-(y)=\min_{|p|\le M}\ell_p(y),\qquad
 \ell_p(y)=u(x,t)+p\cdot(y-x)+th(p).
\]
Each plane evolves to $u(x,t)$ at the observation point under the
effective equation. Adding a constant commutes with evolution, so
\begin{equation}\label{two:planes}
 (S_t^\eps\ell_p)(x)-u(x,t)=(u_p^\eps-u_p)(x,t).
\end{equation}
The speed constraint and the running cost in \eqref{01:control-rep}
are common to $g^-$ and all $\ell_p$ with $|p|\le M$. Thus we may
take the infima over the path and the slope in either order.
Writing $I^\eps(\gamma)$ for the running cost, \eqref{in:main} gives
\begin{equation}\label{tr:firstminus}
 \begin{aligned}
 (u^\eps-u)(x,t)&\ge u^{\eps,-}(x,t)-u(x,t)\\
 &=\inf_{\gamma(t)=x,\,|p|\le M}
   \{\ell_p(\gamma(0))+I^\eps(\gamma)-u(x,t)\}\\
 &=\inf_{|p|\le M}\{(S_t^\eps\ell_p)(x)-u(x,t)\}
 =\inf_{|p|\le M}(u_p^\eps-u_p)(x,t).
 \end{aligned}
\end{equation}
Take $M=K$ and use \eqref{01:affine} at unit period to obtain
\begin{equation}\label{01:lower}
 S_T^1 f(X)-S_T f(X)\ge
 \inf_{|p|\le K}(u_p^1-u_p)(X,T)\ge-\Omega_K
 \qquad (\Lip f\le K).
\end{equation}
No continuity of $\chi_p$ in $p$ is needed.

\section[Upper bound by evolution: a path from the cone vertex]{\ProofTitle{upper}{Upper bound by evolution: a path from the cone vertex}}\label{01:sec-select}

Assume first \eqref{01:super}. Fix a minimizer $z$ in \eqref{in:hopf}.
For $g^+(y)=g(z)+M|y-z|$, a path starting at $z$ pays exactly
$g(z)$ at time zero. By \eqref{in:main} and the action formula
\eqref{01:m-rep} proved below,

\[
 (u^\eps-u)(x,t)\le u^{\eps,+}(x,t)-u(x,t)
 \le \mathscr L^\eps(z,x,t)-\mathscr L(z,x,t).
\]

The required displacement is bounded in terms of the duration.
For any $M>0$ with $\Lip g\le M$, \eqref{in:origin} gives
\begin{equation}\label{two:displace}
 g(x)+M|x-z|-t\max_{\overline B_{2M}}h
 \le g(z)+\mathscr L_{2M}(z,x,t)=u(x,t)\le g(x)-t\min_{\overline B_{2M}}h .
\end{equation}
Thus $|x-z|\le Ct$ with $C$ depending only on $M$ and the bounds
of $h$ on $\overline B_{2M}$. Take $M=K+1$. At unit period the
problem is to join $Y=z/\eps$ to $X=x/\eps$ in time $T=t/\eps$
with $|X-Y|\le CT$ and cost at most $\mathscr L(Y,X,T)+C$.

\subsection{Calibrated arcs from corrected planes}

We first bound the action of every arc from below. Equality will
identify arcs whose cost is determined by their endpoints.
For a curve on \([a,b]\) write
\[
 I^1_{a,b}(\gamma)=\int_a^b L(\dot\gamma(s),\gamma(s))\,ds .
\]

\begin{lemma}\label{01:domination}
For every absolutely continuous \(\gamma\) on \([a,b]\),
\begin{align}
 I^1_{a,b}(\gamma)&\ge
 p\cdot(\gamma(b)-\gamma(a))-(b-a)h(p)
 +\chi_p(\gamma(b))-\chi_p(\gamma(a)),
 \label{01:dom}\\
 S_T^1 f(X)&=\min_Y\{f(Y)+\mathscr L^1(Y,X,T)\}\qquad(\Lip f<\infty).
 \label{01:m-rep}
\end{align}
A curve realizing \eqref{01:m-rep} may be chosen with the speed bound
in Lemma~\ref{01:control}.
\end{lemma}

\begin{proof}
To treat curves of unrestricted speed, we first verify the differential
inequality almost everywhere for a Lipschitz viscosity subsolution.
Fix a differentiability point \(z\) of a subsolution \(w\) and put
\[
 \omega_w(r)=r^{-1}\max_{|\xi|\le r}
      |w(z+\xi)-w(z)-Dw(z)\cdot\xi|.
\]
Choose $\xi_r$ maximizing
\[
 w(z+\xi)-Dw(z)\cdot\xi-2(\omega_w(r)+r)|\xi|^2/r
 \qquad (|\xi|\le r).
\]
On $|\xi|=r$ this expression is at most $w(z)-2r^2$, so
$|\xi_r|<r$. The upper test has gradient
\[
 Dw(z)+4(\omega_w(r)+r)\,\xi_r/r\longrightarrow Dw(z)
 \quad(r\downarrow0).
\]
Pass to the limit in the viscosity inequality at $z+\xi_r$.
The same argument applies to space and time together.

Take \(w(y)=p\cdot y+\chi_p(y)\). For a smooth nonnegative mollifier of radius
\(\delta\), convexity in momentum gives
\[
 H(Dw^\delta,y)\le (\rho_\delta*H(Dw(\cdot),\cdot))(y)+\omega(\delta)
 \le h(p)+\omega(\delta),
 \qquad w^\delta=\rho_\delta*w .
\]
Here $\omega$ is a spatial modulus on the gradient ball. By
Fenchel's inequality,
\begin{align*}
 w^\delta(\gamma(b))-w^\delta(\gamma(a))
 &=\int_a^b Dw^\delta(\gamma)\cdot\dot\gamma\,ds\\
 &\le I^1_{a,b}(\gamma)+(b-a)(h(p)+\omega(\delta)).
\end{align*}
Let \(\delta\downarrow0\) to obtain \eqref{01:dom}.
For \(w(y,s)=S_s^1 f(y)\) mollify in space and time on interior
strips. For $0<a<b<T$ and $\delta<\min\{a,T-b\}$,
\[
 \frac{d}{ds}w^\delta(\gamma(s),s)
 \le L(\dot\gamma,\gamma)+w_s^\delta+H(Dw^\delta,\gamma)
 \le L(\dot\gamma,\gamma)+\omega(\delta).
\]
Integrating and letting $\delta\downarrow0$ gives
$w(\gamma(b),b)-w(\gamma(a),a)\le I^1_{a,b}(\gamma)$.
Take \(a\downarrow0,\ b\uparrow T\). The integrand is bounded below
by \(-\max_y H(0,y)\). This bounds \(S_T^1 f(X)\) from above by the
value of every unrestricted competitor. Lemma~\ref{01:control} provides
one with equality.
\end{proof}

Since \(h\) is superlinear, maximizers of \(p\cdot q-h(p)\) for
\(|q|\le V\) lie in a common ball \(\overline B_M\).
Consequently \(\beta\) is finite and \(M\)-Lipschitz on \(\overline B_V\).
Choosing a maximizing \(p\) at \(q=(X-Y)/T\) in \eqref{01:dom} proves
\begin{equation}\label{01:action-low}
 \mathscr L^1(Y,X,T)-\mathscr L(Y,X,T)
 \ge\chi_p(X)-\chi_p(Y)\ge-\Omega_M\qquad(|q|\le V).
\end{equation}
The same plane supports the effective action and bounds every microscopic
competitor from below.

\smallskip\noindent\emph{A minimizing arc for every duration.}\phantomsection\label{01:calibrated}
For each duration $r$, the value $S_r^1g_p(0)$ involves a new
minimization over starting points. For $g_p+\chi_p$, a single
curve provides a minimizer for every $r$, with equality in
\eqref{01:dom} on every subarc. Its displacement varies continuously
with $r$. We need no continuity of the curve in $p$.
\begin{lemma}\label{01:ray}
For \(|p|\le M\) there is a curve
\(\gamma_p:(-\infty,0]\to\R^n\) ending at \(0\) with
\(\Lip\gamma_p\le V_M\), where \(V_M\) depends only on \(n,H,M\).
Its displacement \(d_p(r)=-\gamma_p(-r)\) satisfies \(d_p(0)=0\) and
\begin{align}
 I^1_{-r,0}(\gamma_p)
  &=p\cdot d_p(r)-rh(p)+\chi_p(0)-\chi_p(-d_p(r)),
                 \label{01:ray-exact}\\
 p\cdot d_p(r)&\ge r(h(p)-h(0))-2\Omega_M
                 \qquad(r\ge0).\label{01:ray-ineq}
\end{align}
\end{lemma}

\begin{proof}
Starting at \(Z_0=0\), take successively a minimizing arc for
\(S_1^1(g_p+\chi_p)(Z_j)\) and call its start \(Z_{j+1}\).
By \eqref{01:osc} and Lemma~\ref{01:control} all these arcs have
a common speed bound $V_M$. Put the $j$th arc on $[-j-1,-j]$ and
denote the resulting curve by $\gamma_p$. With $w(y)=p\cdot y+\chi_p(y)$, let
\[
 D(a,b)=I^1_{a,b}(\gamma_p)-w(\gamma_p(b))+w(\gamma_p(a))+(b-a)h(p).
\]
By \eqref{01:dom} and \eqref{01:plane},
\[
 D(a,b)\ge0,\qquad
 D(-j-1,-j)=S_1^1w(Z_j)-w(Z_j)+h(p)=0.
\]
For any $a\le b\le0$, choose an integer $j\ge-a$. Additivity and
nonnegativity give $0\le D(a,b)\le D(-j,0)=0$.
Taking $a=-r$ and $b=0$ proves \eqref{01:ray-exact}.
With momentum $0$ in \eqref{01:dom} the same arc satisfies
\[
 -rh(0)-\Omega_M
 \le I^1_{-r,0}(\gamma_p)
 \le p\cdot d_p(r)-rh(p)+\Omega_M ,
\]
which gives \eqref{01:ray-ineq}.
\end{proof}

\smallskip\noindent\emph{Starting point: minimization over cone vertices.}
For $M>\Lip f$ the action formula gives
\begin{equation}\label{01:cone-rep}
 S_1^1 f(X)=\min_Y\{f(Y)+\mathscr L_M^1(Y,X,1)\}.
\end{equation}
Indeed a minimizing path for $f$ gives a minimizing vertex at its
start. Conversely, if $Y$ minimizes \eqref{01:cone-rep} and the
minimizing path for its cone starts at $Z$, then
\[
 S_1^1 f(X)=f(Y)+M|Z-Y|+\mathscr L^1(Z,X,1)
 \ge S_1^1 f(X)+(M-\Lip f)|Z-Y|.
\]
Hence $Z=Y$. For $f=g_p+\chi_p$ and $X=Z_j$ this recovers $Z_{j+1}$.
The minimizing property matters. For $H(p)=|p|^2/2$ and $d=|X-Y|$,
minimizing $Mr+(d-r)^2/2$ over $0\le r\le d$ gives
$\mathscr L_M^1(Y,X,1)=\mathscr L^1(Y,X,1)-(d-M)_+^2/2$.
\subsection{Durations of at most \texorpdfstring{$n+1$}{n + 1} arcs: barycentric weights}\label{01:barycentric}

Write $\bar p=\sum_i\lambda_i p_i$ using nearby momenta. Assign
duration $s\lambda_i$ to the arc at $p_i$. Its displacement tends
to zero as $\lambda_i\to0$. Thus the sum of displacements varies
continuously across faces of the grid even when neighboring vertices
use unrelated curves. We apply Brouwer's theorem to make this sum $sq$.

\begin{lemma}[Displacement and cost]\label{01:select}
For each \(V<\infty\) there are \(M,T_0,C\), depending only on
\(n,H,V\), with the following property. If \(s>T_0\) and \(|q|\le V\),
there are \(1\le k\le n+1\), momenta \(p_i\in\overline B_M\) and
durations \(r_i>0\) such that
\begin{align}
 \sum_{i=1}^k r_i=s,\qquad
 \sum_{i=1}^k d_{p_i}(r_i)&=sq,\label{01:disp}\\
 \sum_{i=1}^k\big\{p_i\cdot d_{p_i}(r_i)-r_i h(p_i)\big\}
         &\le s\beta(q)+C.\label{01:sum-cost}
\end{align}
\end{lemma}

\begin{proof}
Choose \(M\) so large that
\begin{equation}\label{01:out}
 h(p)-V|p|\ge h(0)+1\qquad(|p|\ge M/\sqrt n).
\end{equation}
Set \(\delta=(1+s)^{-1}\). Divide the momentum cube
\(Q=[-M/\sqrt n,M/\sqrt n]^n\subset\overline B_M\)
into equal cubes of side at most \(\delta/\sqrt n\). Subdivide each cube into simplices by ordering the
local coordinates in \([0,1]^n\). Explicitly, for a cube with lower
vertex \(p_0\), side \(a\), and \(\bar p=p_0+a\xi\), order
\[
 1\ge\xi_{\pi(1)}\ge\cdots\ge\xi_{\pi(n)}\ge0 .
\]
The vertices \(p_0,\ p_0+a e_{\pi(1)},\ldots,\
p_0+a\sum_{j=1}^n e_{\pi(j)}\) have weights
\[
 1-\xi_{\pi(1)},\quad
 \xi_{\pi(1)}-\xi_{\pi(2)},\quad\ldots,\quad
 \xi_{\pi(n-1)}-\xi_{\pi(n)},\quad \xi_{\pi(n)} .
\]
Tied coordinates give zero weight to the intervening vertex.
On a common face of two cubes, the fixed coordinate is $0$ on
one side and $1$ on the other. Deleting its zero-weight vertex
leaves the same interpolation on both sides.
The barycentric coordinate \(\lambda_i\) of each grid vertex \(p_i\),
extended by zero off the incident simplices, is therefore continuous on
\(Q\). Call a vertex active at \(\bar p\) if \(\lambda_i(\bar p)>0\).
Then
\begin{equation}\label{01:grid}
 \begin{gathered}
 \sum_i\lambda_i(\bar p)=1,\qquad \sum_i\lambda_i(\bar p)p_i=\bar p,\qquad
 \#\{i:\lambda_i(\bar p)>0\}\le n+1,\\
 |p_i-\bar p|\le\delta,\qquad
 |(\bar p)_j|=M/\sqrt n\ \Longrightarrow\ (p_i)_j=(\bar p)_j
 \qquad\text{for each active }i .
 \end{gathered}
\end{equation}

\subsection{Matching the displacement: Brouwer's fixed point theorem}

At each vertex choose one curve from Lemma~\ref{01:ray}. For \(\bar p\in Q\)
define
\[
 r_i=s\lambda_i(\bar p),\qquad
 \Delta_i=d_{p_i}(r_i)-r_i q,\qquad F(\bar p)=\sum_i \Delta_i .
\]
The speed bound on each chosen curve gives continuity of $F$,
\[
 |F(\bar p)-F(\bar p')|
 \le (V_M+V)s\sum_i|\lambda_i(\bar p)-\lambda_i(\bar p')|.
\]
On $\partial Q$, every active $p_i$ satisfies $|p_i|\ge M/\sqrt n$.
Thus \eqref{01:ray-ineq} and \eqref{01:out} give
\begin{align*}
 p_i\cdot\Delta_i
 &\ge r_i(h(p_i)-h(0)-p_i\cdot q)-2\Omega_M\ge r_i-2\Omega_M,\\
 |(\bar p-p_i)\cdot\Delta_i|&\le\delta(V_M+V)r_i .
\end{align*}
Summing over the active vertices gives
\begin{equation}\label{01:boundary}
 \bar p\cdot F(\bar p)\ge s-2(n+1)\Omega_M-\delta(V_M+V)s>0
\end{equation}
as soon as \(s>2(n+1)\Omega_M+V_M+V\).

If $F$ never vanished, Brouwer's theorem applied to the continuous map
\[
 Q\ni p\longmapsto-\frac{M}{\sqrt n}\frac{F(p)}{\|F(p)\|_\infty}
 \in\partial Q
\]
would give a fixed point $\bar p\in\partial Q$ with
\[
 \bar p\cdot F(\bar p)
 =-\frac{M}{\sqrt n}\frac{|F(\bar p)|^2}{\|F(\bar p)\|_\infty}<0,
\]
contrary to \eqref{01:boundary}.
At a zero $\bar p$, discard all vertices with $r_i=0$.
The remaining arcs satisfy \eqref{01:disp}. Since
$\sum_i\Delta_i=0$, we may subtract $\bar p$ in the error term,
\begin{align*}
 \sum_i\{p_i\cdot d_{p_i}(r_i)-r_i h(p_i)\}
 &=\sum_i r_i\{p_i\cdot q-h(p_i)\}+\sum_i(p_i-\bar p)\cdot \Delta_i\\
 &\le s\beta(q)+\delta(V_M+V)s .
\end{align*}
This proves \eqref{01:sum-cost}.
\end{proof}

Two bounds are independent of the number of grid points. At most
$n+1$ corrector oscillations enter \eqref{01:boundary}, and the
momentum error in \eqref{01:sum-cost} is at most $(V_M+V)s/(1+s)$.

\subsection{Joining the arcs by lattice translations}

\begin{proof}[Proof of Theorem~\ref{01:action}]
The lower estimate is \eqref{01:action-low}. For the upper estimate
write \(q=(X-Y)/T\), \(|q|\le V\), and apply
Lemma~\ref{01:select} with velocity bound \(2V+1\).
For \(T>2(n+2)+T_0\) reserve \(n+2\) units of time and put
\[
 s=T-n-2,\qquad q_s=\frac{X-Y}{s}.
\]
Then \(s>T_0\) and \(|q_s|\le 2V\). Select \(k\le n+1\) paths with
durations \(r_i\) and momenta \(p_i\) for \((s,q_s)\). Their
displacements add up to \(X-Y\).

Set \(X_0=X\). For \(1\le i\le k\) take \(Z_i\in\Z^n\) nearest
to \(X_{i-1}\) and set \(X_i=Z_i-d_{p_i}(r_i)\).
The translated path \(\gamma_{p_i}+Z_i\) on \([-r_i,0]\)
runs from \(X_i\) to \(Z_i\). Follow it by a straight segment from
\(Z_i\) to \(X_{i-1}\) of duration one. Since the displacements sum to \(X-Y\),
\[
 |X_k-Y|=\left|\sum_{i=1}^k(Z_i-X_{i-1})\right|
 \le\sum_{i=1}^k|Z_i-X_{i-1}|\le k\sqrt n/2 .
\]
Go from $Y$ to $X_k$ in $n+2-k\ge1$ units of time, then
traverse the pieces in the order $k,\ldots,1$. The total time and
maximum connector speed satisfy
\[
 (n+2-k)+\sum_{i=1}^k(r_i+1)=T,\qquad
 \max\left\{\frac{|X_k-Y|}{n+2-k},\max_i |X_{i-1}-Z_i|\right\}
 \le (n+1)\sqrt n/2 .
\]
Thus the connectors cost at most $C(n,H)$. Periodicity preserves
the action of each translated arc. By \eqref{01:ray-exact} and
\eqref{01:sum-cost},
\begin{align*}
 \mathscr L^1(Y,X,T)&\le C(n,H)+\sum_{i=1}^k I^1_{-r_i,0}(\gamma_{p_i}+Z_i)\\
 &\le C(n,H)+\sum_{i=1}^k
     \big(p_i\cdot d_{p_i}(r_i)-r_i h(p_i)+\Omega_M\big)\\
 &\le s\beta(q_s)+C+(n+1)\Omega_M .
\end{align*}
Since $s(q_s-q)=(n+2)q$, the Lipschitz bound for $\beta$ on $\overline B_{2V+1}$
gives
\[
 |s\beta(q_s)-T\beta(q)|
 \le s\Lip(\beta|_{\overline B_{2V+1}})|q_s-q|+(n+2)|\beta(q)|
 \le C(n,H,V).
\]
For $0<T\le2(n+2)+T_0$ the straight path gives
\[
 \mathscr L^1(Y,X,T)-\mathscr L(Y,X,T)\le
 T\left(\max_{|q'|\le V,\,y}|L(q',y)|+
 \max_{|q'|\le V}|\beta(q')|\right)\le C(n,H,V).
\]
Both constructions have speed bounded in terms of $n,H,V$.
\end{proof}

\subsection{Extension of the cone bound to coercive Hamiltonians}\label{01:sec-return}

\begin{proof}[Proof of the estimate in Theorem~\ref{01:main}]
Under \eqref{01:super}, the bound $|X-Y|\le CT$ at the start of
this section allows us to apply Theorem~\ref{01:action}. Combining
the path from the cone vertex with \eqref{01:lower} gives
\begin{equation}\label{two:direct}
 -\Omega_K\le S_T^1 f(X)-S_T f(X)
 \le\mathscr L^1(Y,X,T)-\mathscr L(Y,X,T)\le C(n,H,K).
\end{equation}

One can also use \eqref{01:action-low} at the start of a minimizing
microscopic curve, whose speed is bounded by Lemma~\ref{01:domination}.

Under \eqref{01:coercive}, take \(M>M_K\) and
\(J=H+(|p|-M)_+^2\) as in Lemma~\ref{01:control}.
By \eqref{01:lips} and \eqref{01:osc},
\[
 \Lip(S_T^1 f)\le M_K,\qquad \Lip(g_p+\chi_p)\le M_K
 \quad (|p|\le K).
\]
Every test momentum in the Cauchy equation and in the cell
equations for $|p|\le K$ lies in $\overline B_{M_K}$, where $J=H$.
Uniqueness gives the same microscopic solution for $J$ and
$h_J=h$ on $\overline B_K$. Truncating the effective action at
$K$ for both Hamiltonians gives
\begin{align*}
 S_T f(X)
 &=\min_Y\left\{f(Y)+\max_{|p|\le K}\{p\cdot(X-Y)-Th(p)\}\right\}\\
 &=\min_Y\{f(Y)+T h_J^*((X-Y)/T)\}.
\end{align*}
Applying the superlinear estimate for $J$ and \eqref{01:scaling} yields
$|u^\eps(x,t)-u(x,t)|\le C(n,H,K)\eps$ independently of $T$ and $f(0)$.
\end{proof}

The modification outside the momentum ball applies to Cauchy data with
a prescribed Lipschitz bound. It would change the assertion for arbitrary
fixed endpoints. For example \(H(p)=\sqrt{1+p^2}\) in one dimension has
\[
 L(q)=
 \begin{cases}
 -\sqrt{1-q^2},&|q|\le1,\\
 +\infty,&|q|>1 .
 \end{cases}
\]
At \(q=1\) the supremum defining \(L(1)\) is approached only as
\(p\to+\infty\). Uniform superlinearity in Theorem~\ref{01:action}
ensures a bounded maximizing momentum on every bounded velocity set.

\section{Examples}
\label{01:sec-example}

\subsection{Sharpness of the linear rate}

In every dimension, the error for $g=0$ can be of order $\eps$ at a
fixed point.

\begin{example}\label{ex:linear}
Let $\phi\in C^\infty(\T^n)$ be nonconstant with $\phi(0)=\min\phi$. Take
\begin{equation}\label{01:gauge}
 H(p,y)=\tfrac12|p-D\phi(y)|^2,\qquad g=0 .
\end{equation}
For every $t>0$,
\[
 -\eps\osc\phi\le (u^\eps-u)(0,t)
 \le-\eps\osc\phi+\frac{n\eps^2}{8t}.
\]
For a positive error in dimension one see \cite[Proposition~4.3]{MTY}.
\end{example}
\begin{proof}
The corrector $\phi-\phi(0)$ gives $h(p)=|p|^2/2$ and $u=0$.
The term $D\phi(\gamma)\cdot\dot\gamma$ in the Lagrangian integrates
to $\phi(X)-\phi(Y)$. A straight segment minimizes the kinetic cost, so
\begin{equation}\label{01:profile}
 \frac{u^\eps(x,t)}{\eps}
 =\min_Y\left\{\phi(X)-\phi(Y)+\frac{|X-Y|^2}{2T}\right\},
 \qquad X=x/\eps,\quad T=t/\eps .
\end{equation}
At $X=0$ drop the kinetic cost for the lower bound. For the upper
bound take a translate of a maximizer within distance $\sqrt n/2$.

In fact \eqref{01:profile} is negative at $X=0$ precisely for $t>\eps T_*$, where
\[
 T_*=\inf_{\phi(Y)>\phi(0)}\frac{|Y|^2}{2(\phi(Y)-\phi(0))}
 \ge\|D^2\phi\|_\infty^{-1}>0 .
\]
For $\phi(Y)=1-\cos(2\pi Y_1)$,
the bound $\phi(Y)\le2\pi^2|Y|^2$ and the limit along $Y=re_1\to0$
give $T_*=1/(4\pi^2)$.
\end{proof}

\subsection{Plane errors do not determine the cone error}

All plane errors can vanish at $(0,1)$ while a fixed cone has error $c\eps>0$.

\begin{example}\label{two:blind}
On $\R$ take $\phi(y)=-c\sin^2(\pi y)$ with $0<c<1/\pi$ and set
\[
 H(p,y)=|p-\phi'(y)|,\qquad g(y)=|y-1/2|.
\]
For every $\eps=1/(2j+1)$, $j\ge0$ an integer,
\[
 (u_p^\eps-u_p)(0,1)=0\quad(p\in\R),\qquad
 (u_g^\eps-u_g)(0,1)=c\eps .
\]
\end{example}
\begin{proof}
Subtracting $\eps\phi(x/\eps)$ gives $v_t+|v_x|=0$, so $h(p)=|p|$.
For any initial datum $f$,
\[
 u_f^\eps(0,1)=\min_{|y|\le1}\{f(y)-\eps\phi(y/\eps)\},\qquad
 u_f(0,1)=\min_{|y|\le1}f(y).
\]
The nonnegative correction vanishes at both endpoints, where
linear data attain their minima. For the cone, $\|\phi'\|_\infty<1$
keeps the minimizer at $1/2$ and $-\phi(1/(2\eps))=c$.
\end{proof}

\addtocontents{toc}{\protect\GuideMark{\protect\GuideRate{periodicvis}}}
\chapter[Second-order periodic equations\protect\BookmarkResult{Theorem B}]{Second-order periodic equations: \mbox{\GuideRate{periodicvis}}}
\label{ch:02}

\section{Introduction}

We study the Cauchy problems
\begin{equation}\label{02:pde}
 \begin{aligned}
 u^\eps_t-\tfrac{\eps}{2}\Delta u^\eps+H(Du^\eps,x/\eps)&=0,
 &u^\eps(\cdot,0)&=g,\\
 u_t+h(Du)&=0, &u(\cdot,0)&=g .
 \end{aligned}
\end{equation}
We impose the zero-mean normalization on the periodic corrector,
\begin{equation}\label{02:cell}
 -\tfrac12\Delta_y\chi(p,y)+H(p+D_y\chi(p,y),y)=h(p),
 \qquad \int_{\T^n}\chi(p,y)\,dy=0 .
\end{equation}

Assume (B1)--(B3) of Theorem~\ref{rate:periodicvis}.
For each $M>0$ there is $\Lambda_M<\infty$ such that
\begin{equation}\label{02:lip}
 |H(p,y)-H(p',z)|\le \Lambda_M\big(|p-p'|+d_{\T^n}(y,z)\big),
 \qquad |p|,|p'|\le M,\quad y,z\in\T^n.
\end{equation}
For each $A>0$ there is $R_A<\infty$ such that for $|p|\ge R_A$,
$y\in\R^n$ and $\ell>0$,
\begin{equation}\label{02:growth}
 n\big[H(p,y+\ell p)-H(p,y)\big]
    +\int_0^\ell H(p,y+sp)^2\,ds\ \ge\ A\ell .
\end{equation}
For smooth $H$, divide \eqref{02:growth} by $\ell$ and let
$\ell\downarrow0$. Conversely, integrate along $s\mapsto y+sp$.
This gives
\[
 \eqref{02:growth}\quad\Longleftrightarrow\quad
 H(p,y)^2+nD_yH(p,y)\cdot p\ge A\quad(|p|\ge R_A).
\]
For locally Lipschitz $H$ we use the differential inequality after
convolution on a fixed annulus.

For $2\le m<\infty$, denote (B4) by $(\mathrm C_m)$. On each
ball $\overline B_M$ there is $\lambda_M>0$ such that
\begin{equation}\label{02:convex}
 \begin{split}
 &\theta H(p,y)+(1-\theta)H(p',y)
       -H(\theta p+(1-\theta)p',y)\\
 &\hspace{22mm}\ge \lambda_M\theta(1-\theta)|p-p'|^m,
 \qquad y\in\T^n,\quad 0\le\theta\le1 .
 \end{split}
\end{equation}
Both momenta belong to $\overline B_M$. We use $(\mathrm C_\infty)$
for convexity alone, with right hand side zero.

\begin{theorem}[The logarithmic estimate]\label{02:main}
Suppose \eqref{02:lip}, \eqref{02:growth} and $(\mathrm C_2)$ hold.
At each $p$ there is a unique normalized periodic viscosity solution
of \eqref{02:cell} and a unique constant $h(p)$. The cell is $C^2$ in
$y$ and $h$ satisfies $(\mathrm C_2)$ on each momentum ball, possibly
with a different constant.

For $K\ge0$, $g\in\cG_K$ and $0<\eps\le1$, the two equations
have unique continuous viscosity solutions with bounded increments
from $g$ on finite time strips. For $x\in\R^n$ and $t\ge0$,
\begin{equation}\label{02:log-rate}
 |u^\eps(x,t)-u(x,t)|
 \le C\eps\left[1+\log\left(1+\frac{t}{\eps}\right)\right],
 \qquad C=C(n,H,K).
\end{equation}
The constant is independent of the strip length.
\end{theorem}

\begin{theorem}[Convexity of order $m$]\label{02:power}
Suppose \eqref{02:lip}, \eqref{02:growth} and $(\mathrm C_m)$ hold,
$2<m\le\infty$. The existence, uniqueness and cell regularity assertions
of Theorem~\ref{02:main} hold, and $h$ satisfies $(\mathrm C_m)$.
For the same data, all $x\in\R^n$ and $t>0$,
\begin{equation}\label{02:power-rate}
 |u^\eps(x,t)-u(x,t)|
 \le C\eps^\vartheta t^{1-\vartheta},\qquad
 \vartheta=
 \begin{cases}
 m/(2m-2),&2<m<\infty,\\
 1/2,&m=\infty ,
 \end{cases}
\end{equation}
where $C=C(n,H,K,m)$. At $0<t\le\eps$ the right hand side
in both theorems may be replaced by $C\sqrt{\eps t}$.
\end{theorem}

\smallskip\noindent\emph{Bound by correctors.}
For every $2\le m\le\infty$ we follow Section~\ref{in:correctors}.
We construct periodic correctors and smooth them in momentum.
We then smooth the two comparison functions in space and add the
correctors at their local slopes. The choice of smoothing scales
balances the cell residual against the diffusion term. The bound
in \eqref{two:res} gives both rates (Section~\ref{02:conclusion}).

\smallskip\noindent\emph{Bound by evolution for $m=2$.}
The oscillation of the correctors bounds the plane errors.
A smooth minimum of plane solutions gives the lower bound. For
the upper bound, each comparison with a cone costs $C\eps$ and
reduces the remaining time by a fixed factor. Summing the costs
gives the logarithm (Section~\ref{02:action}).

\smallskip\noindent\emph{Sharpness.}
Example~\ref{ex:periodic-opening} attains the logarithmic rate for
$m=2$. Examples~\ref{02:degenerate} and~\ref{02:flat} attain the
power $m/(2m-2)$ for $2<m<\infty$ and the power $1/2$ for
$m=\infty$, respectively. Strict convexity alone thus permits
every exponent in $(1/2,1)$.

\section{Comparison and gradient estimates}\label{02:microslopes}

The gradient estimate uses only \eqref{02:lip} and
\eqref{02:growth}. The growth condition rules out a first crossing
of a suitable annulus in momentum space.

\subsection{Comparison on the whole space: a barrier at infinity}

For a continuous $F(p,y)$ uniformly Lipschitz in $p$ on bounded momentum
sets, write
\[
 \mathcal P_{\nu,F}v=v_s-\nu\Delta v+F(Dv,y),\qquad \nu\ge0 .
\]

\begin{lemma}\label{02:classical}
Let $v$ be a classical supersolution at positive times, continuous up to
time zero, with bounded gradient on each finite strip. Let $w$ be a
continuous viscosity subsolution with $w(\cdot,0)\le v(\cdot,0)$.
If $w-v$ is bounded above on each finite strip, then $w\le v$.
The reversed statement holds for a classical subsolution.
\end{lemma}
\begin{proof}
Fix $T>0$ and let $\Lambda$ be a Lipschitz constant for $F$ on the ball of
radius $1+\|Dv\|_\infty$ on this strip. Set
$\psi(y)=\sqrt{1+|y|^2}$. Since $|D\psi|\le1$ and $\Delta\psi\le n$, a
positive maximum of
\[
 w-v-\delta\psi-\delta(1+\nu n+\Lambda)s-\frac{\alpha}{T-s},
 \qquad 0<\delta<1,\quad \alpha>0 ,
\]
would occur at $0<s<T$. At this point,
\[
 \begin{aligned}
 0&\ge\mathcal P_{\nu,F}v
       +\delta(1+\nu n+\Lambda-\nu\Delta\psi)
       +\frac{\alpha}{(T-s)^2}+F(Dv+\delta D\psi,y)-F(Dv,y)\\
 &\ge\mathcal P_{\nu,F}v+\delta+\frac{\alpha}{(T-s)^2}>0 .
 \end{aligned}
\]
Let $\delta,\alpha$ decrease to zero. Negation replaces $F(p,y)$ by
$-F(-p,y)$ and gives the second assertion.
\end{proof}

The penalty also works for bounded time-dependent drifts. For a
classical function bounded above on strips,
\begin{equation}\label{02:linear}
 w_s-\nu\Delta w+b\cdot Dw\le f(s)
 \quad\Longrightarrow\quad
 \sup w(\cdot,s)\le\sup w(\cdot,0)+\int_0^s f(r)\,dr
\end{equation}
when $b$ is bounded and $f$ continuous. For two classical solutions
$v_1,v_2$ take $w=v_1-v_2$, $f=0$ and
\[
 b=\frac{F(Dv_1,y)-F(Dv_2,y)}{|Dw|^2}\,Dw
 \quad\text{on }\{Dw\ne0\},\qquad b=0\quad\text{on }\{Dw=0\}.
\]
Then $|b|\le\Lambda$ on the common momentum ball. On $\T^n$
we can omit the spatial penalty.

\subsection{Smooth approximations by heat flow and convolution}

Write $G_s f$ for convolution with
$G_s(y)=(2\pi s)^{-n/2}\exp(-|y|^2/(2s))$, periodized on $\T^n$.
Gaussian scaling gives
\begin{equation}\label{02:heat}
 \|DG_s f\|_\infty\le A_n s^{-1/2}\|f\|_\infty,\qquad
 \|D^jG_s f\|_\infty\le C_{n,j,\alpha}
       s^{(\alpha-j)/2}[f]_{C^\alpha}\quad(j\ge1,\ 0<\alpha<1).
\end{equation}
For $j\ge1$ we have $\int_{\R^n}D^jG_s=0$. Thus, with periodic
extension when necessary,
\[
 \begin{aligned}
 |D^jG_s f(y)|
 &=\left|\int_{\R^n}D^jG_s(z)\,[f(y-z)-f(y)]\,dz\right|\\
 &\le [f]_{C^\alpha}s^{(\alpha-j)/2}
       \int_{\R^n}|D^jG_1(z)|\,|z|^\alpha\,dz .
 \end{aligned}
\]

Suppose $F$ and $f$ are smooth and bounded together with all derivatives.
For $\delta\ge0$ a solution of
$v_s-\Delta v/2+F(Dv,y)+\delta v=0$ with datum $f$ satisfies
\begin{equation}\label{02:mild}
 v(s)=e^{-\delta s}G_sf-
 \int_0^s e^{-\delta(s-r)}G_{s-r}F(Dv(r),\cdot)\,dr .
\end{equation}
In the supremum norm of $(v,Dv)$ on $[0,T]$, the Lipschitz
constant of the right side is at most
\[
 \|D_p F\|_\infty\int_0^T(1+A_n r^{-1/2})\,dr
 =\|D_p F\|_\infty(T+2A_n\sqrt T).
\]
Choose $T$ so that this bound is less than one. The map is a
contraction on continuous paths with bounded uniformly continuous
values and spatial gradients. Since the bound is independent of the
initial datum, we can restart after each interval of length $T$.

For the iterates $v_i$ starting with $e^{-\delta s}G_sf$, put
$U_{i,j}=\sup_{s\le T}\|D^jv_i(s)\|_\infty$. Suppose
$\sup_i U_{i,k}<\infty$ for $k<j$, $j\ge2$. In
$D^{j-1}[F(Dv_i,y)]$ the only term of order $j$ in $v_i$
is $D_pF(Dv_i,y)\cdot D^{j-1}Dv_i$. Putting one derivative on
the kernel gives
\[
 \begin{aligned}
 U_{i+1,j}
 &\le\|D^jf\|_\infty
   +2C_{n,j}\sqrt T\big(C_j+\|D_pF\|_\infty U_{i,j}\big)\\
 &\le\|D^jf\|_\infty+2C_{n,j}C_j\sqrt T+\tfrac12 U_{i,j}
 \end{aligned}
\]
after decreasing $T$ in terms of $n,j,\|D_pF\|_\infty$.
Here $C_j$ depends on $F$ and the lower order bounds.
Induction and continuation give bounds up to any prescribed
order on finite strips. For $0<a\le1$ and $s+a\le T$, restarting
the heat integral at $s$ gives
\[
 \begin{aligned}
 \|D^j v_{i+1}(s+a)-D^j v_{i+1}(s)\|_\infty
 &\le\|(e^{-\delta a}G_a-I)D^jv_{i+1}(s)\|_\infty+C_j a\\
 &\le C_j\sqrt a
 \end{aligned}
\]
by the bounds through order $j+1$ and $\int |z|G_a(z)\,dz=C_n\sqrt a$.
Local compactness yields the spatial derivatives of the limit.
Differentiating \eqref{02:mild} in time gives the classical equation,
and the increment estimate at $s=0$ gives convergence to $D^jf$.
The argument also applies to $F(p,y)=b(y)\cdot p$ for smooth bounded
$b$ with bounded derivatives, since the first derivatives of the
iterates stay bounded on each short interval.

\begin{lemma}[Convolution on an annulus]\label{02:ann}
Let $A>A'>0$, $M_*>R_A+1$, and let $\rho$ be a smooth nonnegative even
kernel supported in $B_1$, of integral one. Put
$\rho_\kappa=\kappa^{-n}\rho(\cdot/\kappa)$.
Multiply $H$ by a smooth momentum cutoff equal to one on $B_{2M_*+2}$
and zero outside $B_{2M_*+3}$, then convolve in both variables with
$\rho_\kappa$. The result $F$ satisfies, for sufficiently small
$\kappa>0$,
\begin{equation}\label{02:annular}
 F(p,y)^2+nD_yF(p,y)\cdot p>A',
 \qquad M_*\le |p|\le2M_*.
\end{equation}
\end{lemma}
\begin{proof}
For $0\le\phi\in C_c^\infty(\{|p|>R_A\}\times\T^n)$ multiply
\eqref{02:growth} by $\phi/\ell$ and integrate in $p,y$. Translating
the first spatial difference gives
\[
 \begin{aligned}
 A\int\phi
 &\le\int\left[nH(p,y)\frac{\phi(p,y-\ell p)-\phi(p,y)}{\ell}
      +\frac{\phi(p,y)}{\ell}\int_0^\ell H(p,y+sp)^2\,ds\right]dp\,dy\\
 &\xrightarrow{\ell\downarrow0}
 \int\big(H^2\phi-nH p\cdot D_y\phi\big)\,dp\,dy .
 \end{aligned}
\]
Thus $H^2+nD_yH\cdot p\ge A$ almost everywhere there.
For independent offsets $\xi,\zeta$ of density
$\rho_\kappa$, put $X=H(p-\xi,y-\zeta)$. On the annulus and for
$\kappa<1$ we have
\[
 F^2+nD_yF\cdot p
 =\E[X^2+nD_yX\cdot(p-\xi)]+n\E[D_yX\cdot\xi]-\Var X .
\]
Here $R_A<|p-\xi|\le2M_*+1$, so the cutoff is one. With
$\Lambda=\Lambda_{2M_*+1}$,
\[
 \begin{aligned}
 \Var X&\le\E|X-H(p,y)|^2\le4\Lambda^2\kappa^2,\\
 F^2+nD_yF\cdot p&\ge A-n\Lambda\kappa-4\Lambda^2\kappa^2>A'
 \end{aligned}
\]
for all sufficiently small $\kappa$.
\end{proof}

\subsection{Uniform gradient bounds: Bernstein's method}

\begin{proposition}\label{02:grad}
For each $g\in\cG_K$ the microscopic equation has a unique
continuous viscosity solution with $u^\eps-g$ bounded on every
finite strip. There exists $M_*=M_*(n,H,K)$ such that
\[
 \Lip_x u^\eps(\cdot,t)\le M_*\qquad(t\ge0).
\]
For datum $g_p$, $|p|\le K$, the same estimate holds for the solution
with periodic remainder $u_p^\eps-g_p$ of period $\eps$.
\end{proposition}
\begin{proof}
Set $g_\ell=\rho_\ell*g$ and $f(y)=\eps^{-1}g_\ell(\eps y)$.
In microscopic variables solve
\[
 v_s-\tfrac12\Delta v+F(Dv,y)=0,\qquad v(\cdot,0)=f,
\]
where $F$ is as in Lemma~\ref{02:ann} with $M_*>K+3$ still to be chosen.
On $|p|\le K+1$ the quantities $|F|,|D_pF|,|D_yF|$ are at most some
$B=B(H,K)$, independently of $M_*$ and $\kappa<1$.

To allow unbounded $f$, solve for $v-f$ with zero initial data
and Hamiltonian
\[
 (p,y)\longmapsto F(p+Df(y),y)-\tfrac12\Delta f(y).
\]
Since $Df$ and all its derivatives are bounded, the heat construction
gives a smooth solution with $v-f$ bounded on finite strips.

For a unit vector $e$, the function $w=e\cdot Dv$ satisfies
\begin{equation}\label{02:evolve-dir}
 \mathcal A w=-e\cdot D_yF(Dv,y),\qquad
 \mathcal A=\partial_s-\tfrac12\Delta+D_pF(Dv,y)\cdot D .
\end{equation}
Choose $\tau\in(0,1]$ with $B\tau\le1/2$ and
$\pi A_nB\sqrt\tau\le1/2$. The first inequality controls the gradient
up to $\tau$, and the second will allow us to absorb the Hessian term.
As long as $\|Dv\|_\infty\le K+1$, \eqref{02:linear} gives
\[
 \sup_{|e|=1}\|e\cdot Dv(\cdot,s)\|_\infty
 \le K+Bs\le K+\tfrac12\qquad(0\le s\le\tau).
\]
By continuity the gradient cannot reach $K+1$ before $\tau$.

To remove the dependence on $\ell$ in the time derivative bound,
put $Y(s)=\|D^2v(\cdot,s)\|_\infty$ in operator norm.
Differentiate the heat integral for \eqref{02:evolve-dir} to get
\[
 Y(s)\le\frac{A_n K}{\sqrt s}
       +A_n B\int_0^s\frac{1+Y(r)}{\sqrt{s-r}}\,dr,\qquad 0<s\le\tau .
\]
Set $J=\sup_{0<s\le\tau}\sqrt s\,Y(s)$, finite for the smoothed data.
Since $\int_0^s[r(s-r)]^{-1/2}\,dr=\pi$,
\[
 \begin{aligned}
 J&\le A_n K+A_nB(2\tau+\pi\sqrt\tau\,J)
     \le A_nK+2A_nB\tau+\tfrac12J,\\
 \|v_s(\cdot,\tau)\|_\infty
 &\le B+\tfrac{n}{2}Y(\tau)
 \le B+\frac{nJ}{2\sqrt\tau}\le C_0(n,H,K).
 \end{aligned}
\]
Since $\mathcal A v_s=0$, this last bound holds for all $s\ge\tau$.

Choose $A=2C_0^2+2$, $M_*>\max\{K+3,R_A+1\}$ and $\kappa$ small enough
for \eqref{02:annular} with $A'=2C_0^2+1$. For $Z=|Dv|^2/2$,
\[
 \mathcal A Z=-\tfrac12|D^2v|_{\rm HS}^2-D_yF(Dv,y)\cdot Dv .
\]
Use $n|D^2v|_{\rm HS}^2\ge(\Delta v)^2=4(F+v_s)^2$.
For $s\ge\tau$ and $M_*\le |Dv|\le2M_*$ this yields
\begin{equation}\label{02:bern}
 n\mathcal A Z<
 F^2-2(F+v_s)^2-2C_0^2-1
 =-(F+2v_s)^2+2v_s^2-2C_0^2-1\le-1 .
\end{equation}
Until $\|Dv\|_\infty$ first reaches $3M_*/2$, the function
$\Psi(Z)=(Z-M_*^2/2)_+^3$ satisfies
\[
 \mathcal A\Psi(Z)=\Psi'(Z)\mathcal A Z-\tfrac12\Psi''(Z)|DZ|^2\le0 .
\]
It vanishes at $\tau$, so \eqref{02:linear} forces it to vanish throughout
the interval. Continuity excludes such a first time and gives the
global bound $M_*$.

Let $\ell_i,\kappa_i\downarrow0$. Denote the corresponding smooth
Hamiltonian and solution by $F_i,v_i$. Returning to the original
variables, put $v_i^\eps(x,t)=\eps v_i(x/\eps,t/\eps)$. Then
\[
 d_i=\sup_{\overline B_{M_*}\times\T^n}|F_i-H|\to0,\qquad
 \|g_{\ell_i}-g\|_\infty\le K\ell_i.
\]
Since $|Dv_i^\eps|\le M_*$, the residual in \eqref{02:pde} is
bounded by $d_i$ in absolute value. Comparing the subsolution
$v_i^\eps-K\ell_i-d_i t$ with the supersolution
$v_j^\eps+K\ell_j+d_j t$ and interchanging $i,j$ gives, by
Lemma~\ref{02:classical},
\[
 \|v_i^\eps(\cdot,t)-v_j^\eps(\cdot,t)\|_\infty
 \le K(\ell_i+\ell_j)+(d_i+d_j)t .
\]
The uniform limit $u^\eps$ on each strip has $\Lip_x u^\eps\le M_*$
and $u^\eps-g$ bounded. If $u^\eps-\phi$ has a strict local maximum
at $(x,t)$, take maxima $(x_i,t_i)$ of $v_i^\eps-\phi$ on a small
closed cylinder centered at $(x,t)$. For $t>0$,
\[
 \begin{aligned}
 (x_i,t_i)&\to(x,t),\\
 \big(\phi_t-\tfrac{\eps}{2}\Delta\phi+H(D\phi,\cdot/\eps)\big)(x_i,t_i)
 &\le d_i\to0 .
 \end{aligned}
\]
Make the contact strict by adding $|y-x|^4+|s-t|^2$ to $\phi(y,s)$
if necessary. At minima one obtains the reverse inequality.
For any solution $w$ with the stated growth, comparison gives
\[
 |w(x,t)-v_i^\eps(x,t)|\le K\ell_i+d_it
 \quad\Longrightarrow\quad w=u^\eps .
\]
For $g_p$, the initial value of $v-p\cdot y$ is zero. Uniqueness
gives $v(y+k,s)=v(y,s)+p\cdot k$ for $k\in\Z^n$.
Passing to the limit yields the $\eps$-periodic remainder.
\end{proof}

\begin{corollary}[Order and addition of constants]\label{02:unbounded}
For Lipschitz $f,g$ and $c\in\R$,
\[
 f\le g\ \Longrightarrow\ S_t^\eps f\le S_t^\eps g,\qquad
 S_t^\eps(f+c)=S_t^\eps f+c .
\]
\end{corollary}
\begin{proof}
Use the same $F_i$ and smoothing radius $\ell_i$ for $f\le g$.
Since $\rho_{\ell_i}*f\le\rho_{\ell_i}*g$, comparison gives
\[
 v_{i,f}^\eps\le v_{i,g}^\eps
 \quad\Longrightarrow\quad S_t^\eps f\le S_t^\eps g .
\]
The differences are bounded above on each finite strip by the
bounded increments from the ordered data. Uniqueness gives the
identity for $f+c$.
\end{proof}

Uniqueness gives the semigroup property. For $\Lip f\le 2M$,
compare a subsolution with bounded increments and initial value
at most $f$ with the classical supersolutions $v_{i,f}^\eps+2M\ell_i+d_i s$ by Lemma~\ref{02:classical}
and pass to the limit. The reverse comparison is identical.

\smallskip\noindent\emph{Short times.}
For either $\sigma=0$ or $\sigma=1$, comparison for both equations gives,
for $\Lip f\le2M$,
\begin{equation}\label{tr:slice}
 \|S_s^\eps f-f\|_\infty+\|S_s f-f\|_\infty
 \le C(s+\sigma\sqrt{\eps s}).
\end{equation}
Indeed, mollifying $f$ at radius $\rho$ gives
$\|f_\rho-f\|_\infty\le 2M\rho$, $|Df_\rho|\le2M$ and
$|\Delta f_\rho|\le C M/\rho$. Use the barriers
$f_\rho\pm[2M\rho+Cs(1+\sigma\eps/\rho)]$ and take
$\rho=\sqrt{\eps s}$ for $\sigma=1$ or $\rho\downarrow0$ for $\sigma=0$.
In \eqref{tr:slice}, $C$ depends only on $n,M$ and the bounds of
$H,h$ on $\overline B_{2M}$.

\section[Construct the correctors]{\ProofTitle{cells}{Construct the correctors}}\label{02:cell-est}\label{02:errors}

We solve \eqref{02:cell} at fixed $p$ and estimate the solutions
uniformly for $|p|\le M$. To evaluate the corrector at a varying
slope we need the following bound for $|p|,|p'|\le M$,
\begin{equation}\label{02:req-cell}
 \|\chi(p,\cdot)-\chi(p',\cdot)\|_{C^1(\T^n)}
 \le C_M |p-p'|.
\end{equation}
This estimate controls both the new derivatives in momentum and the
error in the cell equation after smoothing.

\subsection{Periodic correctors by vanishing discount}\label{02:periodic-cell}

\begin{lemma}\label{02:poisson}
For $w$ periodic with zero mean and $-\Delta w/2=f\in L^\infty(\T^n)$
in distributions, the gradient has a continuous representative and
\[
 |Dw(y)-Dw(z)|\le C_n\|f\|_\infty\,d(1+|\log d|),
 \qquad d=d_{\T^n}(y,z)\in(0,1/2].
\]
If $f\in C^\alpha(\T^n)$, $0<\alpha<1$, then
$\|w\|_{C^{2,\alpha}}\le C_{n,\alpha}\|f\|_{C^\alpha}$.
\end{lemma}
\begin{proof}
Testing with $1$ gives $\int_{\T^n}f=0$. For $s\ge1$,
\[
 \|D^jG_s f\|_\infty\le
 \|f\|_\infty\sum_{k\in\Z^n\setminus\{0\}}(2\pi|k|)^je^{-2\pi^2|k|^2s}
 \le C_{n,j}e^{-cs}\|f\|_\infty .
\]
For $k\ne0$, $\widehat w(k)=\widehat f(k)/(2\pi^2|k|^2)$, hence
\[
 w=\int_0^\infty G_s f\,ds,\qquad
 -\tfrac12\Delta w=-\int_0^\infty\partial_sG_s f\,ds=f .
\]
On $(0,1]$, use the $L^1$ bounds on the first two derivatives of
the kernel, splitting at $s=d^2$. The integral over $[1,\infty)$
uses the exponential bound with $j=2$. Thus
\[
 |Dw(y)-Dw(z)|\le C_n\|f\|_\infty
 \left[\int_0^{d^2}\frac{ds}{\sqrt s}
       +d\int_{d^2}^1\frac{ds}{s}+d\right].
\]
For $f\in C^\alpha$, \eqref{02:heat} gives
$\|D^2G_sf\|_\infty\le Cs^{-1+\alpha/2}[f]_{C^\alpha}$ near zero.
Using $D^3G_s f$ for $s\ge d^2$ yields
\[
 \begin{aligned}
 |D^2w(y)-D^2w(z)|
 &\le C\|f\|_{C^\alpha}
 \left[\int_0^{d^2}s^{-1+\alpha/2}\,ds
      +d\int_{d^2}^1s^{(\alpha-3)/2}\,ds+d\right]\\
 &\le C_{n,\alpha}\|f\|_{C^\alpha}d^\alpha .
 \end{aligned}
\]
Integration without differencing bounds $\|w\|_{C^2}$.
\end{proof}

\begin{proposition}\label{02:cell-existence}
Under \eqref{02:lip} and \eqref{02:growth}, \eqref{02:cell} determines
a unique pair $(\chi(p,\cdot),h(p))$ among continuous periodic viscosity
solutions with the indicated normalization. For $M<\infty$ and
$0<\alpha<1$,
\begin{equation}\label{02:cell-smooth}
 \sup_{|p|\le M}\big(|h(p)|+\|\chi(p,\cdot)\|_{C^{2,\alpha}(\T^n)}\big)
 \le C(n,H,M,\alpha).
\end{equation}
The effective Hamiltonian $h$ is locally Lipschitz.
\end{proposition}
\begin{proof}
Fix $M$, $|p|\le M$, and $B=1+\sup_{\overline B_{M+1}\times\T^n}|H|$.
For $0<\delta\le1$ solve on $\T^n$
\begin{equation}\label{02:discount}
 w_s-\tfrac12\Delta w+\delta w+F(p+Dw,y)=0,\qquad w(\cdot,0)=0 ,
\end{equation}
with $F$ as in Lemma~\ref{02:ann}. Since $|F(p,y)|\le B$, the
constants $\pm B/\delta$ bound $w$. Differentiating in time gives
\[
 \begin{aligned}
 (\partial_s-\tfrac12\Delta+D_p F(p+Dw,y)\cdot D)(e^{\delta s}w_s)&=0,
      & w_s(\cdot,0)&=-F(p,\cdot),\\
 \|\delta w\|_\infty&\le B,
      &\|w_s(\cdot,s)\|_\infty&\le Be^{-\delta s}.
 \end{aligned}
\]

Set $\widehat p=p+Dw$, $Z=|\widehat p|^2/2$ and
$\mathcal A=\partial_s-\Delta/2+D_pF(\widehat p,y)\cdot D$.
Then
\[
 \mathcal A Z=-\tfrac12|D^2w|_{\rm HS}^2-D_yF(\widehat p,y)\cdot \widehat p
                 -\delta \widehat p\cdot(\widehat p-p).
\]
For $A=8B^2+2$, take $M_*>\max\{2M+2,R_A+1\}$ and apply
Lemma~\ref{02:ann} with $A'=8B^2+1$. On $M_*\le|\widehat p|\le2M_*$,
$\widehat p\cdot(\widehat p-p)\ge0$ and
$\Delta w=2(F+\delta w+w_s)$. Hence
\[
 \begin{aligned}
 n\mathcal A Z
 &<F^2-2(F+\delta w+w_s)^2-8B^2-1\\
 &\le2|\delta w+w_s|^2-8B^2-1\le-1.
 \end{aligned}
\]
As in \eqref{02:bern}, comparison applied to $(Z-M_*^2/2)_+^3$
from time zero gives $\|\widehat p\|_\infty\le M_*$, uniformly in
$\delta,\kappa$.

Let $\delta_i,\kappa_i\downarrow0$ and denote the corresponding
solutions by $w_i$. Choose $s_i=\delta_i^{-2}$ so that
$e^{-\delta_i s_i}=e^{-1/\delta_i}\to0$. Set
\[
 \bar w_i=\int_{\T^n} w_i(y,s_i)\,dy,\qquad
 \chi_i=w_i(\cdot,s_i)-\bar w_i .
\]
By \eqref{02:discount},
\[
 \|D\chi_i\|_\infty\le M_*+M,\qquad
 \tfrac12\|\Delta\chi_i\|_\infty
 \le 2B+\sup_{\overline B_{M_*+1}\times\T^n}|H|.
\]
Since $|\delta_i\bar w_i|\le B$, Lemma~\ref{02:poisson} and the
zero mean of $\chi_i$ give, along a subsequence,
\[
 \chi_i\to\chi(p,\cdot)\text{ in } C^1(\T^n),\qquad
 -\delta_i\bar w_i\to h(p),\qquad
 \|(w_i)_s(\cdot,s_i)\|_\infty\le Be^{-1/\delta_i}.
\]
Since $F_i\to H$ uniformly on $\overline B_{M_*}\times\T^n$,
\[
 \begin{aligned}
 -\tfrac12\Delta\chi_i
 &=-\delta_i\bar w_i-\delta_i\chi_i-(w_i)_s(\cdot,s_i)
                  -F_i(p+D\chi_i,\cdot)\\
 &\longrightarrow h(p)-H(p+D_y\chi,\cdot)\qquad\text{uniformly}.
 \end{aligned}
\]
Thus \eqref{02:cell} holds in distributions. The two estimates in
Lemma~\ref{02:poisson}, applied successively, give
\[
 [D_y\chi]_{C^\alpha}\le C_{M,\alpha},\qquad
 \|\chi\|_{C^{2,\alpha}}\le C_{n,\alpha}
       \|h(p)-H(p+D_y\chi,\cdot)\|_{C^\alpha}\le C_{M,\alpha},
\]
using \eqref{02:lip} on the corrected momentum ball.

Let $(\widehat\chi,\widehat h)$ be a continuous viscosity cell at $p$
and set $w=\widehat\chi-\chi(p,\cdot)$. At a maximum of $w$, testing
$\widehat\chi$ with $\chi+\max w$ gives $h(p)\le\widehat h$.
At a minimum we obtain $\widehat h\le h(p)$. For an upper test $\phi$
of $w$ with $|D\phi|\le1$, testing with $\chi+\phi$ gives
\begin{equation}\label{02:strong-test}
 -\tfrac12\Delta\phi-\Lambda|D\phi|\le0
\end{equation}
for a fixed momentum Lipschitz constant $\Lambda$ on the ball of radius
$1+\|p+D_y\chi\|_\infty$.

To see that $w$ is constant, let $E=\{w=\max w\}$. If $E\ne \T^n$, take
$y_0\notin E$ with $r=d_{\T^n}(y_0,E)<1/8$ and write $d=|y-y_0|$ locally.
For $r/2\le d\le r$ use
\[
 \phi(y)=\max w-a\big(e^{-kd^2}-e^{-kr^2}\big).
\]
Choose $2k(r/2)^2>n+2\Lambda r$, then $a>0$ sufficiently small that
$|D\phi|\le1$ and $\phi\ge w$ on $d=r/2$. In the closed annulus,
\[
 -\tfrac12\Delta\phi-\Lambda|D\phi|
 =ak e^{-kd^2}(2kd^2-n-2\Lambda d)>0 .
\]
A positive interior maximum of $w-\phi$ contradicts
\eqref{02:strong-test}. Thus $w\le\phi$ in the annulus. This inequality
also holds just outside it since $\phi\ge\max w$ for $d\ge r$.
At a point of $E$ with $d=r$ we have an upper test contradicting
\eqref{02:strong-test} again. Hence $E=\T^n$.

At a maximum and a minimum of $\chi(p',\cdot)-\chi(p,\cdot)$
the two gradients coincide. Subtracting the cell equations there gives
\[
 |h(p')-h(p)|\le
 \sup_y|H(p'+D_y\chi(p,y),y)-H(p+D_y\chi(p,y),y)|
 \le C_M|p-p'|
\]
for $|p|,|p'|\le M$.
\end{proof}

\subsection{Momentum dependence and convexity of \texorpdfstring{$h$}{h}: bounded drift}

Subtracting two cell equations gives a drift bounded by the
Lipschitz constant of $H$ on a momentum ball. We need an estimate
that depends only on this bound, since the drift can be discontinuous.

\begin{lemma}[Comparison with the square of a heat evolution]
\label{02:square-heat}
Let $w\in C^2(\T^n)$, $|b|\le B$ on $\T^n$, and
$\mathcal A_b=-\Delta/2+b\cdot D$. The inequalities below are pointwise.
For a constant $C=C(n,B)$ the following hold.
\begin{enumerate}
\item If $|\mathcal A_b w|\le a$, $a\ge0$, then
\begin{equation}\label{02:drift-inverse}
 \osc w+\|Dw\|_\infty\le Ca.
\end{equation}
\item If $\mathcal A_b w\le a-f^2$ for $f\in C(\T^n)$, then
\begin{equation}\label{02:drift-average}
 a\ge C^{-1}\left(\int_{\T^n} |f|\right)^2 .
\end{equation}
\end{enumerate}
\end{lemma}
\begin{proof}
For continuous $F\ge0$ set $R_s F=e^{-B^2s}(G_sF)^2$. Writing
$v=G_sF$ gives
\begin{align*}
 (\partial_s+\mathcal A_b)R_sF
 &=e^{-B^2s}\big(-B^2v^2-|Dv|^2+2v b\cdot Dv\big)\\
 &=-e^{-B^2s}\big(|Dv-vb|^2+(B^2-|b|^2)v^2\big)\le0 .
\end{align*}
For $1\le s\le2$ the periodized Gaussian has a positive minimum
depending only on $n$. Therefore
\begin{equation}\label{02:heat-lower}
 R_s F(y)\ge c(n,B)\left(\int_{\T^n} F\right)^2\qquad(1\le s\le2).
\end{equation}
All comparisons here take place between classical functions at positive
times. At an interior extremum their gradients agree, so no continuity
of $b$ is needed.

For $W=\max w-w$ or $W=w-\min w$,
\[
 (\partial_s+\mathcal A_b)(W+as)\ge0,\qquad R_0\sqrt W=W.
\]
At a zero of $W$, comparison and \eqref{02:heat-lower} give
$a\ge R_1\sqrt W\ge c(n,B)(\int\sqrt W)^2$. Hence
\[
 \sqrt{\osc w}
 \le\int_{\T^n}\big(\sqrt{\max w-w}+\sqrt{w-\min w}\big)
 \le C\sqrt a.
\]
Next let $F=\mathcal A_b w$. Integration of
$\partial_sG_sw=G_s(b\cdot Dw-F)$ gives
\[
 w=G_sw+\int_0^s G_r(F-b\cdot Dw)\,dr .
\]
By \eqref{02:heat}, subtracting $\min w$ in the first term,
\[
 \|Dw\|_\infty\le A_n s^{-1/2}\osc w
           +2A_n\sqrt s\big(a+B\|Dw\|_\infty\big).
\]
Take $s\in(0,1]$ with $2A_nB\sqrt s\le1/2$ to get
$\|Dw\|_\infty\le2A_n s^{-1/2}\osc w+4A_n\sqrt s\,a\le Ca$.

For the second assertion $\mathcal A_b W\ge f^2-a$ with
$W=\max w-w$. Given $0<d<1$ define
\[
 Z(y,s)=\int_d^s R_r|f|(y)\,dr,\qquad d\le s\le2 .
\]
Since $b$ is independent of time,
\[
 \begin{aligned}
 (\partial_s+\mathcal A_b)Z
 &\le R_s|f|-\int_d^s\partial_r(R_r|f|)\,dr=R_d|f|\\
 &\le f^2+\delta_d,\qquad
 \delta_d=\|R_d|f|-f^2\|_\infty\longrightarrow0 .
 \end{aligned}
\]
Consequently $Z\le W+(a+\delta_d)(s-d)$. At a zero of $W$ and $s=2$,
\[
 (a+\delta_d)(2-d)\ge\int_1^2 R_r|f|\,dr
             \ge c(n,B)\left(\int_{\T^n}|f|\right)^2 .
\]
Let $d\downarrow0$. The positive lower cutoff in $Z$ avoids any
differentiation at time zero.
\end{proof}

\begin{proposition}[Variation of the cell and curvature of $h$]
\label{02:cell-response}
Assume \eqref{02:lip} and \eqref{02:growth}. For every $M<\infty$,
\eqref{02:req-cell} holds for $|p|,|p'|\le M$, with
$C_M=C(n,H,M)$. If $H$ satisfies $(\mathrm C_m)$, $2\le m\le\infty$,
then $h$ satisfies $(\mathrm C_m)$.
\end{proposition}
\begin{proof}
For $|p_1|,|p_2|\le M$ the corrected momenta
\[
 \widehat p_i=p_i+D_y\chi(p_i,\cdot),\qquad i=1,2,
\]
lie in a fixed ball by \eqref{02:cell-smooth}.
Put $w=\chi(p_1,\cdot)-\chi(p_2,\cdot)$. At each $y$ choose
\[
 b(y)=\frac{H(\widehat p_1,y)-H(\widehat p_2,y)}{|\widehat p_1-\widehat p_2|^2}(\widehat p_1-\widehat p_2)
\]
where the two vectors differ, and $b=0$ otherwise. Then $|b|\le C_M$
and
\[
 \mathcal A_b w=h(p_1)-h(p_2)-b\cdot(p_1-p_2).
\]
By the zero mean of $w$ and \eqref{02:drift-inverse},
\[
 \|w\|_{C^1}\le\osc w+\|Dw\|_\infty
 \le C_M\|\mathcal A_bw\|_\infty
 \le C_M\big(|h(p_1)-h(p_2)|+|p_1-p_2|\big)
 \le C_M'|p_1-p_2|.
\]
Thus \eqref{02:req-cell} holds even without convexity.

For $p_\theta=\theta p_1+(1-\theta)p_2$ write
$\widehat p_\theta=p_\theta+D_y\chi(p_\theta,\cdot)$ and set
\[
 w=\theta\chi(p_1,\cdot)+(1-\theta)\chi(p_2,\cdot)-\chi(p_\theta,\cdot),
 \qquad
 a=\theta h(p_1)+(1-\theta)h(p_2)-h(p_\theta).
\]
Choose $b(y)\in\partial_p H(\widehat p_\theta(y),y)$.
By \eqref{02:lip} on a ball larger by one, $|b|\le C_M$.
Since $\theta\widehat p_1+(1-\theta)\widehat p_2-\widehat p_\theta=Dw$,
the subgradient inequality gives
\[
 H\big(\theta\widehat p_1+(1-\theta)\widehat p_2,y\big)
 =H(\widehat p_\theta+Dw,y)\ge H(\widehat p_\theta,y)+b\cdot Dw .
\]
Using $(\mathrm C_m)$ and subtracting the three cell equations gives
\begin{align}
 a
 &=-\tfrac12\Delta w+
 \theta H(\widehat p_1,y)+(1-\theta)H(\widehat p_2,y)-H(\widehat p_\theta,y)\notag\\
 &\ge \mathcal A_b w+\lambda\theta(1-\theta)|\widehat p_1-\widehat p_2|^m .
 \label{02:deficit}
\end{align}
Here $\lambda$ is the convexity constant on the ball of corrected
momenta. Under convexity alone omit the last term and evaluate at a
maximum of $w$ to obtain $a\ge0$. For finite $m$ take
\[
 f=\sqrt{\lambda\theta(1-\theta)}\,|\widehat p_1-\widehat p_2|^{m/2}
\]
in \eqref{02:drift-average}. Since $m/2\ge1$, Jensen's inequality gives
\begin{align*}
 a&\ge c_M\lambda\theta(1-\theta)
             \left(\int_{\T^n}|\widehat p_1-\widehat p_2|^{m/2}\right)^2\\
  &\ge c_M\lambda\theta(1-\theta)
             \left|\int_{\T^n} (\widehat p_1-\widehat p_2)\right|^m
   =c_M\lambda\theta(1-\theta)|p_1-p_2|^m .
\end{align*}
In the last step we used $\int_{\T^n}D_y\chi(p_i,y)\,dy=0$.
\end{proof}

Even when $p_1\ne p_2$, the corrected momenta may coincide at
some points. Averaging recovers their mean separation without
differentiating $\chi$ in $p$.

\subsection{Smoothing in momentum: derivatives and cell residuals}\label{02:momentum-smoothing}

By \eqref{02:req-cell}, $\chi$ is Lipschitz in $p$. To differentiate
the correction twice when the slope varies, smooth $\chi$ in $p$.
We use the kernel $\rho$ of Lemma~\ref{02:ann}.
For $0<\eta\le1$, $|p|\le M$ and $\xi\in\T^n$, put
\begin{equation}\label{02:average-cell}
 \widetilde\chi(p,\xi,\eta)=\int_{\R^n}\rho(a)\chi(p-\eta a,\xi)\,da.
\end{equation}
The cell equation is nonlinear. To bound the residual of the
average we use \eqref{02:req-cell} to compare the gradients at
all momenta in the support of the kernel.

\begin{lemma}\label{02:mom}
On $\overline B_M\times\T^n\times(0,1]$,
\begin{align}
 |\widetilde\chi|+|D_\xi \widetilde\chi|+|D_p \widetilde\chi|+\|D^2_{\xi p}\widetilde\chi\|
       +|\partial_\eta\widetilde\chi|+\eta\|D^2_{pp}\widetilde\chi\|&\le C,\label{02:cell-deriv}\\
 \left|-\tfrac12\Delta_\xi \widetilde\chi+H(p+D_\xi \widetilde\chi,\xi)-h(p)\right|&\le C\eta .
 \label{02:cell-res}
\end{align}
Here $C=C(n,H,M)$ for the fixed kernel.
\end{lemma}
\begin{proof}
The $C^{2,\alpha}$ bound in \eqref{02:cell-smooth} gives compactness
in $C^2(\T^n)$ on bounded momentum balls. By \eqref{02:req-cell}
all subsequential limits at a fixed $p$ agree, so $p\mapsto\chi(p,\cdot)$
is continuous in $C^2$. Thus we may differentiate twice in $\xi$
under the integral. For momentum derivatives use $\int D^j\rho=0$.
Writing $\widetilde f$ for the same average of $f=\chi$ or
$f=D_\xi\chi$, we obtain for $j=1,2$
\[
 \begin{aligned}
 D_p^j\widetilde f
 &=\eta^{-j}\int_{\R^n}
      \big[f(p-\eta a,\xi)-f(p,\xi)\big]\otimes D^j\rho(a)\,da,\\
 \|D_p^j\widetilde f\|&\le C\eta^{1-j}
          \int_{\R^n}|a|\,|D^j\rho(a)|\,da .
 \end{aligned}
\]
Differentiability for $\eta>0$ follows by differentiating
$\rho_\eta$. For its bound use
\[
 |\widetilde\chi(p,\xi,\eta)-\widetilde\chi(p,\xi,\eta')|
 \le C|\eta-\eta'|\int |a|\rho(a)\,da .
\]
These arguments give all the bounds in \eqref{02:cell-deriv}.

The corrected momentum $\widehat p_a=p-\eta a+D_\xi\chi(p-\eta a,\xi)$
at $p-\eta a$ satisfies
\[
 |p+D_\xi \widetilde\chi-\widehat p_a|
 \le \eta|a|+C\eta\int|a-b|\rho(b)\,db\le C\eta
 \qquad(a\in\supp\rho).
\]
By averaging \eqref{02:cell} the expression inside the absolute
value in \eqref{02:cell-res} equals
\[
 \int\rho(a)\big[h(p-\eta a)-h(p)
          +H(p+D_\xi \widetilde\chi,\xi)-H(\widehat p_a,\xi)\big]\,da .
\]
The absolute value of the integrand is at most
$C_M\rho(a)(\eta|a|+|p+D_\xi\widetilde\chi-\widehat p_a|)$,
which proves \eqref{02:cell-res}.
\end{proof}

\section[Construct the comparison functions]{\ProofTitle{profiles}{Construct the comparison functions}}\label{02:comparison-functions}

Fix $(x,t)$ with $t>0$ and take $M=K+1$. We smooth the solutions
in \eqref{in:table}, controlling both $W_s^\pm+h(DW^\pm)$ and the
derivatives of $W^\pm$ near the endpoints.

\subsection{Effective solutions for the two comparison data}

For $H(p,y)=\sqrt{1+|p|^2}$ the effective conjugate is infinite for
$|q|>1$, although $(\mathrm C_2)$ holds on every ball.
The truncated action $\mathscr L_M$ is finite everywhere. We verify
that it gives the unique solution, starting with comparison for
continuous $h$.
Let $v,w$ be a subsolution and a supersolution, respectively, of
$u_t+h(Du)=0$, continuous with bounded increments from their
Lipschitz data on finite strips. Suppose $v(\cdot,0)\le w(\cdot,0)$
and one of $v,w$ is spatially
Lipschitz uniformly on the strip, with constant $K'$. If $v-w$ is
positive somewhere at time less than $T$, maximize
\begin{equation}\label{02:double}
 v(x,t)-w(y,s)-\frac{|x-y|^2+|t-s|^2}{2a}
                 -\eta\sqrt{1+|x|^2}-\delta t-\frac{\alpha}{T-t}
\end{equation}
over $x,y\in\R^n$, $0\le t<T$, $0\le s\le T$.
Choose $\delta,\alpha>0$ and then $\eta\in(0,1)$ so the maximum
exceeds a fixed positive number and $\omega(\eta)<\delta$, with
$\omega$ a modulus for $h$ on $\overline B_{K'+2}$.
Bounded increments and initial order give
$v(x,t)-w(y,s)\le C+K|x-y|$, with $K$ a common initial slope bound.
At any maximizer,
\[
 \frac{|x-y|^2+2|t-s|^2}{4a}
  +\eta\sqrt{1+|x|^2}+\frac{\alpha}{T-t}\le C+aK^2 .
\]
The same bound on the positive set ensures attainment.
As $a\downarrow0$ all limit points have $x=y$ and $t=s<T$.
Initial order excludes $t=s=0$. Hence for small $a$ both times
are interior. With $p=(x-y)/a$, testing the two equations gives
\[
 \frac{t-s}{a}+\delta+\frac{\alpha}{(T-t)^2}
      +h\left(p+\frac{\eta x}{\sqrt{1+|x|^2}}\right)
 \le0\le\frac{t-s}{a}+h(p).
\]
Subtracting yields
\[
 \delta+\frac{\alpha}{(T-t)^2}
 \le h(p)-h\left(p+\frac{\eta x}{\sqrt{1+|x|^2}}\right).
\]
One momentum has length at most $K'$ by the spatial Lipschitz bound,
and the other differs by at most $\eta$. This contradicts
$\omega(\eta)<\delta$.

For convex $h$, $M>K$ and $g\in\cG_K$, recall
\begin{equation}\label{02:effective-rep}
 u(x,t)=\min_z\{g(z)+\mathscr L_M(z,x,t)\}.
\end{equation}
Write $\bar\mu_M=\max_{\overline B_M}|h|$. Since
\[
g(z)+\mathscr L_M(z,x,t)\ge g(x)+(M-K)|x-z|-t\bar\mu_M,
\]
the minimum is attained. At $t=0$ it equals $g(x)$. Translating
$x,z$ together, then varying $t$ at fixed $x,z$, gives
\[
|u(x,t)-u(y,s)|\le K|x-y|+\bar\mu_M|t-s|.
\]
Splitting a straight segment in proportion to the two time intervals
and using convexity of $\beta_M$ gives
\[
 u(x,t)=\min_q\{u(x-\ell q,t-\ell)+\ell\beta_M(q)\},
 \qquad 0<\ell\le t .
\]
For an upper test $\phi$ at $(x,t)$ and each fixed $q$,
\[
 \frac{\phi(x,t)-\phi(x-\ell q,t-\ell)}{\ell}\le\beta_M(q)
 \quad\Longrightarrow\quad \phi_t+D\phi\cdot q\le\beta_M(q).
\]
Since $|D\phi|\le K<M$, taking $q\in\partial h(D\phi)$ gives
$\beta_M(q)=D\phi\cdot q-h(D\phi)$ and $\phi_t+h(D\phi)\le0$.

For a lower test choose a minimizer $q_\ell$. Comparing with $0$,
\[
M|q_\ell|-\bar\mu_M\le\beta_M(q_\ell)\le K|q_\ell|+\beta_M(0).
\]
Thus $q_\ell\to q$ along a subsequence and $\ell q_\ell\to0$.
Passing to the limit in the reverse test inequality gives
\[
 \phi_t+D\phi\cdot q
 =\lim_{\ell\downarrow0}\frac{\phi(x,t)-\phi(x-\ell q_\ell,t-\ell)}{\ell}
 \ge\beta_M(q)\ge D\phi\cdot q-h(D\phi).
\]
Comparison with this Lipschitz solution proves uniqueness.

\subsection{Time shifts at the endpoints}

Choose a minimizer $z$ in \eqref{02:effective-rep}.
The two effective solutions in \eqref{in:table} have durations $s$
and $t-s$. On the segment $z_s=z+s(x-z)/t$ the velocities agree,
but displacing $z_s$ by $d$ changes them by $d/s$ and $-d/(t-s)$.
To keep both denominators positive, shift the two times by $\eps$,
\begin{equation}\label{02:pair}
 \begin{aligned}
 V^+(y,s)&=g(z)+\mathscr L_M(z,y,r_+(s)),&\quad r_+(s)&=s+\eps,\\
 V^-(y,s)&=u(x,t)-\mathscr L_M(y,x,r_-(s)),& r_-(s)&=t-s+\eps .
 \end{aligned}
\end{equation}
By \eqref{in:action}, with $\bar\mu_M=\max_{|p|\le M}|h(p)|$, we have
\begin{equation}\label{02:time-shift}
|\mathscr L_M(0,d,r+\eps)-\mathscr L_M(0,d,r)|\le \bar\mu_M\eps\qquad(d\in\R^n,\ r\ge0)
\end{equation}
and $\|V^\pm(\cdot,s)-u^\pm(\cdot,s)\|_\infty\le\bar\mu_M\eps$.

\subsection{Control of the local slopes by convexity of order \texorpdfstring{$m$}{m}}

Choose $p_M(q)\in\overline B_M$ such that
$\beta_M(q)=p_M(q)\cdot q-h(p_M(q))$.
For $m<\infty$ we will have
\begin{equation}\label{02:req-action}
 |p_M(q)-p_M(q')|\le C_M |q-q'|^\gamma,\qquad
 \gamma=\frac{1}{m-1},\qquad q,q'\in\R^n .
\end{equation}
For convexity alone set $\gamma=0$ and use $|p_M(q)-p_M(q')|\le2M$
for any choice of maximizers. In either case
$\vartheta=(1+\gamma)/2$, with $\vartheta=1$ at $m=2$.

For $m<\infty$ strict convexity gives a unique $p=p_M(q)$.
Let $\lambda$ be the constant of $(\mathrm C_m)$ for $h$ on
$\overline B_M$. For $p'\in\overline B_M$ and $0<\theta<1$,
optimality followed by convexity gives
\[
 \begin{aligned}
 \theta q\cdot(p'-p)
 &\le h(p+\theta(p'-p))-h(p)\\
 &\le\theta\big(h(p')-h(p)\big)
        -\lambda\theta(1-\theta)|p'-p|^m.
 \end{aligned}
\]
Divide by $\theta$.
Let $\theta\downarrow0$, set $p'=p_M(q')$ and add the reverse
inequality to obtain
\[
 2\lambda |p'-p|^m\le(q'-q)\cdot(p'-p)
 \quad\Longrightarrow\quad
 |p'-p|\le\left(\frac{|q'-q|}{2\lambda}\right)^{1/(m-1)} .
\]
This proves \eqref{02:req-action} even at boundary maximizers.

For general convex $h$, any two maximizers at $q,q'$ satisfy
\[
 p_M(q)\cdot(q'-q)\le\beta_M(q')-\beta_M(q)
                \le p_M(q')\cdot(q'-q).
\]
Thus $\beta_M$ is convex, $M$-Lipschitz, and $D\beta_M(q)=p_M(q)$
wherever differentiable. For $r>0$, $q=d/r$, this gives
\begin{equation}\label{02:envelope}
 D_d \mathscr L_M(0,d,r)=p_M(q),\qquad
 \partial_r \mathscr L_M(0,d,r)=\beta_M(q)-q\cdot p_M(q)=-h(p_M(q)).
\end{equation}
For finite $m$ the two affine bounds and continuity of $p_M$ give
these derivatives everywhere. For $m=\infty$ the identities hold
for almost every $d$ at each $r>0$. Thus the profiles satisfy
\begin{equation}\label{02:profiles}
 V_s^\pm+h(DV^\pm)=0\quad\text{a.e.},\qquad
 DV^+=p_M\left(\frac{y-z}{r_+}\right),\quad
 DV^-=p_M\left(\frac{x-y}{r_-}\right)
\end{equation}
at points of differentiability. In $DV^-$ the minus sign before
the action cancels the one from differentiating $x-y$.

\subsection{Smoothing in space: derivatives and effective residuals}\label{02:spatial-smoothing}

For $V=V^\pm$ write $r=r_\pm(s)$. We smooth in space at a
radius $\ell$ to be chosen,
\[
 W(y,s)=\int_{\R^n}\rho(a)V(y-\ell a,s)\,da.
\]

A displacement of length $\ell$ changes the velocity by
$\alpha=\ell/r$ and the maximizing momentum by at most
$C\alpha^\gamma$. The error from averaging the action and the
diffusion term balance when
\[
 \underbrace{\alpha^{1+\gamma}}_{\text{averaging the action}}
 \quad\text{and}\quad
 \underbrace{\eps\alpha^\gamma/\ell}_{\text{diffusion}},
 \qquad \ell^2=\eps r .
\]
Write $\eta$ for their common order,
\begin{equation}\label{02:widths}
 \alpha=\sqrt{\eps/r},\qquad \ell=r\alpha=\sqrt{\eps r},\qquad
 \eta=\alpha^{1+\gamma},\qquad \vartheta=(1+\gamma)/2 .
\end{equation}
Thus $0<\alpha,\eta\le1$, $|\ell'|=\alpha/2$ and
$|\eta'|=\vartheta\eta/r$.

\begin{lemma}\label{02:space}
For either choice of $V$ the following bounds hold on the whole
strip, with constants depending only on $n,H,K,m$ and the fixed kernel,
\begin{align}
 |W-V|&\le C r\eta,\qquad |DW|\le M,
 \label{02:height}\\
 |W_s+h(DW)|&\le C\eta,
 \label{02:effective-error}\\
 \|D^2W\|+|DW_s|
     &\le C\frac{\alpha^\gamma}{\ell},\qquad
 \|D^3W\|\le C\frac{\alpha^\gamma}{\ell^2}.
 \label{02:space-derivatives}
\end{align}
\end{lemma}
\begin{proof}
Write $\langle F\rangle=\int\rho(a)F(a)\,da$. In \eqref{02:profiles}
the velocity $q$ equals $(y-z)/r_+$ for $V^+$ and $(x-y)/r_-$ for
$V^-$. At $y-\ell a$ it becomes $q_a=q\mp\alpha a$. Set
$p_a=p_M(q_a)$, with any maximizing $p_0$ at $q$. For fixed $y,s$,
$\beta_M$ is differentiable at $q_a$ for almost every $a$, since
$\alpha>0$. Thus for $a\in\supp\rho$,
\begin{equation}\label{02:sample}
 |p_a-p_0|\le C\alpha^\gamma,\qquad
 \bar p=\langle p_a\rangle=DW,\qquad
 |p_a-\bar p|\le2C\alpha^\gamma .
\end{equation}
When $\gamma=0$ the first bound uses only $|p_a|,|p_0|\le M$.
The affine support inequalities for $\beta_M$ give
\[
 0\le\beta_M(q_a)-\beta_M(q)-p_0\cdot(q_a-q)
     \le (p_a-p_0)\cdot(q_a-q)\le C\alpha^{1+\gamma}.
\]
Taking the average and using $\langle a\rangle=0$ gives
$0\le\pm(W^\pm-V^\pm)\le Cr\alpha^{1+\gamma}=Cr\eta$.

The time derivative is
\begin{equation}\label{02:moving}
 W_s=-\langle h(p_a)\rangle
       -\ell'\langle a\cdot(p_a-\bar p)\rangle .
\end{equation}
The difference quotients in $s$ are bounded by
$\bar\mu_M+M\sup|\ell'|$ and converge for almost every $a$ by
\eqref{02:envelope}. This justifies differentiation under the
integral. Changing variables from $a$ to $q'=q_a$ and using the
evenness of $\rho$ gives the averaged action
\[
 r\int_{\R^n}\beta_M(q')\rho_\alpha(q'-q)\,dq',
\]
which is smooth in $(y,s)$ since $r,\alpha>0$.

By \eqref{02:sample} the second term in \eqref{02:moving} is
$O(\alpha^{1+\gamma})$. In the first term the Lipschitz bound
on $h$ gives $|\langle h(p_a)\rangle-h(\bar p)|\le C\alpha^\gamma$.
To gain the extra factor $\alpha$, test the maximum at $q_a$
with the mean momentum $\bar p$,
\[
 h(p_a)-h(\bar p)\le q_a\cdot(p_a-\bar p).
\]
Convexity and averaging give
\begin{align}
 0\le \langle h(p_a)\rangle-h(\bar p)
 &\le \langle (q_a-q)\cdot(p_a-\bar p)\rangle
 \le C\alpha^{1+\gamma}.
 \label{02:gap}
\end{align}
Here $q$ cancels since $\langle p_a-\bar p\rangle=0$.
The estimate is uniform in $q$.

For $j=1,2$ differentiate the spatial kernel and subtract the
constant $p_0$ using $\int D^j\rho=0$.
\[
 D^j(DW)=
 \ell^{-j}\int_{\R^n}(p_a-p_0)\otimes D^j\rho(a)\,da,\qquad
 \|D^{j+1}W\|\le C\ell^{-j}\alpha^\gamma .
\]
Likewise $\langle a\rangle=0$ removes $\bar p$ in \eqref{02:moving}.
Subtracting $h(p_0)$ and $p_0$ in the differentiated integrals gives
\[
 \begin{aligned}
 \ell DW_s
 &=-\int_{\R^n}[h(p_a)-h(p_0)]D\rho(a)\,da\\
 &\quad-\ell'\sum_i\int_{\R^n}(p_a-p_0)_i\,D(a_i\rho(a))\,da,\\
 \ell|DW_s|
 &\le C(1+|\ell'|)\alpha^\gamma .
 \end{aligned}
\]
This proves \eqref{02:space-derivatives}.
\end{proof}

\section[Add the correctors at the local slopes]{\ProofTitle{add}{Add the correctors at the local slopes}}\label{02:add-stage}\label{02:res-stage}

For either $W=W^\pm$, take the corrector from \eqref{02:average-cell}
at $p=DW(y,s)$. The construction in \eqref{in:W-corrected} gives
\begin{equation}\label{02:W}
 \begin{aligned}
 W^\eps(y,s)&=W(y,s)
   +\eps\widetilde\chi(DW(y,s),y/\eps,\eta(s)),\\
 \mathcal P^\eps W^\eps&=W^\eps_s-\tfrac{\eps}{2}\Delta W^\eps+H(DW^\eps,y/\eps).
 \end{aligned}
\end{equation}

The choice $\eta=\alpha^{1+\gamma}$ in \eqref{02:widths} balances
two terms in the residual. The cell error is at most $C\eta$
by \eqref{02:cell-res}. For the term in the Laplacian involving
two momentum derivatives of the corrector, \eqref{02:cell-deriv}
and \eqref{02:space-derivatives} give
\[
 \eps^2\|D^2_{pp}\widetilde\chi\|\,|D^2W|^2
 \le C\eta^{-1}\alpha^{2+2\gamma}=C\eta .
\]
The remaining terms satisfy the same bound.

\begin{proposition}\label{02:residual}
For either sign, the function $W^\eps$ has bounded gradient on the entire
strip and satisfies
\begin{equation}\label{02:errorW}
 |W^\eps-V|\le C(\eps+r\eta),\qquad
 |\mathcal P^\eps W^\eps|\le C\eta
   = C\left(\frac{\eps}{r}\right)^\vartheta .
\end{equation}
\end{proposition}

\begin{proof}
For either sign set $S=D^2W$ and $\xi=y/\eps$. Evaluating
the derivatives of $\widetilde\chi$ at $(p,\xi,\eta(s))$ gives
\[
 DW^\eps=p+D_\xi \widetilde\chi+\eps SD_p \widetilde\chi,\qquad
 W^\eps_s=W_s+\eps D_p\widetilde\chi\cdot DW_s+\eps\eta' \partial_\eta\widetilde\chi .
\]
Differentiating in space once more, with $A:D=\sum_{i,k}A_{ik}D_{ik}$, gives
\begin{align}
 \Delta W^\eps={}&\Delta W+\eps^{-1}\Delta_\xi \widetilde\chi
             +2D^2_{\xi p}\widetilde\chi:S\notag\\
 &+\eps D^2_{pp}\widetilde\chi:(S^{\mathsf T}S)
             +\eps D_p \widetilde\chi\cdot D\Delta W .
 \label{02:laplacian}
\end{align}

Let $E_\eta=-\Delta_\xi \widetilde\chi/2+H(p+D_\xi \widetilde\chi,\xi)-h(p)$.
We obtain the identity
\begin{align}
 \mathcal P^\eps W^\eps-(W_s+h(p))
  ={}& E_\eta-\tfrac{\eps}{2}\Delta W
      +\eps D_p \widetilde\chi\cdot DW_s+\eps\eta' \partial_\eta\widetilde\chi\notag\\
   &+H(p+D_\xi \widetilde\chi+\eps SD_p\widetilde\chi,\xi)-H(p+D_\xi \widetilde\chi,\xi)\notag\\
   &-\eps D^2_{\xi p}\widetilde\chi:S
      -\tfrac{\eps^2}{2}D^2_{pp}\widetilde\chi:(S^{\mathsf T}S)\notag\\
   &-\tfrac{\eps^2}{2}D_p \widetilde\chi\cdot D\Delta W .
 \label{02:eight}
\end{align}
The scale identities following from \eqref{02:widths} are
\begin{equation}\label{02:costs}
 \frac{\eps}{\ell}=\alpha,\qquad
 \eps\frac{\alpha^\gamma}{\ell}=\eta,\qquad
 \eps^2\frac{\alpha^\gamma}{\ell^2}=\alpha\eta,\qquad
 \eps|\eta'|=\vartheta\alpha^2\eta .
\end{equation}
Since $\eps|SD_p\widetilde\chi|\le C\eta$,
$|p+D_\xi\widetilde\chi|+|DW^\eps|\le 2M+C$.
Using the Lipschitz constant of $H$ on this ball, we obtain
the following bounds in the order of \eqref{02:eight},
\begin{align*}
 |E_\eta|&\le C\eta,
 &\tfrac{\eps}{2}|\Delta W|&\le C\eta,\\
 \eps|D_p\widetilde\chi\cdot DW_s|&\le C\eta,
 &\eps|\eta'\partial_\eta\widetilde\chi|&\le C\alpha^2\eta,\\
 |H(DW^\eps,\xi)-H(p+D_\xi \widetilde\chi,\xi)|&\le C\eta,
 &\eps |D^2_{\xi p}\widetilde\chi:S|&\le C\eta,\\
 \tfrac{\eps^2}{2}|D^2_{pp}\widetilde\chi:(S^{\mathsf T}S)|
       &\le C\eta^{-1}\eta^2,
 &\tfrac{\eps^2}{2}|D_p\widetilde\chi\cdot D\Delta W|
       &\le C\alpha\eta .
\end{align*}
Use \eqref{02:effective-error} for the residual and
\eqref{02:height}, \eqref{02:cell-deriv} for the value estimate.
\end{proof}

For $\gamma=1$ we may also take $\ell=\eps$ and $\eta=\eps/r$.
Indeed $\|D^2V\|_\infty\le C/r$, so one derivative on the kernel gives
$\eps^2\|D^3W\|\le C\eps^2\ell^{-1}\|D^2V\|_\infty\le C\eps/r$.

For $M=K+1$ and $z$ as in \eqref{02:effective-rep},
\eqref{02:time-shift} and \eqref{02:errorW} give
\[
 \begin{aligned}
 |W^{\eps,\pm}-u^\pm|&\le C\eps^\vartheta r_\pm^{1-\vartheta},&
 |\mathcal P^\eps W^{\eps,\pm}|&\le C(\eps/r_\pm)^\vartheta .
 \end{aligned}
\]
Since $r_+(0)=r_-(t)=\eps$ and $r_-(0)=r_+(t)=t+\eps$, take
\[
 E_-(0)=C\eps^\vartheta(t+\eps)^{1-\vartheta},\qquad E_+(0)=C\eps .
\]
At the target, $|W^{\eps,-}(x,t)-u(x,t)|\le E_+(0)$ and
$|W^{\eps,+}(x,t)-u(x,t)|\le E_-(0)$.

\section[Bound by correctors]{\ProofTitle{bound}{Bound by correctors}}\label{02:conclusion}

\begin{proof}[Proof of Theorems~\ref{02:main} and \ref{02:power}]
The claims about the equations and cells follow from
Propositions~\ref{02:grad}, \ref{02:cell-existence} and \ref{02:cell-response}
together with \eqref{02:effective-rep}.
Set $\ell_\pm(s)=C(\eps/r_\pm(s))^\vartheta$ in \eqref{in:error-bounds}.
The gradients of $W^{\eps,\pm}$ and the differences
$W^{\eps,\pm}-g^\pm$ and $u^\eps-g$ are bounded on the strip.
Since $g^-\le g\le g^+$, Lemma~\ref{02:classical} gives
\[
 W^{\eps,-}(y,s)-E_-(s)\le u^\eps(y,s)\le W^{\eps,+}(y,s)+E_+(s).
\]
Evaluate at $(x,t)$ and use $r_-(t-s)=r_+(s)$ to obtain
\begin{equation}
 |u^\eps(x,t)-u(x,t)|
 \le C\left(\eps^\vartheta(t+\eps)^{1-\vartheta}
             +\int_\eps^{t+\eps}(\eps/r)^\vartheta\,dr\right).
 \label{02:final-integral}
\end{equation}
For either sign the integral of the residual bound is determined by
\begin{equation}\label{02:integrated}
 \int_0^t\left(\frac{\eps}{r_\pm(s)}\right)^\vartheta ds
 =
 \begin{cases}
 \eps\log(1+t/\eps),&\vartheta=1,\\[2pt]
 \displaystyle\frac{\eps^\vartheta}{1-\vartheta}
   \big((t+\eps)^{1-\vartheta}-\eps^{1-\vartheta}\big),&\vartheta<1 .
 \end{cases}
\end{equation}
For $\vartheta=1$ this is \eqref{02:log-rate}. For $\vartheta<1$
and $t\ge\eps$, the sum in \eqref{02:final-integral} is bounded by
\[
 \left(1+\frac1{1-\vartheta}\right)\eps^\vartheta(2t)^{1-\vartheta},
\]
giving \eqref{02:power-rate}.

For $0<t\le\eps$, \eqref{tr:slice} gives
$|u^\eps-u|\le C\sqrt{\eps t}\le C\eps^\vartheta t^{1-\vartheta}$
since $\vartheta\ge1/2$. All constants are independent of $g(0)$.
\end{proof}

\begin{proposition}[Errors at intermediate times]\label{02:true-profiles}
Under the assumptions of Theorem~\ref{02:main} or \ref{02:power},
fix either comparison datum $g^\pm$ of slope bound $M$. For
$r=r_\pm$ in \eqref{02:pair} and $0\le s\le t$,
\begin{equation}\label{02:rateC}
 \|u^{\eps,\pm}(\cdot,s)-u^\pm(\cdot,s)\|_\infty
 \le C\left(\eps^\vartheta\max\{r(0),r(s)\}^{1-\vartheta}
       +\int_0^s(\eps/r(a))^\vartheta\,da\right).
\end{equation}
Here $C=C(n,H,M,m)$. The maximum equals $r_+(s)$ for the cone and
$r_-(0)$ for the minimum of planes.
\end{proposition}
\begin{proof}
For either profile, \eqref{02:time-shift} and \eqref{02:errorW} bound
$\|W^{\eps,\pm}(\cdot,s)-u^\pm(\cdot,s)\|_\infty$ by
$C\eps^\vartheta r(s)^{1-\vartheta}$. Compare with the corrected
profile shifted up and down by the initial error plus the integral
of the residual in \eqref{02:errorW}. Lemma~\ref{02:classical} gives
\eqref{02:rateC} by the triangle inequality.
\end{proof}

For $m=2$, Section~\ref{tr:holder} allows a cell error $d$ and
H\"older dependence of the correctors on momentum.

\section{Bound by evolution for \texorpdfstring{$m=2$}{m = 2}}\label{02:action}

We return to the exact periodic corrector in Section~\ref{02:periodic-cell}.
Only its oscillation enters the plane estimate. To pass to Lipschitz
data we will use uniform convexity on the ball of gradients given by
Proposition~\ref{02:grad}.

\subsection[Plane errors: oscillation of periodic correctors]{\ProofTitle{planes}{Plane errors: oscillation of periodic correctors}}\label{02:planes-stage}

For fixed $p$, the function $u_p+\eps\chi(p,\cdot/\eps)$ solves
the microscopic equation. Comparing its two translates with
initial datum $g_p$ as in Theorem~\ref{thm:linear-opening} gives
\begin{equation}\label{02:affine}
 |(u_p^\eps-u_p)(x,t)|\le \eps\osc_y\chi(p,\cdot) .
\end{equation}

Take $M=K+1$ for $g\in\cG_K$. For the two comparisons write
\begin{equation}\label{tr:aff}
 -\eta_-(s)\le (u_p^\eps-u_p)(x,s)\le\eta_+(s)
 \qquad (|p|\le2M).
\end{equation}
By \eqref{02:cell-smooth} and \eqref{02:affine} we can take
$\eta_-=\eta_+=C_M\eps$. We keep the two bounds separate because
only $\eta_+$ will include a waiting cost in Chapter~\ref{ch:03}.

\subsection[Lower bound by evolution: a smooth minimum of planes]{\ProofTitle{lower}{Lower bound by evolution: a smooth minimum of planes}}\label{two:smooth-min}

Fix $(x,t)$ with $t\ge\eps$. By \eqref{in:main} we need a lower
bound for $u^{\eps,-}(x,t)$. Recall from Section~\ref{two:minimum} that
\[
 g^-(y)=\min_{|p|\le M}\ell_p(y),\qquad
 \ell_p(y)=u(x,t)+p\cdot(y-x)+th(p).
\]
When the stochastic control formula applies, write
$X_s^q=x-\int_0^s q_r\,dr+\sqrt\eps B_s$ for a progressively measurable
control $q$ and Brownian motion $B$. Then
\[
 (S_t^\eps g^-)(x)
 =\inf_q\E_B\!\left[\min_{|p|\le M}\ell_p(X_t^q)
         +\int_0^t L(q_s,X_s^q/\eps)\,ds\right]
 \le\inf_{|p|\le M}(S_t^\eps\ell_p)(x).
\]
The optimal process for $\ell_p$ generally depends on $p$. On the left
the minimizing slope can depend on $X_t^q$. To get a lower bound
we construct a subsolution below $g^-$ at time zero.

\begin{lemma}[Exponential averaging]
Let\label{tr:minus} $F_i(\cdot,s)=S_s^\eps f_i$ be a finite family of solutions
of the second-order equation with $\Lip f_i\le2M$.
Suppose the $F_i$ are classical for positive times and for some
$\lambda>0$
\begin{equation}\label{tr:planeconvex}
 p\longmapsto H(p,y/\eps)-\tfrac{\lambda}{2}|p|^2
 \quad\text{is convex on }\co\{DF_i(y,s)\}_i
 \quad\text{at each }(y,s).
\end{equation}
Then
\begin{equation}\label{two:weighted}
 v=-\kappa\log\sum_i a_i e^{-F_i/\kappa}
 \quad\text{is a subsolution for }a_i>0,\qquad\kappa=\eps/\lambda .
\end{equation}
The same conclusion holds if the $F_i$ are
locally uniform limits of classical approximations satisfying
\eqref{tr:planeconvex} with a common $\lambda$ and residuals tending
locally uniformly to zero.
\end{lemma}
\begin{proof}
Put $\omega_i=a_i e^{(v-F_i)/\kappa}$. Then $\sum_i\omega_i=1$,
$v_s=\sum_i\omega_i(F_i)_s$, $Dv=\sum_i\omega_i DF_i$ and
\[
 \Delta v=\sum_i\omega_i\Delta F_i
      -\kappa^{-1}\sum_i\omega_i|DF_i-Dv|^2 .
\]
The equations for the $F_i$ and \eqref{tr:planeconvex} give
\[
 v_s-\tfrac{\eps}{2}\Delta v+H(Dv,y/\eps)
 \le\tfrac12(\eps/\kappa-\lambda)\sum_i\omega_i|DF_i-Dv|^2=0 .
\]
For approximations, the right side gains at most the largest absolute
residual. The smooth minimum changes by at most
$\max_i|F_i-\widetilde F_i|$ when the branches change, so stability of
viscosity subsolutions gives the claim.
\end{proof}

The approximations $v_i^\eps$ in Proposition~\ref{02:grad} converge
uniformly on finite strips, have residual at most $d_i\to0$ and satisfy
$|Dv_i^\eps|\le M_*(n,H,2M)$. On this ball $(\mathrm C_2)$ gives
\eqref{tr:planeconvex} with $\lambda=2\lambda_{M_*}$. Thus
Lemma~\ref{tr:minus} applies.

For $t\ge\eps$ we first approximate $g^-$ by finitely many planes.
Set $\rho=M\eps/t$ and take a $\rho$-net $P$ in $\overline B_{2M}$ with
$\#P\le C_n(1+t/\eps)^n$. For each $y$ choose a minimizing slope $p$
of $g^-(y)$ and write $y-x=|y-x|e$, $|e|=1$. Since $\rho\le M$,
we can take $p'\in P$ within $\rho$ of $p-\rho e$. Then
$(p'-p)\cdot(y-x)\le0$, which gives a uniform bound on all of $\R^n$,
\[
 \min_{p'\in P}\ell_{p'}(y)-g^-(y)
 \le 2t\rho\,\Lip(h|_{\overline B_{2M}})=C_0\eps .
\]
Thus
\[
 v(y,s)=-\kappa\log\sum_{p\in P}
       \exp\big(-(S_s^\eps\ell_p)(y)/\kappa\big)-C_0\eps
\]
is a subsolution with $v(\cdot,0)\le g^-$. By comparison and
\eqref{two:planes},
\begin{equation}\label{tr:visminus}
 \begin{aligned}
 (u^\eps-u)(x,t)&\ge u^{\eps,-}(x,t)-u(x,t)\ge v(x,t)-u(x,t)\\
 &\ge \min_{p\in P}(u_p^\eps-u_p)(x,t)-C_0\eps-\kappa\log(\#P)\\
 &\ge-\eta_-(t)-C\eps[1+\log(1+t/\eps)] .
 \end{aligned}
\end{equation}
Only the lower plane bound at $(x,t)$ enters this estimate.

\subsection[Upper bound by evolution: an intermediate cone vertex]{\ProofTitle{upper}{Upper bound by evolution: an intermediate cone vertex}}\label{two:steps}

Choose a minimizer $z$ in \eqref{in:hopf}. We need one intermediate
cone whose cost is within $C\eps$ of the effective cost.

\smallskip\noindent\emph{Choice of the vertex by convexification.}
The upper datum is $g^+(y)=g(z)+M|y-z|$.
We allow the larger slope $2M$ so that the comparison can later
be localized. Put $N=n+2$ and $s=t/(2N)$. Suppose that
\begin{equation}\label{two:local}
 u^\eps(y,t-s)\le E+g(z)+\mathscr L_{2M}(z,y,t-s)
 \qquad (y\in\R^n).
\end{equation}
Here $E=\sup_y(u^\eps-u)_+(y,t-s)$ works by comparison with
$g(z)+2M|\cdot-z|$. Section~\ref{two:truncation} uses a local supremum.
The following step applies to both orders of the equation.

Split the last $2s$ into an effective interval of length $s$ and
a microscopic interval of the same length. For a vertex $x-d$ the cost is
\begin{equation}\label{tr:cost}
 Q(d)=S_s^\eps[\mathscr L_{2M}(x-d,\cdot,s)](x).
\end{equation}
For the preceding effective time $t-s$ we have
\begin{equation}\label{two:conv}
 \mathscr L_{2M}(z,y,t-s)=\min_d\{
 \mathscr L_{2M}(z,x-d,t-2s)+\mathscr L_{2M}(x-d,y,s)\}.
\end{equation}
Testing both costs at the same momentum proves one inequality.
Splitting the straight segment in proportion to the times gives equality.
Use any $d$ in \eqref{two:local} and evolve for time $s$. Since
$u(x,t)=g(z)+\mathscr L_{2M}(z,x,t)$,
\begin{equation}\label{two:one-step}
 (u^\eps-u)(x,t)\le E+\inf_d\{Q(d)+\mathscr L_{2M}(z,x-d,t-2s)\}
                       -\mathscr L_{2M}(z,x,t).
\end{equation}

For $|p|\le2M$ we have
\[
 p\cdot y-sh(p)=\min_w\{p\cdot w+\mathscr L_{2M}(w,y,s)\}.
\]
Each branch lies above the plane, with equality for
$y-w\in s\partial h(p)$. Evolving for time $s$ and setting $w=x-d$
gives $Q(d)\ge p\cdot d-2sh(p)-\eta_-(s)$. Maximize in $p$ to get
\begin{equation}\label{tr:phi-lower}
 Q(d)\ge\mathscr L_{2M}(0,d,2s)-\eta_-(s).
\end{equation}
To bound \eqref{two:one-step} from above we need one displacement $d$.
We bound the convex envelope of $Q$ at $(x-z)/N$ and select one
term of a convex combination.

\begin{lemma}[Choice of a vertex]\label{lem:step}
Let $N=n+2$, $s=t/(2N)$ and let $Q$ be given by \eqref{tr:cost}.
Assume \eqref{two:local} at time $t-s$ and the plane bounds
\eqref{tr:aff} at $(x,s)$. If
\begin{equation}\label{tr:vertex-test}
 \inf_d\{Q(d)-p\cdot d+2sh(p)\}\le e
 \qquad (|p|\le2M),
\end{equation}
then
\begin{equation}\label{tr:step}
 (u^\eps-u)(x,t)\le E+Ne+(N-1)\eta_-(s).
\end{equation}
\end{lemma}
\begin{proof}
Set $\bar d=(x-z)/N$. Since $\Lip Q\le2M$ by contraction,
the hypothesis bounds the convex envelope of $Q$ at $\bar d$,
\[
 Q^{**}(\bar d)=\sup_{|p|\le 2M}
 \{p\cdot\bar d+\inf_d(Q(d)-p\cdot d)\}
 \le N^{-1}\mathscr L_{2M}(z,x,t)+e .
\]
The infimum of the average cost over convex combinations of mean
$\bar d$ defines the largest convex minorant of $Q$. It is finite by
\eqref{tr:phi-lower}, hence continuous and equal to $Q^{**}$.
Carath\'eodory's theorem in $\R^{n+1}$ applied to $(d_i,Q(d_i))$
therefore gives, for any $\xi>0$, at most $N$ terms with
\[
 N\sum_i\theta_i d_i=x-z,\qquad
 N\sum_i\theta_i Q(d_i)\le\mathscr L_{2M}(z,x,t)+Ne+\xi.
\]
Choose $j$ with $N\theta_j\ge1$. The weights
$b_i=N\theta_i-\mathbf1_{\{i=j\}}$ are nonnegative, sum to $N-1$
and satisfy $\sum_i b_i d_i=x-z-d_j$. By \eqref{tr:phi-lower} and
convexity of $\beta_{2M}$,
\[
 \begin{aligned}
 N\sum_i\theta_i Q(d_i)-Q(d_j)
 &=\sum_i b_i Q(d_i)\\
 &\ge 2s\sum_i b_i\beta_{2M}(d_i/(2s))-(N-1)\eta_-(s)\\
 &\ge\mathscr L_{2M}(z,x-d_j,t-2s)-(N-1)\eta_-(s).
 \end{aligned}
\]
Subtract, use $d=d_j$ in \eqref{two:one-step} and let $\xi\downarrow0$.
\end{proof}

\smallskip\noindent\emph{Cost of one comparison by exponential averaging.}\phantomsection\label{two:diffstep}
The minimum over vertices represents a plane before evolution.
With diffusion we replace this minimum by an exponential average
and use the same average at the end of the step.

\begin{lemma}[Cost of diffusion in one step]\label{02:cone-step}
Suppose \eqref{two:weighted} holds and the planes satisfy
\eqref{tr:aff} at $(x,s)$. Then $Q$ in \eqref{tr:cost} satisfies
\begin{equation}\label{tr:phi-upper}
 \inf_d\{Q(d)-p\cdot d+2sh(p)\}
 \le 2\eta_+(s)+\eta_-(s)+2n\kappa\log 2,\qquad |p|\le 2M .
\end{equation}
\end{lemma}
\begin{proof}
For $|p|<2M$ let
\[
 G(d)=\mathscr L_{2M}(0,d,s)-p\cdot d+sh(p),\qquad
 F(d)=Q(d)-p\cdot d+2sh(p).
\]
These are the excesses over the plane before and after the microscopic
step. Average over the vertices $w$ to form the subsolution
\[
 v(y,\tau)=-\kappa\log\int_{\R^n}
 \exp\!\left(-\frac{p\cdot w+sh(p)+S_\tau^\eps[\mathscr L_{2M}(w,\cdot,s)](y)}
 {\kappa}\right)\,dw,\quad 0\le\tau\le s .
\]
Indeed, Riemann sums on bounded boxes give \eqref{two:weighted}.
Contraction gives continuity in $w$ and \eqref{tr:slice} bounds the
integrand on compact sets of $(y,\tau)$ by
$C\exp(-(2M-|p|)|w|/\kappa)$. Hence the convergence is locally uniform.
Also $v(y,\tau)-p\cdot y$ is bounded on the strip by \eqref{tr:slice}.

At $\tau=0$ and at $(x,s)$ the change of variables $d=y-w$ gives
\[
 v(y,0)=p\cdot y-\kappa\log\int e^{-G/\kappa},\qquad
 v(x,s)=u_p(x,s)-\kappa\log\int e^{-F/\kappa}.
\]
Comparison with the solution starting at $v(\cdot,0)$ and
\eqref{tr:aff} yield
\begin{equation}\label{tr:integral-bound}
 e^{-\eta_+(s)/\kappa}\int e^{-G/\kappa}\le\int e^{-F/\kappa}.
\end{equation}

The two equal time intervals give
$\mathscr L_{2M}(0,d,2s)=2\mathscr L_{2M}(0,d/2,s)$.
Thus \eqref{tr:phi-lower} implies $F(d)\ge 2G(d/2)-\eta_-(s)$.
With $2F(d)\ge\inf F+2G(d/2)-\eta_-(s)$ we obtain
\begin{equation}\label{tr:cancellation}
 \int e^{-F/\kappa}\le
 e^{(\eta_-(s)-\inf F)/(2\kappa)}\int e^{-G(y/2)/\kappa}\,dy
 =2^n e^{(\eta_-(s)-\inf F)/(2\kappa)}\int e^{-G/\kappa}.
\end{equation}
Cancel the common integral in \eqref{tr:integral-bound} and
\eqref{tr:cancellation}. Taking logarithms gives \eqref{tr:phi-upper}.
The bound extends to $|p|=2M$ since
$p\mapsto\inf_d(Q(d)-p\cdot d)$ is finite and concave on the closed ball,
so its boundary value is at most its radial limit.
\end{proof}

\phantomsection\label{two:sum}
\begin{proof}[Proof of \eqref{02:log-rate} by evolution]
For the upper bound take $E=\sup_y(u^\eps-u)_+(y,t-s)$.
Taking the right side of \eqref{tr:phi-upper} for $e$ in Lemma~\ref{lem:step} gives
\begin{equation}\label{tr:continuous-rec}
 Ne+(N-1)\eta_-(s)=2N\eta_+(s)+(2N-1)\eta_-(s)+2nN\kappa\log2 .
\end{equation}
By \eqref{02:affine} this costs at most $C\eps$. Each step
multiplies the remaining time by $1-1/(2N)$. Stop when
$s<\eps$, so that the remaining time is less than $2N\eps$.
Its error is at most $C\eps$ by \eqref{tr:slice}. Hence
\[
 (u^\eps-u)(x,t)
 \le C\eps+C\eps\sum_{j\ge0:\,(1-1/(2N))^jt\ge2N\eps}1
 \le C\eps[1+\log(1+t/\eps)] .
\]
The lower bound follows from \eqref{tr:visminus} for $t\ge\eps$.
For $0<t<\eps$, \eqref{tr:slice} gives $C\sqrt{\eps t}$ for both signs.
\end{proof}

For $m=2$, each step of \eqref{tr:continuous-rec} costs at most
$C\eps$, and each dyadic interval $[r,2r]$ in \eqref{02:integrated}
contributes at most $C\eps\log2$. Both estimates thus give one logarithm. For $m>2$
the costs $C\eps^\vartheta r^{1-\vartheta}$ form a geometric sum.

In this range the convexity gain need not control the quadratic
variance in Lemma~\ref{tr:minus}. The proof with correctors uses
the variation of the local slopes.

\section{Examples}\label{02:examples}

\subsection{Sharpness of the rate for \texorpdfstring{$m=2$}{m = 2}}\label{two:quadratic}

The errors for $g^+$ and $g^-$ can both be of order $\eps\log(1/\eps)$ with opposite signs.

\begin{example}\label{two:build}
Let $\phi\in C^\infty(\T^n)$ and take
\begin{equation}\label{quad:gauge}
 H(p,y)=\tfrac12|p-D\phi(y)|^2+\tfrac12\Delta\phi(y).
\end{equation}
Every plane error is bounded by $\eps\osc\phi$. For $g=0$, $x=z=0$
and $M=t=1$, \eqref{in:data} gives
\[
 g^+(y)=|y|,\qquad
 g^-(y)=\min_{|p|\le1}\{p\cdot y+\tfrac12|p|^2\}
       =-\tfrac12|y|^2+\tfrac12(|y|-1)_+^2 .
\]
The corresponding errors satisfy
\begin{equation}\label{two:both}
 (u^{\eps,\pm}-u^\pm)(0,1)
      =\pm\tfrac n2\eps\log(1/\eps)+O(\eps).
\end{equation}
\end{example}
\begin{proof}
The corrector $\phi$ gives $h(p)=|p|^2/2$ and the plane bound. For Lipschitz $f$ put
\begin{equation}\label{two:cost}
 A_f(y)=f(y)+\tfrac12|y|^2-u_f(0,1)\ge0 .
\end{equation}
Since $\exp[-u_f^\eps/\eps+\phi(\cdot/\eps)]$ solves the heat equation,
\begin{equation}\label{two:mass}
 e^{-(u_f^\eps-u_f)(0,1)/\eps}
 =(2\pi\eps)^{-n/2}\int_{\R^n}
 e^{\phi(y/\eps)-\phi(0)}e^{-A_f(y)/\eps}\,dy .
\end{equation}
The periodic factor is bounded above and away from zero.
Since $A_{g^+}=|y|+|y|^2/2$ and $A_{g^-}=(|y|-1)_+^2/2$, the integrals
have orders $\eps^n$ and $1$. Taking logarithms gives \eqref{two:both}.
\end{proof}

\begin{proposition}[Sign of the logarithmic term]\label{two:volume}
For \eqref{quad:gauge}, if $|\{A_f\le r\}|\asymp r^\alpha$ as
$r\downarrow0$, then
\[
 (u_f^\eps-u_f)(0,1)=(\alpha-n/2)\eps\log(1/\eps)+O(\eps).
\]
\end{proposition}
\begin{proof}
Since $A_f(y)\ge |y|^2/4-C$, the sublevel volumes grow at most
polynomially. Splitting at $s=r_0/\eps$ for fixed small $r_0$ gives
\[
 \int e^{-A_f/\eps}=\int_0^\infty e^{-s}|\{A_f\le\eps s\}|\,ds
 \asymp\eps^\alpha .
\]
Apply \eqref{two:mass}. For $f(y)=|e\cdot y|$, $|e|=1$, the widths are
of order $r$ along $e$ and $\sqrt r$ transversely, so $\alpha=(n+1)/2$.
For $f(y)=1/2-|e\cdot y|$, two balls of radius $\sqrt{2r}$ give $\alpha=n/2$.
\end{proof}

\smallskip\noindent\phantomsection\label{two:curvature}\emph{The coefficient from the residual.}
For \eqref{quad:gauge} the corrector cancels all oscillatory terms,
\begin{equation}\label{two:curvature-cancel}
 \mathcal P^\eps(W+\eps\phi(y/\eps))
   =W_s+\tfrac12|DW|^2-\tfrac\eps2\Delta W.
\end{equation}
Take $W^\pm=V^\pm$ in \eqref{02:pair} at $(0,1)$ with $z=0$, $M=1$.
Since $D\beta_1$ projects onto $\overline B_1$, we have
$0\le\pm D^2W^\pm\le I/r_\pm$ a.e., with the upper bound attained near
zero. The $C^{1,1}$ bounds extend the one-sided estimates to test contacts.
In \eqref{two:res} the endpoints cost $O(\eps)$ and either residual contributes
\[
 \frac{n\eps}2\int_0^1\frac{ds}{r_\pm(s)}
   =\tfrac n2\eps\log(1/\eps)+O(\eps).
\]

\subsection{No logarithmic loss for a finite minimum of planes}\label{two:family}

In \eqref{quad:gauge}, a fixed finite set of slopes in $g^-$ reduces the error to $O(\eps)$.

\begin{proposition}\label{two:packing}
Let $P\subset\overline B_1$ be nonempty and compact, and let $N(P,r)$ be
the largest size of an $r$-separated subset of $P$. For \eqref{quad:gauge},
\[
 g(y)=\min_{p\in P}\{p\cdot y+\tfrac12|p|^2\}
 \quad\Longrightarrow\quad
 (u_g^\eps-u_g)(0,1)=-\eps\log N(P,\sqrt\eps)+O(\eps).
\]
The constant depends only on $n$ and $\osc\phi$.
\end{proposition}
\begin{proof}
Completing the square gives $u_g(0,1)=0$ and
$A_g(y)=\dist(-y,P)^2/2$. Take a largest $\sqrt\eps$-separated
family $p_1,\ldots,p_N$. On the disjoint balls
$B_{\sqrt\eps/2}(-p_i)$ we have $A_g\le\eps/8$, so
\eqref{two:mass} is bounded below by $cN$.
The balls of radius $\sqrt\eps$ about $p_i$ cover $P$, whence
\[
 \min_i|y+p_i|^2\le 2\dist(-y,P)^2+2\eps,\qquad
 e^{-A_g(y)/\eps}\le e^{1/2}\sum_{i=1}^N e^{-|y+p_i|^2/(4\eps)} .
\]
Integration gives the upper bound $CN$. Take logarithms.
For finite $P$, $N\le\#P$. For a unit $k$-ball, $N(P,r)\asymp r^{-k}$
gives coefficient $-k/2$ of $\eps\log(1/\eps)$, and for $\mathbb S^{n-1}$
the coefficient is $-(n-1)/2$.
\end{proof}

\subsection{Sharpness of the rate for \texorpdfstring{$2<m<\infty$}{2 < m < ∞}}

Even for strictly convex $h$, errors of both signs can have order $\eps^{m/(2m-2)}$.

\begin{example}\label{02:degenerate}
In dimension one take
\[
 H(p,y)=a(y)F(p),\quad a(y)=\tfrac34+\tfrac14\cos(2\pi y),\quad
 F(p)=|p|^m/m .
\]
The effective Hamiltonian is strictly convex and loses quadratic
convexity only at zero. Take
\[
 f_1(x)=|x|,\qquad f_2(x)=-\max_{|p|\le1}\{px-F(p)\}.
\]
The corresponding errors satisfy
\[
 (u_{f_1}^\eps-u_{f_1})(0,1)\asymp\eps^{m/(2m-2)},\qquad
 (u_{f_2}-u_{f_2}^\eps)(0,1)\asymp\eps^{m/(2m-2)} .
\]
\end{example}
\begin{proof}
Since $1/2\le a\le1$,
\[
 H^2+pD_yH\ge\frac{|p|^{2m}}{4m^2}
         -\frac{\|a'\|_\infty}{m}|p|^{m+1}\longrightarrow+\infty
 \qquad (|p|\to\infty).
\]
For $d\ne0$,
\[
 F(p+d)-F(p)-F'(p)d
  =(m-1)|d|^m\int_0^1(1-r)|p/d+r|^{m-2}\,dr\ge c_m|d|^m .
\]
The integral is continuous and positive in $p/d$, and tends to
infinity as $|p/d|\to\infty$. Apply the inequality at
$p_\theta=\theta p+(1-\theta)p'$ with increments $p-p_\theta$
and $p'-p_\theta$. The linear terms cancel, so
\[
 \begin{aligned}
 \theta F(p)+(1-\theta)F(p')-F(p_\theta)
 &\ge c_m\theta(1-\theta)
   \big[(1-\theta)^{m-1}+\theta^{m-1}\big]|p-p'|^m\\
 &\ge 2^{2-m}c_m\theta(1-\theta)|p-p'|^m .
 \end{aligned}
\]
Thus $H$ and $h$ satisfy $(\mathrm C_m)$ and Theorem~\ref{02:power}
gives both upper estimates.

At the extrema of the cell function we obtain
\begin{equation}\label{02:effective-sandwich}
 \tfrac12 F(p)\le h(p)\le F(p).
\end{equation}
In particular $h(0)=0$ and
\[
 0\le\tfrac12(h(p)+h(-p))-h(0)\le F(p)=o(p^2).
\]
To compute the leading coefficient put
$\widehat p=p+\chi_y(p,\cdot)$. For $|p|\le1$ take $b$ to be the
bounded difference quotient of $H$ between $p$ and $\widehat p$.
Then
\[
 \mathcal A_b\chi(p,\cdot)=h(p)-a(\cdot)F(p).
\]
By \eqref{02:drift-inverse} and \eqref{02:effective-sandwich},
\[
 \begin{aligned}
 \|\widehat p-p\|_\infty&\le C|p|^m,\\
 \|F(\widehat p)-F(p)\|_\infty
 &\le (|p|+\|\widehat p-p\|_\infty)^{m-1}\|\widehat p-p\|_\infty
 \le C|p|^{2m-1}.
 \end{aligned}
\]
Integrating the cell equation gives
$h(p)=\int_{\T}a F(\widehat p)=\tfrac34 F(p)+O(|p|^{2m-1})$.

If $p\ne0$, then
\[
 \widehat p_y=2(aF(\widehat p)-h(p)),\qquad
 \widehat p=0\ \Longrightarrow\ \widehat p_y=-2h(p)<0 .
\]
Every zero of $\widehat p$ would be a strict downward crossing.
Periodicity excludes this, so $\widehat p$ has the sign of its
mean $p$. At a minimum of
$|\widehat p|$ we have $aF(\widehat p)=h(p)\ge F(p)/2$, so
$\min|\widehat p|\ge2^{-1/m}|p|$. On any compact interval $I$
avoiding zero, this gives
\[
 \inf_{\substack{p\in I\\y\in\T}} F''(\widehat p(y))
 \ge (m-1)\big(2^{-1/m}\dist(I,\{0\})\big)^{m-2}>0 .
\]
The same lower bound holds between any two such corrected momenta,
which have the same sign. Hence \eqref{02:deficit} and
\eqref{02:drift-average} give $(\mathrm C_2)$ for $h$ on $I$.

Write $k=m/(m-1)$ and $\vartheta=k/2$. Then
\[
 f_2(x)=-\begin{cases}|x|^k/k,&|x|\le1,\\ |x|-1/m,&|x|>1.\end{cases}
\]
Thus $\Lip f_2=1$. Since $h\le F$ and $\min h=h(0)=0$,
$f_i(x)+\beta(-x)\ge-|x|^k/k+F^*(-x)=0$ with equality at zero.
Hence $u_{f_i}(0,1)=0$ for $i=1,2$.

For $f_1$ set
\[
 w(z,s)=d(1-e^{-s/2}\cos z)-\frac{d^m}{m}s,\qquad 0<d\le\tfrac12 .
\]
Since $|w_z|\le d$, $w_s-w_{zz}/2=-d^m/m$ and
$m(\vartheta-1/2)=\vartheta$, the rescaled function
$v(x,s)=\eps^\vartheta w(x/\sqrt\eps,s)$ satisfies
\[
 \mathcal P^\eps v
 =\eps^\vartheta\left(-\frac{d^m}{m}
                    +a(x/\eps)\frac{|w_z|^m}{m}\right)\le0 .
\]
Since $1-\cos z\le|z|$, we have $v(x,0)\le d\eps^{\vartheta-1/2}|x|\le f_1(x)$.
Comparison gives
\[
 u^\eps_{f_1}(0,1)
 \ge\eps^\vartheta\left(d(1-e^{-1/2})-\frac{d^m}{m}\right)
 \ge c_m\eps^\vartheta
\]
for any fixed $d\in(0,1/2]$ with $d^{m-1}\le m(1-e^{-1/2})/2$.

For $f_2$ the heat evolution satisfies
$\mathcal P^\eps(G_{\eps s} f_2)=H(DG_{\eps s}f_2,x/\eps)\ge0$.
With $Z$ standard normal and $0<\eps\le1$, comparison gives
\[
 \begin{aligned}
 u^\eps_{f_2}(0,1)&\le \E f_2(\sqrt\eps\, Z)\\
 &\le -\frac{\eps^{k/2}}{k}
   \E\big[|Z|^k\mathbf1_{\{|Z|\le1/\sqrt\eps\}}\big]
 \le -\frac{\eps^\vartheta}{k}
   \E\big[|Z|^k\mathbf1_{\{|Z|\le1\}}\big].
 \end{aligned}
\]
\end{proof}

\subsection{Sharpness of the rate for \texorpdfstring{$m=\infty$}{m = ∞}}

If $h$ has an affine interval, the error can have order $\sqrt\eps$ with either sign.

\begin{example}\label{02:flat}
On $\R$ take
\[
 a(y)=1+\tfrac14\cos(2\pi y),\qquad
 b(y)=\frac{1+a'(y)/2}{a(y)},\qquad
 H(p,y)=b(y)p+(|p|-2)_+^4 .
\]
Then $h(p)=p$ on $[-8/5,8/5]$. For $g(x)=|x|$,
\[
 (u^\eps_g-u_g)(1,1)\asymp\sqrt\eps,\qquad
 (u_{-g}-u^\eps_{-g})(1,1)\asymp\sqrt\eps .
\]
\end{example}
\begin{proof}
The Hamiltonian is convex and locally Lipschitz. For large $|p|$,
\[
 H^2+pD_yH\ge c|p|^8-\|b'\|_\infty|p|^2\longrightarrow+\infty ,
\]
which gives \eqref{02:growth}. For $|p|\le8/5$ take
$\chi(p,y)=p\sin(2\pi y)/(8\pi)$. Since
$|p+\chi_y|=|pa|\le(8/5)(5/4)=2$,
\[
 -\tfrac12\chi_{yy}+H(p+\chi_y,y)=p(ba-a'/2)=p .
\]
Thus $h(p)=p$ on this interval. Every test $\phi$ touching $\pm g(x-t)$ satisfies
\[
 |\phi_x|\le1,\qquad
 \phi_t+h(\phi_x)=\phi_t+\phi_x
 =\left.\frac d{ds}\phi(x+s,t+s)\right|_{s=0}=0 ,
\]
since the value is constant along this line. Thus
$u_{\pm g}(x,t)=\pm g(x-t)$ and $u_{\pm g}(1,1)=0$.

The change of variable
\[
 A(x)=\int_0^x a(y/\eps)\,dy
     =x+\frac{\eps}{8\pi}\sin(2\pi x/\eps)
\]
satisfies $b(x/\eps)A'-\eps A''/2=1$. For
$z=(A(x)-s)/\sqrt\eps$ and a smooth $w(z,s)$, direct differentiation
gives
\[
 \left(\partial_s-\tfrac{\eps}{2}\partial_{xx}
                      +b(x/\eps)\partial_x\right)
 \big[\sqrt\eps\, w(z,s)\big]
 =\sqrt\eps\left(w_s-\tfrac12 a(x/\eps)^2 w_{zz}\right).
\]
Since $9/32\le a^2/2\le25/32$, we have $|a^2/2-17/32|\le1/4$.
Take
\[
 w(z,s)=d\left(1-e^{-17s/32}\cos z-\tfrac14s\right),
 \qquad d=\tfrac12 .
\]
Then
\[
 w_s-\tfrac12a^2w_{zz}
 =d\left[(17/32-a^2/2)e^{-17s/32}\cos z-\tfrac14\right]\le0 .
\]
For $v(x,s)=\sqrt\eps\,w(z,s)$, $|v_x|\le5d/4<2$.
The fourth-power term vanishes for both signs, so
\[
 \mathcal P^\eps v\le0,\qquad \mathcal P^\eps(-v)=-\mathcal P^\eps v\ge0,\qquad
 v(x,0)\le d|A(x)|\le 5d|x|/4\le g(x).
\]
Comparison at $(1,1)$ yields
\[
 \min\big\{u^\eps_g(1,1),-u^\eps_{-g}(1,1)\big\}
 \ge v(1,1)\ge d(3/4-e^{-17/32})\sqrt\eps .
\]
The reverse bounds follow from \eqref{02:power-rate}.
\end{proof}

\addtocontents{toc}{\protect\GuideMark{\protect\GuideRate{random}}}
\chapter[First-order equations in random media\protect\BookmarkResult{Theorem C}]{First-order equations in random media: \mbox{\GuideRate{random}}}\label{ch:03}

\section{Introduction}\label{03:cost}

Suppose $H(0,y)=\min_p H(p,y)$ for every $y$. After subtracting
the essential supremum of the minimum value, we have
\[
 H(0,y)=-W(y)\le 0,\qquad
 L(0,y)=W(y),\qquad L(q,y)\ge W(y).
\]
Waiting at $y$ for time $s$ costs $sW(y)$. A lower bound for the
action must hold along every path, whereas an upper bound requires
one path of low cost. Only the upper bound requires a search for a
place to wait.

The role of the zero and positive energy levels also appears
in the metric approach of \cite[Theorem~4]{ACS}.

\smallskip\noindent\emph{The random medium.}
Let $n\ge1$. The jointly measurable field $H^o(p,y,\omega)$ has a law
invariant under every spatial translation. For a Borel set $U\subset\R^n$
write
\[
 \mathcal F(U)=\sigma\{H^o(p,y,\cdot):p\in\R^n,\ y\in U\}.
\]
There is an $\ell>0$ such that $\mathcal F(U)$ and $\mathcal F(U')$ are
independent whenever $\dist(U,U')>\ell$. The sets may be disconnected.

Assume that on a single event of probability one,
\begin{equation}\label{03:structure}
 \begin{aligned}
 |H^o(p,y)|&\le C_M &&(|p|\le M),\\
 |H^o(p,y)-H^o(p',z)|&\le C_M(|p-p'|+|y-z|)
       &&(|p|,|p'|\le M),\\
 H^o(p,y)&\ge V|p|-C_V &&(V>0).
 \end{aligned}
\end{equation}
On this event $H^o(\cdot,y)$ is convex and $H^o(0,y)=\min_p H^o(p,y)$ for every $y$.

All constants in \eqref{03:structure} are deterministic. We normalize by
\[
 c_*=\esssup_\omega H^o(0,0,\omega),\qquad
 H=H^o-c_*,\qquad W(y)=-H(0,y).
\]
For the continuous version in Appendix~\ref{app:03}, stationarity gives
\[
 \PP\{\inf_y W(y)<0\}
 \le\sum_{y\in\mathbb Q^n}\PP\{H^o(0,y)>c_*\}=0 .
\]
The shift changes only the constants in \eqref{03:structure}.
Restoring $c_*$ subtracts $c_*t$ from both solutions. We work with
\begin{equation}\label{03:eq}
 \begin{aligned}
 u_t^\eps+H(Du^\eps,x/\eps,\omega)&=0,& u^\eps(\cdot,0)&=g,\\
 u_t+h(Du)&=0,& u(\cdot,0)&=g .
 \end{aligned}
\end{equation}

For $d>0$ set
\begin{equation}\label{03:law}
 F(d)=\PP\left\{\min_{\overline B_1}W\le d\right\}
 \ \ge\ \PP\{H^o(0,0)>c_*-d\}>0 .
\end{equation}
Using $\le d$ retains any atom at $d$. The minimum is measurable
in $\mathcal F(\overline B_1)$ up to a null set, as shown in
Appendix~\ref{app:03}.

\smallskip\noindent\emph{Rates for Lipschitz and constant data.}
Fix $0<d_0\le1$. For $0<\eps\le1/2$ set $R=1/\eps$.
Microscopic time $s$ corresponds to physical time $\eps s$.
Since $\log(e/\eps)=1+|\log\eps|\asymp|\log\eps|$, we use
$\log(e/\eps)$ in the cutoff and $|\log\eps|$ in the rates.
The sum in Theorem~\ref{rate:random} is given by
\begin{align}
 w_F^\eps(s)&=\min\left\{s,\ \inf_{0<d\le d_0}
       \left[sd+\left(\frac{\log(e/\eps)}{F(d)}\right)^{1/n}\right]\right\},
       \label{03:w}\\
 \Omega_F(\eps)&=\eps
   \sum_{\substack{i\ge0\\2^{-i}\ge\eps\log(e/\eps)}}w_F^\eps(2^{-i}R).
       \label{03:omega}
\end{align}
In \eqref{03:w}, $sd$ bounds the waiting cost and
$(\log(e/\eps)/F(d))^{1/n}$ sets the distance to a site with $W\le d$.
The alternative bound $s$ comes from the time Lipschitz estimate.
As an infimum of affine functions of nonnegative slope, $w_F^\eps$ is
nondecreasing and concave in $s$, with $w_F^\eps(0)=0$. In particular,
\begin{equation}\label{03:scale-w}
 w_F^\eps(s)\le w_F^\eps(\lambda s)\le\lambda w_F^\eps(s)
                   \qquad(\lambda\ge1).
\end{equation}

\begin{theorem}\label{03:main}
Under the assumptions above there is a deterministic finite, convex,
superlinear $h$ with $\min h=h(0)=0$. For every globally Lipschitz $g$,
\eqref{03:eq} has unique solutions Lipschitz on each finite time strip.
The microscopic assertion holds simultaneously for all such $g$ on a
single event of probability one.

Fix $D,T,K,m>0$. For each $0<\eps\le1/2$ there is an event of probability
at least $1-C_m\eps^m$ on which, simultaneously for $|x|\le D$, $0\le t\le T$
and $\Lip g\le K$,
\begin{equation}\label{03:rate}
 \begin{aligned}
 u_g(x,t)-u_g^\eps(x,t)&\le C_m\sqrt{\eps|\log\eps|},\\
 u_g^\eps(x,t)-u_g(x,t)&\le C_m\big[\sqrt{\eps|\log\eps|}+\Omega_F(\eps)\big].
 \end{aligned}
\end{equation}
On the same event each constant datum $g\equiv a$ satisfies
\begin{equation}\label{03:one-search}
 0\le u_g^\eps(x,t)-a
 \le C_m\inf_{0<d\le d_0}
       \left[d+\eps\left(\frac{|\log\eps|}{F(d)}\right)^{1/n}\right].
\end{equation}
Here $C_m$ depends only on $n,\ell,D,T,K,m,d_0$ and the bounds in
\eqref{03:structure}. For every admissible $F$,
$\lim_{\eps\downarrow0}\Omega_F(\eps)=0$.
\end{theorem}

Since the event is common to all $g\in\cG_K$, we may choose
$g$ after observing the medium.

\begin{corollary}\label{03:tail}
If $F(d)\ge c_0d^\theta$ for $0<d\le d_0$, $\theta\ge0$, then
\begin{equation}\label{03:power}
 u_g^\eps-u_g\le
 C_m\left[\sqrt{\eps|\log\eps|}+\eps^{n/(n+\theta)}|\log\eps|^{1/(n+\theta)}\right].
\end{equation}
For constant data only the second term is needed.
Both signs in \eqref{03:rate} are bounded by $C_m\sqrt{\eps|\log\eps|}$ if
$\theta\le n$, or more generally if
\begin{equation}\label{03:critical}
 F(d)\ge \frac{c_0 d^n}{(1+|\log d|)^{n-1}},\qquad 0<d\le d_0 .
\end{equation}
If $F(d)\ge\exp(-A d^{-\alpha})$ on the same interval with
$A,\alpha>0$, then $u_g^\eps-u_g\le C_m|\log\eps|^{-1/\alpha}$.
The constants may also depend on the indicated tail bounds.
\end{corollary}

\smallskip\noindent\emph{Idea of the proof.}
Distances to a point and from a half-space give the lower and
upper plane estimates, respectively. Near zero energy the upper
estimate also requires a site where waiting is cheap. The minimum
of planes uses only the lower estimate at $(x,t)$. For the cone,
each shorter time interval requires a new upper estimate, which
accounts for the sum in \eqref{03:omega}. For constant data one
search suffices.

\section{Finite propagation speed and local comparison}\label{03:finite}

Fix a regular realization and take $\eps=1$. A speed bound depending
only on the initial slope and the structural constants determines
which part of the medium can affect the value at $(x,t)$.

\subsection{A common speed bound for Lipschitz data}

\begin{lemma}\label{03:flow}
For $\Lip g\le K$ and all sufficiently large $V$,
\begin{equation}\label{03:action}
 S_t^1g(x)=
 \inf_{\substack{\gamma(t)=x\\|\dot\gamma|\le V}}
 \left\{g(\gamma(0))+\int_0^t L(\dot\gamma(r),\gamma(r))\,dr\right\}.
\end{equation}
The paths are absolutely continuous. The value solves the first equation
of \eqref{03:eq} at scale one and satisfies
\begin{equation}\label{03:lip}
 |S_t^1g(x)-S_s^1g(y)|\le C|t-s|+M|x-y|.
\end{equation}
The threshold for $V$ and the constants $C,M$ depend only on $K$ and
the structural bounds. Evaluations at deterministic $x,t,g$ are measurable.
\end{lemma}

\begin{proof}
Fix a realization satisfying \eqref{03:structure}. On each momentum
ball $H$ is uniformly bounded and Lipschitz, and the last inequality
in \eqref{03:structure} gives uniform superlinearity. Thus
Lemma~\ref{01:control} applies with $J=H$ by
Remark~\ref{01:nonperiodic}. The constants in
\eqref{01:cap} can be chosen independently of the realization. Choose
\[
 C\ge\sup_{|p|\le K,y}|H(p,y)|,\qquad M>K+1,\qquad
 M-C_1'>C+1,\quad H(p,y)\ge |p|-C_1' .
\]
Then $H>C+1$ for $|p|\ge M$. For example, the proof of
\eqref{01:control-rep} permits any
$V>2\sup_{|p|\le M+2,y}|H(p,y)|$, using $M+1$ as the outer
momentum radius. These choices give \eqref{03:action} and
\eqref{03:lip} by \eqref{01:lips}.

For measurability we need continuity of the cost in the control.
For $|q|\le V$, \eqref{03:structure} gives
\[
 p\cdot q-H(p,y)\le C_{V+1}-|p|,\qquad
 L(q,y)\ge-H(0,y)=W(y)\ge0 .
\]
Hence the supremum defining $L$ can be restricted to
$\overline B_{C_{V+1}}$. In particular
$|L(q,y)-L(q',z)|\le C_V(|q-q'|+|y-z|)$ for $|q|,|q'|\le V$.
Parametrize paths by measurable controls
$q:[0,1]\to\overline B_V$ and write
\[
 \gamma_q(r)=x-t\int_r^1q(\tau)\,d\tau,\qquad
 I(q)=g(\gamma_q(0))+t\int_0^1 L(q(r),\gamma_q(r))\,dr .
\]
Since $\|\gamma_q-\gamma_{q'}\|_\infty\le t\|q-q'\|_1$,
\[
 |I(q)-I(q')|\le t[K+C_V(1+t)]\|q-q'\|_1 .
\]
Dyadic step controls with values in a countable dense subset of
$\overline B_V$ are dense in $L^1$ among these controls.
Thus $S_t^1g(x)$ is the infimum of countably many costs $I(q)$.
Each is measurable by Riemann sums and the identity
$L(q,y)=\sup_{p\in\mathbb Q^n}(p\cdot q-H(p,y))$.
\end{proof}

\subsection{Local comparison on a backward cone}

\begin{lemma}\label{03:local}
Let $w$ and $\widetilde w$ be a subsolution and a supersolution of the
same first-order equation. Suppose their spatial Lipschitz constants
are at most $M$ and $V$ bounds the momentum Lipschitz constant of $H$
on $\overline B_M$. Then
\begin{equation}\label{03:cone}
 (w-\widetilde w)(x,t)\le
 \max_{|y-x|\le Vt}(w-\widetilde w)(y,0)
\end{equation}
provided the solutions are defined in a neighborhood of the closed
backward cone down to time zero. The terminal value may be taken by
continuity.
\end{lemma}

\begin{proof}
At a strict upper test $\phi$ of $w-\widetilde w$ at an interior point
maximize locally
\[
 w(y,s)-\widetilde w(z,r)-\phi(y,s)
              -\frac{|y-z|^2+|s-r|^2}{2\delta}.
\]
On a small closed product neighborhood, each limiting maximizer
lies on the diagonal at the contact. At the resulting interior
maxima let $p=(y-z)/\delta$. Spatial Lipschitz continuity bounds
$|p|,|p+D\phi|$ by $M$. The two viscosity inequalities yield
\[
 \frac{s-r}{\delta}+\phi_s+H(p+D\phi,y)\le0,\qquad
 \frac{s-r}{\delta}+H(p,z)\ge0 ,
\]
so
\[
 \phi_s\le H(p,z)-H(p+D\phi,y)\le C_M|y-z|+V|D\phi|.
\]
Thus $Z=w-\widetilde w$ satisfies $Z_s-V|DZ|\le0$.

Choose $t'>t$ and $\eta>0$ small. Set
\[
 a=\max_{|y-x|\le Vt'+4\eta}Z(y,0),\quad
 f(y,s)=\sqrt{|y-x|^2+\eta^2}-V(t'-s)-2\eta .
\]
In $|y-x|\le V(t'-s)+4\eta$, $0\le s<t'$, compare $Z$ with
\[
 \psi(y,s)=a+k(f(y,s)_+)^2+\frac{\delta}{t'-s}.
\]
Since $f_s=V$ and $|Df|\le1$,
\[
 \psi_s-V|D\psi|=2k f_+V(1-|Df|)+\frac{\delta}{(t'-s)^2}>0 .
\]
On the lateral boundary $f\ge2\eta$, so $4k\eta^2\ge\sup(Z-a)_+$
suffices there. At $s=0$ we have $Z\le a$. A positive interior
maximum of $Z-\psi$ would contradict the strict inequality.
As $f(x,t)<0$,
\[
 Z(x,t)\le a+\frac{\delta}{t'-t}.
\]
Let $\delta\downarrow0$, $t'\downarrow t$, then $\eta\downarrow0$.
\end{proof}

In particular, two solutions with the same initial datum agree
wherever the entire backward cone lies in their common domain.
The comparison argument also applies to a finite convex superlinear Hamiltonian
depending only on the momentum and having minimum zero at zero.
\section[Plane errors: random distances and waiting costs]{\ProofTitle{planes}{Plane errors: random distances and waiting costs}}\label{03:moving}

We will construct a deterministic $h$ for which both plane estimates
hold on one event. At unit scale we write the error and its elementary
bound for $|p|\le M$ as
\begin{equation}\label{03:det-cap}
 E_p(x,s)=(u_p^1-u_p)(x,s)=u_p^1(x,s)-p\cdot x+sh(p),\qquad
 |E_p(x,s)|\le C_Ms .
\end{equation}
The bound follows from \eqref{03:lip} and local boundedness of $h$.
Our goal is the following improvement for $s\ge\log(e/\eps)$.

\begin{proposition}\label{03:affine}
Fix $D,T,M,m>0$. For $0<\eps\le1/2$ set $R=1/\eps$ and choose
$d_*\in(0,d_0]$, deterministically in terms of $\eps$ and $F$.
There is an event of probability at least $1-C_m\eps^m$ on which,
simultaneously for $|x|\le DR$, $0\le s\le TR$ and $|p|\le M$,
\begin{equation}\label{03:affine-rate}
 -C_m\sqrt{s\log(e/\eps)}\le E_p(x,s)\le C_m\big[\sqrt{s\log(e/\eps)}+w_F^\eps(s)\big].
\end{equation}
Each such $x$ is within $C_m(\log(e/\eps)/F(d_*))^{1/n}$ of some $z$ with
$W(z)\le d_*$. For any $\mu_*>0$ the same event gives
\begin{equation}\label{03:positive}
 |E_p(x,s)|\le C_{m,\mu_*}\sqrt{s\log(e/\eps)}\qquad (h(p)\ge\mu_*).
\end{equation}
\end{proposition}

To prove this estimate we need a stationary comparison function
for each sign. If $H(Dw,y)=\mu$, then at slope $p$ we have
\[
 \chi_p(y)=w(y)-p\cdot y,\qquad H(p+D\chi_p,y)=\mu,\qquad
 u_p+\chi_p=w-\tau h(p).
\]
The function $w-\mu\tau$ solves the evolution equation. By
\eqref{03:cone} we need to control the corrector only on the base
and at the vertex of the comparison cone. The same argument works
with a one-sided stationary inequality.

\subsection{Stationary comparison functions from random distances}\label{03:dist}

Fix an energy bound $\mu_0>0$ and let $0<\mu\le\mu_0$. Define
\[
 K_\mu(y)=\{p:H(p,y)\le\mu\},\qquad
 \sigma_\mu(y,q)=\max_{p\in K_\mu(y)}p\cdot q .
\]
For $|p|\le1$ we have $H(p,y)\le C_1|p|$, while
$H(p,y)\ge |p|-C_1'$ for every $p$. Thus
\begin{equation}\label{03:sublevel}
 \overline B_{\rho_\mu}\subset K_\mu(y)\subset\overline B_{M_0},
 \qquad \rho_\mu=c\min\{1,\mu\},\qquad
 \rho_\mu|q|\le \sigma_\mu(y,q)\le M_0|q|.
\end{equation}
We can take $c=(1+C_1)^{-1}$ and $M_0=\mu_0+C_1'$.
We will need concentration bounds uniform as $\rho_\mu\downarrow0$.

For $|y-z|\le r$ and $p\in K_\mu(y)$,
\[
 H(p,z)\le\mu+Cr,\qquad
 H\left(\frac{\mu}{\mu+Cr}p,z\right)\le\mu .
\]
Interchanging $y,z$ gives, with a constant depending on $\mu_0$,
\begin{equation}\label{03:density}
 |\sigma_\mu(y,q)-\sigma_\mu(z,q)|\le
 \omega_\mu(r)|q|,\qquad
 \omega_\mu(r)=M_0\frac{Cr}{\mu+Cr}.
\end{equation}
Define
\begin{equation}\label{03:distance}
 d_\mu(y,z)=\inf_{\gamma(0)=y,\ \gamma(1)=z}
     \int_0^1\sigma_\mu(\gamma(r),\dot\gamma(r))\,dr .
\end{equation}
The first argument is the departure point. Reversal changes the density
to $\sigma_\mu(y,-q)$, which can differ from $\sigma_\mu(y,q)$.
An argument of $d_\mu$ that is a set denotes the infimum over that set.

\begin{lemma}\label{03:geodesic}
The infimum in \eqref{03:distance} is attained. Every subarc of a
minimizer has cost equal to the distance between its endpoints in path
order. For all $x,y,z,y',z'$,
\begin{equation}\label{03:distance-bd}
 \begin{aligned}
 \rho_\mu|z-y|&\le d_\mu(y,z)\le M_0|z-y|,\\
 d_\mu(y,z)&\le d_\mu(y,x)+d_\mu(x,z),\\
 |d_\mu(y,z)-d_\mu(y',z')|&\le
       M_0(|y-y'|+|z-z'|).
 \end{aligned}
\end{equation}
The distance from a point to a nonempty closed set, in either order,
is attained.
\end{lemma}

\begin{proof}
The bounds follow from \eqref{03:sublevel} and concatenation with
straight segments. Positive homogeneity permits parametrization by
arclength. A minimizing sequence can therefore be taken with constant
Euclidean speeds bounded by $V=(d_\mu(y,z)+1)/\rho_\mu$. Extract
a uniformly convergent subsequence $\gamma_j\to\gamma$.

Write $I_\mu$ for the integral in \eqref{03:distance}. On a dyadic
partition $(r_i)$ of mesh $\delta$, freezing at the left endpoint
and applying convexity give
\[
 I_\mu(\gamma_j)\ge
 \sum_i\sigma_\mu\big(\gamma_j(r_i),
                  \gamma_j(r_{i+1})-\gamma_j(r_i)\big)
                  -V\omega_\mu(V\delta).
\]
Let $\dot\gamma_\delta$ be the interval average of $\dot\gamma$
on this partition. Passage to the limit on the finite sum gives
\[
 \liminf_{j\to\infty}I_\mu(\gamma_j)
 \ge I_\mu(\gamma)-M_0\|\dot\gamma_\delta-\dot\gamma\|_1
                   -2V\omega_\mu(V\delta).
\]
The averages converge in $L^1$ by approximation with continuous
functions. Sending $\delta\downarrow0$ proves attainment. Replacing
a subarc of excess cost would decrease the minimum. For a closed
target the lower bound $\rho_\mu|z-y|$ restricts a minimizing
sequence of endpoints to a compact set, and $d_\mu$ is continuous.
\end{proof}

\smallskip\noindent\emph{Choice of the fixed endpoint.}
We need a stationary subsolution touching a plane at the observation
point and a supersolution away from a source. Both follow from the
same distance with different choices of the fixed endpoint.

\begin{lemma}\label{03:test}
If a function $w$ satisfies
\begin{equation}\label{03:dom}
 w(z)-w(y)\le d_\mu(y,z)\qquad(y,z\in\R^n),
\end{equation}
then it is $M_0$-Lipschitz and $H(Dw,y)\le\mu$ in the
viscosity sense. For a nonempty closed set $J$, $d_\mu(J,\cdot)$
satisfies \eqref{03:dom} everywhere and solves $H(Dw,y)=\mu$ on
$\R^n\setminus J$.
\end{lemma}

\begin{proof}
For an upper test $\phi$ at $z$ and $r>0$ small,
\[
 \phi(z)-\phi(z-rq)
 \le d_\mu(z-rq,z)
 \le r\sigma_\mu(z,q)+r|q|\omega_\mu(r|q|).
\]
Hence $D\phi(z)\cdot q\le\sigma_\mu(z,q)$ for all $q$, which is
equivalent to $D\phi(z)\in K_\mu(z)$ by separation. The Lipschitz
bound follows directly from \eqref{03:distance-bd}.

For $w=d_\mu(J,\cdot)$ the triangle inequality gives
\eqref{03:dom}. If a lower test $\phi$ at $z\notin J$ has
$H(D\phi(z),z)<\mu$, there exist $r,\delta>0$ so that
$\overline B_r(z)$ is disjoint from $J$, the contact holds throughout
the ball and
\[
 D\phi(y)+\overline B_\delta\subset K_\mu(y)
                      \qquad(y\in\overline B_r(z)).
\]
Let $y$ be the last hit of $\partial B_r(z)$ on a minimizing path
from $J$ to $z$. The last subarc gives
\[
 \phi(z)-\phi(y)\ge w(z)-w(y)
 =\int_{y\to z}\sigma_\mu(\gamma,\dot\gamma)\,ds
 \ge\phi(z)-\phi(y)+\delta r ,
\]
a contradiction.
\end{proof}

In particular, for each fixed $x$,
\[
 -d_\mu(z,x)+d_\mu(y,x)\le d_\mu(y,z)
 \quad\Longrightarrow\quad H(D[-d_\mu(\cdot,x)],\cdot)\le\mu
\]
in the viscosity sense, including at $x$.

\subsection{The effective Hamiltonian from mean distances}

Set $f_\mu(q)=\E d_\mu(0,q)$. Fixed distances are measurable by
the polygonal approximation in Appendix~\ref{app:03}.
Stationarity and \eqref{03:distance-bd} imply
\[
 \E d_\mu(y,z)=f_\mu(z-y),\qquad
 f_\mu(q+q')\le f_\mu(q)+f_\mu(q'),\qquad
 \Lip f_\mu\le M_0 .
\]

\begin{proposition}\label{03:shape}
The limit
\[
 \bar\sigma_\mu(q)=\lim_{r\to\infty}r^{-1}f_\mu(rq)
              =\inf_{k\in\N,\ k\ge1}k^{-1}f_\mu(kq)
\]
exists locally uniformly and defines a sublinear function.
There is a finite convex superlinear $h$ with $h(0)=\min h=0$ such that
\begin{equation}\label{03:K}
 \begin{aligned}
 K_\mu&=\{p:p\cdot q\le\bar\sigma_\mu(q)\ \text{for every }q\}
       =\{p:h(p)\le\mu\},\\
 \bar\sigma_\mu(q)&=\max_{p\in K_\mu}p\cdot q\le f_\mu(q).
 \end{aligned}
\end{equation}
Its bounds and Lipschitz constants on each momentum ball depend only
on the radius and the structural constants.
\end{proposition}

\begin{proof}
For integers $k=ij+l$, $0\le l<j$,
\[
 \frac{f_\mu(kq)}k\le\frac{i f_\mu(jq)}k+\frac{M_0 j|q|}k .
\]
Taking the upper limit and then the infimum over $j$ gives
\[
 \limsup_{k\to\infty}\frac{f_\mu(kq)}k
 \le\inf_{j\ge1}\frac{f_\mu(jq)}j
 \le\liminf_{k\to\infty}\frac{f_\mu(kq)}k .
\]
Since $|f_\mu(rq)-f_\mu(\lfloor r\rfloor q)|\le M_0|q|$, the real
limit agrees with the integer limit. For a finite $\delta$-net
$\mathcal N$ of a compact set $B$,
\[
 \sup_{q\in B}\left|r^{-1}f_\mu(rq)-\bar\sigma_\mu(q)\right|
 \le 2M_0\delta+
 \max_{q\in\mathcal N}\left|r^{-1}f_\mu(rq)-\bar\sigma_\mu(q)\right|.
\]
Let $r\to\infty$ and then $\delta\downarrow0$. Dilation and
subadditivity give, for $a\ge0$,
\[
 \bar\sigma_\mu(aq)=a\bar\sigma_\mu(q),\qquad
 \bar\sigma_\mu(q+q')\le\bar\sigma_\mu(q)+\bar\sigma_\mu(q').
\]
By convex duality $\bar\sigma_\mu$ is the support function of
$K_\mu$. The bounds $\rho_\mu|q|\le\bar\sigma_\mu(q)\le M_0|q|$
give $\overline B_{\rho_\mu}\subset K_\mu\subset\overline B_{M_0}$.
Taking $j=1$ gives $\bar\sigma_\mu(q)\le f_\mu(q)$.

For $\mu,\mu'>0$ and $0\le\lambda\le1$ write
$\mu_\lambda=(1-\lambda)\mu+\lambda\mu'$. Pointwise convexity yields
\[
 (1-\lambda)K_\mu(y)+\lambda K_{\mu'}(y)\subset K_{\mu_\lambda}(y).
\]
Taking support functions and integrating along each path yields
\[
 \begin{aligned}
 d_{\mu_\lambda}
 &\ge\inf_\gamma\big[(1-\lambda)I_\mu(\gamma)
                         +\lambda I_{\mu'}(\gamma)\big]\\
 &\ge(1-\lambda)d_\mu+\lambda d_{\mu'} .
 \end{aligned}
\]
Taking expectations and passing to the limit gives concavity of
$\bar\sigma_\mu(q)$ in $\mu$. It is nondecreasing and continuous
for $\mu>0$, so
\[
 (1-\lambda)K_\mu+\lambda K_{\mu'}\subset K_{\mu_\lambda},\qquad
 K_\mu=\bigcap_{\mu'>\mu}K_{\mu'} .
\]
Define $h(p)=\inf\{\mu>0:p\in K_\mu\}$. The intersection identifies
$\{h\le\mu\}=K_\mu$ for $\mu>0$. For $h(p),h(p')<\infty$ apply
the inclusion at levels $h(p)+\delta,h(p')+\delta$ to get
\[
 h((1-\lambda)p+\lambda p')
 \le (1-\lambda)h(p)+\lambda h(p')+\delta\qquad(\delta>0).
\]
Finiteness and superlinearity follow from
\[
 \begin{aligned}
 \mu\ge\sup_{|p|\le M,y}H(p,y)&\ \Longrightarrow\
             \overline B_M\subset K_\mu,\\
 H(p,y)\ge V|p|-C_V&\ \Longrightarrow\
             K_\mu\subset\overline B_{(\mu+C_V)/V}.
 \end{aligned}
\]
In the first case $\sigma_\mu(y,q)\ge M|q|$ on every path.
In the second, testing a straight segment gives
$\bar\sigma_\mu(q)\le(\mu+C_V)|q|/V$, hence $h(p)\ge V|p|-C_V$.
Also $0\in K_\mu$ for every $\mu>0$, so $h\ge h(0)=0$.
For $|p|\le M$ and $q\in\partial h(p)$,
\[
 |q|\le\sup_{|e|=1}\{h(p+e)-h(p)\}
 \le\sup_{\overline B_{M+1}}h .
\]
\end{proof}

\subsection{Random distances: fluctuations and convergence of the mean}\label{03:plane-mean}

For the lower bound we can use $\E d_\mu(y,x)\ge\bar\sigma_\mu(x-y)$
directly. For the upper bound we must estimate how far the mean cost
exceeds its limit. We do this by letting the starting point vary
on a plane.

\begin{theorem}[Concentration uniform in positive energy]\label{03:concentration}
Let $d$ be $d_\mu$ or its reverse, $0<\mu\le\mu_0$. For a
deterministic $x$ and a target $J$ consisting of a point or a closed
half-space, set $D=d(x,J)$ and $r=\dist(x,J)$. For $a>0$,
\begin{equation}\label{03:concentration-rate}
 \PP\{|D-\E D|\ge a\}\le2\exp\left(-\frac{a^2}{C(1+r)}\right).
\end{equation}
The constant depends only on $M_0$ and $\ell$.
\end{theorem}

The Euclidean length bound $M_0r/\rho_\mu$ diverges as $\mu\downarrow0$.
Appendix~\ref{app:03} reveals the sets reached at successive cost
levels. The mesh depends on $\mu$, but the stopping times defined
using \eqref{03:clock} group the observations into at most
$2M_0r+2$ martingale increments. This gives the denominator $1+r$
uniformly in $\mu$.

\smallskip\noindent\emph{The mean distance from a half-space.}
For $|e|=1$ and $l\in\R$, write $\Pi_{e,l}=\{z:e\cdot z\le l\}$ and
$\kappa_\mu(e)=\max\{a\ge0:ae\in K_\mu\}$. For $r\ge0$ put
\[
 D_{\mu,e}(x,r)=d_\mu(\Pi_{e,e\cdot x-r},x),\qquad
 f_{\mu,e}(r)=\E D_{\mu,e}(x,r).
\]
Stationarity makes $f_{\mu,e}$ independent of $x$.
Theorem~\ref{03:concentration} applies to $D_{\mu,e}$ by reversing
the metric.

\begin{proposition}\label{03:half}
For $r\ge1$,
\begin{equation}\label{03:half-rate}
 |f_{\mu,e}(r)-r\kappa_\mu(e)|
 \le C\left(1+\sqrt{r\log(2+r/\rho_\mu)}\right)
\end{equation}
with $C=C(n,M_0,\ell)$. The radial intercept satisfies
\begin{equation}\label{03:radial}
 \kappa_\mu(e)=\min_{e\cdot q=1}\bar\sigma_\mu(q).
\end{equation}
\end{proposition}

\begin{proof}
On the line, $e=\pm1$ and every path from the half-line to $x$
crosses the interval from $x-re$ to $x$. Traversing it once gives
\[
 D_{\mu,e}(x,r)=d_\mu(x-re,x)=\int_0^r\sigma_\mu(x-se,e)\,ds .
\]
By stationarity, $f_{\mu,e}(r)=r\,\E\sigma_\mu(0,e)=r\bar\sigma_\mu(e)$.
Since \eqref{03:K} gives $\kappa_\mu(e)=\bar\sigma_\mu(e)$ and
$e\cdot q=1$ forces $q=e$, both claims follow.

Now let $n\ge2$. For the reverse distance from $x$, the cost of reaching depth $2r$
is at most $2M_0r$. The path length bound puts the first hit of
the intermediate plane in
\[
 \Sigma=\left\{z:e\cdot(z-x)=-r,\quad
                   |z-x|\le2M_0 r/\rho_\mu\right\}.
\]
For the lower bound, split a minimizing path to depth $2r$ at its
first visit to $\Sigma$. For the upper bound, extend a minimizing
path to depth $r$ by an optimal path from its endpoint to depth $2r$.
Both intermediate points lie in $\Sigma$, so
\[
 \inf_{z\in\Sigma}D_{\mu,e}(z,r)\le D_{\mu,e}(x,2r)-D_{\mu,e}(x,r)
                       \le\sup_{z\in\Sigma}D_{\mu,e}(z,r).
\]
All $z\in\Sigma$ have the same final half-space. Hence
$D_{\mu,e}(\cdot,r)$ is $M_0$-Lipschitz on $\Sigma$. Using a unit
net with $N\le C(2+r/\rho_\mu)^n$ points gives
\[
 \PP\left\{\sup_\Sigma|D_{\mu,e}(\cdot,r)-f_{\mu,e}(r)|>M_0+a\right\}
       \le \min\{1,2N\exp(-a^2/[C(1+r)])\}.
\]
For $a_*=\sqrt{C(1+r)\log(2N)}$ and $f=f_{\mu,e}$ we get
\[
 \begin{aligned}
 |f(2r)-2f(r)|
 &\le\E\sup_\Sigma |D_{\mu,e}(\cdot,r)-f(r)|\\
 &\le M_0+a_*+2N\int_{a_*}^\infty \frac{a}{a_*}
                          e^{-a^2/[C(1+r)]}\,da\\
 &=M_0+a_*+\frac{C(1+r)}{2a_*}.
 \end{aligned}
\]
Thus
\begin{equation}\label{03:doubling}
 |f_{\mu,e}(2r)-2f_{\mu,e}(r)|\le C\left(1+\sqrt{r\log(2+r/\rho_\mu)}\right).
\end{equation}

To identify the limiting slope, fix $\mu$ and return to the
original orientation. Put
\[
 \mathcal Q=\{q:e\cdot q=1,\ |q|\le M_0/\rho_\mu\}.
\]
A normal segment costs at most $M_0r$. Cutting a minimizer at the
last exit from the half-space gives a start $x-rq$ with
$e\cdot q=1$ and $\rho_\mu r|q|\le M_0r$. Hence
\[
 D_{\mu,e}(x,r)=\min_{q\in\mathcal Q}d_\mu(x-rq,x),\qquad
 \E d_\mu(x-rq,x)=f_\mu(rq).
\]
For the fixed endpoints the concentration denominator is now
bounded by $C(1+M_0r/\rho_\mu)$. A unit net on $x-r\mathcal Q$
and the preceding integration give
\[
 \begin{aligned}
 \Big|f_{\mu,e}(r)-\min_{q\in\mathcal Q}f_\mu(rq)\Big|
 &\le \E\sup_{q\in\mathcal Q}|d_\mu(x-rq,x)-f_\mu(rq)|\\
 &\le C_{\mu,\mu_0}\big(1+\sqrt{r\log(2+r)}\big)=o(r).
 \end{aligned}
\]
Proposition~\ref{03:shape} gives uniform convergence on $\mathcal Q$,
so
\[
 \lim_{r\to\infty}\frac{f_{\mu,e}(r)}r
 =\lim_{r\to\infty}\min_{q\in\mathcal Q}\frac{f_\mu(rq)}r
 =\min_{q\in\mathcal Q}\bar\sigma_\mu(q).
\]
For $e\cdot q=1$, $\bar\sigma_\mu(q)\ge \kappa_\mu(e)$. A unit supporting
normal $e'$ to $K_\mu$ at $\kappa_\mu(e)e$ satisfies
\[
 \kappa_\mu(e)e\cdot e'=\bar\sigma_\mu(e')\ge\rho_\mu,\qquad
 \frac{e'}{e\cdot e'}\in\mathcal Q,\qquad
 \bar\sigma_\mu\left(\frac{e'}{e\cdot e'}\right)=\kappa_\mu(e).
\]
This proves \eqref{03:radial}. The minimizing displacement can
have a transverse component.

To remove the dependence on $\mu$ from the constant, telescope
along the dyadic sequence and apply \eqref{03:doubling},
\[
 \begin{aligned}
 |f(r)-r\kappa_\mu(e)|
 &\le\sum_{j\ge0}2^{-j-1}|2f(2^jr)-f(2^{j+1}r)|\\
 &\le C+C\sqrt r\sum_{j\ge0}2^{-j/2}
          \big(\sqrt{\log(2+r/\rho_\mu)}+\sqrt{j\log 2}\big)\\
 &\le C\left(1+\sqrt{r\log(2+r/\rho_\mu)}\right).
 \end{aligned}
\]
\end{proof}

\subsection{Lower bound for a plane: distance to the observation point}

\begin{proof}[Proof of Proposition~\ref{03:affine}]
For $s<\log(e/\eps)$, \eqref{03:det-cap} gives
$|E_p(x,s)|\le C_M\sqrt{s\log(e/\eps)}$. Fix $x,p$ and
$\log(e/\eps)\le s\le TR$. Take
$\mu_0>1+\max_{\overline B_M}h$ and a comparison speed $V\ge1$
for the evolving planes and stationary tests of Lipschitz constant
$M_0$. Lemmas~\ref{03:flow} and \ref{03:local} allow the same
$V$ for all these functions. Choose a unit net $\mathcal N$ of
$\overline B_{Vs}(x)$ containing $x$ with $\#\mathcal N\le C(1+s)^n$.

For $\mu=\max\{h(p),R^{-1}\}$ set
\[
 \chi_p^-(y)=p\cdot(x-y)-d_\mu(y,x),\qquad w^-(y)=p\cdot y+\chi_p^-(y).
\]
By Lemma~\ref{03:test}, $w^--\mu\tau$ is a subsolution with $\chi_p^-(x)=0$.
The support inequality gives
\[
 \E d_\mu(y,x)\ge\bar\sigma_\mu(x-y)\ge p\cdot(x-y).
\]
By \eqref{03:concentration-rate}, for any $k\ge1$, each $y\in\mathcal N$
satisfies
\begin{equation}\label{03:lower-node}
 d_\mu(y,x)\ge p\cdot(x-y)-k\sqrt{s\log(e/\eps)}
\end{equation}
except on an event of probability at most
$2\exp[-k^2s\log(e/\eps)/(C(1+Vs))]\le2\eps^{ck^2}$. If all tests hold,
\[
 \max_{y\in\overline B_{Vs}(x)}\{w^-(y)-p\cdot y\}
 \le\max_{y\in\mathcal N}\{w^-(y)-p\cdot y\}+M_0+M
 \le k\sqrt{s\log(e/\eps)}+M_0+M .
\]
Compare $w^--\mu\tau$ with $u_p^1$ by \eqref{03:cone}. Since
$0\le\mu-h(p)\le1/R$,
\[
 -E_p(x,s)
 =w^-(x)-\mu s-u_p^1(x,s)+s(\mu-h(p))
 \le\max_{y\in\overline B_{Vs}(x)}\{w^-(y)-p\cdot y\}+s/R .
\]
This gives
\begin{equation}\label{03:lower}
 E_p(x,s)\ge-k\sqrt{s\log(e/\eps)}-M_0-M-s/R .
\end{equation}
This argument also covers $h(p)=0$.

\subsection{Upper bound for a plane: distance from a half-space}

For $h(p)\ge R^{-1}$ take $\mu=h(p)$ and $e=p/|p|$.
Then $\kappa_\mu(e)=|p|$ since $h(0)=0$ and
$h(\lambda p)\ge\lambda h(p)$ for $\lambda>1$.
Place the source behind the base of the comparison cone. For
$l=e\cdot x-(V+2)s$ and $r_y=e\cdot y-l$ set
\[
 \chi_p^+(y)=d_\mu(\Pi_{e,l},y)-|p|r_y,\qquad
 w^+(y)=p\cdot y+\chi_p^+(y).
\]
For $y\in\overline B_{Vs}(x)$ we have $2s\le r_y\le(2V+2)s$
and $D_{\mu,e}(y,r_y)=d_\mu(\Pi_{e,l},y)$. Thus $w^+-\mu\tau$
solves the equation near the cone and the residual is zero.
Proposition~\ref{03:half} and $\rho_\mu\ge c/R$ give
\[
 \begin{aligned}
 |\E w^+(y)-p\cdot y|
 &=|f_{\mu,e}(r_y)-r_y\kappa_\mu(e)|\\
 &\le C\left(1+\sqrt{r_y\log(2+r_y/\rho_\mu)}\right)
 \le C_T\sqrt{s\log(e/\eps)}.
 \end{aligned}
\]
The tests
\begin{equation}\label{03:upper-node}
 |D_{\mu,e}(y,r_y)-f_{\mu,e}(r_y)|\le k\sqrt{s\log(e/\eps)},
                 \qquad y\in\mathcal N ,
\end{equation}
each fail with probability at most $2\eps^{ck^2}$.
When all tests hold, interpolation and \eqref{03:cone} give
\[
 \begin{aligned}
 \max_{y\in\overline B_{Vs}(x)}|w^+(y)-p\cdot y|
 &\le\max_{y\in\mathcal N}|w^+(y)-p\cdot y|+M_0+M
 \le C_T(1+k)\sqrt{s\log(e/\eps)},\\
 E_p(x,s)
 &=u_p^1(x,s)-(w^+(x)-\mu s)+w^+(x)-p\cdot x\\
 &\le\max_{y\in\overline B_{Vs}(x)}\{p\cdot y-w^+(y)\}+w^+(x)-p\cdot x.
 \end{aligned}
\]
These are the initial error and the error at $(x,s)$. Thus
\begin{equation}\label{03:upper-positive}
 E_p(x,s)\le 2C_T(1+k)\sqrt{s\log(e/\eps)}.
\end{equation}

\subsection{Upper bound near zero energy: waiting at a low-cost site}

For $h(p)<R^{-1}$ we can instead compare with a cone centered
at a site $z$ where $W(z)\le d$. Choose $M_1\ge M$
so large that $H(p',y)\ge0$ for $|p'|=M_1$. Then
\begin{equation}\label{03:wait}
 g_p(y)\le p\cdot z+M_1|y-z|,\qquad
 u_p^1(y,s)\le p\cdot z+M_1|y-z|+sd .
\end{equation}
For a test $\phi$ touching the right side of the second inequality
in \eqref{03:wait} from below, $\phi_s=d$ and
\[
 \begin{aligned}
 y\ne z&:\quad |D\phi|=M_1,\qquad \phi_s+H(D\phi,y)\ge d,\\
 y=z&:\quad \phi_s+H(D\phi,z)\ge d+H(0,z)=d-W(z)\ge0 .
 \end{aligned}
\]
Comparison gives \eqref{03:wait} and hence
\[
 u_p^1(y,s)-g_p(y)\le(M_1+M)|y-z|+sd .
\]

For $0\le h(p)<R^{-1}$, \eqref{03:wait} implies
\begin{equation}\label{03:upper-zero}
 E_p(x,s)\le (M_1+M)|x-z|+sd+s/R
                   \qquad\text{if }W(z)\le d .
\end{equation}
When $w_F^\eps(s)=s$, \eqref{03:det-cap} suffices. Otherwise choose
$d_s\in(0,d_0]$ before observing the medium so that
\[
 sd_s+\big(\log(e/\eps)/F(d_s)\big)^{1/n}<2w_F^\eps(s).
\]
The event
\begin{equation}\label{03:well-node}
 \min_{\overline B_{k(\log(e/\eps)/F(d_s))^{1/n}}(x)}W\le d_s
\end{equation}
fails with probability at most $\eps^{ck^n}$ for $k\ge k_0(n,\ell)$
by Lemma~\ref{03:packing}. When it holds,
\[
 E_p(x,s)\le (M_1+M)k\big(\log(e/\eps)/F(d_s)\big)^{1/n}+sd_s+s/R
           \le C(1+k)w_F^\eps(s)+s/R .
\]

\subsection{Uniform estimates in position, time and slope}

Fix the net before sampling the medium so that the slope may be
chosen after we observe it.
Use mesh $(1,1,R^{-1})$ in $(x,s,p)$ and test for a site with
$W\le d_*$ at every position node. The union bound and interpolation
in Section~\ref{03:net} give \eqref{03:affine-rate} and the site
estimate on the same event, including across $h(p)=R^{-1}$.

For $\mu_*>0$, put $R_*=(1+\Lip(h|_{\overline B_M}))/\mu_*$.
If $h(p)\ge\mu_*$ and $R\ge R_*$, a nearest momentum node $p'$
satisfies
\[
 h(p')\ge\mu_*-R^{-1}\Lip(h|_{\overline B_M})\ge R^{-1}.
\]
Thus \eqref{03:upper-positive} applies at $p'$. If $R<R_*$, use
$|E_p(x,s)|\le C_Ms\le C_M\sqrt{TR_*}\sqrt{s\log(e/\eps)}$. This proves
\eqref{03:positive} without a further exceptional event.
\end{proof}

\smallskip\noindent\emph{Data close to a plane.}
For a datum close to a positive-energy plane we can avoid the
search cost. Let $V$ be a common comparison speed for both
equations on data of slope at most $\max\{M,K\}$. For
$\Lip g\le K$, on the event of Proposition~\ref{03:affine},
\begin{equation}\label{03:near-plane}
 \begin{aligned}
 |u_g^\eps(x,t)-u_g(x,t)|
 &\le C_{m,\mu_*}\sqrt{\eps t|\log\eps|}\\
 &\quad+2\inf_{\substack{|p|\le M,\ h(p)\ge\mu_*\\a\in\R}}
        \max_{|y-x|\le Vt}|g(y)-p\cdot y-a|
 \end{aligned}
\end{equation}
for $|x|\le D$ and $0\le t\le T$. In fact, for every $p,a$
in the infimum, \eqref{03:cone} gives
\[
 \begin{aligned}
 \max\{|u_g^\eps-u_p^\eps-a|,|u_g-u_p-a|\}(x,t)
 &\le\max_{|y-x|\le Vt}|g(y)-p\cdot y-a|,\\
 |(u_p^\eps-u_p)(x,t)|
 &=\eps|E_p(x/\eps,t/\eps)|\le C_{m,\mu_*}\sqrt{\eps t|\log\eps|}.
 \end{aligned}
\]
Add the three errors and take the infimum.

\smallskip\noindent\emph{Plane errors in the original variables.}
Take $M=2K$ in Proposition~\ref{03:affine}. The spatial radius
$D_*$ may be any fixed enlargement of $D$. After rescaling,
$(u_p^\eps-u_p)(x,s)=\eps E_p(x/\eps,s/\eps)$. Put
\begin{equation}\label{03:eta}
 \delta=\eps\log(e/\eps),\qquad
 w(s)=C_m\eps w_F^\eps(s/\eps).
\end{equation}
For $|x|\le D_*$, $0\le s\le T$ and $|p|\le 2K$ this gives
\[
 -C_m\sqrt{\eps s\log(e/\eps)}\le (u_p^\eps-u_p)(x,s)
       \le C_m\sqrt{\eps s\log(e/\eps)}+w(s).
\]
Choose $d_*$ before observing the medium so that the cost in \eqref{03:one-search} is at most twice its infimum.
The same event will then suffice for constant data.

\section[Lower bound by evolution: infima over paths and planes]{\ProofTitle{lower}{Lower bound by evolution: infima over paths and planes}}\label{03:lower-stage}\label{03:return}

Let $\Lip g\le K$ and take $M=K$ in \eqref{in:data}. The speed
bound in \eqref{03:action} is common to $g^-$ and every plane in
its minimum. In fact, for any family $g_i$ with a common Lipschitz
bound and finite pointwise infimum, minimizing over the path and
the index in either order gives
\[
 S_t^\eps\big(\inf_i g_i\big)=\inf_i S_t^\eps g_i .
\]
Thus \eqref{tr:firstminus} and the lower plane estimate give
\[
 (u_g^\eps-u_g)(x,t)\ge
 \inf_{|p|\le K}(u_p^\eps-u_p)(x,t)
 \ge -C_m\sqrt{\eps t|\log\eps|}\ge-C_{m,T}\sqrt{\eps|\log\eps|}.
\]
This proves the first inequality in \eqref{03:rate}. No search
for a low-cost site enters this bound.

\section[Upper bound by evolution: waiting costs for successive cones]{\ProofTitle{upper}{Upper bound by evolution: waiting costs for successive cones}}\label{two:truncation}

In the cone comparison of Section~\ref{two:steps} the error at the
preceding time was bounded on all of $\R^n$. Here the plane estimates
hold only on $B_{D_*}$. We show that a deterministic enlargement
$D_*=D+CT$ suffices and keep track of the cost $w$ at each scale.

For Theorem~\ref{rate:randomvis} we use the same localization and
geometric sum with $w=0$. Section~\ref{04:lower-stage} estimates the
extra error in the smooth minimum under ordinary convexity.

\begin{proposition}[Local comparison]\label{tr:power}
Fix $D,T,M>0$ and the medium. Assume comparison and the semigroup
property, with $h$ finite and convex and $H$ bounded uniformly in
space on bounded momentum sets. For $\sigma=0$ assume a common path
formula for data in $\cG_{2M}$. For $\sigma=1$ assume the subsolution
property \eqref{two:weighted} for such data.

For a sufficiently large $D_*=D+CT$, suppose \eqref{tr:aff} holds
on $B_{D_*}\times[\delta,T]$ with $\delta\ge\eps$ and
\begin{equation}\label{two:rates-in}
 \eta_-(s)=C_0\sqrt{s\delta},\qquad
 \eta_+(s)=C_0\sqrt{s\delta}+w(s),
\end{equation}
where $w$ is nondecreasing and concave with $w(0)=0$. Then for
$|x|\le D$, $0\le t\le T$ and $\Lip g\le M$,
\begin{equation}\label{two:rates-out}
 -C_T\sqrt{t\delta}\le(u^\eps-u)(x,t)
 \le C_T\left(\sqrt{t\delta}+\sum_{i\ge0:\,2^{-i}\ge\delta}w(2^{-i})\right).
\end{equation}
The radius depends only on $n,M,T,D$ and the bounds of $H,h$
on $\overline B_{2M}$. The error constant may also depend on
$C_0$, $\Lip(h|_{\overline B_{2M}})$ and, for $\sigma=1$, on $\lambda$.
\end{proposition}

\subsection{Localizing one comparison with a steeper cone}

\begin{proof}[Proof of Proposition~\ref{tr:power}]
For $t<\delta$ or $\delta>1$, \eqref{tr:slice} gives both bounds.
For $g^-$ use \eqref{tr:firstminus} in the first-order case and
\eqref{tr:visminus} in the second. Both give
\[
 (u^\eps-u)(x,t)\ge-\eta_-(t)-C\sigma\eps[1+\log(1+t/\eps)]
                  \ge-C\sqrt{t\delta}.
\]
Here $\log(1+r)\le 2\sqrt r$ and $t\ge\delta\ge\eps$.

Let $z$ be the vertex of $g^+$. Put $N=n+2$, $s=t/(2N)$ as in
Section~\ref{two:steps}. For $s\ge\delta$, \eqref{two:local} holds with
\[
 E=\sup_{|y-x|\le ct}(u^\eps-u)_+(y,t-s)
\]
for a fixed $c$. Inside the ball this follows by comparison with
the effective cone. Outside, \eqref{tr:slice} and \eqref{in:action} give
\[
 u^\eps(y,t-s)\le g(z)+M|y-z|+Ct,\qquad
 \mathscr L_{2M}(z,y,t-s)\ge2M|y-z|-Ct.
\]
By \eqref{two:displace} we have $|x-z|\le Ct$. For $c$ large
enough, the extra $M|y-z|$ therefore absorbs both errors.

To apply Lemma~\ref{lem:step}, first take $\sigma=0$.
For $|p|\le2M$ the initial profile of this step is
\[
 \min_a\{p\cdot a+\mathscr L_{2M}(a,y,s)\}=p\cdot y-sh(p).
\]
All branches are $2M$-Lipschitz. As in \eqref{tr:firstminus},
we can interchange the infima over the path and the vertex $a$.
Putting $a=x-d$ in \eqref{tr:cost} gives
\begin{equation}\label{tr:fo-envelope}
 \inf_d\{Q(d)-p\cdot d+2sh(p)\}=(u_p^\eps-u_p)(x,s)\le\eta_+(s).
\end{equation}
For $\sigma=1$ use Lemma~\ref{02:cone-step} instead. Substituting
the two bounds for $e$ in \eqref{tr:step} gives in either case
\begin{equation}\label{03:rec}
 (u^\eps-u)(x,t)\le
 \sup_{|y-x|\le ct}(u^\eps-u)_+(y,t-s)
       +C\big(\sqrt{s\delta}+w(s)\big),
\end{equation}
since $\eps\le\sqrt{s\delta}$. The successive times decrease by
the factor $1-1/(2N)$, so the radii sum to at most $2Nct$.
We may take $D_*=D+2NcT$.

\subsection{Summing the cost over dyadic time intervals}

Stop when $s<\delta$. At that point $t<2N\delta$ and the remaining
error is at most $C\delta$ by \eqref{tr:slice}. Each interval
$(2^{-i-1}t,2^{-i}t]$ contains at most $C_n$ step lengths. Hence
\begin{equation}\label{two:first-result}
 (u^\eps-u)(x,t)\le C\delta+
 C\sum_{i\ge0:\,2^{-i}t\ge\delta}
       \big(\sqrt{2^{-i}t\delta}+w(2^{-i}t)\big).
\end{equation}
The square roots sum to at most $\sqrt{t\delta}/(1-2^{-1/2})$.
Round the times $2^{-i}t\in[\delta,1]$ up to distinct dyadic
points $2^{-j}$. Times above one contribute at most $C_T w(1)$
since $w(s)\le sw(1)$ for $s\ge1$. This proves \eqref{two:rates-out}.
\end{proof}

For general nondecreasing $\eta_\pm$, replace the summand in
\eqref{two:first-result} by $(\eta_-+\eta_+)(2^{-i}t)+\sigma\eps$.
For qualitative convergence see Davini and Kosygina~\cite[Theorem~3.1]{DK}.

\subsection{Search costs for Lipschitz and constant data}

\begin{proof}[Proof of Theorem~\ref{03:main}]
Proposition~\ref{03:shape} constructs $h$. Lemmas~\ref{03:flow} and
\ref{03:local} give well-posedness and the common action formula
\eqref{03:action}. Use the event at the end of Section~\ref{03:moving}
with $D_*$ from Proposition~\ref{tr:power}.

\smallskip\noindent\emph{Lipschitz data.}
The plane estimates have the form \eqref{two:rates-in} with
$M=K$ and $\delta,w$ as in \eqref{03:eta}. Therefore we may use
\eqref{two:rates-out}.
By \eqref{03:omega} the waiting costs in \eqref{two:rates-out}
sum to $C_m\Omega_F(\eps)$, giving \eqref{03:rate} for all $g\in\cG_K$.

\smallskip\noindent\emph{Constant data.}
For $g\equiv a$, we have $u_g=a$ and $L\ge0$. For every $|x|\le D$
our event provides a point $z$ with $W(z)\le d_*$ and
$|x/\eps-z|\le C_m(\log(e/\eps)/F(d_*))^{1/n}$. A single use of
\eqref{03:wait} at $p=0$ gives
\[
 0\le u_g^\eps(x,t)-a
 \le M_1\eps |x/\eps-z|+td_* .
\]
The choice of $d_*$ yields \eqref{03:one-search}.

Testing the $O(|\log\eps|)$ terms in \eqref{03:omega} at a fixed
$d\in(0,d_0]$ and summing the geometric series gives
\begin{equation}\label{03:fixed-d}
 0\le\Omega_F(\eps)\le2d+C\eps|\log\eps|^{1+1/n}F(d)^{-1/n}.
\end{equation}
Letting $\eps\downarrow0$ and then $d\downarrow0$ yields $\Omega_F(\eps)\to0$.
The limit $u_p^\eps(0,1)\to-h(p)$ in
probability determines $h$ uniquely. At $\eps=2^{-j}$ the failure
probabilities are summable, so \eqref{03:rate} holds almost surely
for all sufficiently large $j$ by Borel--Cantelli.
\end{proof}

\subsection{Rates for power-law and exponential lower tails}

\begin{proof}[Proof of Corollary~\ref{03:tail}]
If $F(d)\ge c_0d^\theta$ with $\theta>0$, set
$d_s=(\log(e/\eps)/s^n)^{1/(n+\theta)}$. For $d_s\le d_0$ the search
radius in \eqref{03:w} is at most $c_0^{-1/n}sd_s$.
Otherwise use $s\le sd_s/d_0$. Hence $w_F^\eps(s)\le Csd_s$ and
\[
 \Omega_F(\eps)\le C\eps[\log(e/\eps)]^{1/(n+\theta)}
     \sum_{i\ge0}(2^{-i}R)^{\theta/(n+\theta)}
 \le C\eps^{n/(n+\theta)}|\log\eps|^{1/(n+\theta)}.
\]
For constants, testing \eqref{03:one-search} at $\min\{d_R,d_0\}$
gives the same bound. For $\theta=0$ let $d\downarrow0$ in
\eqref{03:one-search} and \eqref{03:fixed-d}. The respective bounds are
$C_m\eps|\log\eps|^{1/n}$ and $C\eps|\log\eps|^{1+1/n}$.
The latter is $O(\sqrt{\eps|\log\eps|})$.

Condition \eqref{03:critical} includes the power laws with $0\le\theta\le n$.
Under this condition set $d_s=\sqrt{\log(e/\eps)/s}$ for
$\log(e/\eps)\le s\le R$. When $d_s\le d_0$, we have
$1+|\log d_s|\le\log(e/\eps)$, so
\[
 \left(\frac{\log(e/\eps)}{F(d_s)}\right)^{1/n}
 \le C\,\frac{\log(e/\eps)}{d_s}=Csd_s .
\]
Otherwise use $s\le sd_s/d_0$. Summing $Csd_s$ over the dyadic
times in \eqref{03:omega} gives $\Omega_F(\eps)\le C\sqrt{\eps|\log\eps|}$.

Under the exponential lower bound take
$d=(2A/(n|\log\eps|))^{1/\alpha}$ for small $\eps$.
Then $d\le d_0$, $F(d)\ge\eps^{n/2}$ and \eqref{03:fixed-d} gives
\[
 \Omega_F(\eps)\le2d+C\sqrt\eps\,|\log\eps|^{1+1/n}
 \le C|\log\eps|^{-1/\alpha}.
\]
For the remaining $\eps$, use $\Omega_F(\eps)\le\eps R\sum_{i\ge0}2^{-i}=2$.
\end{proof}
\section{Examples}\label{03:examples}

\subsection{No algebraic rate without a power-law lower bound on \texorpdfstring{$F$}{F}}\label{03:wells}

Under (C1)--(C5), the uniform error in Theorem~\ref{rate:random} is $O(\eps^\gamma)$
for some $\gamma>0$ if and only if $F(d)\ge c d^\theta$ for some
$c>0$, $\theta\ge0$ and all sufficiently small $d>0$.

Sufficiency follows from \eqref{03:rate} and \eqref{03:power}.
For necessity fix $g\in\cG_K$ with $g(0)=\min g$, for instance
$g(x)=K|x|$. Then $u_g(0,1)=g(0)$ since $\min\beta=\beta(0)=0$.
In microscopic time $R=1/\eps$ the paths in \eqref{03:action} ending at
zero stay in $\overline B_{VR}$. Since $L\ge W$, the error is at least
$\min_{\overline B_{VR}}W$. Covering this ball by $O(R^n)$ unit balls gives
\[
 \PP\{(u_g^\eps-u_g)(0,1)\le d\}
 \le \PP\{\min_{\overline B_{VR}} W\le d\}
 \le C\eps^{-n}F(d).
\]
If the left side is at least $1/2$ for $d=A\eps^\gamma$ and all small
$\eps$, then $F(d)\ge c d^{n/\gamma}$ near zero. In particular, if
$F(d)=o(d^\theta)$ for every $\theta>0$, then for every $\gamma>0$,
\[
 \eps^{-\gamma}(u_g^\eps-u_g)(0,1)\longrightarrow+\infty
 \quad\text{in probability}.
\]

\begin{proposition}[Isolated wells]\label{03:wells-prop}
Let $G$ be a distribution function on $[0,1]$ with $G(d)>0$ for $d>0$.
There is a smooth field satisfying (C1)--(C5) with
\[
 H(p,y)=\tfrac12|p|^2-W(y),\qquad 0\le W\le1,\qquad
 F(d)\asymp G(d)\quad(0<d<1).
\]
For $g\in\cG_K$ with $g(0)=\min g$ and every $0<d<1$,
\begin{equation}\label{03:lower-example}
 \PP\{(u_g^\eps-u_g)(0,1)\ge cd\}\ge \exp\big(-C[1+(Rd)^n]G(d)\big).
\end{equation}
In particular, for $G(d)=\exp(1-d^{-\alpha})$ on $(0,1]$, $\alpha>0$,
\[
 \PP\{c|\log\eps|^{-1/\alpha}\le (u_g^\eps-u_g)(0,1)
             \le C|\log\eps|^{-1/\alpha}\}\longrightarrow1 .
\]
\end{proposition}

\begin{proof}
Mark a unit intensity Poisson process $\{X_i\}$ in $\R^n$ independently
with $U_i$ of law $G$. Choose $0\le\phi\le1$ smooth, equal to one on
$\overline B_{1/8}$ and supported in $B_{1/4}$. Put
\[
 \mathcal I=\{i:|X_i-X_j|>6\text{ for all }j\ne i\},\qquad
 W(y)=1-\sum_{i\in\mathcal I}(1-U_i)\phi(y-X_i).
\]
The supports are disjoint, so $\|D^kW\|_\infty\le\|D^k\phi\|_\infty$
for $k\ge1$. The rule commutes with translations and uses only points
within distance $6+1/4$, giving dependence range $2(6+1/4)$.

Let $N_d(B)$ count all points in $B$ with $U_i\le d$. If the only
point in $B_7$ lies in $B_{1/8}$ and has mark at most $d$, then
$W(0)\le d$. Conversely, $\min_{\overline B_1}W\le d<1$ requires
$N_d(B_{5/4})\ge1$. Thus $c_*=0$ and
\begin{equation}\label{03:gf}
 c_nG(d)\le F(d)\le |B_{5/4}|G(d),\qquad
 c_n=|B_{1/8}|\exp(-|B_7|),\qquad 0<d<1 .
\end{equation}

To estimate the cost of crossing the gaps, choose a smooth
$0\le\psi\le1$ equal to one on $\overline B_{1/4}$ and supported in
$B_{1/2}$. Put
\[
 \Phi(y)=y-\sum_{i\in\mathcal I}\psi(y-X_i)(y-X_i),
 \qquad U=\bigcup_{i\in\mathcal I}\overline B_{1/4}(X_i).
\]
Then $\|\Phi-\mathrm{Id}\|_\infty\le1/2$, $\|D\Phi\|_\infty\le C$,
$D\Phi=0$ on $U$ and $W=1$ off $U$. Every subpath from $y$ to $z$
satisfies
\[
 \begin{aligned}
 |z-y|-1 &\le|\Phi(z)-\Phi(y)|
                  \le C\int_{\gamma\notin U}|\dot\gamma|\,ds,\\
 \int_\gamma\left(\tfrac12|\dot\gamma|^2+W(\gamma)\right)ds
       &\ge\sqrt2\int_{\gamma\notin U}|\dot\gamma|\,ds
           \ge c(|z-y|-1).
 \end{aligned}
\]
For $r=\max\{2,Rd\}$, Poisson thinning gives
\[
 \PP\{N_d(B_{r+1})=0\}=e^{-|B_{r+1}|G(d)}
 \ge e^{-|B_{3/2}| r^nG(d)} .
\]
On this event $W\ge d$ in $\overline B_r$. A path ending at zero
either stays there or travels distance $r$ after its last crossing
of the boundary. Since $g\ge g(0)=u_g(0,1)$,
\[
 (u_g^\eps-u_g)(0,1)\ge\eps\min\{Rd,c(r-1)\}\ge c'd .
\]
This proves \eqref{03:lower-example} since $r^n\le C(1+(Rd)^n)$.

For the exponential tail take $d=((n+1)|\log\eps|)^{-1/\alpha}$. Then
$[1+(Rd)^n]G(d)\to0$. The upper bound follows from
\eqref{03:gf} and Corollary~\ref{03:tail}.
\end{proof}

\subsection{Sharpness of (\ref*{03:rate}) on the line when \texorpdfstring{$F\equiv1$}{F = 1}}\label{03:free}

When $F\equiv1$, Corollary~\ref{03:tail} gives $|u_g^\eps-u_g|\le C_m\sqrt{\eps|\log\eps|}$.
Even with zero waiting cost everywhere, a single cone gives errors of
both signs at scale $\sqrt\eps$. At failure probability $O(\eps^m)$
both bounds are sharp at the same point.

\begin{example}\label{ex:line}
Let $\mathcal N$ be a Poisson process of unit intensity on $\R$.
Take $0\le\eta\in C_c^\infty((-1,1))$ of integral one and put
\[
 J(y)=\mathbf1_{\{\mathcal N([y-1,y+1])=0\}},\qquad
 \xi=\eta*(J-e^{-2}),\qquad \rho=1+\xi .
\]
Set
\[
 H(p,y)=\frac{p^2}{2\rho(y)^2},\qquad g(x)=4|x|,\qquad X_\eps=(u_g^\eps-u_g)(1,1).
\]
Then (C1)--(C5) hold, $F\equiv1$ and $h(p)=p^2/2$. For every $m>0$,
all sufficiently small $\eps$ and either choice of sign,
\[
 \PP\{\pm X_\eps\ge c\sqrt\eps\}\ge c'>0,\qquad
 \PP\{\pm X_\eps\ge c_m\sqrt{\eps|\log\eps|}\}\ge\eps^{m/2}.
\]
\end{example}

\begin{proof}
The field $\rho$ is stationary with dependence range four,
$1-e^{-2}\le\rho\le2$ and $\|\rho'\|_\infty\le\|\eta'\|_1$.
Since $\E J=e^{-2}$, we have $\E\rho=1$. Also $H(0,y)=\min_p H(p,y)=0$.
At energy $\mu>0$ the distance density is $\sqrt{2\mu}\,\rho(y)|q|$.
Integrating along an interval gives $\bar\sigma_\mu(q)=\sqrt{2\mu}|q|$,
so \eqref{03:K} yields $h(p)=p^2/2$.

Write $\Phi_\eps(x)=\int_0^x\rho(y/\eps)\,dy$ and $\Phi_0(x)=x$.
Since $L(q,y)=\rho(y)^2q^2/2$, the change of variable $x\mapsto\Phi_\eps(x)$
turns the action from $z$ to $1$ in unit time into
$\tfrac12|\Phi_\eps(1)-\Phi_\eps(z)|^2$.
For either $\Phi=\Phi_\eps$ or $\Phi_0$,
\[
 4|z|+\tfrac12|\Phi(1)-\Phi(z)|^2
 \ge\tfrac12\Phi(1)^2+4|z|-\Phi(1)|\Phi(z)|\ge\tfrac12\Phi(1)^2 .
\]
Both minima occur at $z=0$. With $Z_s=\int_0^s\xi(y)\,dy$ we obtain
\[
 X_\eps=\frac{\Phi_\eps(1)+1}{2}\,\eps Z_{1/\eps},\qquad
 \tfrac12\le\frac{\Phi_\eps(1)+1}{2}\le\tfrac32 .
\]
The field $\xi$ is the one in Theorem~\ref{04:lower} with $r=1$.
By \eqref{04:variance}, $(\E X_\eps^2)^{1/2}\asymp\sqrt\eps$.
The proof of \eqref{04:tail} works for either sign since
$\E(\pm Z_s)_+=\tfrac12\E|Z_s|$. The independent blocks used
after \eqref{04:lowerfixed} therefore give
\[
 \PP\{\pm Z_s\ge c\sqrt{as}\}\ge e^{-Ca}
 \qquad(1\le a\le c_0s).
\]
Take $s=1/\eps$ and use $a=1$ and $a=m|\log\eps|/(2C)$, respectively.
\end{proof}

\subsection{Necessity of a common minimizer in (C5)}\label{03:drift}

If $H(0,y)=0$ but the minimizing momentum varies with $y$, then
$F\equiv1$ in \eqref{03:law} no longer guarantees an algebraic rate
even at the vertex of a cone.

\begin{example}\label{ex:first-drift}
Take $v=W$ from Proposition~\ref{03:wells-prop} with $G(d)=\exp(1-1/d)$.
Set
\[
 H(p,y)=\tfrac12|p|^2-v(y)p_1,\qquad g(x)=|x|.
\]
Conditions (C1)--(C4) hold. The minimizer is $v(y)e_1$. Almost surely
\[
 c|\log\eps|^{-2}\le u_g^\eps(0,1)\le C|\log\eps|^{-2}
 \qquad\text{for all sufficiently small }\eps .
\]
\end{example}
\begin{proof}
Waiting costs $L(0,y)=v(y)^2/2$. For $d_r=\min_{\overline B_r}v$, count
marks in $B_{r+1}$ and use \eqref{03:gf} on $cr^n$ independent translates to get
\[
 \PP\{d_r\le d\}\le Cr^nG(d),\qquad
 \PP\{d_r>d\}\le e^{-cr^nG(d)}\quad(r\ge C,\ 0<d<1).
\]
Taking $d=1/(2n\log r)$ and $2/(n\log r)$, respectively, gives
summable probabilities on dyadic radii. Thus $d_r\asymp1/\log r$
almost surely by monotonicity.

By \eqref{03:action}, for all sufficiently large $V$,
\[
 u_g^\eps(0,1)=\inf_{\substack{\gamma(R)=0\\|\dot\gamma|\le V}} J(\gamma),
 \qquad J(\gamma)=\frac{|\gamma(0)|}{R}
   +\frac1{2R}\int_0^R|\dot\gamma+v(\gamma)e_1|^2\,ds .
\]
If $J\le1$, then $\int_0^R|\dot\gamma|\le R(1+\sqrt{2J})<3R$.
Integrating the first coordinate gives
\[
 d_{3R}\le\frac1R\int_0^R v(\gamma)\,ds
 \le\frac{|\gamma(0)|}R+\sqrt{2J}\le(1+\sqrt2)\sqrt J .
\]
For the upper bound, wait at a minimizer of $v$ in $\overline B_{\sqrt R}$
and return at unit speed. Thus
\[
 (1+\sqrt2)^{-2}d_{3R}^2\le u_g^\eps(0,1)
 \le\tfrac12d_{\sqrt R}^2+3R^{-1/2} .\qedhere
\]
\end{proof}

\filbreak
\subsection{Optimality of (\ref*{03:one-search})}\label{03:confidence}

The rate in \eqref{03:one-search} extends to any minimum of $g$.
The isolated wells show it is sharp at a single point, both for
constant data and for the cone $g(x)=|x|$.

For $\eps\le e^{-1}$ and $1\le a\le|\log\eps|$ write
\[
 I_\eps(a)=\inf_{0<d\le d_0}
 \left[d+\eps\left(\frac a{F(d)}\right)^{1/n}\right].
\]
\begin{corollary}\label{03:sharp-confidence}
Let $g\in\cG_K$ satisfy $g(0)=\min g$ and set $X_g^\eps=(u_g^\eps-u_g)(0,1)$.
For every $m>0$ and all sufficiently small $\eps$,
\[
 \begin{aligned}
 \PP\{X_g^\eps>C_m I_\eps(|\log\eps|)\}&\le\eps^m
                   &&\text{under (C1)--(C5)},\\
 \PP\{X_g^\eps\ge c_m I_\eps(|\log\eps|)\}&\ge\eps^{m/2}
                   &&\text{for the isolated wells}.
 \end{aligned}
\]
\end{corollary}

\begin{proof}
Choose $d$ with cost at most $2I_\eps(a)$ and let
$r=k(a/F(d))^{1/n}$, $k\ge k_0$. By Lemma~\ref{03:packing},
except on an event of probability at most $e^{-ck^n a}$, there is
a $z\in\overline B_r$ with $W(z)\le d$. For fixed $k$,
$\eps r\le2kI_\eps(|\log\eps|)\to0$, as is seen by testing any fixed $d$
and then sending $d\downarrow0$. In microscopic time $R$, travel
from $0$ to $z$ and back at unit speed, waiting at $z$ between trips.
Since $L$ is bounded at unit speed, \eqref{03:action} gives
\[
 0\le X_g^\eps\le d+C\eps r\le CkI_\eps(a).
\]
Take $a=|\log\eps|$ and $k$ large enough that $ck^n\ge m$.

For the reverse estimate fix $0<\delta<1/2$ and set
$d=\delta I_\eps(a)$. For small $\eps$, $d<d_0$, so
\[
 (1-\delta)I_\eps(a)\le\eps\left(\frac a{F(d)}\right)^{1/n},
 \qquad (Rd)^nG(d)\le C\delta^n a
\]
by \eqref{03:gf}. Thus \eqref{03:lower-example} yields
\[
 \PP\{X_g^\eps\ge c\delta I_\eps(a)\}
 \ge\exp[-C(1+\delta^n a)].
\]
For $a=|\log\eps|$ choose $\delta$ with $C\delta^n<m/4$.
For $a=1$ the same two estimates show that $I_\eps(1)$ is the
sharp order at any sufficiently small fixed failure probability.
\end{proof}

\addtocontents{toc}{\protect\GuideMark{\protect\GuideRate{randomvis}}}
\chapter[Second-order equations in random media\protect\BookmarkResult{Theorem D}]{Second-order equations in random media: \mbox{\GuideRate{randomvis}}}\label{ch:04}

\section{Introduction}

Suppose $H(p_0,y)=\min_p H(p,y)=c$ at every site $y$. The change
\[
 u^\eps\mapsto u^\eps-p_0\cdot x+ct,\qquad
 H(p,y)\mapsto H(p+p_0,y)-c
\]
sends $g$ to $g-g_{p_0}$ and leaves $u^\eps-u$ unchanged.
This change centers the quadratic bounds at zero and normalizes the
minimum value to zero, as in (D4)--(D5). Then $u_0^\eps=u_0=0$.
For Theorem~\ref{rate:randomvis} the estimates for $g_p$ must
remain uniform as $p\to0$.

Let $n\ge1$. The jointly measurable field $H(p,y,\omega)$ is stationary
in law under all translations of $y$. For Borel $U\subset\R^n$, write
\[
   \mathcal F(U)=\sigma\{H(p,y,\cdot):p\in\R^n,\ y\in U\}.
\]
Assume that for some $\ell>0$ and all Borel sets $U,U'$,
\begin{equation}\label{04:range}
 \dist(U,U')>\ell
 \quad\Longrightarrow\quad
 \mathcal F(U)\ \text{and}\ \mathcal F(U')\ \text{are independent}.
\end{equation}
On a single event of probability one, $H$ is continuous in $(p,y)$,
convex in $p$ and satisfies, for all $p,y$ and deterministic
$0<\lambda\le\Lambda<\infty$,
\begin{equation}\label{04:quadratic}
 H(0,y)=\min H(\cdot,y)=0,\qquad
 \tfrac{\lambda}{2}|p|^2\le H(p,y)\le\tfrac{\Lambda}{2}|p|^2 .
\end{equation}
These bounds allow affine segments away from the common minimizer.
The microscopic and effective equations are
\begin{equation}\label{04:pde}
 \begin{aligned}
 u_t^\eps-\tfrac{\eps}{2}\Delta u^\eps+H(Du^\eps,x/\eps)&=0,
 &u^\eps(\cdot,0)&=g,\\
 u_t+h(Du)&=0, &u(\cdot,0)&=g.
 \end{aligned}
\end{equation}
We suppress the environment in the notation for solutions.
Expectations $\E$ and probabilities $\PP$ refer to the field.

Armstrong and Cardaliaguet \cite[Theorem~3]{ACvis} proved algebraic
rates under a common minimum condition. Under \eqref{04:quadratic} we
estimate the error uniformly over a Lipschitz ball.

\begin{theorem}\label{04:main}
There is a deterministic finite convex $h$ such that
\begin{equation}\label{04:mean}
 h(p)=-\lim_{s\to\infty}\frac{\E u_p^1(0,s)}{s},\qquad
 \tfrac{\lambda}{2}|p|^2\le h(p)\le\tfrac{\Lambda}{2}|p|^2 .
\end{equation}
The limit is locally uniform in $p$. For $g\in\cG_K$ both Cauchy
problems in \eqref{04:pde} have unique continuous viscosity solutions
with bounded increments from $g$ on finite time strips.

Fix $D,T,K>0$. There is a constant $C=C(D,T,K,n,\lambda,\Lambda,\ell)$
such that for each $0<\eps\le1/2$ and $a\ge0$, on an event of
probability at least $1-Ce^{-a}$,
\begin{equation}\label{04:rate}
 \sup_{g\in\cG_K}\ \sup_{B_D\times[0,T]}
          |u_g^\eps-u_g|\le C\sqrt{\eps(1+|\log\eps|+a)} .
\end{equation}
\end{theorem}

\smallskip\noindent\emph{Idea of the proof.}
Quadratic bounds on $H$ give $g_p-u_p^1\asymp |p|^2s$.
At energy $\mu\asymp |p|^2>0$ the change of variables
\[
 X=\sqrt\mu\,y,\qquad \tau=\mu s,\qquad
 \partial_s-\tfrac12\Delta_y=\mu(\partial_\tau-\tfrac12\Delta_X)
\]
preserves the diffusion coefficient and changes the dependence
range from $\ell$ to $\sqrt\mu\,\ell$. We subtract the linear part
of the cost of reaching a half-space to obtain a local corrector.
The corrected plane solves the equation inside a cube. A barrier
controls the boundary error, giving plane estimates uniform as
$p\to0$. For the lower bound we smooth
the minimum of planes. For the upper bound we average over cone
vertices. In both comparisons convexity leaves a diffusion error
that we balance against the cost of smoothing.

The examples in Section~\ref{04:example} give sharpness for a fixed
cone at failure probability $\eps^m$. They also show that dropping
either (D4) or (D5) can rule out every algebraic rate, even for
linear or constant initial data.

\section{Elliptic and parabolic gradient estimates}\label{04:gradient-prep}

We first work with smooth Hamiltonians. In addition to
\eqref{04:range} and \eqref{04:quadratic}, assume for now that
\begin{equation}\tag{S}\label{04:smooth}
 \|H\|_{C^3(\overline B_M\times\R^n)}\le A_M\quad(M>0),\qquad
 D^2_{pp}H\ge\nu I
\end{equation}
for deterministic $A_M<\infty$ and $\nu>0$. The constants in
\eqref{04:rate} will be independent of $A_M$ and $\nu$.
Section~\ref{04:approx} constructs approximations preserving the
common minimum and the quadratic bounds up to fixed constants.

\subsection{Elliptic estimates by rescaling to unit energy}

For $\xi\in\partial_p H(p,y)$, convexity and \eqref{04:quadratic} give
\begin{equation}\label{04:growth}
 p\cdot\xi\ge H(p,y)\ge\tfrac\lambda2 |p|^2,\qquad
 |\xi|\le 2\Lambda|p| .
\end{equation}
For the second bound test the supporting plane at $p+|p|\xi/|\xi|$
when $p,\xi\ne0$. At $p=0$ the upper quadratic bound forces $\xi=0$.
At energy $\mu>0$ the rescaled Hamiltonian and its convex dual are
\begin{equation}\label{04:scaled}
 \begin{aligned}
 H_\mu(p,X)&=\mu^{-1}H(\sqrt\mu\,p,X/\sqrt\mu),\\
 L_\mu(q,X)&=\mu^{-1}L(\sqrt\mu\,q,X/\sqrt\mu).
 \end{aligned}
\end{equation}
Both \eqref{04:quadratic} and \eqref{04:growth} are invariant under
this rescaling. Although $D_XH_\mu$ can grow as $\mu\downarrow0$,
the gradient estimate uses only the two quadratic bounds.

\begin{lemma}\label{04:gradient}
Let $f\in C^2(B_{4r}(y))$ solve
\[
 -\tfrac12\Delta f+J(Df,\cdot)=F,\quad |F|\le A,\quad
 \tfrac\lambda2|p|^2\le J(p,\cdot)\le\tfrac\Lambda2|p|^2 .
\]
If $Ar^2\le1$, then $|Df(y)|\le C/r$, with $C=C(n,\lambda,\Lambda)$.
In the whole space this gives $\|Df\|_\infty\le C\sqrt A$.
For the weaker inequality
$|\Delta f|\le A+B|Df|^2$ in $B_2$, the bound on $|Df(0)|$ depends
only on $n,A,B$ and $\osc_{B_2} f$.
\end{lemma}

\begin{proof}
Rescale $f$ to $f(y+r\,\cdot)$. The Hamiltonian becomes
$r^2J(p/r,y+r\,\cdot)$ and the forcing has norm at most $Ar^2$.
We may take $y=0$, $r=1$, $A\le1$. For $b>0$,
\[
 \Delta e^{-bf}=b e^{-bf}\big(b|Df|^2-2J(Df,\cdot)+2F\big).
\]
Put $U=e^{-\lambda f}$, $Z=e^{-\Lambda f}$ and $\theta=\lambda/\Lambda$. Then
\[
 \Delta U\le2\lambda U,\qquad
 \Delta Z\ge-2\Lambda Z,\qquad U=Z^\theta .
\]
Choose $0<\rho<1$ so that $3\rho\sqrt{2\lambda}\le\pi/3$.
In the extra variable $s$ the functions
\[
 U(x)\cos(\sqrt{2\lambda}\,s),\qquad
 Z(x)e^{\sqrt{2\Lambda}\,s}
\]
are respectively superharmonic and subharmonic on
$B_4\times(-3\rho,3\rho)$. The ball mean
inequalities in $\R^{n+1}$ give, for $\rho\le r_1<r_2\le3\rho/2$,
\begin{equation}\label{04:iteration}
 \rho^{-n}\int_{B_{3\rho/2}}\! U\le C\inf_{B_\rho}U,\qquad
 \sup_{B_{r_1}} Z\le C(r_2-r_1)^{-n}\int_{B_{r_2}}\!Z .
\end{equation}
A ball of radius $3\rho$ centered at $(x,0)$, $|x|\le\rho$,
contains $B_{3\rho/2}\times[-\rho,\rho]$ and the cosine stays at least
$1/2$ on the ball. For the second bound use radii $r_2-r_1$.

Let $Z_j=\sup_{B_{3\rho/2-\rho2^{-j-1}}}Z$ and
$I=\rho^{-n}\int_{B_{3\rho/2}}U$. From \eqref{04:iteration},
\[
 Z_j\le C2^{n(j+2)} I Z_{j+1}^{1-\theta}.
\]
Since $Z$ is positive and continuous on $\overline B_{3\rho/2}$,
\[
 \log Z_0\le
 \sum_{j=0}^{k-1}(1-\theta)^j
    \big[\log(CI)+n(j+2)\log 2\big]+(1-\theta)^k\log Z_k
 \ \xrightarrow[k\to\infty]{}\ C'+\theta^{-1}\log I .
\]
Hence
\[
 \sup_{B_\rho}Z\le C I^{1/\theta}
 \le C(\inf_{B_\rho} U)^{1/\theta}=C\inf_{B_\rho}Z,
 \qquad \osc_{B_\rho} f\le C.
\]

It remains to prove the bound with prescribed oscillation. Suppose
$|\Delta f_j|\le A+B|Df_j|^2$, $\osc_{B_2}f_j\le C_0$ and
$|Df_j(0)|\to\infty$. Maximize $(1-|x|)|Df_j(x)|$ over $\overline B_1$
at $x_j$. Put $M_j=|Df_j(x_j)|$ and
\[
 w_j(z)=f_j(x_j+z/M_j)-f_j(x_j).
\]
On $B_{(1-|x_j|)M_j/2}$, whose radius tends to infinity,
\[
 |w_j|\le C_0,\quad |Dw_j|\le2,\quad |Dw_j(0)|=1,\quad
 |\Delta w_j|\le A/M_j^2+B|Dw_j|^2.
\]
Interior $W^{2,n+1}$ estimates for the Laplacian give
subsequential convergence in $C^1_{\rm loc}$ to a bounded $w$ with
$|Dw(0)|=1$. For $b\ge\max(1,B)$,
\[
 \Delta e^{\pm b w_j}\ge -b e^{bC_0}A/M_j^2,\qquad
 \Delta e^{\pm b w}\ge0
\]
in distributions. Each $W_\pm=\sup_{\R^n}e^{\pm bw}-e^{\pm bw}$ is
nonnegative and superharmonic with infimum zero. For $R>2|x|$,
$B_R\subset B_{3R/2}(x)$, so
\[
 0\le \limsup_{R\to\infty}\frac{1}{|B_R|}\int_{B_R}W_\pm
 \le (3/2)^n W_\pm(x).
\]
Taking the infimum over $x$ gives
$\lim_{R\to\infty}|B_R|^{-1}\int_{B_R}(W_++W_-)=0$.
If $\inf w<\sup w$, then
\[
 \min_{\inf w\le t\le\sup w}
   (e^{b\sup w}-e^{bt}+e^{-b\inf w}-e^{-bt})>0 ,
\]
contradicting the limit of the sum of the means. Thus $w$ is
constant, contrary to $|Dw(0)|=1$. For the first assertion apply
this bound to $f(\rho\,\cdot/2)$, since
$|\Delta f|\le2+\Lambda|Df|^2$ after rescaling. In the whole
space take $r=A^{-1/2}$ for $A>0$ and let $r\to\infty$ for $A=0$.
\end{proof}

\subsection{Parabolic estimates by comparison of time translates}

For a smooth $f$ with bounded uniformly continuous first and second
derivatives set
\[
 D_f=\tfrac12\|\Delta f\|_\infty+\tfrac{\Lambda}{2}\|Df\|_\infty^2 .
\]
The unit-scale solution $U=S_s^1 f$ satisfies
\begin{equation}\label{04:semibounds}
 |U(y,s)-f(y)|\le sD_f,\qquad
 |U_s|\le D_f,\qquad |DU|\le C\sqrt{D_f}\quad(s>0).
\end{equation}
Here and below unbounded initial profiles have at most linear growth
and the increment over the initial datum stays bounded on finite strips.

To construct $U$, replace $H(p,y)$ by $H(\pi_M(p),y)$, where $\pi_M$
is smooth, equals the identity on $B_M$, vanishes off $B_{2M}$ and
satisfies $|\pi_M|\le2M$. Use the Gaussian convolution $G_s$
of \eqref{02:heat} on $\R^n$. For $W=U-f$ we obtain
\[
 W(s)=\int_0^s G_{s-r}
 \left[\tfrac12\Delta f-H(\pi_M(Df+DW(r)),\cdot)\right]\,dr .
\]
Denote the right side by $\mathcal T W$. Since
$\|DG_r\|_1\le C r^{-1/2}$, on $\R^n\times[0,s]$ we have
\[
 \|(\mathcal T W-\mathcal T W',D\mathcal T W-D\mathcal T W')\|_\infty
 \le C_M(s+2\sqrt s)\|DW-DW'\|_\infty .
\]
Choose $s$ so that the coefficient is less than one. Successive
approximations on intervals of this length give a measurable
solution, with $DU$ uniformly continuous in time on finite strips.
We also have
\[
\|DG_s(\cdot+z)-DG_s\|_1
     \le C_\alpha |z|^\alpha s^{-(1+\alpha)/2},\qquad
\|DG_{s+r}-DG_s\|_1\le C\min(s^{-1/2},rs^{-3/2}).
\]
Since $\int_0^s\min(r^{-1/2},a r^{-3/2})\,dr\le4\sqrt a$,
$DU$ is H\"older continuous in space and time for $s>0$.
Restart the integral equation for $U$ at a positive time. For
$F=H(\pi_M(DU),\cdot)$ and $0<\alpha<1$,
\[
|D^2G_r F(y)|
\le\int_{\R^n}|D^2G_r(z)|\,|F(y-z)-F(y)|\,dz
 \le C[F]_{C^\alpha}r^{-1+\alpha/2}.
\]
This integrable bound gives continuous second derivatives, and
the equation gives $U_s$.

For $M>\|Df\|_\infty$, $f\pm sD_f$ are barriers. The difference
of two classical solutions satisfies a linear equation with bounded
drift, so comparison follows by adding $\eta e^{Cs}(1+|y|^2)$ to
a supersolution and letting $\eta\downarrow0$. Comparing time translates,
\[
 \|U(\cdot,s+r)-U(\cdot,s)\|_\infty
 \le\|U(\cdot,r)-f\|_\infty\le rD_f .
\]
Up to the first time $\|DU\|_\infty$ reaches $M$ the truncation is
inactive. On every such time slice Lemma~\ref{04:gradient} gives
\[
 -\tfrac12\Delta U+H(DU,\cdot)=-U_s,\qquad
 \|DU\|_\infty\le C\sqrt{\|U_s\|_\infty}\le C\sqrt{D_f}.
\]
Taking $M>1+\|Df\|_\infty+C\sqrt{D_f}$ excludes a first exit by
continuity and proves \eqref{04:semibounds}.

For a Lipschitz $f$ let $f_j$ be smooth convolutions converging
uniformly to $f$. Contraction and stability give a viscosity solution
$U$ with bounded increments on finite strips,
\[
 \sup_{0\le s\le T}\|S_s^1f_j-S_s^1f_k\|_\infty
 \le\|f_j-f_k\|_\infty,\qquad U(\cdot,s)=\lim_j S_s^1 f_j .
\]
For uniqueness write $U_j=S_s^1 f_j$. If $0<\eta\le1$, put
\[
 \Phi(y,s)=\eta\big(\sqrt{1+|y|^2}+Cs\big)+\eta/(T-s).
\]
For $C>n/2+2\Lambda(1+\|DU_j\|_\infty)$, \eqref{04:growth} gives
\[
 \Phi_s-\tfrac12\Delta\Phi
 -|H(DU_j\pm D\Phi,y)-H(DU_j,y)|
 \ge\eta/(T-s)^2 .
\]
Thus any solution $v$ in the stated class satisfies
\[
 U_j-\|f_j-f\|_\infty-\Phi
 \le v\le U_j+\|f_j-f\|_\infty+\Phi .
\]
A violation would give an interior contact since the increments
are bounded and $\Phi$ diverges at infinity and at $s=T$.
Let $\eta\downarrow0$ and then $j\to\infty$. Each time slice
of $U$ is a uniform limit of Lipschitz functions. The same
argument on this class gives uniqueness after a time shift.
Thus $S^1$ is a semigroup and inherits comparison, contraction
and invariance under addition of constants.

\subsection{Smooth approximation preserving the common minimum}\label{04:approx}

We now construct the smooth fields used in the proof and establish
stability of their evolutions. Suppose only \eqref{04:range},
\eqref{04:quadratic}, continuity and convexity in $p$.

\smallskip\noindent\emph{The Hamiltonians.}
Convolve $H$ in both variables with even smooth probability kernels
supported in $B_r$, $0<r\le1$, to obtain $G_r$. Then
\[
 \tfrac{\lambda}{2}|p|^2\le G_r(p,y)
 \le\tfrac{\Lambda}{2}(|p|^2+r^2).
\]
The convolution may move the minimum. To keep it at zero, let
$Q(p)=\lambda|p|^2/4$ and let $\Phi_r$ be the convolution of $s_+$
with an even smooth probability density supported in $[-r^2,r^2]$.
For $B=2+\Lambda/2$ put
\[
 H^r(p,y)=Q(p)+\Phi_r\big(G_r(p,y)-Br^2-Q(p)\big)+\tfrac r2|p|^2 .
\]
Since $0\le\Phi_r'\le1$ and $\Phi_r''\ge0$, the first two terms
form a smooth convex maximum of $Q$ and $G_r-Br^2$. The second
term vanishes near zero. Using $\Phi_r(s)\le(s+r^2)_+$ gives
\[
 \tfrac{\lambda}{4}|p|^2\le H^r(p,y)\le
 \tfrac{\Lambda+1}{2}|p|^2,\qquad D^2_{pp}H^r\ge r I .
\]
Thus \eqref{04:smooth} holds for each $r$, with derivative bounds
on momentum balls obtained by differentiating the kernels.
The construction commutes with spatial translations and uses only
the field within distance $r$, so $H^r$ is stationary with dependence
range at most $\ell+2r$. Almost surely $G_r\to H$ locally uniformly.
Since $H\ge Q$, the same holds for $H^r$.

\smallskip\noindent\emph{The evolutions.}
Fix $\eps>0$. For a smooth datum $f$ as in \eqref{04:semibounds},
write $U_r$ for the microscopic solution with Hamiltonian $H^r$.
Apply \eqref{04:semibounds} to $f(\eps\,\cdot)/\eps$ at unit scale.
The gradients, time derivatives and increments from $f$ on finite
strips are bounded independently of $r$. By compactness and viscosity
stability, each locally uniform limit solves \eqref{04:pde} with
Hamiltonian $H$ and datum $f$.

For uniqueness let $V$ be any such solution with bounded increments
on $\R^n\times[0,T]$. Put $M=1+\sup_r\|DU_r\|_\infty$ and
\[
 e_r(R)=\sup_{|p|\le M,\ |y|\le R/\eps}|H^r(p,y)-H(p,y)|.
\]
By \eqref{04:growth}, for $0<\theta<1$ and $A>n\eps/2+2\Lambda M$,
\[
 U_r(x,t)\ \pm\ \big[\theta(\sqrt{1+|x|^2}+At)+t e_r(R)\big]
\]
are classical upper and lower barriers on $B_R\times[0,T]$.
Choose $R$ large enough for both boundary inequalities against $V$,
uniformly in $r$. Send $r\downarrow0$ and then $\theta\downarrow0$.
This proves uniqueness and $U_r\to V$ locally uniformly.

For Lipschitz data take smooth convolutions and use contraction.
The same barriers with the uniform initial error added on each
side give uniqueness. Each time slice is a uniform limit of
Lipschitz functions by the gradient bound for smooth data.
Comparison extends to this class by uniform approximation, so time
translation gives the semigroup property.

For fixed $\eps$, if $f_j\to f$ locally uniformly with a common
Lipschitz bound, then $S_s^\eps f_j\to S_s^\eps f$ locally uniformly
in space and time. Indeed, after mollification at any fixed scale,
\eqref{04:semibounds} gives equicontinuity uniformly in $j$, also
in the limit $r\downarrow0$. Contraction removes the mollification.
By \eqref{tr:slice} each subsequential limit has bounded increments,
so stability and uniqueness identify it. All these assertions hold
on the same event of probability one.

\section{The exterior Dirichlet problem at unit energy}\label{04:exterior}
Fix $\mu>0$ and use $H_\mu$ from \eqref{04:scaled}.
We assume \eqref{04:smooth} until the limiting argument at the end of
Section~\ref{04:plane-stage}. The rescaled field still satisfies
$D^2_{pp}H_\mu\ge\nu I$. Its dependence range is $\sqrt\mu\,\ell$. In particular, for $0<\mu\le\mu_0$ all
these ranges are bounded by $\sqrt{\mu_0}\,\ell$. For a closed
target $S$ we consider the problem
\begin{equation}\label{04:metric}
 -\tfrac12\Delta m_S+H_\mu(Dm_S,X)=1 \quad\text{in }\R^n\setminus S,
 \qquad m_S=0 \quad\text{on }S .
\end{equation}
The dependence of $m_S$ on $H_\mu$ is understood. We choose the maximal
subsolution so that comparison across an intermediate target will
hold in both directions.

\begin{proposition}\label{04:metricprop}
Let $S$ be a nonempty compact union of closed unit balls or a closed
half-space. There is a solution $m_S$ of \eqref{04:metric}, locally
$C^{2,\alpha}$ off $S$, maximal among all upper semicontinuous global
subsolutions of the inequality at level one that are nonpositive on
$S$. For constants depending only on $n,\lambda,\Lambda$,
\begin{equation}\label{04:distance}
 c(\dist(X,S)-1)\le m_S(X)\le M_0\dist(X,S),\qquad
 m_S\ge0,\qquad \Lip m_S\le M_0 .
\end{equation}
For compact targets, $m_S$ depends only on the field off $S$,
continuously for locally uniform convergence of the field within
the class with the stated bounds at fixed $\mu$. Also
\begin{equation}\label{04:target}
 \|m_S-m_{S'}\|_\infty\le M_0 d_H(S,S')
\end{equation}
for any two such targets at finite Hausdorff distance.
\end{proposition}

\subsection{Comparison and regularity on bounded domains}

Taking the convex dual of \eqref{04:quadratic} and using
\eqref{04:growth} gives
\begin{equation}\label{04:dual}
 \frac{|q|^2}{2\Lambda}\le L_\mu(q,X)\le\frac{|q|^2}{2\lambda},
 \quad D_pH_\mu(p,X)=q\ \Longrightarrow\ |p|\le 2|q|/\lambda .
\end{equation}
For $|q|\le V$, both maximizers in the comparison of
$L_\mu(q,X)$ and $L_\mu(q,Y)$ have norm at most $2V/\lambda$. Hence
\[
 |L_\mu(q,X)-L_\mu(q,Y)|
 \le\sup_{|p|\le 2V/\lambda}|H_\mu(p,X)-H_\mu(p,Y)|
 \le C_{V,\mu}|X-Y|.
\]
Thus $H_\mu^V(p,X)=\sup_{|q|\le V}\{p\cdot q-L_\mu(q,X)\}$ is
$V$-Lipschitz in $p$ and $C_{V,\mu}$-Lipschitz in $X$.
For $|p|\le V/(2\Lambda)$ we may take $q=D_pH_\mu(p,X)$, so
\begin{equation}\label{04:trunc}
 0\le H_\mu^V\le H_\mu,\qquad H_\mu^V(p,X)=H_\mu(p,X)\quad (|p|\le V/(2\Lambda)).
\end{equation}

To prove comparison for the truncated operator on a bounded open set
$O$, let $w$ and $\widetilde w$ be bounded upper and lower
semicontinuous sub- and supersolutions, respectively, at level one,
ordered on the boundary. For $B\ge1+\|w\|_\infty$, set
\[
 w^\delta(X)=\max_{Y\in\overline O}
       \{w(Y)-|X-Y|^2/(2\delta)\},\qquad r_\delta=2\sqrt{B\delta}.
\]
At a maximizer $Y$, $|X-Y|^2\le4B\delta$. If $\phi$ touches
$w^\delta$ from above at $X$ and $\dist(X,\partial O)>r_\delta$,
then $Z\mapsto\phi(X+Z-Y)+|X-Y|^2/(2\delta)$ touches $w$ from
above at $Y$. For each constant $|q|\le V$ this gives
\[
 -\tfrac12\Delta w^\delta+q\cdot Dw^\delta
       \le 1+L_\mu(q,X)+C_{V,\mu}r_\delta .
\]
To pass to distributions, consider
$-\Delta w_0/2+q\cdot Dw_0\le F$ with $w_0,F$ continuous.
Substitute $w_0=e^{q\cdot X}w_1$ to obtain
$\Delta w_1\ge |q|^2w_1-2e^{-q\cdot X}F=:f$.
Let $\mathcal M_r$ denote the spherical mean. Comparison
with the harmonic extension after subtracting a quadratic of Laplacian
$\inf_{B_r(X)} f$ gives
\begin{equation}\label{04:meanlap}
 2nr^{-2}(\mathcal M_r w_1-w_1)(X)\ge\inf_{B_r(X)}f.
\end{equation}
For $0\le\zeta\in C_c^\infty$ in the interior, self-adjointness
of $\mathcal M_r$ and Taylor's formula give
\[
 \int f\zeta
 =\lim_{r\downarrow0}\int\zeta(X)\inf_{B_r(X)}f\,dX
 \le\lim_{r\downarrow0}\int w_1\,\frac{2n(\mathcal M_r\zeta-\zeta)}{r^2}
 =\int w_1\Delta\zeta .
\]
Multiplying back by $e^{q\cdot X}$ proves the distributional
inequality for $w_0=w^\delta$.

Convolve $w^\delta$ with a smooth probability kernel of radius
$\delta^2$. The convolution $W^\delta$ differs from $w^\delta$ by
$O(\delta)$ since $\Lip w^\delta\le\diam(O)/\delta$ on $O$.
Taking the supremum over $q$ after convolution gives, at depth
greater than $r_\delta+\delta^2$,
\[
 -\tfrac12\Delta W^\delta+H_\mu^V(DW^\delta,X)
 \le1+C_{V,\mu}(r_\delta+\delta^2).
\]
For $0<\theta<1$ set $\Phi=\theta W^\delta-(1-\theta)B$. By convexity,
\[
 -\tfrac12\Delta\Phi+H_\mu^V(D\Phi,X)
 \le\theta[1+C_{V,\mu}(r_\delta+\delta^2)]<1
\]
for small $\delta$. At an interior maximum of $\Phi-\widetilde w$
a translate of $\Phi$ would contradict the supersolution inequality.
If $X_\delta$ on the inner boundary tends to $X\in\partial O$,
the corresponding maximizers tend to $X$, so
\[
 \limsup_{\delta\downarrow0}(\Phi-\widetilde w)(X_\delta)
 \le\theta w(X)-(1-\theta)B-\widetilde w(X)\le0.
\]
As $w^\delta\ge w$, letting $\delta\downarrow0$ and
$\theta\uparrow1$ proves comparison.

\begin{lemma}\label{04:ellreg}
A locally Lipschitz viscosity solution of
$-\Delta w/2+J(Dw,X)=F$ for locally Lipschitz $J$ and locally
H\"older $F$ is locally $C^{2,\alpha}$ for some $\alpha>0$.
\end{lemma}

\begin{proof}
On each interior ball let $M$ bound $\Lip w$. All test slopes
have length at most $M$, so \eqref{04:meanlap} applied to both
signs gives, in distributions,
\[
 |\Delta w|\le2\big(\sup_{|p|\le M}|J(p,\cdot)|+\|F\|_\infty\big).
\]
Interior estimates give $w\in W^{2,k}_{\rm loc}$ for $1<k<\infty$,
hence $w\in C^{1,\alpha}_{\rm loc}$ for $0<\alpha<1$. Every contact
gradient now equals $Dw$. Applying \eqref{04:meanlap} again yields
\[
 \Delta w=2(J(Dw,\cdot)-F)\quad\text{in distributions}.
\]
The right side is locally H\"older continuous. Interior Schauder
estimates give the assertion.
\end{proof}

\subsection{The maximal exterior solution: Perron's method}

\begin{proof}[Proof of Proposition~\ref{04:metricprop}]
For compact $S$, take $R$ so large that $S\subset B_{R-2}$.
On $O=B_R\setminus S$ impose zero boundary data and use $H_\mu^V$.
Zero is a subsolution.
At each boundary point a closed unit ball in $O^c$ is tangent to $O$.
For its center $Y$ and $w(X)=C(|X-Y|-1)$, choose $C$ and then $V$
so that $V\ge2\Lambda C$ and
\[
 -\tfrac12\Delta w+H_\mu^V(Dw,X)
 \ge-\tfrac{n-1}{2}C+\tfrac\lambda2 C^2\ge1 .
\]
Comparison bounds the supremum $w_{R,V}$ of bounded subsolutions
with nonpositive trace by
\begin{equation}\label{04:boundary}
 0\le w_{R,V}(X)\le C\dist(X,\partial O).
\end{equation}
For the upper bound take a ball at a nearest boundary point.
At a strict upper contact with the upper envelope $w_{R,V}^*$,
maximizing the test difference for a sequence of competitors gives
contacts converging to the given one. Thus $w_{R,V}^*$ is a
subsolution. It has zero trace by \eqref{04:boundary}, so it
belongs to the family and $w_{R,V}^*=w_{R,V}$.

Write $w=w_{R,V}$. If a lower test $\phi$ of $w_*$ at $X_0$ had
residual strictly below one, subtract $|X-X_0|^4$ from $\phi$.
For some $r,\eta>0$ we would have
\[
 -\tfrac12\Delta\phi+H_\mu^V(D\phi,X)<1\ \text{in }B_r(X_0),
 \qquad \phi+2\eta\le w_*\ \text{on }\overline B_r(X_0)\setminus B_{r/2}(X_0).
\]
The maximum of $w$ and $\phi+\eta$ in this ball, extended by $w$
outside, is an admissible subsolution. At points $X_j\to X_0$
with $w(X_j)\to w_*(X_0)=\phi(X_0)$ it exceeds $w$ for large $j$,
a contradiction. Comparison now gives $w=w_*$.

On $O\cap(O-z)$ the translate $w(\cdot+z)$ has residual at most
$1+C_{V,\mu}|z|$. Dividing by this bound yields a subsolution by
convexity. On the boundary either $w(X+z)=0$ or
$w(X+z)\le C|z|$ by \eqref{04:boundary}. Hence
\[
 \frac{w(X+z)}{1+C_{V,\mu}|z|}-C|z|\le w(X).
\]
Reversing the translation gives
\[
 |w(X+z)-w(X)|\le (C+C_{V,\mu}\|w\|_\infty)|z|.
\]
Lemma~\ref{04:ellreg} gives interior classical regularity.

For $d=\dist(X,\partial O)<1$, set $w_d(Z)=w(X+dZ)/d$ on $B_{1/2}$.
By \eqref{04:boundary} and \eqref{04:trunc},
\[
 0\le w_d\le 3C/2,\qquad
 |\Delta w_d|\le 2d+d\Lambda|Dw_d|^2 .
\]
Apply the last part of Lemma~\ref{04:gradient} to $w_d(\cdot/4)$.
For $d\ge1$ apply it to $w(X+\cdot/4)$, using $\osc_Ow\le2CR$.
This gives
\[
 |Dw(X)|\le
 \begin{cases}
 C(n,\lambda,\Lambda), & d<1,\\
 C(n,\lambda,\Lambda,R), &d\ge1 .
 \end{cases}
\]
Choose $V$ larger than $2\Lambda$ times both bounds. By
\eqref{04:trunc} the equation now holds with $H_\mu$.
For $d\ge1$ apply the first part of Lemma~\ref{04:gradient}
with $r=1/4$ and $A=1$. Thus $|Dw|\le M_0(n,\lambda,\Lambda)$
throughout $O$. The zero extension has the same Lipschitz bound
by restriction to segments. Denote it by $w_R$.

For $R'>R$ use a common $V>2\Lambda M_0$ in the smaller domain.
Comparison and the zero extensions give
\[
 0\le w_R\le w_{R'}\le M_0\dist(\cdot,S),\qquad
 w_R\uparrow m_S\quad\text{locally uniformly}.
\]
The limit solves \eqref{04:metric} by stability. Lemma~\ref{04:ellreg}
gives its interior regularity. At an upper contact on $S$,
$\phi\ge m_S\ge0=\phi(X)$ locally. Hence $D\phi(X)=0$ and
$D^2\phi(X)\ge0$, proving the global subsolution inequality.
For $d=\dist(X,S)>0$ use in $B_d(X)$ the subsolution
\[
 Y\longmapsto c\big(d-\sqrt{1+|Y-X|^2}\big),\qquad
 \tfrac n2 c+\tfrac{\Lambda}{2}c^2<1 .
\]
On the boundary this function is negative. Its gradient has norm
at most $c$ and its Laplacian is at least $-nc$. Comparison
gives $m_S(X)\ge c(d-1)$ and thus $m_S(X)\to\infty$ as $|X|\to\infty$.

Let $w$ be any global subsolution nonpositive on $S$. Replace $w$ by
$\max\{w,0\}$, which is still a subsolution since $H_\mu(0,X)=0$.
To compare it without a growth hypothesis, put
\[
 \psi_b(s)=s-\nu^{-1}\log(1+b e^{\nu s})
                  +\nu^{-1}\log(1+b),\qquad b>0 .
\]
This function is bounded above, $\psi_b(0)=0$ and, with
$\theta=\psi_b'\in(0,1)$,
\[
 -\psi_b''=\nu\theta(1-\theta),\qquad
 H_\mu(\theta p,X)\le\theta H_\mu(p,X)
                     -\tfrac{\nu}{2}\theta(1-\theta)|p|^2 .
\]
At an upper contact of $\psi_b(w)$ by $\phi$ let $v=\psi_b^{-1}(\phi)$.
Then $v$ touches $w$ from above and, with $\theta=\psi_b'(v)$,
\[
 \begin{aligned}
 -\tfrac12\Delta\phi+H_\mu(D\phi,X)
 &\le\theta\big(-\tfrac12\Delta v+H_\mu(Dv,X)\big)\\
 &\quad-\tfrac12\big(\psi_b''(v)+\nu\theta(1-\theta)\big)|Dv|^2
 \le\theta .
 \end{aligned}
\]
Since $\sup\psi_b<\infty$, $\psi_b(w)\le m_S$ on sufficiently large
spheres. Compare in the bounded exterior with $V>2\Lambda M_0$,
using $H_\mu^V\le H_\mu$ for the subsolution. As $b\downarrow0$,
$\psi_b(w)\uparrow w$ for $w\ge0$. Only this comparison uses $\nu$.
The limit $b\downarrow0$ is taken for each fixed field, so $\nu$
does not enter \eqref{04:distance}.

Conversely, if $v\ge0$ is a supersolution off $S$, then
$(1-\eta)w_R$ has residual at most $1-\eta$ and vanishes on
$\partial O$. A positive maximum against $v$ is impossible. Thus
\[
 v\ge (1-\eta)w_R
 \quad\overset{\eta\downarrow0}{\Longrightarrow}\quad v\ge w_R
 \quad\overset{R\to\infty}{\Longrightarrow}\quad v\ge m_S .
\]
The two comparisons identify $m_S$ from the exterior field alone.
For locally uniformly converging fields the corresponding metrics
have a common Lipschitz bound and vanish on $S$. By stability,
each locally uniform subsequential limit is a nonnegative solution
off $S$ with zero trace. The two comparisons force it to equal $m_S$.

For $|e|=1$ write $\Pi_r=\Pi_{e,r}=\{X:X\cdot e\le r\}$. To treat
$\Pi_0$, take
\[
 S_j=(\overline B_j\cap\{X\cdot e\le-1\})+\overline B_1,\qquad j\ge2.
\]
The sets increase to $\Pi_0$. Maximality gives
$m_{S_{j+1}}\le m_{S_j}$, so the common Lipschitz bound yields
locally uniform convergence to a solution $m_{\Pi_0}$. Every
competitor for $\Pi_0$ lies below each $m_{S_j}$, hence below
the limit. This proves maximality and covariance under translations.
For any two admissible targets at finite Hausdorff distance,
\[
 \sup_{S'}m_S\le M_0d_H(S,S')
 \quad\Longrightarrow\quad m_S-M_0d_H(S,S')\le m_{S'}.
\]
Interchanging the targets proves \eqref{04:target}.
\end{proof}

\section[Plane errors: a local corrector on a cube]{\ProofTitle{planes}{Plane errors: a local corrector on a cube}}\label{04:plane-stage}

For $a\ge0$ we seek the following estimate, uniform down to $p=0$,
\begin{equation}\label{04:goal}
 |(u_p^\eps-u_p)(x,t)|\le C\sqrt{\eps t(1+|\log\eps|+a)}.
\end{equation}

\begin{corollary}\label{04:window}
For fixed $D_*,T,M>0$, $0<\eps\le1/2$ and $a\ge0$, there is an event
of probability at least $1-Ce^{-a}$ on which \eqref{04:goal} holds
simultaneously for $|x|\le D_*$, $0\le t\le T$ and $|p|\le M$.
\end{corollary}

We prove the corollary first under \eqref{04:smooth}, with $C$
independent of $\nu$ and $A_M$, then pass to continuous Hamiltonians.
The proof also identifies $h$. We choose the energy so that the
mean cost of reaching a half-space has the prescribed slope. Removing
the linear part leaves a corrector small enough to compare with the
plane on a cube. We first record how the plane solutions depend on
position, time and slope.

\subsection{Dependence of plane solutions on position, time and slope}

For the datum $g_p$, write $v_p$ for the increment from time zero,
\[
 v_p(y,s)=u_p^1(y,s)-g_p(y),\qquad
 u_p^\eps(x,t)=g_p(x)+\eps v_p(x/\eps,t/\eps).
\]
Uniqueness gives $v_p(y+z,s;H)=v_p(y,s;H(\cdot,\cdot+z))$.
Thus $v_p(\cdot,s)$ is stationary in law.
Plane barriers and \eqref{04:semibounds} give
\begin{equation}\label{04:planes}
 \begin{aligned}
-\tfrac{\Lambda}{2}|p|^2s\le v_p(y,s)&\le-\tfrac{\lambda}{2}|p|^2s,\\
|\partial_s v_p|&\le\tfrac{\Lambda}{2}|p|^2,\qquad
 |D u_p^1|\le C|p|,\\
\|v_p(\cdot,s)-v_{p'}(\cdot,s)\|_\infty
    &\le C_M s |p-p'| \qquad (|p|,|p'|\le M).
 \end{aligned}
\end{equation}
For the last bound use $v_{p'}\pm C_Ms|p-p'|$ as barriers, since
\[
\left|\partial_s v_{p'}-\tfrac12\Delta v_{p'}+
H(p+Dv_{p'},y)\right|
=|H(p+Dv_{p'},y)-H(p'+Dv_{p'},y)|\le C_M|p-p'| .
\]
Convexity makes every convex combination of plane solutions a
subsolution. Comparison gives
\[
 \theta u_p^1(y,s)+(1-\theta)u_{p'}^1(y,s)
     \le u_{\theta p+(1-\theta)p'}^1(y,s)\qquad(0\le\theta\le1).
\]
Consequently $p\mapsto-\E v_p(0,s)/s$ is convex, with a Lipschitz
bound on every momentum ball uniform in $s>0$.

\subsection{Fluctuations of the cost of reaching a target}

\begin{proposition}\label{04:concentration}
For each deterministic target $S$ of Proposition~\ref{04:metricprop},
each $X\in\R^n$ and $a>0$,
\begin{equation}\label{04:concbound}
 \PP\{|m_S(X)-\E m_S(X)|>a\}
 \le C\exp\left(-\frac{ca^2}{1+\dist(X,S)}\right).
\end{equation}
The constants are uniform over $0<\mu\le\mu_0$ and depend only
on $n,\lambda,\Lambda,\sqrt{\mu_0}\ell$.
\end{proposition}

For a compact target let $R_s=\{m_S\le s\}$. If two fields
agree on $R_s$, their metrics differ by at most one on $R_{s-C}$.
Observations near $R_s$ therefore determine the cost up to a bounded
error. We use independence outside a fixed enlargement of $R_s$.
Appendix~\ref{app:04} constructs the observation regions and proves
Proposition~\ref{04:concentration}. The localization follows the
front construction in \cite[Proposition~2.2]{AC}.

\subsection{Mean cost and limiting slope for a half-space}\label{04:mean-prep}

Fix $\mu>0$ and $|e|=1$. For the half-spaces $\Pi_r=\{X:X\cdot e\le r\}$ put
\[
 f(r)=f_{\mu,e}(r)=\E m_{\Pi_0}(re)\qquad(r\ge0).
\]
By stationarity,
\[
 \E m_{\Pi_r}(X)=f(X\cdot e-r),\qquad X\cdot e\ge r .
\]
A diffusion starting at $(r+s)e$ first reaches $\partial\Pi_r$
at a point that depends on the field. To compare $f(r+s)$ with
$f(r)+f(s)$, we first stop the diffusion in a fixed environment.

Let $B$ be a standard Brownian motion on an independent probability
space with expectation $\E_B$. For a progressive control $q$ let
\[
 X_s=z+B_s-\int_0^s q_a\,da,\qquad
 \tau=\inf\{s\ge0:X_s\cdot e\le r\},\qquad z\cdot e>r\ge0 .
\]
A control is admissible if
$\E_B[\tau+\int_0^\tau |q_s|^2\,ds]<\infty$.

\begin{lemma}\label{04:stop}
For $w=m_{\Pi_0}$ or $w=m_{\Pi_r}$ one has
\begin{equation}\label{04:control}
 w(z)=\inf_q\E_B\left[w(X_\tau)
              +\int_0^\tau(1+L_\mu(q_s,X_s))\,ds\right]
\end{equation}
over admissible controls. The minimizing feedback
$q_s=D_pH_\mu(Dw(X_s),X_s)$ satisfies
\begin{equation}\label{04:feedback}
 \E_B\!\left[\tau+\int_0^\tau |q_s|^2\,ds\right]\le Cw(z),\qquad
 \E_B\sup_{s\le\tau}|X_s-z|\le C(1+w(z)).
\end{equation}
\end{lemma}

\begin{proof}
The feedback is locally Lipschitz in $\{X\cdot e>r\}$.
Successive approximations on compact subsets give a solution up to
the hit. Since $|q_s|\le2\Lambda M_0$, no finite time escape is
possible. For this solution and each admissible competitor set
\[
 \tau_j=j\wedge\inf\left\{s\ge0:
     X_s\cdot e-r\le j^{-1}\ \text{or}\ |X_s|\ge j\
              \text{or}\ \int_0^s |q_a|^2\,da\ge j\right\}.
\]
Then $\tau_j\uparrow\tau$. It\^o's formula and \eqref{04:metric}
give
\begin{align}
 &\E_B\left[w(X_{\tau_j})+
      \int_0^{\tau_j}(1+L_\mu(q_s,X_s))\,ds\right]-w(z)
       \notag\\
 &\hspace{8mm}
   =\E_B\int_0^{\tau_j}
    \left[H_\mu(Dw(X_s),X_s)+L_\mu(q_s,X_s)
                        -q_s\cdot Dw(X_s)\right]\,ds\ge0 .
 \label{04:gap}
\end{align}
Since $\E_B\int_0^{\tau_j}|Dw(X_s)|^2\,ds\le M_0^2j$, the stopped
stochastic integral is a square-integrable martingale of mean zero.
For the feedback the integrand in
\eqref{04:gap} vanishes by duality. Since $w\ge0$,
\[
 \E_B\left[\tau_j+\frac{1}{2\Lambda}
                 \int_0^{\tau_j}|q_s|^2\,ds\right]\le w(z).
\]
Monotone convergence proves admissibility. For any admissible $q$,
\[
 \E_B\sup_{s\le\tau}|B_s|^2\le4n\E_B\tau,\qquad
 \E_B\int_0^\tau |q_s|\,ds
 \le\left(\E_B\tau\,\E_B\int_0^\tau |q_s|^2\,ds\right)^{1/2}.
\]
The first inequality follows from the $L^2$ maximal inequality at
$\tau\wedge j$ and monotone convergence. Thus
\[
 \E_B\sup_{s\le\tau}|X_s-z|
 \le 2\sqrt{n\E_B\tau}+
       \left(\E_B\tau\,\E_B\int_0^\tau |q_s|^2\,ds\right)^{1/2}.
\]
For the feedback this gives \eqref{04:feedback}. For all competitors,
\[
 0\le w(X_{\tau_j})\le w(z)+M_0\sup_{s\le\tau}|X_s-z|\in L^1.
\]
Dominated convergence for the terminal value and monotone convergence
for the running cost in \eqref{04:gap} prove \eqref{04:control},
with equality for the feedback.
\end{proof}

For $w=m_{\Pi_r}$ and $d=z\cdot e-r$, the terminal term vanishes.
Optional stopping and $\E_B\tau<\infty$ give
\[
 \E_B B_{\tau\wedge j}=0,\qquad
 \sup_j\E_B |B_{\tau\wedge j}|^2\le n\E_B\tau<\infty,\qquad
 \E_B B_\tau=\lim_{j\to\infty}\E_B B_{\tau\wedge j}=0.
\]
Projecting the stopped path onto $e$ yields
\[
 d=\E_B\int_0^\tau q_s\cdot e\,ds,\qquad
 1+L_\mu(q_s,X_s)\ge 1+\frac{|q_s|^2}{2\Lambda}
                    \ge\sqrt{2/\Lambda}\,|q_s| .
\]
For $q=\sqrt{2\lambda}\,e$,
\[
 0\le \E_B[X_{\tau\wedge j}\cdot e-r]
 =d-\sqrt{2\lambda}\,\E_B(\tau\wedge j).
\]
Thus $\E_B\tau<\infty$. The first identity above gives
$\E_B\tau=d/\sqrt{2\lambda}$. Since $1+L_\mu(q,X)\le2$ for this
control, \eqref{04:control} yields
\begin{equation}\label{04:linear}
 \sqrt{2/\Lambda}\,d\le m_{\Pi_r}(z)\le\sqrt{2/\lambda}\,d .
\end{equation}

\par
\begin{lemma}\label{04:bias}
There is a number $\gamma_{\mu,e}\in[\sqrt{2/\Lambda},\sqrt{2/\lambda}]$
such that, for $r\ge0$,
\begin{equation}\label{04:planemean}
 |f(r)-\gamma_{\mu,e}r|\le C\sqrt{(1+r)\log(2+r)} .
\end{equation}
The constant is uniform in $e$ and $0<\mu\le\mu_0$.
\end{lemma}

\begin{proof}
Fix $r,s\ge1$ and start both feedbacks at $z=(r+s)e$. Write $Y_0,Y_r$
for their respective hits on $\partial\Pi_r$, and $J_0,J_r$ for the
expected running costs up to the hits. Applying each control to
the other problem in \eqref{04:control} gives
\[
 \begin{aligned}
 m_{\Pi_0}(z)&=J_0+\E_B m_{\Pi_0}(Y_0)
                         \le J_r+\E_B m_{\Pi_0}(Y_r),\\
 m_{\Pi_r}(z)&=J_r\le J_0 .
 \end{aligned}
\]
It follows in the fixed environment that
\begin{equation}\label{04:cross}
  \E_B m_{\Pi_0}(Y_0)\le m_{\Pi_0}(z)-m_{\Pi_r}(z)
                                \le \E_B m_{\Pi_0}(Y_r).
\end{equation}
To use concentration at deterministic points, take
\[
 d=1+r+s,\qquad D=\partial\Pi_r\cap\overline B_{d^2}(re),
 \qquad Z=\sup_D|m_{\Pi_0}-f(r)|.
\]
For $i=0,r$, \eqref{04:feedback} and \eqref{04:linear} give
\[
 \PP_B\{Y_i\notin D\}\le d^{-2}\E_B|Y_i-re|
 \le d^{-2}(s+C(1+m_{\Pi_i}(z)))\le C/d .
\]
Since $|m_{\Pi_0}-f(r)|\le Cr$ everywhere on $\partial\Pi_r$,
\[
 |\E_B m_{\Pi_0}(Y_i)-f(r)|
 \le Z+Cr\PP_B\{Y_i\notin D\}\le Z+Cr/d .
\]
A deterministic unit net in $D$ has at most $C(2+d)^{2n}$ points.
Using \eqref{04:concbound} and Lipschitz interpolation,
\[
 \PP\{Z>M_0+a\}\le C(2+d)^{2n}e^{-ca^2/d}.
\]
Set $A=C_1\sqrt{d\log(2+d)}$ with $cC_1^2>2n+1$. Then
\[
 \begin{aligned}
 \E Z&\le M_0+A+C(2+d)^{2n}\int_A^\infty e^{-ca^2/d}\,da\\
 &\le M_0+A+C(2+d)^{2n}\frac{d}{A}e^{-cA^2/d}
 \le C\sqrt{d\log(2+d)}.
 \end{aligned}
\]
By \eqref{04:cross}, in each realization,
\[
 |m_{\Pi_0}(z)-m_{\Pi_r}(z)-f(r)|\le Z+Cr/d .
\]
Taking expectations and using stationarity gives
\begin{equation}\label{04:add}
 |f(r+s)-f(r)-f(s)|\le C\sqrt{(1+r+s)\log(2+r+s)} .
\end{equation}

For $r\ge1$, \eqref{04:add} at $2^jr,2^jr$ gives
\[
 \begin{aligned}
 \sum_{j\ge0}2^{-j-1}|f(2^{j+1}r)-2f(2^jr)|
 &\le C\sqrt r\,\sum_{j\ge0}2^{-j/2}
             \sqrt{\log(2+r)+(j+1)\log2}\\
 &\le C\sqrt{r\log(2+r)} .
 \end{aligned}
\]
Thus $f_\infty(r)=\lim_{j\to\infty}2^{-j}f(2^jr)$ exists for every
$r>0$, by starting once $2^jr\ge1$. For $r,s>0$,
\[
 |f_\infty(r+s)-f_\infty(r)-f_\infty(s)|
 \le C\lim_{j\to\infty}
 2^{-j}\sqrt{(1+2^j(r+s))\log(2+2^j(r+s))}=0 .
\]
Since $\Lip f_\infty\le M_0$, $f_\infty(r)=\gamma_{\mu,e}r$.
The preceding series bounds $|f-f_\infty|$ for $r\ge1$.
Use \eqref{04:linear} to bound the slope and to treat $0\le r<1$.
\end{proof}

\subsection{Choosing the energy to match a prescribed slope}

The mean cost of reaching a half-space grows with slope
$\gamma_{\mu,e}e$ at unit energy. To use it for $g_p$ with $p\ne0$, we first
choose $\mu$ so that
\[
 p=\sqrt\mu\,\gamma_{\mu,e}e .
\]
In rescaled variables $m_{\Pi_0}(X)-\tau$ then solves the
parabolic equation outside $\Pi_0$ and has the required mean slope.
We translate the half-space away from the observation point so
that we can compare the two solutions throughout a cube.

The coefficient field $H_\mu$ changes with $\mu$. To compare
energies we must first undo the change of spatial variable. In the
same realization, with $e$ fixed, put
\[
 m_{\mu,e}(y)=m_{\Pi_0}^{H_\mu}(\sqrt\mu\,y)
   =\sup\left\{w(y):
         -\tfrac12\Delta w+H(Dw,\cdot)\le\mu,\ \
                         w|_{\Pi_0}\le0\right\}.
\]
The supremum runs over global upper semicontinuous subsolutions.
For $w(y)=v(\sqrt\mu\,y)$ the change of variables gives
\[
 -\tfrac12\Delta_y w+H(D_yw,y)
 =\mu\big(-\tfrac12\Delta_X v+H_\mu(D_Xv,X)\big),\qquad X=\sqrt\mu\,y .
\]
Applying this identity to tests in both directions justifies
the supremum formula. It is nondecreasing in $\mu$. Convexity
gives, for $0\le\theta\le1$,
\[
 \theta m_{\mu,e}+(1-\theta)m_{\nu,e}
              \le m_{\theta\mu+(1-\theta)\nu,e}.
\]
The combination satisfies the subsolution inequality classically
off $\Pi_0$. It vanishes on $\Pi_0$ and is nonnegative everywhere,
so at any upper contact on $\Pi_0$ the test has zero gradient
and nonnegative Hessian.

By \eqref{04:planemean},
\begin{equation}\label{04:radial}
 \kappa_\mu(e)=\lim_{r\to\infty}\frac{\E m_{\mu,e}(re)}r
        =\sqrt\mu\,\gamma_{\mu,e},\qquad
 \sqrt{2\mu/\Lambda}\le \kappa_\mu(e)\le\sqrt{2\mu/\lambda}.
\end{equation}
The function $\mu\mapsto\kappa_\mu(e)$ is therefore concave and
nondecreasing, with continuous extension by zero at $\mu=0$.
For $0<\mu<\nu<\nu'$,
\[
 0\le\frac{\kappa_{\nu'}(e)-\kappa_\nu(e)}{\nu'-\nu}
 \le\frac{\kappa_\nu(e)-\kappa_\mu(e)}{\nu-\mu}.
\]
Equality $\kappa_\mu(e)=\kappa_\nu(e)$ would contradict
$\kappa_{\nu'}(e)\to\infty$ as $\nu'\to\infty$. Define
\begin{equation}\label{04:inverse}
 h(0)=0,\qquad \kappa_{h(p)}(p/|p|)=|p|\quad(p\ne0).
\end{equation}
The quadratic bounds in \eqref{04:mean} follow. Convexity in $p$
will follow from comparison with the evolving planes.

\subsection{The local corrector: subtracting the linear part}\label{04:localcell}

For $p=\kappa_\mu(e)e$ we subtract the linear part of $m_{\Pi_r}$
on a cube disjoint from $\Pi_r$. Concentration bounds the resulting
corrector. We estimate the boundary error separately.

\begin{proposition}\label{04:affinepoint}
Fix $\mu_0,T_0>0$ and an integer $J\ge1$. Take $0<\mu\le\mu_0$,
$|e|=1$, $p=\kappa_\mu(e)e$. For deterministic $y$, $R\ge2$,
$0\le s\le T_0R$ and $a\ge0$, except on an event of probability
at most $Ce^{-a}R^{-J}$,
\begin{equation}\label{04:fixedplane}
|v_p(y,s)+\mu s|\le C_J\min\{\mu s,\sqrt{\mu s(1+\log(2+R)+a)}\}.
\end{equation}
The constants are uniform in $\mu$ and $e$.
\end{proposition}

\begin{proof}
In the scaled variables \eqref{04:radial} gives
\[
 p_\mu=p/\sqrt\mu=\gamma_{\mu,e}e,\qquad z=\sqrt\mu\,y,\qquad
 \tau_*=\mu s .
\]
The rescaled plane solution
\[
 U(X,\tau)=u_p^1(X/\sqrt\mu,\tau/\mu)
=p_\mu\cdot X+v_p(X/\sqrt\mu,\tau/\mu)
\]
satisfies
\[
 U_\tau-\tfrac12\Delta U+H_\mu(DU,X)=0,\quad
 |DU|\le C,\qquad |U(X,\tau)-p_\mu\cdot X|\le C\tau .
\]
The constants follow from \eqref{04:planes} and $|p|^2\le2\mu/\lambda$.
This proves \eqref{04:fixedplane} if $\tau_*<1+\log(2+R)+a$.
Otherwise, for $V>0$ to be fixed below, set
$Q=z+[-V\tau_*,V\tau_*]^n$ and $r=z\cdot e-(2+2\sqrt n V)\tau_*$.
On $Q$,
\[
 (2+\sqrt n V)\tau_*\le X\cdot e-r\le(2+3\sqrt n V)\tau_*.
\]
Subtracting the limiting plane gives a local corrector on $Q$,
\[
 \chi(X)=m_{\Pi_r}(X)-\gamma_{\mu,e}(X\cdot e-r),\qquad
 -\tfrac12\Delta\chi+H_\mu(p_\mu+D\chi,X)=1.
\]

Fix $V$ independently of the medium. The following constants may depend on $V$.

By \eqref{04:planemean} and \eqref{04:concbound}, at every
deterministic point of $Q$,
\[
 \begin{aligned}
 |\E\chi(X)|&\le C\sqrt{\tau_*\log(2+\tau_*)},\\
 \PP\{|\chi(X)-\E\chi(X)|>C_1\sqrt{\tau_*(1+\log(2+R)+a)}\}
                        &\le C e^{-cC_1^2(1+\log(2+R)+a)}.
 \end{aligned}
\]
A unit net in $Q$ has at most $C(1+\tau_*)^n\le CR^n$ points.
For $cC_1^2>J+n+1$ the probability of failure on the net is at most
\[
 CR^n e^{-cC_1^2(1+\log(2+R)+a)}\le Ce^{-a}R^{-J}.
\]
Since $\Lip\chi\le C$, interpolation costs at most $C$.
Using $\log(2+\tau_*)\le C\log(2+R)$ gives
\begin{equation}\label{04:base}
 A=\sup_Q|\chi|\le C_J\sqrt{\tau_*(1+\log(2+R)+a)}.
\end{equation}

\subsection{Comparison with the corrected plane: a boundary barrier}\label{04:barr}

The comparison function is the plane $W(X,\tau)=p_\mu\cdot X-\tau$.
Since $h(p)=\mu$, its rescaled energy is one. The corrected plane
has zero residual,
\[
 W^1=W+\chi,\qquad
 W^1_\tau-\tfrac12\Delta W^1+H_\mu(DW^1,X)=0,\qquad
 \Lip_X W^1\le M_0 .
\]

Both $U$ and $W^1$ are classical in the interior for $\tau>0$,
with gradients in a fixed ball. Their difference satisfies
\[
 (\partial_\tau-\tfrac12\Delta+a\cdot D)(U-W^1)=0,\qquad |a|\le V_0 .
\]
Indeed, integrate $D_pH_\mu$ along the segment between their
gradients. By \eqref{04:growth}, $V_0$ is independent of
$\mu,V,\nu$ and $A_M$.
Take $V>V_0+2$. The initial discrepancy is bounded by
$A=\sup_Q|\chi|$. On $\partial Q\times[0,\tau_*]$ we have
\[
 |U-W^1|\le C\tau_*+\gamma_{\mu,e}|X\cdot e-r|+m_{\Pi_r}(X)
 \le C(1+\tau_*)=:B .
\]
The function
\[
 \Phi(X,\tau)=B\sum_{i=1}^n\sum_{\pm}
       \exp\big(\pm(X_i-z_i)-V\tau_*+(V_0+1/2)\tau\big)
\]
dominates $B$ on the lateral boundary. Since $|D\Phi|\le\Phi$ and
$\Delta\Phi=\Phi$, the linear operator above maps $\Phi$ to a
nonnegative function. Comparing both signs of $U-W^1$ with
$A+\Phi$ and using $|W^1-W|\le A$ at the center gives
\begin{equation}\label{tr:cube-bound}
 |v_p(y,s)+\tau_*|=|(U-W)(z,\tau_*)|
 \le 2A+2nB\,e^{-(V-V_0-1/2)\tau_*}.
\end{equation}

The boundary term is at most $C(1+\tau_*)e^{-\tau_*}\le C$.
Since $\tau_*\ge1$, \eqref{04:base} now gives \eqref{04:fixedplane}.
\end{proof}

\subsection{Uniform estimates in position, time and slope}

For $0<|p|\le M$ choose $\mu=h(p)$, $e=p/|p|$ and take
$R=s\ge2$, $a=0$ in Proposition~\ref{04:affinepoint}.
On the exceptional set use $|v_p(0,s)+\mu s|\le C_Ms$.
Thus
\[
\E|v_p(0,s)+\mu s|
 \le C_J\sqrt{\mu s(1+\log(2+s))}+C_Ms\cdot Cs^{-J}.
\]
Since $\mu\le\Lambda M^2/2$ and $v_0=h(0)=0$, this gives
\[
 \sup_{|p|\le M}
\left|-\frac1s\E v_p(0,s)-h(p)\right|
 \le C_M\left(\sqrt{\frac{\log(2+s)}s}+s^{-J}\right).
\]
This proves \eqref{04:mean}. The uniform limit retains the
convexity and local Lipschitz bounds from \eqref{04:planes}.
Hopf--Lax and comparison give the unique effective solution for
$g\in\cG_K$ in the class of bounded increments.

\begin{proof}[Proof of Corollary~\ref{04:window}]
First assume \eqref{04:smooth}. Set $R=1/\eps$, so $\log(2+R)\le C|\log\eps|$.
As in Chapter~\ref{ch:03}, write
\[
 E_p(y,s)=(u_p^1-u_p)(y,s)=v_p(y,s)+s h(p).
\]
By \eqref{04:planes} its Lipschitz constants in $y,s,p$ are
bounded by $C_M,C_M,C_Ms$, respectively. On $\overline B_M\times\overline B_{D_*R}\times[0,TR]$
take a net of meshes $R^{-1},1,1$. Apply
\eqref{04:fixedplane} at its nodes with $J>2n+2$,
$\mu_0=1+\Lambda M^2/2$ and $T_0=T$, using $E_0(y,s)=0$.
The $O(R^{2n+1})$ tests fail with total probability at most
$CR^{2n+1-J}e^{-a}\le Ce^{-a}$.
For $s\ge1+|\log\eps|+a$ take a nearest node $(p',y',s')$. Then
\[
 \begin{aligned}
|E_p(y,s)|&\le |E_{p'}(y',s')|
         +C_M\big(|y-y'|+|s-s'|+s|p-p'|\big)\\
 &\le C\sqrt{(s+1)(1+|\log\eps|+a)}+C_M(2+s/R)\\
 &\le C\sqrt{s(1+|\log\eps|+a)}.
 \end{aligned}
\]
For $s<1+|\log\eps|+a$ the same bound follows from $|E_p(y,s)|\le C_Ms$.
Rescaling by $(u_p^\eps-u_p)(x,t)=\eps E_p(x/\eps,t/\eps)$ gives \eqref{04:goal}.

For a continuous $H$ take $H^r$ from Section~\ref{04:approx}.
Write $h_r$ for its effective Hamiltonian and $u_p^{\eps,r}$
for its microscopic plane solution. The mean estimate above gives
\[
 \sup_{|p|\le M}
 \left|h_r(p)+s^{-1}\E u_p^{1,r}(0,s)\right|
 \le C_M\sqrt{\log(2+s)/s},\qquad s\ge2 ,
\]
uniformly in $r$. For fixed $s$ the expectation converges by
Section~\ref{04:approx} and the plane barriers. Thus the oscillation
of $h_r(p)$ as $r\downarrow0$ is at most twice the right side for
every $s$. Letting $s\to\infty$ gives a limit $h(p)$. The same mean
estimate holds for $H,h$ by passage to the limit at each $p$, proving
local uniformity in \eqref{04:mean}. The plane barriers give the
bounds in \eqref{04:mean}. Convexity and the common bounds give
$h_r\to h$ locally uniformly. Hopf--Lax gives the effective solution.

For fixed $\eps,a$ take the limsup of the events just proved for
$r=1/j$. Its probability is at least $1-Ce^{-a}$. In each such
realization a single subsequence works for all slopes, positions
and times. Passing to the limit gives \eqref{04:goal}.
\end{proof}

\section[Lower bound by evolution: a smooth minimum of planes]{\ProofTitle{lower}{Lower bound by evolution: a smooth minimum of planes}}\label{04:lower-stage}\label{04:return}

Work on the event of Corollary~\ref{04:window} for $|p|\le2K$ and
the radius $D_*$ of Proposition~\ref{tr:power}. The quadratic bounds
\eqref{04:quadratic} concern the minimum of $H$. At other slopes the
convexity gap in Lemma~\ref{tr:minus} may vanish. We retain the
diffusion term in that calculation.

For a finite family with $\Lip f_i\le2K$ and $a_i>0$ write
$\mathcal M_\kappa(f_i)=-\kappa\log\sum_i a_i e^{-f_i/\kappa}$.
For every $\kappa>0$ we claim
\begin{equation}\label{04:average}
 \mathcal M_\kappa(S_s^\eps f_i)
 \le S_s^\eps[\mathcal M_\kappa(f_i)]+R_s(\kappa),\qquad
 R_s(\kappa)=C\eps(1+s/\kappa).
\end{equation}
The constant depends only on $n,K,\lambda,\Lambda$.

First assume \eqref{04:smooth}. Mollify each $f_i$ at scale $\eps$
to obtain $\tilde f_i$ with
\[
 \|\tilde f_i-f_i\|_\infty\le C\eps,\qquad
 \|D\tilde f_i\|_\infty+\eps\|\Delta\tilde f_i\|_\infty\le C .
\]
For $F_i=S_s^\eps\tilde f_i$, \eqref{04:semibounds} applied to
$\tilde f_i(\eps\,\cdot)/\eps$ gives $|DF_i|\le C$.
Set $v=\mathcal M_\kappa(F_i)$, $\omega_i=a_i e^{(v-F_i)/\kappa}$.
As in Lemma~\ref{tr:minus}, $Dv=\sum_i\omega_i DF_i$, so convexity gives
\[
 \begin{aligned}
 v_s-\tfrac\eps2\Delta v+H(Dv,x/\eps)
 &=H(Dv,x/\eps)-\sum_i\omega_i H(DF_i,x/\eps)
   +\frac{\eps}{2\kappa}\sum_i\omega_i|DF_i-Dv|^2\\
 &\le C\eps/\kappa .
 \end{aligned}
\]
Compare $v-Cs\eps/\kappa$ with the evolution of its initial datum.
Both $S_s^\eps$ and $\mathcal M_\kappa$ are contractions in the
supremum norm, so restoring $f_i$ costs at most $C\eps$.
This proves \eqref{04:average} under \eqref{04:smooth}.
Section~\ref{04:approx} gives the general case by passage to the limit.

For $t\ge\eps(1+|\log\eps|+a)$ take $M=K$ in the construction
of $P$ preceding \eqref{tr:visminus}, with $\#P\le C_n(1+t/\eps)^n$.
Since $\min_{p\in P}\ell_p\le g^-+C\eps\le g+C\eps$,
\eqref{04:average} with unit weights and \eqref{04:goal} give
\[
 \begin{aligned}
 (u^\eps-u)(x,t)
 &\ge \min_{p\in P}(u_p^\eps-u_p)(x,t)-C\eps
         -\kappa\log\#P-R_t(\kappa)\\
 &\ge -C\sqrt{\eps t(1+|\log\eps|+a)}
      -C\big[\kappa(1+\log(1+t/\eps))+\eps t/\kappa\big].
 \end{aligned}
\]
Choose $\kappa=\sqrt{\eps t/(1+\log(1+t/\eps))}$.
This gives the lower bound $-C_T\sqrt{\eps t(1+|\log\eps|+a)}$.
For smaller $t$ use \eqref{tr:slice}.

\section[Upper bound by evolution: a geometric sum of cone errors]{\ProofTitle{upper}{Upper bound by evolution: a geometric sum of cone errors}}\label{04:upper-stage}

\begin{proof}[Completion of the proof of Theorem~\ref{04:main}]
Set $N=n+2$, $s=t/(2N)$. For $s\ge\eps(1+|\log\eps|+a)$ apply \eqref{04:average}
to the branches
\[
 p\cdot w+sh(p)+\mathscr L_{2K}(w,\cdot,s)
\]
in Lemma~\ref{02:cone-step}. The smooth minima from the Riemann
sums at time zero are $2K$-Lipschitz and converge locally uniformly.
Section~\ref{04:approx} gives convergence of their evolutions.
Since $R_s$ is independent of the weights and number of vertices,
\eqref{tr:integral-bound} becomes
\[
 e^{-(\eta_+(s)+R_s(\kappa))/\kappa}\int e^{-G/\kappa}
 \le \int e^{-F/\kappa},\qquad |p|<2K .
\]
Cancel the common integral using \eqref{tr:cancellation} and pass
to the boundary slopes as in that lemma. With
$\eta_\pm(s)=C\sqrt{\eps s(1+|\log\eps|+a)}$ from \eqref{04:goal} we obtain
\[
 \inf_d\{Q(d)-p\cdot d+2sh(p)\}
 \le 2\eta_+(s)+\eta_-(s)+2R_s(\kappa)+2n\kappa\log2 .
\]
Taking $\kappa=\sqrt{\eps s}$ bounds the right side by
$C\sqrt{\eps s(1+|\log\eps|+a)}$. Thus \eqref{tr:step} gives
\eqref{03:rec} with $w=0$ and $\delta=\eps(1+|\log\eps|+a)$.
Use the radii and times of Proposition~\ref{tr:power} and stop when
$s<\eps(1+|\log\eps|+a)$. By \eqref{tr:slice} the remaining error is
at most $C\eps(1+|\log\eps|+a)$. For $t\ge\eps(1+|\log\eps|+a)$,
\[
 (u^\eps-u)(x,t)\le
 C\sum_{i\ge0}\sqrt{2^{-i}\eps t(1+|\log\eps|+a)}
 \le C'\sqrt{\eps t(1+|\log\eps|+a)} .
\]
For smaller $t$ use \eqref{tr:slice} directly. Both estimates hold
on the same event for every $g\in\cG_K$, proving \eqref{04:rate}.
\end{proof}

\section{Examples}\label{04:example}
\renewcommand{\displaygap}{6.8pt}\normalsize

\subsection{Sharpness of the rate in Theorem D}\label{04:fixed-example}

At failure probability $O(\eps^m)$, the rate
$\sqrt{\eps|\log\eps|}$ is sharp for a fixed cone at a single point.

\begin{theorem}\label{04:lower}
Let $\mathcal N$ be a unit intensity Poisson process on $\R$.
For $r>0$ take a nonnegative $\eta\in C_c^\infty((-r,r))$ of integral one.
Set
\[
 J(y)=\mathbf1_{\{\mathcal N([y-r,y+r])=0\}},\qquad
 \xi=\eta*(J-e^{-2r}),\qquad Z_y=\int_0^y\xi(s)\,ds .
\]
For $p_0,\mu>0$ and sufficiently small $\rho>0$ put
\begin{equation}\label{04:exact}
 w(y)=p_0 y+\rho Z_y,\qquad
 H(p,y)=\frac{\mu+w''(y)/2}{w'(y)^2}\,p^2 .
\end{equation}
Then (D1)--(D5) hold and $h(p_0)=\mu$. Fix $q\in\partial h(p_0)$ and
$g(x)=K|x|$ with $K>p_0+\rho$. Then $q>0$ and, for all small $\eps$,
\begin{equation}\label{04:loweruniform}
 \PP\{(u^\eps-u)(q,1)\ge c_1\sqrt{\eps a}\}
         \ge e^{-Ca}\qquad(1\le a\le c_0/\eps).
\end{equation}
In particular, for each $m>0$ there is a $c_m>0$ such that
\begin{equation}\label{04:lowerpoly}
 \lim_{\eps\downarrow0}
 \eps^{-m}\PP\{(u^\eps-u)(q,1)
                  \ge c_m\sqrt{\eps|\log\eps|}\}=+\infty .
\end{equation}
\end{theorem}

\begin{proof}
The field $\xi$ is stationary and centered. Its restriction to $U$ uses
only Poisson points within $2r$ of $U$, and
$\|\xi^{(j)}\|_\infty\le K_j:=\|\eta^{(j)}\|_1$. In particular $K_0=1$.
Choose $\rho\le p_0/2$ with $\rho K_1\le\mu$. Then
\[
 p_0/2\le w'\le3p_0/2,\qquad \mu/2\le\mu+w''/2\le3\mu/2 .
\]
Thus $H$ satisfies (D1)--(D5) with range $4r$. By \eqref{04:exact},
\begin{equation}\label{04:stationary}
 -\tfrac12 w''+H(w',y)=\mu .
\end{equation}

\smallskip\noindent\emph{Fluctuations of the corrector.}
The Poisson formula gives
\[
 \begin{aligned}
 C_J(s)&:=\Cov(J(0),J(s))=(e^{-(2r+|s|)}-e^{-4r})_+,\\
 \Gamma(s)&:=\Cov(\xi(0),\xi(s))=\iint\eta(a)\eta(b) C_J(s+a-b)\,da\,db .
 \end{aligned}
\]
Thus $\Gamma$ vanishes off $[-4r,4r]$ and
\begin{equation}\label{04:variance}
 \frac{\E Z_s^2}{s}=\int_\R(1-|b|/s)_+\Gamma(b)\,db
 \longrightarrow\int_\R C_J(b)\,db>0 \qquad(s\to+\infty).
\end{equation}
We claim that for some $b>0$, $\pi_0\in(0,1)$ and $s_0>0$,
\begin{equation}\label{04:tail}
 \PP\{Z_s\ge b\sqrt s\}\ge\pi_0\qquad(s\ge s_0).
\end{equation}
Order the four variables in $\E Z_s^4$ as $0<y_1<\cdots<y_4<s$.
If $y_2-y_1>4r$ or $y_4-y_3>4r$, the extreme factor is centered
and independent of the other three. Therefore
\[
 \E Z_s^4\le 4!K_0^4\!\!\int_{0<y_1<\cdots<y_4<s}
 \mathbf1_{\{y_2-y_1\le4r,\ y_4-y_3\le4r\}}\,dy_1\cdots dy_4
 \le 4!(4r)^2K_0^4s^2 .
\]
For $Y=Z_s/\sqrt s$, H\"older's inequality and centering give
\[
 2\E Y_+=\E |Y|\ge\frac{(\E Y^2)^{3/2}}{(\E Y^4)^{1/2}}\ge c,
 \qquad \E Y_+\le b+(\E Y^2)^{1/2}\PP(Y\ge b)^{1/2}.
\]
Take $b=c/4$ and $s_0$ large enough for these bounds. Then
$\PP\{Y\ge b\}\ge b^2/\sup_{s\ge s_0}\E Y^2>0$ by
\eqref{04:variance}.

\smallskip\noindent\emph{The effective energy.}
Using $\E |Z_{\pm s}|^2\le Cs$ from
\eqref{04:variance} and stationarity gives, for $\alpha>0$,
\[
 \sum_{j\ge1}\PP\{|Z_{\pm j^2}|>\alpha j^2\}
 \le C\alpha^{-2}\sum_{j\ge1}j^{-2}<\infty,\qquad
 \sup_{j^2\le s\le(j+1)^2}|Z_{\pm s}-Z_{\pm j^2}|\le(2j+1)K_0 .
\]
Borel--Cantelli with $\alpha=1/k$, $k\in\N$, gives
$w(y)-p_0y=o(|y|)$ almost surely as $|y|\to\infty$.

For $0<\alpha<1$, choose $C_\alpha$ with
$|\rho Z_y|\le C_\alpha+\alpha\sqrt{1+y^2}$. Let $V$ bound $|D_pH|$
on $|p|\le p_0+\rho+1$. By \eqref{04:stationary},
\[
 w(y)-\mu s\ \pm\
 \left[C_\alpha+\alpha\big(\sqrt{1+y^2}+(1+V)s\big)\right]
\]
are a supersolution and a subsolution bracketing $p_0y$ initially.
Comparison at $y=0$ gives
\[
 \limsup_{s\to\infty}|s^{-1}u_{p_0}^1(0,s)+\mu|\le\alpha(1+V).
\]
Send $\alpha\downarrow0$ and apply dominated convergence using
\eqref{04:planes} and \eqref{04:mean}. Hence $h(p_0)=\mu$.

\smallskip\noindent\emph{A corrected plane below the cone.}
Since $q\in\partial h(p_0)$ and $h(0)=0$, we have $q\ge\mu/p_0>0$.
The inequality
\[
 K|y|+\beta(q-y)\ge K|y|+p_0(q-y)-\mu\ge\beta(q)
\]
is exact at $y=0$, so $u(q,1)=p_0q-\mu$. By \eqref{04:stationary},
$W^{\eps,-}(y,s)=\eps w(y/\eps)-\mu s$ solves the microscopic equation
and $W^{\eps,-}(y,0)\le(p_0+\rho)|y|\le g(y)$. Thus
\begin{equation}\label{04:point}
 (u^\eps-u)(q,1)\ge W^{\eps,-}(q,1)-(p_0q-\mu)=\eps\rho Z_{q/\eps}.
\end{equation}
With $s=q/\eps$, \eqref{04:tail} gives
\begin{equation}\label{04:lowerfixed}
 \PP\{(u^\eps-u)(q,1)\ge\rho b\sqrt{q\eps}\}\ge\pi_0 .
\end{equation}

\smallskip\noindent\emph{Smaller failure probabilities.}
For $1\le a\le c_0/\eps$, take $k=\lceil a\rceil$. Divide $[0,s]$
into $k$ blocks of equal length $d$, separated by $k-1$ gaps of a
fixed length $d_0>4r$. Choose $c_0>0$ so that
\[
 \frac{k}{s}\le\frac{2c_0}{q}\le
 \min\left\{\frac1{2d_0},\frac1{2s_0},
               \frac{b^2}{16K_0^2d_0^2}\right\}.
\]
Then
\[
 d=\frac{s-(k-1)d_0}{k}\ge\frac{s}{2k}\ge s_0,\qquad
 K_0 k d_0\le\tfrac b4\sqrt{ks}.
\]
For the blocks $I_1,\ldots,I_k$ put $Z(I_i)=\int_{I_i}\xi(y)\,dy$.
Since each block is independent of the union of the others,
\[
 \begin{aligned}
 \PP\{Z_s\ge kb\sqrt d-K_0(k-1)d_0\}
 &\ge\prod_{i=1}^k\PP\{Z(I_i)\ge b\sqrt d\}\\
 &\ge\pi_0^k\ge e^{-2a|\log\pi_0|}
 \end{aligned}
\]
by stationarity and \eqref{04:tail}. The threshold is at least
$b(1/\sqrt2-1/4)\sqrt{ks}\ge (b/4)\sqrt{as}$.
Since $s=q/\eps$, \eqref{04:point} yields \eqref{04:loweruniform}
with $c_1=\rho b\sqrt q/8$ and $C=2|\log\pi_0|$.
Finally take $a=m|\log\eps|/(2C)$ and $c_m=c_1\sqrt{m/(2C)}$.
For small $\eps$, $1\le a\le c_0/\eps$ and
\[
 \eps^{-m}\PP\{u^\eps(q,1)-u(q,1)
   \ge c_m\sqrt{\eps|\log\eps|}\}
 \ge\eps^{-m}e^{-Ca}=\eps^{-m/2}\to\infty .
\]
\end{proof}

\subsection{Necessity of a common minimizer in (D4)}\label{04:drift}

Even with $H(0,y)=0$ everywhere and uniform convexity in $p$, a varying
minimizer can give an error of order $|\log\eps|^{-2}$ for a single plane.

\begin{example}[A random drift]\label{ex:drift}
On $\R$ let $\mathcal N$ be a Poisson process of unit intensity.
Take a nonnegative $\rho\in C_c^\infty((-1/4,1/4))$ of integral one and put
\[
 b=\rho*\mathbf 1_{\{\dist(\cdot,\mathcal N)\le1\}},\qquad
 H(q,y)=\tfrac12 q^2-b(y)q .
\]
Only (D4) fails. For some deterministic $p>0$, almost surely
$u_p^\eps(x,t)\to u_p(x,t)=px$ locally uniformly and
\begin{equation}\label{04:drift-rate}
 c|\log\eps|^{-2}\le (u_p^\eps-u_p)(0,1)\le C|\log\eps|^{-2}
\end{equation}
for all sufficiently small $\eps$, with deterministic $c,C>0$.
\end{example}

\begin{proof}
The stationary field $0\le b\le1$ has dependence range $5/2$ and
$\|b^{(j)}\|_\infty\le\|\rho^{(j)}\|_1$. Moreover
\[
 H(0,y)=0,\qquad H(q,y)-H(b(y),y)=\tfrac12|q-b(y)|^2 .
\]
\smallskip\noindent\emph{Intervals with and without drift.}
Set $L=A\log S$ and $\ell_S=a\log S$. For small $m>0$, $0<a<1/2$
and large $A$, the following hold almost surely for all large $S$.
\begin{enumerate}[label=(\roman*),leftmargin=27pt,itemsep=1pt,topsep=4pt]
\item If $|I|\ge L$ and one endpoint of $I$ lies in $[-S^2,S^2]$,
then $\int_I b\ge m|I|$.
\item Every interval of length $\sqrt S$ in $[-S^2,S^2]$ contains
an interval of length $\ell_S$ on which $b=0$.
\end{enumerate}
On a unit lattice interval, a point in the middle half forces
$b=1$ throughout. These independent events have probability
$1-e^{-1/2}$. The binomial bound for fewer than $2mk$ successes in
$k$ consecutive intervals is $Ce^{-ck}$. Summing over $O(S^2)$
starting or ending integers and $k\ge L-2$ costs $CS^2e^{-cL}$.
Discarding the two partial intervals gives (i).

For (ii) test $c\sqrt S/\log S$ disjoint intervals of length
$\ell_S+3$ in each interval of length $\sqrt S/2$ with integer left
endpoint in $[-S^2,S^2]$. Each is empty with probability $e^{-3}S^{-a}$,
forcing $b=0$ on its central $\ell_S$. The failure probability is
at most $CS^2\exp(-cS^{1/2-a}/\log S)$. Both bounds are summable over
integer $S$. Apply Borel--Cantelli and round $S$ up, adjusting $A,a$.

\smallskip\noindent\emph{The plane solution.}
Fix $0<p<m$, $y=x/\eps$ and $S=t/\eps$. For Brownian motion $B$ let
\[
 dZ_s=dB_s+b(y+Z_s)\,ds,\quad Z_0=0,\qquad
 v(y,s)=\exp[-u_p^\eps(\eps y,\eps s)/\eps].
\]
Since $v_s=v_{yy}/2+b(y)v_y$ and $v(y,0)=e^{-py}$, averaging over $B$ gives
\begin{equation}\label{04:drift-transform}
 u_p^\eps(x,t)-px=-\eps\log \E_B e^{-pZ_S}.
\end{equation}
Both estimates below are uniform for $|y|\le S^2/2$.

\smallskip\noindent\emph{Upper bound on the error.}
Take a drift-free interval of length $\ell_S$ in $[y,y+\sqrt S]$
by (ii). Since $Z_s\ge B_s$, $y+Z$ reaches its center by time $S/2$
with probability at least $\PP_B(B_{S/2}\ge\sqrt S)>c$. From the
center the first Dirichlet eigenfunction bounds the probability
of staying inside for time $S$ below by $e^{-\pi^2S/(2\ell_S^2)}$.
The strong Markov property gives
\[
 \E_B e^{-pZ_S}\ge c\exp\big(-p\sqrt S-\pi^2 S/(2\ell_S^2)\big)
 \ge \exp\big(-CS/(\log S)^2\big).
\]

\smallskip\noindent\emph{Lower bound on the error.}
To control negative displacements set
\[
 U(z)=\int_0^z b(y+r)\,dr,\qquad
 f(z)=\int_z^\infty e^{-2U(w)}\,dw .
\]
By (i), $f(0)\le L+(2m)^{-1}$ and integration on $[z,z+1]$ gives
$f(z)\ge e^{2m(|z|-1)}$ for $z\le-L-1$. Since $f''/2+b(y+\cdot)f'=0$,
$f(Z_s)$ is a nonnegative local martingale. Thus
\[
 \E_B e^{-2pZ_S}\le e^{2p(L+1)}+e^{2m}\E_B f(Z_S)
 \le e^{2p(L+1)}+e^{2m}f(0)\le S^C .
\]

To estimate slow displacements, take $F(0)=0$ and set, for $|z|\le3S$,
\[
 F'(z)=\int_{-3S}^z e^{-2(U(z)-U(w))}\,dw .
\]
By (i), $0\le F'\le L+(2m)^{-1}\le 2L$ for large $S$.
Differentiation gives $F''/2+b(y+\cdot)F'=1/2$. Up to the first
exit $\tau$ of $Z$ from $(-3S,3S)$, It\^o's formula gives
\[
 F(Z_{S\wedge\tau})=\tfrac12(S\wedge\tau)+M_S,\qquad
 M_S=\int_0^{S\wedge\tau}F'(Z_s)\,dB_s,\qquad
 \langle M\rangle_S\le4L^2S .
\]
Since $0\le b\le1$, $\PP_B(\tau\le S)\le 4e^{-2S}$.
On $\{\tau>S,\ Z_S\le S/(8L)\}$ we have $M_S\le-S/4$.
The exponential martingale inequality gives
\[
 \PP_B\{Z_S\le S/(8L)\}\le 4e^{-2S}+e^{-S/(128L^2)} .
\]
By Cauchy--Schwarz and the moment bound,
\[
 \E_B e^{-pZ_S}\le e^{-pS/(8L)}
 +(\E_B e^{-2pZ_S})^{1/2}\PP_B\{Z_S\le S/(8L)\}^{1/2}
 \le e^{-cS/(\log S)^2}.
\]
Together with \eqref{04:drift-transform} this proves
\eqref{04:drift-rate} and local uniform convergence to $px$ for
$t>0$. The plane barriers $px\pm Ct$ give convergence up to $t=0$.
\end{proof}

\subsection{Necessity of a common minimum value in (D5)}\label{ch:traps}

If $p=0$ minimizes $H$ everywhere but the minimum value varies, the
error for $g=0$ can be $O(\eps)$ without diffusion and of order
$|\log\eps|^{-2/n}$ with diffusion.

\begin{example}[Small diffusion in a random potential]\label{ex:trap}\label{trap:main}
Let $n\ge2$. For a Poisson process $\mathcal N=\{X_i\}$ of unit intensity in $\R^n$, set
\[
 W(y,\omega)=\sum_{i:\,\mathcal N(\overline B_4(X_i))=1}\phi(y-X_i),
 \qquad \phi\in C^\infty_c(B_1),\quad 0\le\phi\le1,\quad\inf_{B_{1/2}}\phi>0 .
\]
Take $H(p,y)=|p|^2/2-W(y)$ and $g=0$. Only (D5) fails.
For $\sigma=0,1$ in
\eqref{in:problem}--\eqref{in:effective}, $h^\sigma(0)=0$. Almost surely
$u^{\eps,\sigma}\to u^\sigma=0$ locally uniformly and, for all small $\eps$,
\begin{equation}\label{trap:rates}
 \begin{aligned}
0&\le u^{\eps,0}(x,t)\le\min\{t,3\eps\}\qquad(x\in\R^n,\ t\ge0),\\
 c|\log\eps|^{-2/n}&\le u^{\eps,1}(0,1)\le C|\log\eps|^{-2/n}.
 \end{aligned}
\end{equation}
Here $c,C>0$ are deterministic.
\end{example}

Put $w_0=\inf_{B_{1/2}}\phi$ and, for Brownian motion with generator
$\Delta/2$, write $Z_y(s)=\E_y\exp(-\int_0^s W(B_r)\,dr)$.
For the full Poisson process Sznitman \cite{Szn} obtained the
asymptotic $-\log Z_0(S)\sim cS(\log S)^{-2/n}$, also recalled in
\cite[Eq.~(11)]{Fuk}. For the isolated centers above we use
the following estimate, proved in Appendix~\ref{app:survival}.

\begin{lemma}\label{trap:survival}
Almost surely, for all sufficiently large $S$,
\begin{equation}\label{trap:Z}
 c\,S(\log S)^{-2/n}\le -\log Z_0(S)\le C\,S(\log S)^{-2/n},
\end{equation}
where $c,C$ depend only on $n,w_0$.
\end{lemma}

\begin{proof}[Proof of Example~\ref{ex:trap}]
The retained centers are more than four units apart. Hence $0\le W\le1$
and $\|D^j W\|_\infty\le\|D^j\phi\|_\infty$. The selection commutes
with translations and uses only points within distance five of the
region in question. Thus $H$ is stationary with range ten and
\[
 H(0,y)=-W(y),\qquad H(p,y)-H(0,y)=\tfrac12|p|^2 .
\]
Almost surely there are isolated centers by independence on disjoint
balls. At these centers $W>0$, and off the supports $W=0$.

\smallskip\noindent\emph{First-order equation.}
Put $y=x/\eps$, $s=t/\eps$. The constant path costs $sW(y)\le s$.
There is a $z$ with $W(z)=0$ and $|z-y|\le2$ since the supports
are disjoint. For $s\ge1$, wait at $z$ for $s-1$ and travel to $y$
in one unit of time. By \eqref{in:microaction},
\[
 0\le\frac{u^{\eps,0}(x,t)}{\eps}
 \le (s-1)W(z)+\tfrac12|y-z|^2+\int_0^1 W(z+r(y-z))\,dr\le 3 .
\]

\smallskip\noindent\emph{Second-order equation.}
The function $v(y,s)=\exp[-u^{\eps,1}(\eps y,\eps s)/\eps]$
solves $v_s-\Delta v/2=-Wv$ with $v(\cdot,0)=1$. Feynman--Kac gives
\begin{equation}\label{trap:transform}
 u^{\eps,1}(x,t)=-\eps\log Z_{x/\eps}(t/\eps).
\end{equation}
At $(0,1)$, \eqref{trap:transform} and \eqref{trap:Z} with
$S=1/\eps$ give the second bound in \eqref{trap:rates}.
For local uniform convergence fix integers $D,T\ge1$. The empty
ball estimate \eqref{trap:window} holds simultaneously for
$|y|\le DS$ and $0\le s\le TS$ at all large dyadic $S$,
\[
 0\le-\log Z_y(s)\le C\sqrt S+Cs(\log S)^{-2/n}.
\]
Choose dyadic $S$ with $S/2\le1/\eps\le S$. For $|x|\le D$, $0\le t\le T$,
\[
 0\le u^{\eps,1}(x,t)
 \le C\eps\sqrt S+Ct(\log S)^{-2/n}
 \le C\sqrt\eps+CT|\log\eps|^{-2/n}\longrightarrow0.
\]
Intersect the probability-one events over $D,T\in\N$.
Since $u^\sigma(x,t)=-t h^\sigma(0)$ for $g_0=0$, the limit
identifies $h^0(0)=h^1(0)=0$.
\end{proof}

\smallskip\noindent\emph{No bounded corrector at zero slope.}
Suppose a bounded $\chi$ satisfies
\[
 -\tfrac12\Delta\chi+\tfrac12|D\chi|^2-W(y)\ge-d
     \qquad\text{on }\R^n,\qquad d\ge0 .
\]
Then
$\eps(\chi(x/\eps)-\inf\chi)+dt$ is a supersolution above $g_0$.
Almost surely, for all sufficiently small $\eps$,
\[
 c|\log\eps|^{-2/n}\le u^{\eps,1}(0,1)\le\eps\osc\chi+d .
\]
Taking $d=0$ rules out a bounded corrector at energy $h^1(0)=0$.

\begin{corollary}[Dependence on the diffusion coefficient]\label{trap:decay}
For each $\gamma\ge0$, let $\sigma=|\log\eps|^{-\gamma}$. Almost surely, as $\eps\downarrow0$,
\[
 u^{\eps,\sigma}(0,1)\asymp |\log\eps|^{-2\gamma-2/n}.
\]
\end{corollary}
\begin{proof}
For $0<\sigma\le1$ set
\[
 v(y,s)=\exp\left[-\frac{u^{\eps,\sigma}(\eps y,\eps s/\sigma)}
                             {\sigma\eps}\right].
\]
In these variables $v_s-\Delta v/2=-\sigma^{-2}Wv$ and
$v(\cdot,0)=1$. At $(0,1)$ this gives
\begin{equation}\label{trap:sigma}
 u^{\eps,\sigma}(0,1)=-\sigma\eps\log
 \E_0\exp\left(-\sigma^{-2}\int_0^{\sigma/\eps}W(B_r)\,dr\right).
\end{equation}
Put $S=\sigma/\eps$ and choose dyadic $R$ with $R/2\le S\le R$.
Since $\sigma^{-2}W\ge W$, \eqref{trap:Z} gives the lower bound.
For the upper bound apply \eqref{trap:window} at the dyadic
scale $R$ with $y=0$, $s=S$ and $\lambda=\sigma^{-2}$. Thus
\[
 c\frac{S}{(\log S)^{2/n}}
 \le \frac{u^{\eps,\sigma}(0,1)}{\sigma\eps}
 \le C\left(\sigma^{-2}\sqrt S+\frac{S}{(\log S)^{2/n}}\right).
\]
For $\sigma=|\log\eps|^{-\gamma}$ we have
\[
 \log S=|\log\eps|-\gamma\log|\log\eps|\sim|\log\eps|,\qquad
 \frac{\sigma^{-2}(\log S)^{2/n}}{\sqrt S}
 \le\sqrt\eps\,|\log\eps|^{5\gamma/2+2/n}\longrightarrow0.
\]
Multiplication by $\sigma\eps$ gives
$u^{\eps,\sigma}(0,1)\asymp\sigma^2(\log S)^{-2/n}\asymp|\log\eps|^{-2\gamma-2/n}$.
\end{proof}

\appendix
\renewcommand{\thechapter}{\Roman{chapter}}
\renewcommand{\theHchapter}{\Roman{chapter}}

\addtocontents{toc}{\protect\GuideMark{\protect\GuideRate{random}}}
\chapter[Random distances and waiting costs\protect\BookmarkResult{Theorem C}]{Random distances and waiting costs: \mbox{\GuideRate{random}}}\label{app:03}
\renewcommand{\displaygap}{5.85pt}\normalsize

The plane estimate in Proposition~\ref{03:affine} uses two bounds.
Theorem~\ref{03:concentration} controls fluctuations in both directions
of travel uniformly as $\mu\downarrow0$. Lemma~\ref{03:packing}
bounds the distance to a site where $W$ is small. Section~\ref{03:net}
combines these bounds on one event for all positions, times and
slopes in the proposition.

\section{Measurability of distances and low-cost sites}\label{03:regional}

Fix a closed ball $B$ and a countable dense set $D_B\subset B$.
By continuity, up to a null set, $\{\min_B W\le d\}$ equals
\[
 \bigcap_{j\ge1}\ \bigcup_{y\in D_B}\{W(y)<d+1/j\}\in\mathcal F(B).
\]
On the exceptional null set replace $H$ by a single regular
realization. The Borel $\sigma$-algebra for locally uniform
convergence of continuous fields is generated by evaluations at
rational points. For any Borel $U$, an event determined by the
modified field on $U$ agrees almost surely with one in $\mathcal F(U)$.
This holds for each evaluation and passes to complements and countable
unions. Hence stationarity and independence at distance greater than
$\ell$ hold for the modified field. We use this version below.

Fix $0<\mu\le\mu_0$. For $d=d_\mu$ take $\sigma(y,q)=\sigma_\mu(y,q)$.
For the reverse distance $d(y,z)=d_\mu(z,y)$ take
$\sigma(y,q)=\sigma_\mu(y,-q)$. In either case \eqref{03:sublevel} gives
\[
 \rho_\mu|q|\le\sigma(y,q)\le M_0|q|.
\]
If $H(p,y)\le\mu$ and $0<a<1$, convexity gives
$H(ap,y)\le a\mu<\mu$. Approximation of $ap$ by rational points
and passage to $a\uparrow1$ give
\[
 \sigma_\mu(y,q)=
 \sup_{\substack{p\in\mathbb Q^n\\ H(p,y)<\mu}}p\cdot q .
\]
Interpolate a minimizer $\gamma$ on a dyadic mesh of size $\delta$
in $[0,1]$. Move each interior vertex by at most $\delta^2$ to a
rational point. For the resulting polygon $\eta$, writing
$P_\delta$ for averaging on each mesh interval, we have
\[
 \|\dot\gamma-\dot\eta\|_1
 \le \|\dot\gamma-P_\delta\dot\gamma\|_1+2\delta\to0,\qquad
 \|\gamma-\eta\|_\infty\le\|\dot\gamma-\dot\eta\|_1 .
\]
By \eqref{03:density} the cost difference is at most
\[
 M_0\|\dot\gamma-\dot\eta\|_{L^1}
    +\|\dot\gamma\|_{L^1}\omega_\mu(\|\gamma-\eta\|_\infty)
\]
and tends to zero. For prescribed endpoints $y,z$ this proves
\[
 d(y,z)=\inf_{\eta}\int_0^1\sigma(\eta,\dot\eta)\,ds ,
\]
where the infimum is over the countable family of dyadic polygons
with rational interior vertices. Each integral is a limit of measurable
Riemann sums. The construction also applies to the continuous
densities used below. For a compact source $I$ and a closed
target $J$, choose countable dense subsets $I_0,J_0$.
By \eqref{03:distance-bd},
\[
 |d(y,z)-d(y',z')|\le M_0(|y-y'|+|z-z'|),\qquad
 d(I,J)=\inf_{y\in I_0,\,z\in J_0}d(y,z).
\]
Thus the distance between the two sets is measurable.

\section{Conditional mean of the remaining distance}\label{03:front}

\subsection{The region reached at a prescribed cost}

Fix a starting point $x$ and a target $J$ as in
Theorem~\ref{03:concentration}. Write
\[
 D=d(x,J),\qquad m=\E D,\qquad
 R_s=\{y:d(x,y)\le s\}\quad(s\ge0).
\]
Thus $\{x\}\subset R_s\subset\overline B_{s/\rho_\mu}(x)$.
For $s>0$ we record which rational points can be reached at
cost less than $r<s$, together with the field at those points,
\[
 B_{z,r}=\{d(x,z)<r\},\qquad
 \mathcal H_s=\sigma\{\mathbf 1_{B_{z,r}},\
              \mathbf 1_{B_{z,r}} H(p,z):
       z,p\in\mathbb Q^n,\ r\in(0,s)\cap\mathbb Q\}.
\]
Take $\mathcal H_0$ trivial. These $\sigma$-algebras are increasing.

\begin{lemma}\label{03:front-m}
The compact set $R_s$, the event $\{D\le s\}$ and the variable
$s\wedge D$ are $\mathcal H_s$-measurable. For $t\ge s\ge0$,
\begin{equation}\label{03:front-dpp}
 D=(s\wedge D)+d(R_s,J),\qquad
 d_H(R_s,R_t)\le(t-s)/\rho_\mu ,
\end{equation}
where $d_H$ denotes Hausdorff distance.
\end{lemma}

\begin{proof}
For $s>0$ we have
\[
 R_s=\overline{\{z\in\mathbb Q^n:d(x,z)<s\}} .
\]
In fact if $d(x,y)=s$, cutting a minimizer at cost $s-\delta$
gives $y_\delta$ with $d(x,y_\delta)=s-\delta$ and
$|y_\delta-y|\le\delta/\rho_\mu$. Approximate each $y_\delta$
inside the open sublevel by rational points. For closed $A$,
\[
 \{R_s\cap A\ne\varnothing\}
   =\bigcap_{j\ge1}\
     \bigcup_{\substack{z\in\mathbb Q^n\\\dist(z,A)<1/j}}
     \ \bigcup_{r\in(0,s)\cap\mathbb Q} B_{z,r}.
\]
Compactness of $R_s$ gives the reverse inclusion. These events
generate the Hausdorff Borel $\sigma$-algebra since every open set
is a countable union of closed balls. In particular
\[
 \{D\le s\}=\{R_s\cap J\ne\varnothing\}\in\mathcal H_s,\qquad
 \{s\wedge D\le r\}=\{D\le r\}\in\mathcal H_r\quad(0\le r<s).
\]
At time zero $R_0=\{x\}$ and $\{D=0\}=\{x\in J\}$.

For $D>s$ cut a minimizer from $x$ to $J$ at cost $s$, at a point
$z\in R_s$. The triangle inequality and optimality give
\[
 D-s\le\inf_{y\in R_s}d(y,J)\le d(z,J)=D-s .
\]
For $D\le s$ we have $R_s\cap J\ne\varnothing$. For
$y\in R_t\setminus R_s$ cut a minimizer to $y$ at the same cost.
Then
\[
 \rho_\mu\dist(y,R_s)\le d(R_s,y)\le d(x,y)-s\le t-s .
\]
Since $R_s\subset R_t$, both assertions in \eqref{03:front-dpp} follow.
\end{proof}

\subsection{Independence beyond the reached region}

Define $U(K)=\E d(K,J)$ for nonempty deterministic compact sets $K$.
In $U(R_s)$ we evaluate this deterministic function at the observed
set $R_s$. The estimate \eqref{03:distance-bd} gives
\begin{equation}\label{03:U}
 \max\big\{|d(K,J)-d(K',J)|,\ |U(K)-U(K')|\big\}
                 \le M_0d_H(K,K').
\end{equation}
For each $j$ approximate $K$ by the nearest nonempty subset
of $2^{-j}\Z^n\cap\overline B_j$ in Hausdorff distance, breaking
ties in a fixed order. These finite-valued Borel maps converge
to $K$. Thus \eqref{03:U} gives joint measurability of
$(K,\omega)\mapsto d(K,J)$. Since $x\in R_s\subset R_t$,
$0\le U(R_t)\le U(R_s)\le U(\{x\})=m$.

\begin{proposition}\label{03:conditional}
For deterministic $s\ge0$,
\begin{equation}\label{03:cond}
 \left|\E[D\mid\mathcal H_s]-(s\wedge D)-U(R_s)\right|
                \le M_0(\ell+5)\quad\text{almost surely}.
\end{equation}
\end{proposition}

\begin{proof}
At $s=0$ both $\E[D\mid\mathcal H_0]$ and $U(R_0)$ equal $m$.
Fix $s>0$.
Let $\mathcal Q$ be the finite family of closed grid cubes of diameter
at most one meeting $\overline B_{s/\rho_\mu}(x)$. For a nonempty subfamily
$i\subset\mathcal Q$ let
\[
 E_i=\{\{Q\in\mathcal Q:Q\cap R_s\ne\varnothing\}=i\},
 \qquad C_i=\bigcup_{Q\in i}Q .
\]
Write $K^{+r}=K+\overline B_r$ for $r>0$ and set
\[
 J_i=C_i^{+2},\qquad J_i'=J_i^{+(\ell+2)} .
\]
The $E_i$ are an $\mathcal H_s$-measurable partition, with boundary
hits included. On $E_i$,
\begin{equation}\label{03:close-sets}
 R_s\subset C_i\subset R_s^{+1},\qquad
 R_s\subset J_i'\subset R_s^{+(\ell+5)}.
\end{equation}

\smallskip
\noindent\emph{Interior observations.}
We first prove
\begin{equation}\label{03:inside}
 A\in\mathcal H_s\quad\Longrightarrow\quad
                       A\cap E_i\in\mathcal F(J_i).
\end{equation}
With $\chi_i(y)=\min\{1,(2-\dist(y,C_i))_+\}$ replace the density by
\[
 \sigma_i(y,q)=\chi_i(y)\sigma(y,q)+(1-\chi_i(y))M_0|q| .
\]
It is at least $\sigma$, agrees with $\sigma$ on $C_i^{+1}$,
and uses no observations outside $J_i$. Let $d_i,R_{s,i}$ denote
the resulting distance and reached set. Then $R_{s,i}\subset R_s$.
By Section~\ref{03:regional}, $E_i'$, the event that $R_{s,i}$
meets exactly the cubes in $i$, belongs to $\mathcal F(J_i)$.

On $E_i$, every prefix of a path from $x$ of cost at most $s$
ends in $R_s\subset C_i$. The cost of that path is unchanged, so
$R_s=R_{s,i}$ and $E_i\subset E_i'$. Conversely, on $E_i'$
suppose such a path $\gamma$ first reaches distance one from $C_i$
at time $t$. Then
\[
 d_i(x,\gamma(t))\le\int_0^t\sigma_i(\gamma,\dot\gamma)\,dr
 =\int_0^t\sigma(\gamma,\dot\gamma)\,dr\le s ,
\]
contrary to $R_{s,i}\subset C_i$. Hence $R_{s,i}=R_s$ on $E_i'$
and $E_i=E_i'\in\mathcal F(J_i)$.

On $E_i$, every path from $x$ of cost less than $r<s$ stays
in $C_i$. Since $d_i\ge d$,
\[
 \mathbf 1_{E_i}\mathbf 1_{B_{z,r}}
 =\mathbf 1_{E_i}\mathbf 1_{\{d_i(x,z)<r\}} .
\]
If $z\notin J_i$ this product vanishes. Otherwise $H(p,z)$ is
$\mathcal F(J_i)$-measurable. This proves \eqref{03:inside} on the
generators and hence on $\mathcal H_s$.

\smallskip
\noindent\emph{The exterior cost.}
Put $Z_i=d(J_i',J)$, $r_i(y)=\dist(y,J_i)$ and
$O_i=\{y:r_i(y)\ge\ell+1\}$. To show that $Z_i$ is
$\mathcal F(O_i)$-measurable, use the density
\[
 \widetilde\sigma_i(y,q)
  =\theta_i(y)\sigma(y,q)+(1-\theta_i(y))M_0|q|,
 \qquad
 \theta_i(y)=\min\{1,(r_i(y)-\ell-1)_+\}.
\]
Let $\widetilde d_i$ denote the corresponding distance. When
$J_i'\cap J\ne\varnothing$, both distances from $J_i'$ to $J$
vanish. Otherwise let $\gamma$ minimize $d(J_i',J)$, and let $t$
be its last visit to $J_i'$. Then $\theta_i(\gamma(r))=1$ for
$r>t$, so
\[
 Z_i\le\widetilde d_i(J_i',J)
 \le\int_t^1\widetilde\sigma_i(\gamma,\dot\gamma)\,dr
 =\int_t^1\sigma(\gamma,\dot\gamma)\,dr\le Z_i .
\]
Thus $Z_i=\widetilde d_i(J_i',J)$ is $\mathcal F(O_i)$-measurable
by the polygon formula.

For $A\in\mathcal H_s$, \eqref{03:inside} and
$\dist(J_i,O_i)\ge\ell+1$ give
\[
 \E[\mathbf 1_{A\cap E_i}Z_i]=\PP(A\cap E_i)U(J_i'),\qquad
 \mathbf 1_{E_i}\E[Z_i\mid\mathcal H_s]=\mathbf 1_{E_i}U(J_i').
\]
On $E_i$ apply \eqref{03:U} to the nested sets in
\eqref{03:close-sets}. We obtain
\[
 0\le d(R_s,J)-Z_i\le M_0(\ell+5),\qquad
 0\le U(R_s)-U(J_i')\le M_0(\ell+5).
\]
Condition the first inequality on $\mathcal H_s$. Since
$E_i\in\mathcal H_s$, on $E_i$ we have
\[
 \E[d(R_s,J)\mid\mathcal H_s],\ U(R_s)
 \ \in\ [U(J_i'),\,U(J_i')+M_0(\ell+5)] .
\]
The interval has length $M_0(\ell+5)$. The partition and
\eqref{03:front-dpp} now give \eqref{03:cond}.
\end{proof}

\section{Distance concentration uniform in energy: stopping times}\label{03:stopping}

\begin{proof}[Proof of Theorem~\ref{03:concentration}]
Write $r=\dist(x,J)$. If $r=0$ the conclusion is immediate.
The straight segment gives $0\le D\le T:=M_0r$. In
\eqref{03:cond} the observed cost increases and the expected
remaining cost decreases. To bound the sum of their variations, set
\[
 \tau(s)=s+m-U(R_s),\qquad 0\le s\le T .
\]
We have $\tau(0)=0$, $\tau(T)\le T+m$ and, for $0\le s\le t\le T$,
\begin{equation}\label{03:clock}
 \begin{aligned}
 |(t\wedge D)+U(R_t)-(s\wedge D)-U(R_s)|
     &\le \tau(t)-\tau(s)\\
     &\le(1+M_0/\rho_\mu)(t-s).
 \end{aligned}
\end{equation}
The first bound follows from monotonicity of $U(R_s)$, and the
second from \eqref{03:front-dpp} and \eqref{03:U}.
Choose a deterministic partition $0=s_0<\cdots<s_N=T$ of mesh at
most $(1+M_0/\rho_\mu)^{-1}$ and put
\[
 \mathcal H_i'=\mathcal H_{s_i},\qquad
 Y_i=\E[D\mid\mathcal H_i'],\qquad
 I_j=\min\big(\{i:\tau(s_i)\ge j\}\cup\{N\}\big).
\]
For $i<N$ the event $\{I_j\le i\}=\{\tau(s_i)\ge j\}$ belongs
to $\mathcal H_i'$. Hence the $I_j$ are nondecreasing stopping
times. With $k=\lceil T+m\rceil+1$ we have $I_0=0$ and $I_k=N$.
By \eqref{03:clock} a single mesh interval increases $\tau$ by
at most one. Thus for $I_j<N$,
\[
 j\le \tau(s_{I_j})\le\tau(s_{I_{j+1}})\le j+2 .
\]
For $I_j=N$ both times agree. Apply \eqref{03:cond} simultaneously
at the finitely many $s_i$, then use \eqref{03:clock} to obtain
\[
 X_j=Y_{I_{j+1}}-Y_{I_j},\qquad
 |X_j|\le 2+2M_0(\ell+5)=:C_0.
\]
For $A\in\mathcal H_{I_j}'$ the event
$A\cap\{I_j<i\le I_{j+1}\}$ lies in $\mathcal H_{i-1}'$. Hence
\[
 \E[\mathbf 1_A X_j]=
 \sum_{i=1}^N\E\big[\mathbf 1_{A\cap\{I_j<i\le I_{j+1}\}}
                      (Y_i-Y_{i-1})\big]=0 .
\]
Use the chord of $e^{\lambda x}$ on $[-C_0,C_0]$ and
$\E[X_j\mid\mathcal H_{I_j}']=0$ to get
\[
 \E[e^{\lambda X_j}\mid\mathcal H_{I_j}']
 \le\cosh(\lambda C_0)\le e^{\lambda^2C_0^2/2}.
\]
Since $D=D\wedge T$ is $\mathcal H_T$-measurable,
\[
 \sum_{j<k}X_j=Y_N-Y_0=D-m,\qquad
 \E e^{\lambda(D-m)}\le e^{k\lambda^2 C_0^2/2}
\]
by successive conditioning. For $\lambda=a/(kC_0^2)$ this gives
$\PP\{\pm(D-m)\ge a\}\le e^{-\lambda a+k\lambda^2 C_0^2/2}$, so
\[
 \PP\{|D-m|\ge a\}\le 2\exp\left(-\frac{a^2}{2kC_0^2}\right),
 \qquad k\le2M_0r+2 .
\]
This is \eqref{03:concentration-rate}. The mesh size depends on
$\rho_\mu$, but the bound on $k$ does not.
\end{proof}

\section{Uniform plane errors: travel and waiting costs}\label{03:net}

\subsection{Search radius for a low-cost site: independent trials}

\begin{lemma}\label{03:packing}
Let $F$ be as in \eqref{03:law}. For every deterministic $x$,
$d>0$, $a\ge1$ and $k\ge k_0(n,\ell)$,
\[
 \PP\left\{\min_{\overline B_{k(a/F(d))^{1/n}}(x)}W>d\right\}
                  \le e^{-ck^n a}.
\]
\end{lemma}

\begin{proof}
Take $r=k(a/F(d))^{1/n}$ and
$\mathcal N=(x+(\ell+4)\Z^n)\cap\overline B_{r-1}(x)$.
For $k$ large, $\#\mathcal N\ge cr^n$. The closed unit balls at
these points have pairwise distance greater than $\ell$. The field
on each ball is independent of the field on the union of the others. Thus
\[
 \begin{aligned}
 \PP\{\min_{\overline B_r(x)} W>d\}
 &\le\prod_{z\in\mathcal N}\PP\{\min_{\overline B_1(z)} W>d\}\\
 &=(1-F(d))^{\#\mathcal N}
 \le e^{-cr^n F(d)}=e^{-ck^n a}.
 \end{aligned}
\]
\end{proof}

\subsection{Plane errors on a grid: union bound and interpolation}

Fix $D,T,M,m,d_*$ as in Proposition~\ref{03:affine}. Set $R=1/\eps$.
Choose deterministic nets of mesh $1,1,R^{-1}$ in $\overline B_{DR}$,
$[\log(e/\eps),TR]$ and $\overline B_M$, respectively.
If $TR<\log(e/\eps)$ the time net is empty. At each triple test
\eqref{03:lower-node} and, for $h(p)\ge R^{-1}$, \eqref{03:upper-node}.
The number of distance tests is at most
\[
 \underbrace{CR^n\cdot CR\cdot CR^n}_{\text{triples }(x,s,p)}
 \ \underbrace{C(1+TR)^n}_{\text{points in the comparison ball}}
 \le CR^{3n+1}.
\]
At each position and time with $w_F^\eps(s)<s$, test
\eqref{03:well-node} with a deterministic $d_s$. Also test the depth
$d_*$ at every position, even if the time net is empty. These tests
number at most $CR^n(1+R)$. With $k\ge k_0$ and
$\min\{ck^2,c'k^n\}\ge 3n+1+m$, the union bound gives
\[
 \PP\{\text{some test fails}\}
 \le CR^{3n+1}\big(\eps^{ck^2}+\eps^{c'k^n}\big)\le C_m\eps^m.
\]
Moving the center by at most one increases the distance to the
$d_*$-site to at most $(k+1)(\log(e/\eps)/F(d_*))^{1/n}$.

For a nearest triple $(x',s',p')$ and $s\ge\log(e/\eps)$, \eqref{03:lip} and
\eqref{03:cone} imply
\[
 \begin{aligned}
 |E_p(x,s)-E_p(x',s')|&\le C_M(|x-x'|+|s-s'|),\\
 |E_p(x',s')-E_{p'}(x',s')|&\le
   s'\big(V+\Lip(h|_{\overline B_M})\big)|p-p'|.
 \end{aligned}
\]
For the second line, shift the planes to agree at $x'$ and use
\[
 \left|(u_p^1-u_{p'}^1)(x',s')-(p-p')\cdot x'\right|
 \le \max_{|y-x'|\le Vs'} |(p-p')\cdot(y-x')|\le Vs'|p-p'| .
\]
Consequently
\[
 |E_p(x,s)-E_{p'}(x',s')|\le C_M(2+s'/R)\le C_{M,T}\sqrt{s\log(e/\eps)}.
\]
Since $s'\le s+1\le2s$, \eqref{03:scale-w} gives
$w_F^\eps(s')\le2w_F^\eps(s)$. For $s<\log(e/\eps)$ use \eqref{03:det-cap}.
This gives \eqref{03:affine-rate} on the whole ball needed for
Proposition~\ref{tr:power}.


\addtocontents{toc}{\protect\GuideMark{\protect\GuideRate{randomvis}}}
\chapter[Fluctuations of half-space costs\protect\BookmarkResult{Theorem D}]{Fluctuations of half-space costs: \mbox{\GuideRate{randomvis}}}\label{app:04}

Proposition~\ref{04:concentration} bounds the fluctuations
$m_S-\E m_S$ of the cost of reaching $S$. For a half-space,
Section~\ref{04:mean-prep} uses this bound to estimate the mean cost
and Section~\ref{04:localcell} uses it to control the local corrector.
We prove \eqref{04:concbound} first for compact targets, then for
half-spaces by approximation from within. Throughout this appendix
we assume \eqref{04:smooth}. Only the metric bounds in
\eqref{04:distance} and the dependence range enter the concentration
constants.

\section{Localization of the cost by an exponential barrier}

We work at unit energy with
\[
 H_\mu(p,X)=\mu^{-1}H(\sqrt\mu\,p,X/\sqrt\mu),\qquad
 0<\mu\le\mu_0 .
\]
In this appendix $\mathcal F(U)$ records $H_\mu$ on $U$ for all
momenta. Its dependence range is at most $\ell_*=\sqrt{\mu_0}\ell$.
The bounds on the metric and its gradient are uniform in $\mu$.
First let $S$ be a deterministic compact union of closed unit balls.
Write
\[
 m=m_S,\qquad R_t=\{m\le t\},\qquad K^{+b}=K+\overline B_b
 \quad(b\ge0).
\]
By \eqref{04:distance}, $R_t$ is compact. At any local minimum
off $S$ a constant lower test in \eqref{04:metric} gives
$0\ge1$. Hence $R_0=S$ and $\overline{\{m<t\}}=R_t$ for $t>0$.
For each compact $K\supset S$,
\begin{equation}\label{04:enclose}
 m|_{\partial K}\ge d>0 \quad\Longrightarrow\quad \{m<d\}\subset K .
\end{equation}
Otherwise the minimum of $m$ on the closed exterior is attained
below $d$ by coercivity, hence off $\partial K$.

For $X\notin R_s$ put $d=\dist(X,R_s)$ and choose $c>0$ so that
$nc+\Lambda c^2<2$. On $B_d(X)$ the function
$\phi(Y)=c(d-\sqrt{1+|Y-X|^2})$ satisfies
\[
 -\tfrac12\Delta\phi+H_\mu(D\phi,Y)
 \le\tfrac n2 c+\tfrac\Lambda2 c^2<1,\qquad
 \phi\le0\le m-s\quad\text{on }\partial B_d(X).
\]
Comparison at $X$ and the inclusion $R_s\subset R_t$ give
\begin{equation}\label{04:haus}
 \begin{aligned}
 m(X)-s&\ge c(\dist(X,R_s)-1) &&(X\notin R_s),\\
 d_H(R_s,R_t)&\le1+c^{-1}(t-s) &&(0\le s\le t).
 \end{aligned}
\end{equation}

\begin{lemma}\label{04:local}
Let $m_1,m_2$ be the metrics of $S$ in two fields with the same
bounds, and let $R_t^i=\{m_i\le t\}$. If the fields agree on
$R_t^1$, then
\begin{equation}\label{04:inside}
 m_1\le m_2+C e^{\alpha(m_2-t)}\quad\text{on }R_t^1,\qquad
 |m_1-m_2|\le1\quad\text{on }R_{t-A_0}^1
\end{equation}
for $\alpha,C,A_0>0$ depending only on $n,\lambda,\Lambda$.
Negative sublevels are empty.
\end{lemma}

\begin{proof}
For $t>0$ choose $\alpha>0$ with $\alpha M_0^2/2\le1$ and set
\[
 k=\max_{\{m_1=t\}}(t-m_2)_+,\qquad
 \phi(z)=z+k e^{\alpha(z-t+k)} .
\]
Since $H_\mu(0,X)=0$, convexity gives
$H_\mu(\theta p,X)\ge\theta H_\mu(p,X)$ for $\theta\ge1$.
On $\{m_1<t\}\setminus S$ the two fields coincide, $\phi'\ge1$
and $\phi''=\alpha(\phi'-1)$. Thus
\[
 \begin{aligned}
 -\tfrac12\Delta\phi(m_2)+H_\mu(D\phi(m_2),X)
 &\ge \phi'(m_2)\big(-\tfrac12\Delta m_2+H_\mu(Dm_2,X)\big)
       -\tfrac12\phi''(m_2)|Dm_2|^2\\
 &\ge1+(\phi'(m_2)-1)(1-\alpha M_0^2/2)\ge1 .
 \end{aligned}
\]
On $S$ we have $\phi(m_2)\ge0$, and on $\{m_1=t\}$,
$\phi(m_2)\ge\phi(t-k)=t$. For $0<\eta<1$, convexity gives
\[
 -\tfrac12\Delta((1-\eta)m_1)+H_\mu((1-\eta)Dm_1,X)\le1-\eta .
\]
Compare $(1-\eta)m_1$ with $\phi(m_2)$ and let $\eta\downarrow0$.
Thus $m_1\le\phi(m_2)$ on $R_t^1$.

To control $k>0$, take $X$ with $m_1(X)=t$ and $m_2(X)=t-k$.
By \eqref{04:distance},
\[
 t\le M_0\dist(X,S),\qquad
 t-k\ge c(\dist(X,S)-1)\ge c(t/M_0-1).
\]
Set $d=1/\alpha$. If $t-k\le d$, this already bounds $t$ and $k$.
Otherwise \eqref{04:haus} gives $Y\in R_{t-k-d}^2$ with
$|Y-X|\le1+c^{-1}d$. Since $m_2\ge t-k$ on $\partial R_t^1$,
\eqref{04:enclose} gives $Y\in R_t^1$. Hence
\[
 t-M_0(1+c^{-1}d)\le m_1(Y)
 \le \phi(t-k-d)=t-k-d+ke^{-\alpha d}.
\]
It follows that $k(1-e^{-1})\le M_0(1+c^{-1}d)-d$.
This bounds $k$ uniformly in $t$. Taking $C\ge\sup_{t>0} k e^{\alpha k}$
gives the first inequality in \eqref{04:inside} and
$m_2\ge t-C$ on $\partial R_t^1$.

For $t>2C+2$ apply \eqref{04:enclose} to $m_2$ and $R_t^1$.
On the resulting smaller set $R_{t-C-1}^2$ the fields agree,
so we can reverse the argument there. In particular,
\[
 \begin{aligned}
 m_2|_{\partial R_t^1}\ge t-C
    &\ \Longrightarrow\ R_{t-C-1}^2\subset R_t^1,\\
 m_1|_{\partial R_{t-C-1}^2}\ge t-2C-1
    &\ \Longrightarrow\ R_{t-2C-2}^1\subset R_{t-C-1}^2 .
 \end{aligned}
\]
Choose $A_0>2C+2$ with $Ce^{-\alpha(A_0-C-1)}\le1$.
At every $X\in R_{t-A_0}^1$ we have
\[
 \begin{aligned}
 m_2-m_1&\le Ce^{\alpha(m_1-t+C+1)}\le1,\\
 m_1-m_2&\le Ce^{\alpha(m_2-t)}\le 1\qquad\text{if }m_2\le m_1 .
 \end{aligned}
\]
For $t<A_0$ the smaller sublevel is empty. At $t=0$ both metrics
vanish on $S$.
\end{proof}

\section{Deterministic approximations of the reached sets}

We observe the field on a deterministic region $U$. A completion
is an admissible field agreeing with these observations on $U$.
We need an approximation to $R_t$ valid for every such completion.

Fix $\mu>0$ and the constants in \eqref{04:smooth}. The resulting
bounds through order three give compactness of the closure
$\mathcal C$ of the rescaled fields in the local $C^2$ topology by
Arzel\`a--Ascoli. Limits retain \eqref{04:quadratic}, the lower
Hessian bound $\nu I$ and locally Lipschitz second derivatives, which suffice
for Proposition~\ref{04:metricprop}. On $\mathcal C$ this topology
agrees with locally uniform convergence by compactness. Thus
evaluations on a countable dense set generate the Borel
$\sigma$-algebra, and we may work with the induced law on $\mathcal C$.

For Borel $U$, let $\pi_U$ record the evaluations on a countable
dense subset of $\R^n\times U$. Then $\mathcal F(U)=\sigma(\pi_U)$
and $\pi_U(\mathcal C)$ is compact and metrizable. For continuous
$F:\mathcal C\to\R$ and $\xi_j\to\xi$ in this image, take a
subsequence attaining the limsup along which maximizers converge
to $H_*$. Then $\pi_U H_*=\xi$ and
\[
 \limsup_{j\to\infty}\max_{\pi_U H'=\xi_j} F(H')
 =F(H_*)\le\max_{\pi_U H'=\xi}F(H')
\]
by continuity. The same argument applies to pairs of completions.
Thus the maxima are upper semicontinuous in the observations.
The resulting Borel events pull back to the original probability
space on the full-measure regularity event.

For $t>0$ the map $H_\mu\mapsto R_t$ is continuous in Hausdorff
distance. In fact, if $H_j\to H_\mu$ in $\mathcal C$, the metrics
$m_j\to m$ locally uniformly by Proposition~\ref{04:metricprop}.
The sublevels $R_t^j=\{m_j\le t\}$ lie in $S^{+(1+t/c)}$.
Consequently
\[
 X_j\in R_t^j,\quad X_j\to X
 \quad\Longrightarrow\quad m(X)=\lim_jm_j(X_j)\le t .
\]
Conversely, for $\eta>0$ take a finite $\eta$-net of $R_t$ in
$\{m<t\}$, using $\overline{\{m<t\}}=R_t$. For large $j$ every net
point belongs to $R_t^j$, hence $R_t\subset(R_t^j)^{+\eta}$.
These inclusions give $d_H(R_t^j,R_t)\to0$.

Partition the nonempty compact sets containing $S$ into countably
many nonempty Borel classes $\mathcal K_i$ of Hausdorff diameter
at most one. For instance, use Hausdorff balls of radius $1/2$
around finite rational nets enlarged by $S$, removing previously
covered sets. With $b_0=1+c^{-1}(A_0+2M_0+4)$ set
\[
 K_i=\overline{\bigcup_{K\in\mathcal K_i}K^{+1}},\qquad
 U_i=K_i^{+b_0}.
\]
Each $K_i$ is a compact union of closed unit balls since it equals
$(\overline{\bigcup_{K\in\mathcal K_i}K})^{+1}$. If $R_t\in\mathcal K_i$,
then
\[
     R_t^{+1}\subset K_i\subset R_t^{+2}.
\]
By \eqref{04:haus}, the choice of $b_0$ ensures
\[
 R_{t+A_0+2M_0+4}\subset R_t^{+b_0}\subset U_i
 \qquad (R_t\in\mathcal K_i).
\]

For a constant $C_0$ fixed below, call $A_i(t)$ the event that
\begin{equation}\label{04:observed}
 d_H(\{m'\le t\},K_i)\le C_0,\quad
 \sup_{\partial K_i}|m'-t|\le C_0,\quad
 \sup_{K_i}|m'-m''|\le C_0
\end{equation}
for all completions of the restriction to $U_i$, with $m',m''$
their metrics of $S$. The compactness argument shows that
$A_i(t)\in\mathcal F(U_i)$.

For the actual field choose $i$ with $R_t\in\mathcal K_i$.
Every completion agrees with that field on
$R_{t+A_0+2M_0+4}$. By Lemma~\ref{04:local},
\[
 |m'-m|\le1\quad\text{on }R_{t+2M_0+4}\supset K_i,\qquad
 R_{(t-1)_+}\subset\{m'\le t\}\subset R_{t+2}.
\]
For $t<1$ the left inclusion uses $R_0=S$. On $\partial R_{t+2}$
we have $m'\ge t+1$, so \eqref{04:enclose} gives the right inclusion.
Using \eqref{04:haus} and $R_t^{+1}\subset K_i\subset R_t^{+2}$,
\[
 \begin{aligned}
 \{m'\le t\}&\subset K_i^{+(1+2/c)},\qquad
 K_i\subset \{m'\le t\}^{+(3+1/c)},\\
 t-1&\le m'\le t+2M_0+1\quad\text{on }\partial K_i,\qquad
 \sup_{K_i}|m'-m''|\le2 .
 \end{aligned}
\]
Thus $C_0=3+2/c+2M_0$ suffices in \eqref{04:observed}.
In particular, $\bigcup_i A_i(t)=\mathcal C$.

\section{Conditional mean of the remaining cost}

At integer level $j\ge1$, let
\[
 E_i(j)=A_i(j)\setminus\bigcup_{k<i} A_k(j).
\]
These events partition $\mathcal C$. If $A_i(j)\cap A_k(j)$
is nonempty, then
\[
 d_H(K_i,K_k)\le d_H(K_i,R_j)+d_H(R_j,K_k)\le2C_0 .
\]
Hence
\begin{equation}\label{04:event}
 E_i(j)=A_i(j)\setminus
     \bigcup_{\substack{k<i\\d_H(K_k,K_i)\le2C_0}} A_k(j)
 \ \in\ \mathcal F(K_i^{+(b_0+2C_0)}).
\end{equation}
For $1\le s\le j$ we also have
\begin{equation}\label{04:nested}
 E_k(s)\cap E_i(j)\ne\varnothing
       \quad\Longrightarrow\quad
 K_k\subset R_s^{+C_0}\subset R_j^{+C_0}
       \subset K_i^{+2C_0}
\end{equation}
for a realization in the intersection. The inclusion between the
outer sets is deterministic.

Fix $X$ and set $\mathcal H_0=\{\varnothing,\mathcal C\}$.
For $j\ge1$ define
\[
 \mathcal H_j=\sigma\big\{ E_k(s)\cap F:
             1\le s\le j,\ F\in\mathcal F(U_k),\ k\ge1\big\},
 \qquad Y_j=\E[m(X)\mid\mathcal H_j].
\]
Write $Y_0=\E m(X)$. Fix $E=E_i(j)$ and define
\[
 U_i'=K_i^{+(b_0+4C_0)},\qquad \widetilde K_i=(U_i')^{+(1+\ell_*)}.
\]
For $1\le s\le j$ and $F\in\mathcal F(U_k)$, if $E_k(s)$
meets $E$, then \eqref{04:event} and \eqref{04:nested} give
\[
 E_k(s)\cap F\in\mathcal F(K_k^{+(b_0+2C_0)})
 \subset\mathcal F(K_i^{+(b_0+4C_0)})=\mathcal F(U_i').
\]
Otherwise $(E_k(s)\cap F)\cap E=\varnothing$. Since
$E\in\mathcal F(U_i')$, the class
$\{A:A\cap E\in\mathcal F(U_i')\}$ is a $\sigma$-algebra containing
the generators. In particular
\[
 A\cap E\in\mathcal F(U_i')\qquad(A\in\mathcal H_j).
\]

We claim that, almost surely on $E$,
\begin{equation}\label{04:conditional}
 \begin{cases}
  |Y_j-m(X)|\le 2C_0, &X\in K_i,\\
  |Y_j-j-\E m_{K_i}(X)|\le C, &X\notin K_i .
 \end{cases}
\end{equation}
If $X\in K_i$, let $m_i^*(X)$ be the largest value of $m'(X)$
over completions of the field on $U_i$. By construction
$\mathbf1_E m_i^*(X)$ is $\mathcal H_j$-measurable. Taking conditional
expectations in \eqref{04:observed} gives
\[
 \begin{aligned}
 \mathbf1_E|Y_j-m_i^*(X)|
 &\le\E\big[\mathbf1_E|m(X)-m_i^*(X)|\mid\mathcal H_j\big]
 \le C_0\mathbf1_E,\\
 \mathbf1_E|Y_j-m(X)|&\le 2C_0\mathbf1_E .
 \end{aligned}
\]

For $X\notin K_i$ we first show the pathwise bound
\begin{equation}\label{04:pasting}
 |m(X)-j-m_{K_i}(X)|\le C_0\qquad\text{on }E.
\end{equation}
Use the competitors
\[
 \begin{aligned}
 v&=\begin{cases}
 0 &\text{on }K_i,\\
 \max\{0,m-j-C_0\}&\text{off }K_i,
 \end{cases}
 &
 w&=\begin{cases}
 m&\text{on }K_i,\\
 \max\{m,j-C_0+m_{K_i}\}&\text{off }K_i .
 \end{cases}
 \end{aligned}
\]
On $\partial K_i$ we have $m-j-C_0\le0$ and
$j-C_0+m_{K_i}\le m$. Thus $v,w$ are continuous, and at the
interface any upper test also touches $0,m$, respectively.
Both are global subsolutions. Since $v|_{K_i}=0$ and $w|_S=0$,
maximality gives $v\le m_{K_i}$ and $w\le m$, proving
\eqref{04:pasting}.

To use independence, enlarge $K_i$ to $\widetilde K_i$.
By Proposition~\ref{04:metricprop}, $Z_i=m_{\widetilde K_i}(X)$
is continuous in the field and constant over all completions of
the observations on $\R^n\setminus\widetilde K_i$. Thus $Z_i$ is
measurable with respect to this exterior field. Since
$\dist(U_i',\R^n\setminus\widetilde K_i)\ge1+\ell_*$, we have
\[
 \begin{aligned}
 \E[\mathbf1_A\mathbf1_E Z_i]&=\PP(A\cap E)\,\E Z_i
                     &&(A\in\mathcal H_j),\\
 \mathbf1_E\E[Z_i\mid\mathcal H_j]&=\mathbf1_E\E Z_i .
 \end{aligned}
\]
By \eqref{04:target}, $|m_{K_i}(X)-Z_i|\le M_0(b_0+4C_0+1+\ell_*)$.
Using \eqref{04:pasting}, we obtain on $E$,
\[
 \begin{aligned}
 |Y_j-j-\E m_{K_i}(X)|
 &\le\E[|m(X)-j-Z_i|\mid\mathcal H_j]
          +|\E Z_i-\E m_{K_i}(X)|\\
 &\le C_0+2M_0(b_0+4C_0+1+\ell_*) .
 \end{aligned}
\]
This proves \eqref{04:conditional}.

\section{Concentration for compact targets and half-spaces}

On $E_i(j)\cap E_k(j+1)$ we have
\[
 d_H(K_i,K_k)\le 2C_0+d_H(R_j,R_{j+1})
             \le 2C_0+1+c^{-1}=:d .
\]
If $X$ belongs to both sets or to neither, \eqref{04:conditional}
and \eqref{04:target} give
\[
 |Y_{j+1}-Y_j|\le
 \begin{cases}
 4C_0,&X\in K_i\cap K_k,\\
 1+2C+M_0d,&X\notin K_i\cup K_k .
 \end{cases}
\]
If $X$ belongs to just one set, write $K$ for the other and $s$
for its level. Then $\dist(X,\partial K)\le d$, hence
\[
 \begin{aligned}
 |m(X)-s|&\le C_0+M_0d,\qquad \E m_K(X)\le M_0d,\\
 |Y_{j+1}-Y_j|&\le2C_0+|m(X)-s|+\E m_K(X)+C .
 \end{aligned}
\]
At level zero take $K_i=S$. The same bounds hold since
$Y_0=\E m_S(X)$, $m|_S=0$ and $d_H(S,K_k)\le1+c^{-1}+C_0$ on
$E_k(1)$. Thus $|Y_{j+1}-Y_j|\le C_1$ almost surely for every $j\ge0$.

Let $J=\lceil M_0\dist(X,S)+C_0+2\rceil$. On $E_i(J)$ we have
\[
 m(X)<J-C_0\le\inf_{\partial K_i}m .
\]
By \eqref{04:enclose}, $X\in K_i$, hence $|Y_J-m(X)|\le2C_0$.
As in Appendix~\ref{app:03}, the chord bound for the exponential
on $[-C_1,C_1]$ and $\E[Y_{j+1}-Y_j\mid\mathcal H_j]=0$ give
\[
 \E[e^{\theta(Y_{j+1}-Y_j)}\mid\mathcal H_j]
 \le\cosh(\theta C_1)\le e^{\theta^2 C_1^2/2}.
\]
Iterating for $\theta$ and $-\theta$ gives, for $\theta>0$,
\[
 \PP\{|Y_J-Y_0|>a\}
 \le e^{-\theta a}\sum_\pm \E e^{\pm\theta(Y_J-Y_0)}
 \le 2e^{-\theta a+J\theta^2 C_1^2/2}.
\]
Set $\theta=a/(JC_1^2)$. Since $|Y_J-m(X)|\le2C_0$,
\[
 \PP\{|m(X)-\E m(X)|>a+2C_0\}
       \le 2\exp\!\left(-\frac{a^2}{2JC_1^2}\right).
\]
Here $J\le C(1+\dist(X,S))$. For thresholds $a\ge4C_0$ use
$a-2C_0\ge a/2$. For $a<4C_0$ enlarge the prefactor in
\eqref{04:concbound}.

Finally take $S_j=(\overline B_j\cap\{X\cdot e\le-1\})+\overline B_1$,
$j\ge2$, as in the proof of Proposition~\ref{04:metricprop}. Then
\[
 S_j\uparrow\Pi_0,\qquad
 0\le m_{S_j}(X)\le M_0\dist(X,S_2),\qquad
 m_{S_j}(X)\downarrow m_{\Pi_0}(X).
\]
The expectations converge by dominated convergence. Fatou's
lemma and the compact estimate give
\[
 \begin{aligned}
 \PP\{|m_{\Pi_0}(X)-\E m_{\Pi_0}(X)|>a\}
 &\le\liminf_j\PP\{|m_{S_j}(X)-\E m_{S_j}(X)|>a\}\\
 &\le C\exp\!\left(-\frac{ca^2}{1+\dist(X,\Pi_0)}\right),
 \end{aligned}
\]
since $\dist(X,S_j)\downarrow\dist(X,\Pi_0)$. By stationarity the
same estimate holds for $\Pi_r$. This proves \eqref{04:concbound}
for the half-spaces used in \eqref{04:fixedplane}.

\addtocontents{toc}{\protect\GuideMark{\protect\GuideExample{ex:trap}}}
\chapter[Brownian survival without (D5)\protect\BookmarkResult{Example \ref*{ex:trap}}]{Brownian survival without (D5): \mbox{\GuideExample{ex:trap}}}\label{app:survival}

In Example~\ref{ex:trap} the minimum of $H$ varies with position,
so (D5) fails. By \eqref{trap:transform}, the logarithmic rate follows
from the two bounds on $-\log Z_0$ in Lemma~\ref{trap:survival}.
Confinement in an empty ball gives the upper bound and also yields
\eqref{trap:window} for Corollary~\ref{trap:decay}. For the lower bound
we use the density of obstacles to estimate the first Dirichlet
eigenvalue.

Let $W$ be the potential of Example~\ref{ex:trap}, with
$\phi\ge w_0>0$ on $B_{1/2}$. Its retained centers are more
than four units apart, so $0\le W\le1$. For a fixed realization,
write $\PP_y,\E_y$ for the law and expectation of Brownian motion
with generator $\Delta/2$ starting at $y$. Recall
\[
Z_y(s)=\E_y\exp\left(-\int_0^s W(B_r)\,dr\right).
\]
Probabilities $\PP$ without a subscript concern only $\mathcal N$.
All constants below are deterministic and may depend on $n,w_0$.

We first estimate $Z_0(S)$ at dyadic times $S=2^j$, then use
monotonicity to pass to all sufficiently large $S$.

\section{Upper bound on the error: confinement in an empty ball}

For each fixed $D\ge1$ we prove that almost surely, for all
sufficiently large dyadic $S$,
\begin{equation}\label{trap:window}
 -\log\E_y e^{-\lambda\int_0^s W(B_r)\,dr}
 \le C\lambda\sqrt S+\frac{Cs}{(\log S)^{2/n}}
 \qquad(|y|\le DS,\ s\ge0,\ \lambda\ge1).
\end{equation}
The threshold is independent of $s$ and $\lambda$. We use
$\lambda=1$ in \eqref{trap:transform} and $\lambda=\sigma^{-2}$
in \eqref{trap:sigma}.

Take $R=(a\log S)^{1/n}$ with $2^n|B_1|a<n/4$. Cover $\overline B_{DS}$
by at most $C_D S^{n/2}$ cubes of diameter $\sqrt S$.
In each cube a lattice of spacing $3(R+1)$ gives at least
$c S^{n/2}/(R+1)^n$ disjoint balls of radius $R+1$.
Each ball is empty with probability
\[
 e^{-|B_1|(R+1)^n}\ge S^{-2^n |B_1|a}\ge S^{-n/4}
 \qquad(R\ge1).
\]
By independence within a cube and a union bound over the cubes,
\[
 \begin{aligned}
 \PP\{\text{some cube has no empty ball in this family}\}
 &\le C_D S^{n/2}(1-S^{-n/4})^{c S^{n/2}/(R+1)^n}\\
 &\le C_D S^{n/2}\exp\left(-c\,\frac{S^{n/4}}{\log S}\right).
 \end{aligned}
\]
The sum over $S=2^j$ is finite. By Borel--Cantelli, almost surely
for all large dyadic $S$ and every $y\in\overline B_{DS}$ we can choose $z$
in its cube such that
\[
 |y-z|\le\sqrt S,\qquad
 \mathcal N(B_{R+1}(z))=0,\qquad W|_{B_R(z)}=0.
\]

Put $t=\sqrt S$ and $\rho=R/\sqrt n$. For $\rho\ge2$, integrate the
Gaussian density over $B_1(z)$ to get
\begin{equation}\label{trap:reach}
\PP_y\{B_t\in B_{\rho/2}(z)\}
 \ge |B_1|(2\pi t)^{-n/2}
       \exp\left(-\frac{(|z-y|+1)^2}{2t}\right)
 \ge e^{-C\sqrt S}.
\end{equation}
Let $\tau_Q$ be the first exit time from
$Q=z+(-\rho,\rho)^n\subset B_R(z)$. The function
\[
f(x)=\prod_{i=1}^n \cos\left(\frac{\pi(x_i-z_i)}{2\rho}\right)
\]
vanishes on $\partial Q$, satisfies $0<f\le1$ in $Q$, and
$-\Delta f/2=\lambda_Q f$ with $\lambda_Q=n\pi^2/(8\rho^2)$.
It\^o's formula for $e^{\lambda_Q r}f(B_r)$ stopped at
$\tau_Q\wedge s$ gives, for $x\in B_{\rho/2}(z)$,
\[
 \PP_x(\tau_Q>s)\ge
 \E_x[f(B_s)\mathbf1_{\{\tau_Q>s\}}]
 =e^{-\lambda_Qs}f(x)\ge2^{-n/2}e^{-\lambda_Qs}.
\]
Since $W\le1$ before time $t$ and $W=0$ in $Q$, for $s\ge t$
the Markov property gives
\[
 \begin{aligned}
 \E_y e^{-\lambda\int_0^s W(B_r)\,dr}
&\ge e^{-\lambda t}\PP_y\{B_t\in B_{\rho/2}(z)\}
\inf_{x\in B_{\rho/2}(z)}\PP_x\{\tau_Q>s-t\}\\
 &\ge 2^{-n/2}\exp\big(-\lambda t-C\sqrt S-\lambda_Q(s-t)\big).
 \end{aligned}
\]
For $s<t$ use $\E_y e^{-\lambda\int_0^sW(B_r)\,dr}\ge e^{-\lambda s}$.
Since $\lambda_Q=C_n/R^2$ and $\lambda\ge1$, these bounds prove
\eqref{trap:window}. In particular, at $y=0$, $s=S$ and $\lambda=1$,
\begin{equation}\label{trap:Zlower}
Z_0(S)\ge e^{-t-C\sqrt S}\,2^{-n/2}e^{-C(S-t)/R^2}
       \ge \exp\left(-\frac{CS}{(\log S)^{2/n}}\right).
\end{equation}

\section{Lower bound on the first eigenvalue: obstacle density}

For a deterministic open cube $Q$ of side $L$ sufficiently large,
choose $N\ge c L^n$ disjoint closed balls of radius five contained
in $Q$, for example on a lattice of spacing twelve. At a center $z$
consider the event
\[
 \mathcal N(B_{1/8}(z))=\mathcal N(\overline B_5(z))=1 .
\]
Its probability is $p=|B_{1/8}|e^{-|B_5|}>0$. The unique point
in $B_{1/8}(z)$ is retained because its closed ball of radius four
lies in $B_5(z)$. This gives $W\ge w_0$ on $B_{1/4}(z)$.
The events concern disjoint balls of radius five, so the number
of successes satisfies $Y\sim\operatorname{Bin}(N,p)$. Hence
\[
 \PP\{Y<pN/2\}\le e^{pN/2}(1-p+pe^{-1})^N
                   \le e^{-(1/2-e^{-1})pN}.
\]
Each success contributes at least $|B_{1/4}|$ to
$|\{W\ge w_0\}\cap Q|$. Since $N\ge cL^n$, there exist
$\theta,c>0$ such that
\begin{equation}\label{trap:density}
 \PP\big\{|\{W\ge w_0\}\cap Q|<\theta |Q|\big\}\le e^{-cL^n}.
\end{equation}

Now set $L=(A\log S)^{1/n}$ with $A$ large,
$k=\lceil S/L\rceil$, and $D=(-kL,kL)^n$. Partition $D$ up to
faces into $(2k)^n$ cubes of side $L$. By \eqref{trap:density}, if $cA>n+1$,
\[
 \sum_{S=2^j}\PP\{\exists Q:\ |Q\cap\{W\ge w_0\}|<\theta|Q|\}
 \le \sum_{S=2^j}(2k)^n e^{-cL^n}
 \le C\sum_{j\ge1}2^{j(n-cA)}<\infty ,
\]
where the sums start at large $j$ and $Q$ runs over the partition.
Thus the density bound holds almost surely in every cube for
all sufficiently large dyadic $S$.

On this event fix a cube $Q$ and $u\in H^1(Q)$. Set
$\bar u_Q=|Q|^{-1}\int_Q u$ and $E_Q=Q\cap\{W\ge w_0\}$.
Integrating $|\bar u_Q|^2\le2|u-\bar u_Q|^2+2|u|^2$ over $E_Q$
and using $|E_Q|\ge\theta|Q|$ gives
\[
 |Q|\,|\bar u_Q|^2\le
 \frac{2}{\theta}\int_{E_Q}|u-\bar u_Q|^2+
 \frac{2}{\theta w_0}\int_Q W |u|^2 .
\]
The Poincar\'e inequality on a cube gives
\[
 \int_Q |u|^2
 =\int_Q|u-\bar u_Q|^2+|Q|\,|\bar u_Q|^2
 \le C L^2\int_Q|Du|^2+C\int_Q W|u|^2.
\]
Sum over the partition, using $L\ge1$, to obtain the quadratic
form bound
\begin{equation}\label{trap:form}
 \tfrac12\int_D|Du|^2+\int_D W|u|^2
       \ge \frac{c}{L^2}\int_D |u|^2
                \qquad (u\in H^1_0(D)).
\end{equation}

\section{Lower bound on the error: the Dirichlet semigroup and exit times}

Fix a realization for which \eqref{trap:form} holds. For the first
exit time $\tau_D$ from $D$, the Dirichlet Feynman--Kac formula
represents the semigroup of $-\Delta/2+W$ on $D$ by
\[
 (T_s f)(x)=\E_x\left[
    e^{-\int_0^s W(B_r)\,dr} f(B_s)\mathbf1_{\{\tau_D>s\}}\right].
\]
For $v=T_s f$, $s>0$, the energy inequality \eqref{trap:form} gives
\[
 \frac12\frac{d}{ds}\|v\|_2^2
 =-\tfrac12\|Dv\|_2^2-\int_D W|v|^2
 \le -\frac c{L^2}\|v\|_2^2,\qquad
 \|T_s f\|_2\le e^{-cs/L^2}\|f\|_2 .
\]
For the pointwise bound write $T_S=T_1 T_{S-1}$. Since $W\ge0$,
the free Gaussian kernel gives
\[
 |(T_1 f)(0)|\le (2\pi)^{-n/2}\int_D e^{-|y|^2/2}|f(y)|\,dy
                           \le C\|f\|_{L^2(D)}.
\]
In particular,
\[
 (T_S\mathbf1)(0)\le C\|T_{S-1}\mathbf1\|_{L^2(D)}
             \le C |D|^{1/2}e^{-c(S-1)/L^2}.
\]
A path leaving $D$ by time $S$ has some coordinate of absolute
value at least $kL\ge S$ during $[0,S]$. The reflection principle
and the Gaussian tail bound yield
\[
 \PP_0(\tau_D\le S)\le 4n\,e^{-(kL)^2/(2S)}\le4n\,e^{-S/2}.
\]
The weight of this event is at most its probability. Since
$|D|\le C S^n$ and $\log S=o(S/L^2)$,
\begin{equation}\label{trap:Zupper}
Z_0(S)\le (T_S\mathbf1)(0)+\PP_0(\tau_D\le S)
 \le \exp\left(-\frac{cS}{(\log S)^{2/n}}\right)
\end{equation}
for all sufficiently large dyadic $S$ on the same event.

Intersect the two probability-one events for \eqref{trap:Zlower}
and \eqref{trap:Zupper}. For any real $S$ with $2^j\le S<2^{j+1}$,
nonnegativity of $W$ gives
\[
-\log Z_0(2^j)\le -\log Z_0(S)\le-\log Z_0(2^{j+1}).
\]
Since $2^j\le S<2^{j+1}$, both endpoint values of
$s(\log s)^{-2/n}$ are comparable to $S(\log S)^{-2/n}$.
This proves \eqref{trap:Z} for every sufficiently large $S$.
Only the threshold depends on the realization.

\addtocontents{toc}{\protect\GuideMark{\protect\GuideExtension}}
\chapter[Approximate correctors\protect\BookmarkResult{extensions of Section \ref*{in:contacts}}]{Approximate correctors: \mbox{\GuideExtension}}\label{app:cells}

\renewcommand{\displaygap}{5.85pt}\normalsize
We consider two extensions of Section~\ref{in:contacts}, neither
needed for Theorems~\ref{rate:periodic}--\ref{rate:randomvis}.
Can plane errors yield local correctors? How much regularity in
momentum suffices for varying slopes?

\section{Fixed slopes: plane errors and cell inequalities}\label{tr:fixed}

Fix $p$, assume comparison and write
\[
 \mathcal C_p f=-\tfrac{\sigma}{2}\Delta f+H(p+Df,y),\qquad
 \mathcal P^\eps v=v_s-\tfrac{\sigma\eps}{2}\Delta v+H(Dv,y/\eps).
\]

\subsection{Plane errors from global and local correctors}\label{tr:forward}

For $W=u_p$ and $W^\eps=W+\eps\chi(y/\eps)$,
\[
 \mathcal P^\eps W^\eps=(\mathcal C_p\chi)(y/\eps)-h(p).
\]
For viscosity inequalities, subtract $W$ from the test function
and rescale. Suppose the correctors satisfy $|\chi^\pm|\le A$ on
$\R^n$ and
\[
 \mathcal C_p\chi^-\le h(p)+d,\qquad
 \mathcal C_p\chi^+\ge h(p)-d,\qquad d\ge0 .
\]
Comparison with $W^{\eps,\pm}=W+\eps\chi^\pm(y/\eps)$ gives
\begin{equation}\label{tr:localplane}
 \begin{aligned}
 W^{\eps,-}-\eps\sup\chi^- -sd&\le u_p^\eps
                    \le W^{\eps,+}-\eps\inf\chi^+ +sd,\\
 |u_p^\eps-u_p|(x,t)&\le\eps\max_\pm\osc\chi^\pm+td\le 2\eps A+td .
 \end{aligned}
\end{equation}
For the discounted equation $\delta v_\delta+\mathcal C_p v_\delta=0$
take $\chi^\pm=\chi=v_\delta+h(p)/\delta$. Since
$\mathcal C_p\chi-h(p)=-\delta\chi$, \eqref{tr:localplane} with
$A=\|\chi\|_\infty$, $d=\delta A$ gives
\[
 |(u_p^\eps-u_p)(x,t)|\le 3t\|\delta v_\delta+h(p)\|_\infty
 \qquad(\delta=\eps/t).
\]

On $Q=x+(-L,L)^n$ there is also a boundary cost.
At a trial energy $c$, suppose
\[
 w_s+\mathcal C_p w=c,\quad w(\cdot,0)=0,\qquad
 \mathcal C_p\chi^-\le c+d,\quad \mathcal C_p\chi^+\ge c-d .
\]
Assume $|\chi^\pm|\le A$ on $\overline Q$ and
$|w-\chi^\pm|\le B$ on $\partial Q\times[0,t]$.
If $H$ is $V_0$-Lipschitz in momentum, comparison on $Q\times[0,t]$ gives
\[
 |w(x,t)|\le 2A+td+2nB\exp\big(-L+(V_0+\sigma/2)t\big).
\]
As in Section~\ref{04:barr}, take
$b=B\sum_{i,\pm}\exp(\pm(y_i-x_i)-L+(V_0+\sigma/2)s)$. Then
$b_s-\sigma\Delta b/2\ge V_0|Db|$. Compare $w$ from below with
$\chi^--A-sd-b$ and from above with $\chi^++A+sd+b$.
For $c=h(p)$ take $w=u_p^1-u_p$.

\subsection{Local correctors from plane errors: time penalization}\label{tr:reverse}

The unit-scale error $w=E_p=u_p^1-u_p$ satisfies
$w_s+\mathcal C_p w=h(p)$. Suppose $|w|\le A$ on
$U\times[\tau,2\tau]$ with $U$ open and $\tau>0$.
For $A>0$ put $\varphi(s)=3A(2s/\tau-3)^2$ and set
\[
 \chi^-(y)=\max_{\tau\le s\le2\tau}(w(y,s)-\varphi(s)),\qquad
 \chi^+(y)=\min_{\tau\le s\le2\tau}(w(y,s)+\varphi(s)).
\]
At $3\tau/2$ the penalty vanishes and at both endpoints it equals
$3A$. Thus $|\chi^\pm|\le A$ and both extrema occur at interior times.
If $f$ touches $\chi^-$ from above at $y$ and $s$ realizes the maximum,
$f+\varphi$ touches $w$ from above at $(y,s)$. At a lower contact
for $\chi^+$ use $f-\varphi$ and the minimizing time. Since
$|\varphi'|\le12A/\tau$, we obtain
\begin{equation}\label{tr:recover-error}
 \mathcal C_p\chi^-\le h(p)+12A/\tau,\qquad
 \mathcal C_p\chi^+\ge h(p)-12A/\tau\quad\text{in }U .
\end{equation}
For $A=0$ take $\chi^\pm=0$.

For $\tau\ge2$, Corollary~\ref{04:window} with $\eps=1/\tau$ and
$T=2$ gives, on the same event for all $|p|\le M$ and
$(y,s)\in B_{\tau D_*}\times[\tau,2\tau]$,
\[
 |E_p(y,s)|=\tau\big|(u_p^{1/\tau}-u_p)(y/\tau,s/\tau)\big|
 \le C\sqrt{\tau(1+\log\tau+a)} .
\]
Thus both one-sided inequalities in \eqref{tr:recover-error} hold
on $B_{\tau D_*}$ with error $C\sqrt{(1+\log\tau+a)/\tau}$.

\section{Varying slopes: error bounds for Lipschitz data}\label{tr:varying}

Section~\ref{tr:reverse} treats each $p$ separately. For the varying
slope $p=DW^\pm$ in \eqref{in:W-corrected}, we retain the Lipschitz
bound on $D\beta_M$ from \eqref{02:req-action} for $m=2$.

\subsection{Correctors with H\"older dependence on momentum}\label{tr:holder}

\begin{proposition}\label{tr:holder-cells}
Let $M>\Lip g$ and assume $D\beta_M$ is Lipschitz. Assume comparison,
\eqref{in:table}, and local Lipschitz continuity of $h,H$ in $p$,
uniformly in space. Suppose
\[
 \sup_{|p|\le M+1}\|\chi(p,\cdot)\|_{C^2}\le C_M,\qquad
 \sup_{|p|\le M+1}\|\mathcal C_p\chi(p,\cdot)-h(p)\|_\infty\le d
\]
and, for some $\alpha\in(0,1]$,
\begin{equation}\label{tr:holder-assumption}
 \|\chi(p,\cdot)-\chi(p',\cdot)\|_{C^1}\le C_M |p-p'|^\alpha,
\qquad |p|,|p'|\le M+1 .
\end{equation}
For either $\sigma=0$ or $\sigma=1$,
\begin{equation}\label{tr:holder-rate}
 |u^\eps(x,t)-u(x,t)|\le td+C\left(\eps+
 \int_\eps^{t+\eps}\left(\frac{\eps}{r}\right)^\alpha\,dr\right).
\end{equation}
For a fixed kernel, $C$ depends on $n,M$, the regularity bounds
above and $\Lip(D\beta_M)$, independently of $d$.
\end{proposition}

\begin{proof}
\hyperref[overview:cells]{\textit{Construct the correctors.}}
Fix a smooth nonnegative kernel $\rho$ supported in $B_1$ with
integral one. Set $\rho_\eta=\eta^{-n}\rho(\cdot/\eta)$ and
$\chi_\eta=\rho_\eta*_p\chi$ for $0<\eta\le1$. As in
Lemma~\ref{02:mom}, subtract the central value under each
differentiated kernel. Then
\[
 \begin{aligned}
 |D_p\chi_\eta|+|D^2_{\xi p}\chi_\eta|+|\partial_\eta\chi_\eta|
       &\le C\eta^{\alpha-1},&
 |D^2_{pp}\chi_\eta|&\le C\eta^{\alpha-2},\\
 |\mathcal C_p\chi_\eta-h(p)|&\le d+C\eta^\alpha .
 \end{aligned}
\]
The Laplacian commutes with averaging. Since the momenta vary
by at most $2\eta$ and the gradients by $C\eta^\alpha$, the Lipschitz
bounds on $h,H$ give the last estimate.

\smallskip\noindent\hyperref[overview:profiles]{\textit{Construct the comparison functions.}}
Use the shifted profiles $V^\pm$ and durations $r_\pm$ in
\eqref{02:pair}. In either case write $r=r_\pm$, $V=V^\pm$.
The Lipschitz bound for $D\beta_M$ gives
$V_s=-h(DV)$, $|D^2V|\le C/r$ almost everywhere and
$|V-u^\pm|\le\eps\max_{|p|\le M}|h(p)|$. Smooth in space on scale
$\eps$, setting $W^\pm=\rho_\eps*_y V^\pm$. Suppressing the
sign, write $p=DW$. Then
\[
 \begin{gathered}
 |W^\pm-u^\pm|\le C\eps,\qquad
 |Dp|+|p_s|\le C/r,\qquad |\Delta p|\le C/(\eps r),\\
 |W_s+h(p)|=\big|h(p)-\rho_\eps*_y h(DV)\big|\le C\eps/r .
 \end{gathered}
\]
Indeed $DV$ varies by at most $C\eps/r$ on the averaging ball.
Also $p_s=-\rho_\eps*_y D[h(DV)]$, so $|p_s|\le C/r$, and
$\|D\rho_\eps\|_1\le C/\eps$ gives the estimate for $\Delta p$.

\smallskip\noindent\hyperref[overview:add]{\textit{Add the correctors at the local slopes.}}
With $\eta=\eps/r$ we have $|\eta'|\le\eta/r$. Set
\[
 W^{\eps,\pm}(y,s)=W^\pm(y,s)
    +\eps\chi_{\eps/r_\pm(s)}(DW^\pm(y,s),y/\eps).
\]
By $\eps|Dp|\le C\eta$, $|DW^\eps-p-D_\xi\chi_\eta|\le C\eta^\alpha$,
so the gradients stay bounded.

The chain rule in \eqref{02:eight}, with the diffusion terms
multiplied by $\sigma$, gives
\[
 \begin{aligned}
 |\mathcal P^\eps W^\eps|
 &\le d+C\left(\frac{\eps}{r}+\eta^\alpha
        +\frac{\eps}{r}\eta^{\alpha-1}
        +\frac{\eps^2}{r^2}\eta^{\alpha-2}
        +\eps|\eta'|\eta^{\alpha-1}\right)\\
 &\le d+C\eta^\alpha .
 \end{aligned}
\]
Thus for $0\le s\le t$,
\begin{equation}\label{tr:smooth-cost}
 |W^{\eps,\pm}-u^\pm|\le C\eps,\qquad
 |\mathcal P^\eps W^{\eps,\pm}|\le d+C(\eps/r_\pm)^\alpha .
\end{equation}
The first estimate controls the errors at time zero and at $(x,t)$.
For $\ell_\pm(s)=d+C(\eps/r_\pm(s))^\alpha$, changing variables gives
\[
 \int_0^t\ell_-(s)\,ds=\int_0^t\ell_+(s)\,ds
     =td+C\int_\eps^{t+\eps}(\eps/r)^\alpha\,dr .
\]
Substituting in \eqref{two:res} proves \eqref{tr:holder-rate}.
\end{proof}

For $d=0$ and $\alpha=1$, \eqref{tr:holder-rate} recovers the
bound $C\eps[1+\log(1+t/\eps)]$ of Theorem~\ref{rate:periodicvis}
for $m=2$. For $\alpha<1$ it gives
$td+C_\alpha(\eps+\eps^\alpha t^{1-\alpha})$.

\subsection{Interpolation from a finite grid of slopes}\label{tr:convex-cells}

Section~\ref{two:smooth-min} combines solutions evolved from finitely
many planes. Here we interpolate the correctors at the grid points
before evaluating them at $DW^\pm$.

\smallskip\noindent\emph{One-sided bound: convexity.}
Suppose $\lambda_i\ge0$, $\sum_i\lambda_i=1$,
$p=\sum_i\lambda_i p_i$ and $|p_i-p|\le\eta$.
Let $\chi_i$ be classical subsolutions at $p_i$ with
$\mathcal C_{p_i}\chi_i\le h(p_i)+d_i$ on a common region.
With the weights fixed in space, $\bar\chi=\sum_i\lambda_i\chi_i$
satisfies
\begin{equation}\label{tr:convex-defect}
 \begin{aligned}
 p+D\bar\chi&=\sum_i\lambda_i(p_i+D\chi_i),\\
 \mathcal C_p\bar\chi-h(p)
 &\le\sum_i\lambda_i d_i+\sum_i\lambda_i h(p_i)-h(p)
 \le\sum_i\lambda_i d_i+L\eta ,
 \end{aligned}
\end{equation}
where $L$ bounds the Lipschitz constant of $h$ on the momentum ball.
The first inequality follows from convexity of $H(\cdot,y)$ and
linearity of the Laplacian. If $h$ has Lipschitz gradient, the
last term improves to $\tfrac12\Lip(Dh)\eta^2$ because
$\sum_i\lambda_i(p_i-p)=0$.

\smallskip\noindent\emph{Two-sided bounds: smoothed weights.}
To obtain both signs we use the gradient control in
\eqref{tr:holder-assumption}.
For fixed $t$, suppose the correctors satisfy the same bounds
only at vertices $p_i\in\overline B_{M+1}$ of a triangulation of
mesh $\le\eps/[2(t+\eps)]$ covering $\overline B_{M+1/2}$.
Let $\lambda_i$ be the piecewise affine barycentric coordinates.
For an even kernel with $\eta=\eps/(2r)$, set
\[
 a_i(p,\eta)=(\rho_\eta*_p\lambda_i)(p),\qquad
 \widetilde\chi(p,\xi,\eta)=\sum_i a_i(p,\eta)\chi(p_i,\xi).
\]
For $|p|\le M$ the kernel samples only the triangulated region.
The mesh size is at most $\eta$, and the kernel has zero first
moment. The barycentric identities therefore give
\[
 a_i\ge0,\quad \sum_i a_i=1,\quad \sum_i a_i p_i=p,\qquad
 a_i>0\ \Longrightarrow\ |p_i-p|\le2\eta .
\]
All sampled gradients differ by at most $C\eta^\alpha$.
As in the proof of Proposition~\ref{tr:holder-cells}, averaging the
cell equations bounds the absolute residual by $d+C\eta^\alpha$.
In each differentiated sum the coefficients add to zero, so we
may subtract any one sampled corrector before estimating the sum.
Since $\lambda_i\ge0$ and $\sum_i\lambda_i=1$, the $L^1$ norms
of the differentiated kernels give
\[
 \sum_i\big(|D_p a_i|+|\partial_\eta a_i|+\eta|D^2_{pp}a_i|\big)
 \le C/\eta .
\]
The derivative bounds in the proof of Proposition~\ref{tr:holder-cells}
therefore hold independently of the number of vertices. Substituting
$\widetilde\chi$ in the corrected functions gives \eqref{tr:holder-rate}.

\renewcommand{\displaygap}{6.8pt}\normalsize
\backmatter

\phantomsection
\addcontentsline{toc}{chapter}{References}
\renewcommand{\bibname}{References}


\begin{thebibliography}{99}
\small\fontsize{10}{11.8}\selectfont\raggedright
\interlinepenalty=10000
\setlength{\itemsep}{2.2pt plus 1pt minus .7pt}
\setlength{\parsep}{0pt}
\bibitem{ACvis} S. N. Armstrong and P. Cardaliaguet.
Quantitative stochastic homogenization of viscous Hamilton--Jacobi equations.
\emph{Comm. Partial Differential Equations} 40 (2015), 540--600.
\arxivref{1312.7593}.
\bibitem{AC} S. Armstrong and P. Cardaliaguet.
Stochastic homogenization of quasilinear Hamilton--Jacobi equations and geometric motions.
\emph{J. Eur. Math. Soc.} 20 (2018), 797--864.
\arxivref{1504.02045}.
\bibitem{ACS} S. N. Armstrong, P. Cardaliaguet and P. E. Souganidis.
Error estimates and convergence rates for the stochastic homogenization of Hamilton--Jacobi equations.
\emph{J. Amer. Math. Soc.} 27 (2014), 479--540.
\arxivref{1206.2601}.
\bibitem{AT} S. N. Armstrong and H. V. Tran.
Stochastic homogenization of viscous Hamilton--Jacobi equations and applications.
\emph{Anal. PDE} 7 (2014), 1969--2007. \arxivref{1310.1749}.
\bibitem{Bur} D. Burago.
Periodic metrics. \emph{Adv. Soviet Math.} 9 (1992), 205--210.
\doiref{10.1090/advsov/009/10}.
\bibitem{CI} I. Capuzzo-Dolcetta and H. Ishii.
On the rate of convergence in homogenization of Hamilton--Jacobi equations.
\emph{Indiana Univ. Math. J.} 50 (2001), 1113--1129.
\doiref{10.1512/iumj.2001.50.1933}.
\bibitem{Coop} W. Cooperman.
A near-optimal rate of periodic homogenization for convex Hamilton--Jacobi equations.
\emph{Arch. Ration. Mech. Anal.} 245 (2022), 809--817. \arxivref{2110.09430}.
\bibitem{CIL} M. G. Crandall, H. Ishii and P.-L. Lions.
User's guide to viscosity solutions of second order partial differential equations.
\emph{Bull. Amer. Math. Soc.} 27 (1992), 1--67. \arxivref{math/9207212}.

\bibitem{DK} A. Davini and E. Kosygina.
Homogenization of viscous and non-viscous HJ equations: a remark and an application.
\emph{Calc. Var. Partial Differential Equations} 56 (2017), Paper No.~95.
\arxivref{1608.01893}.

\bibitem{DSZ} A. Davini, R. Saona and B. Ziliotto.
Stochastic homogenization of HJ equations: a differential game approach.
\emph{Ann. Inst. H. Poincar\'e C Anal. Non Lin\'eaire} (2026), online first.
\doiref{10.4171/AIHPC/174}.
\bibitem{Evans} L. C. Evans.
The perturbed test function method for viscosity solutions of nonlinear PDE.
\emph{Proc. Roy. Soc. Edinburgh Sect. A} 111 (1989), 359--375.
\doiref{10.1017/S0308210500018631}.
\bibitem{Evans92} L. C. Evans.
Periodic homogenisation of certain fully nonlinear partial differential equations.
\emph{Proc. Roy. Soc. Edinburgh Sect. A} 120 (1992), 245--265.
\doiref{10.1017/S0308210500032121}.
\bibitem{Fuk} R. Fukushima.
From the Lifshitz tail to the quenched survival asymptotics in the trapping problem.
\emph{Electron. Commun. Probab.} 14 (2009), 435--446. \arxivref{0905.4436}.

\bibitem{Gao} H. Gao.
Random homogenization of coercive Hamilton--Jacobi equations in 1d.
\emph{Calc. Var. Partial Differential Equations} 55 (2016), Paper No.~30.
\arxivref{1507.07048}.
\bibitem{GJTZ} X. Guo, W. Jing, H. V. Tran and Y. P. Zhang.
Quantification of ergodicity for Hamilton--Jacobi equations in a dynamic random environment.
Preprint, 2026. \arxivref{2604.00315}.
\bibitem{HJMT} Y. Han, W. Jing, H. Mitake and H. V. Tran.
Quantitative homogenization of state-constraint Hamilton--Jacobi equations on perforated domains and applications.
\emph{Arch. Ration. Mech. Anal.} 249 (2025), Paper No.~18. \arxivref{2405.01408}.
\bibitem{JSTY} J. Jang, Q. Sun, H. V. Tran and Y. Yu.
Optimal convergence rates in periodic homogenization of nonconvex Hamilton--Jacobi equations.
Preprint, 2026. \arxivref{2608.18032}.
\bibitem{JST} W. Jing, P. E. Souganidis and H. V. Tran.
Stochastic homogenization of viscous superquadratic Hamilton--Jacobi equations in dynamic random environment.
\emph{Res. Math. Sci.} 4 (2017), Paper No.~6. \arxivref{1606.06409}.
\bibitem{KRV} E. Kosygina, F. Rezakhanlou and S. R. S. Varadhan.
Stochastic homogenization of Hamilton--Jacobi--Bellman equations.
\emph{Comm. Pure Appl. Math.} 59 (2006), 1489--1521.
\doiref{10.1002/cpa.20137}.
\bibitem{KV} E. Kosygina and S. R. S. Varadhan.
Homogenization of Hamilton--Jacobi--Bellman equations with respect to time-space shifts in a stationary ergodic medium.
\emph{Comm. Pure Appl. Math.} 61 (2008), 816--847.
\doiref{10.1002/cpa.20220}.
\bibitem{LPV} P.-L. Lions, G. Papanicolaou and S. R. S. Varadhan.
Homogenization of Hamilton--Jacobi equations. Unpublished manuscript, 1987.
\bibitem{LSst} P.-L. Lions and P. E. Souganidis.
Homogenization of “viscous” Hamilton--Jacobi equations in stationary ergodic media.
\emph{Comm. Partial Differential Equations} 30 (2005), 335--375.
\doiref{10.1081/PDE-200050077}.
\bibitem{LTY} Z. Liu, H. V. Tran and Y. Yu.
Sharp global and almost everywhere convergence rates for periodic homogenization of viscous quadratic Hamilton--Jacobi equations.
Preprint, 2026. \arxivref{2604.19948}.
\bibitem{MTY} H. Mitake, H. V. Tran and Y. Yu.
Rate of convergence in periodic homogenization of Hamilton--Jacobi equations: the convex setting.
\emph{Arch. Ration. Mech. Anal.} 233 (2019), 901--934.
\arxivref{1801.00391}.
\bibitem{NT} H. Nguyen-Tien.
Optimal convergence rate for homogenization of convex Hamilton--Jacobi equations in the periodic spatial-temporal environment.
\emph{Asymptot. Anal.} 138 (2024), 135--150. \arxivref{2212.14782}.
\bibitem{QSTY} J. Qian, T. Sprekeler, H. V. Tran and Y. Yu.
Optimal rate of convergence in periodic homogenization of viscous Hamilton--Jacobi equations.
\emph{Multiscale Model. Simul.} 22 (2024), 1558--1584.
\doiref{10.1137/24M1642822}.
\bibitem{Qin} K. Qin.
Convergence rates in the periodic homogenization of vanishing-viscous Hamilton--Jacobi equations.
Preprint, September 2026. \arxivref{2609.30693}.
\bibitem{RT} F. Rezakhanlou and J. E. Tarver.
Homogenization for stochastic Hamilton--Jacobi equations.
\emph{Arch. Ration. Mech. Anal.} 151 (2000), 277--309.
\doiref{10.1007/s002050050198}.
\bibitem{Schwab} R. W. Schwab.
Stochastic homogenization of Hamilton--Jacobi equations in stationary ergodic spatio-temporal media.
\emph{Indiana Univ. Math. J.} 58 (2009), 537--582. \doiref{10.1512/iumj.2009.58.3455}.
\bibitem{Soug} P. E. Souganidis.
Stochastic homogenization of Hamilton--Jacobi equations and some applications.
\emph{Asymptot. Anal.} 20 (1999), 1--11.
\doiref{10.3233/ASY-1999-332}.
\bibitem{Szn} A.-S. Sznitman.
Brownian asymptotics in a Poissonian environment.
\emph{Probab. Theory Related Fields} 95 (1993), 155--174.
\doiref{10.1007/BF01192268}.

\bibitem{TY} H. V. Tran and Y. Yu.
Optimal convergence rate for periodic homogenization of convex Hamilton--Jacobi equations.
\emph{Indiana Univ. Math. J.} 74 (2025), 555--573.
\arxivref{2112.06896}.
\bibitem{Zil} B. Ziliotto.
Stochastic homogenization of nonconvex Hamilton--Jacobi equations: a counterexample.
\emph{Comm. Pure Appl. Math.} 70 (2017), 1798--1809.
\arxivref{1512.06375}.
\end{thebibliography}
\end{document}